\documentclass[aos,preprint]{imsart}

\RequirePackage{amsmath,amssymb,amsthm,mathtools}
\RequirePackage[numbers,sort&compress]{natbib}
\RequirePackage[colorlinks,citecolor=blue,urlcolor=blue,linkcolor=blue]{hyperref}
\RequirePackage{graphicx,booktabs}
\RequirePackage{enumitem}

\startlocaldefs
\numberwithin{equation}{section}
\theoremstyle{plain}
\newtheorem{theorem}{Theorem}[section]
\newtheorem{lemma}[theorem]{Lemma}
\newtheorem{proposition}[theorem]{Proposition}
\newtheorem{corollary}[theorem]{Corollary}

\theoremstyle{definition}
\newtheorem{definition}[theorem]{Definition}
\newtheorem{assumption}[theorem]{Assumption}

\newcommand{\R}{\mathbb R}
\newcommand{\E}{\mathbb E}
\newcommand{\Prb}{\mathbb P}
\newcommand{\cF}{\mathcal F}
\newcommand{\cG}{\mathcal G}
\newcommand{\norm}[1]{\lVert #1\rVert}
\newcommand{\abs}[1]{\lvert #1\rvert}
\newcommand{\qv}[1]{\langle #1\rangle}          %
\newcommand{\VoV}{\mathrm{VoV}}
\newcommand{\Lev}{\mathrm{Lev}}
\newcommand{\TV}{\operatorname{TV}}
\newcommand{\KL}{\operatorname{KL}}
\newcommand{\BG}[1]{\norm{#1}_{\beta}}           %
\newcommand{\epsn}{\varepsilon_n}               %

\newcommand{\Thz}{\Theta_0}
\newcommand{\Throu}{\Theta_{\mathrm{rough}}}
\newcommand{\Threg}{\Theta_{\mathrm{reg}}}
\newcommand{\ThLevy}{\Theta_{\mathrm{L\acute evy}}}
\newcommand{\ThTC}{\Theta_{\mathrm{TC}}}
\newcommand{\condR}{\textup{(R)}}               %
\newcommand{\condS}{\ensuremath{\textup{(S}_\kappa\textup{)}}}
\newcommand{\ECF}{\widehat{\varphi}}
\newcommand{\chat}{\widehat c}
\newcommand{\clip}{\mathfrak t}

\endlocaldefs

\AtBeginDocument{\hypersetup{pdfsubject={}}}
\begin{document}
\begin{frontmatter}
\title{Volatility of volatility and leverage under infinite-variation jumps: a square-root law}
\runtitle{Vol-of-vol and leverage under jumps}

\begin{aug}
\author[A]{\fnms{Yi}~\snm{Liu}\ead[label=e1]{yliu42@yorku.ca}}
\address[A]{York University\printead[presep={,\ }]{e1}}
\runauthor{Y. Liu}
\end{aug}

\begin{abstract}
We determine the minimax rates for estimating the volatility of volatility $\qv{c,c}_1$ (under a standard regularity condition on the volatility coefficients) and the leverage $\qv{X,c}_1$ from $n$ high-frequency observations of an It\^o semimartingale whose jump compensator is bounded in the Blumenthal--Getoor norm of index $\beta<2$. The rates depend on how the compensator may vary in time. Over the standard nonparametric class, which leaves this variation unrestricted, the minimax rate is $n^{-1/4}\vee n^{-(2-\beta)/4}$. Its jump term is the square root of the jump bias of spot-variance estimation at a fixed frequency, so the jump-free rate $n^{-1/4}$ is attained only for $\beta\le1$. If the compensator is an It\^o process this critical index rises to $3/2$, and L\'evy jumps impose no barrier. Whether the logarithm of the Jacod--Rei\ss\ rate for integrated volatility enters these rates is determined by the regularity of the compensator at the sampling scale. Jumps that react to the price within a sampling interval also show that, for indices above one, the Jacod--Rei\ss\ rate is not attainable over their general class. The lower bounds over the standard class use a hidden spot-variance shift that moves both functionals by the square root of its size, and characteristic-function estimators on blocks of class-dependent length attain the rates.
\end{abstract}

\begin{keyword}[class=MSC]
\kwdgroup[type=primary]{\kwd{62M05}\kwd{62G20}}
\kwdgroup[type=secondary]{\kwd{62C20}\kwd{60G51}\kwd{62P05}}
\end{keyword}

\begin{keyword}
\kwd{High-frequency data}
\kwd{volatility of volatility}
\kwd{leverage effect}
\kwd{infinite-variation jumps}
\kwd{Blumenthal--Getoor index}
\kwd{minimax rates}
\kwd{empirical characteristic function}
\end{keyword}
\end{frontmatter}

\section{Introduction}\label{sec:intro}

In stochastic volatility models the spot variance $c_t$ of an asset price is itself a random process, and two of its features are of particular importance in applications: how strongly it fluctuates and how its fluctuations co-move with returns. They are measured by the \emph{volatility of volatility} $\VoV=\qv{c,c}_1$ and the \emph{leverage} $\Lev=\qv{X,c}_1$, the quadratic covariation of the log-price $X$ with $c$. The negative correlation between returns and volatility changes is one of the oldest stylised facts of equity markets \cite{christie1982stochastic,bollerslev2006leverage,aitsahalia2013leverage,bandi2012time}, and the variance of variance is priced: it is traded through options on the VIX, and variance-of-variance risk premia carry information about future returns and tail risk \cite{bollerslev2009expected,park2015volatility,huang2019volatility}. From high-frequency returns both quantities are estimated by differencing spot-variance estimates over adjacent windows. For observations without microstructure noise these estimators converge at the rate $n^{-1/4}$ and satisfy central limit theorems \cite{vetter2015estimation,wang2014estimation,kalnina2017nonparametric,aitsahalia2017estimation,stoltenberg2022clt,toscano2024vov}, which have been extended to noisy observations, with the rate $n^{-1/8}$ \cite{li2022volatility}, and to irregular sampling and rough volatility \cite{chen2026leverage,chen2026rough}.

Asset prices jump, however, and their jumps are often highly active. Estimates of the Blumenthal--Getoor index $\beta$ of the small jumps, computed from transaction data on individual stocks, lie between $1.4$ and $1.8$ \cite[Table~4]{aitsahalia2009estimating} (see also \cite{todorov2010activity,aitsahalia2012analyzing}), so that the jumps have infinite variation. In this regime truncation-based estimators of integrated and spot variance lose their optimality as $\beta$ grows \cite{mancini2009nonparametric,boniece2024efficient,boniece2025debiased}, and estimators based on the empirical characteristic function of the increments \cite{jacod2014efficient,liu2018spot,jacod2018limit} carry, over general jump classes, a jump bias of order $(n\log n)^{-(2-\beta)/2}$ or $n^{-(2-\beta)/2}$, depending on the frequency at which the characteristic function is evaluated. For integrated volatility an error of the first order is unavoidable. Jacod and Rei\ss\ \cite{jacod2014remark} proved that over the class of semimartingales whose jump compensator is bounded in the Blumenthal--Getoor norm no estimator of $\int_0^1c_t\,dt$ converges faster than
\begin{equation}\label{eq:JR}
 n^{-1/2}\vee\epsn,\qquad \epsn=\epsn(\beta)=(n\log n)^{-(2-\beta)/2},
\end{equation}
and that this rate is attained for L\'evy processes.

For the volatility of volatility and the leverage, Liu, Liu, Yang and Zhou \cite{liu2025ecf} recently constructed estimators based on the empirical characteristic function and proved central limit theorems at the rate $n^{-1/4}$ under infinite-variation jumps. Their jumps consist of a locally $\beta$-stable component $\int\gamma\,dL$ and a general component $J'$ of index $r$, and their central limit theorem holds for $\beta<3/2$ and $r<1$ in the case of $\VoV$, and for $\max\{\beta,r\}\le1$ in the case of $\Lev$. How fast can $\VoV$ and $\Lev$ be estimated when the jumps have an arbitrary index $\beta<2$, and how does the jump bias enter their rates? We show that the answer to both questions depends on how fast the jump compensator $\nu_t$ may vary in time, a feature that leaves the polynomial order of the rate for integrated volatility unchanged.

Over the standard nonparametric class, in which the compensator is bounded in the Blumenthal--Getoor norm at each time but may vary arbitrarily in time, we show that the minimax rate for both functionals is
\[
 n^{-1/4}\vee n^{-(2-\beta)/4}.
\]
The jump term is the square root of the jump bias $n^{-(2-\beta)/2}$ of spot-variance estimation at a fixed frequency, and we call this the \emph{square-root law}. In particular, the rate $n^{-1/4}$ of the jump-free case is attained if and only if $\beta\le1$, and at the empirically typical value $\beta=1.5$ the rate is $n^{-1/8}$. The reason is that $\VoV$ and $\Lev$ are second-order functionals of the spot variance. A perturbation of $c$ that the jumps hide at every instant can change them by the square root of its size, and thus by much more than it changes $\int_0^1c_t\,dt$. The rate is attained by characteristic-function estimators on blocks of length $n^{-1/2}\vee n^{-(2-\beta)/2}$, which for $\beta>1$ are much longer than the windows of length $n^{-1/2}$ used in the central limit theory. For $\beta>4/3$ the standard window does not suffice: when the compensator changes from block to block, the jump bias of the standard window accumulates in the squared differences of the spot estimates, and the resulting estimator of $\VoV$ misses the minimax rate for every $\beta>4/3$ and is inconsistent for $\beta\ge3/2$.

Time regularity of the compensator raises the critical index. If $t\mapsto\nu_t$ is an It\^o process in the Blumenthal--Getoor norm, the minimax rate is $n^{-1/4}\vee\epsn$, so that $n^{-1/4}$ is attained up to $\beta=3/2$. For L\'evy jumps the rate is $n^{-1/4}$ for every $\beta<2$, and in time-changed L\'evy models, where the jump bias is proportional to $c_t$, the same holds for scale-free functionals such as $\qv{X,\log c}_1$. Whether the logarithm in $\epsn$ appears depends on a weak continuity condition on the compensator at the sampling scale. Under this condition with a small enough exponent ($\kappa<\beta/4$ in Theorem~\ref{thm:sharp}), the minimax rate over the standard class is the square root of \eqref{eq:JR}. Without it, a compensator that reacts to the price within a sampling interval can reproduce additional Gaussian variance exactly, and the rate carries no logarithm. The same mechanism applies to integrated volatility. It shows that for $\beta>1$ the rate \eqref{eq:JR}, which is minimax over the L\'evy subclass, is not attainable over the general class of Jacod and Rei\ss, and thereby answers a question raised in \cite{jacod2014remark}. For the jump conditions of \cite{liu2025ecf}, these results imply that their index condition on the general jump component cannot be relaxed beyond $1$, and that for their locally stable component, under the additional conditions of Proposition~\ref{prop:liu}, the leverage can be estimated at the rate $n^{-1/4}$ up to $\beta=3/2$.

Our lower bounds rest on a perturbation that we call the \emph{drift budget}. The spot variance is shifted by a process with values in $[0,\eta_n]$ that the jumps hide, so that the observations cannot reveal it. A shift of this amplitude whose drift is of order one can mean-revert at speed $\eta_n^{-1}$, with a volatility of order $\eta_n^{1/2}$, and if it is driven by the Brownian motion $B$ of $c$, which is correlated with the price, it moves $\VoV$ and $\Lev$ by order $\eta_n^{1/2}$, much more than its size. The jumps hide shifts of size $\epsn$ through the construction of \cite{jacod2014remark}, and shifts of size $n^{-(2-\beta)/2}$ when they may react to the price. Because the shift is driven by the Brownian motion of $c$, the increments of the perturbed model are no longer independent. We therefore condition on the drivers of the volatility, as in Hoffmann's jump-free lower bound \cite{hoffmann2002rate}, and show that the conditional laws retain the product structure to which the total-variation bound of \cite{jacod2014remark} applies. In the upper bounds the jump bias of the spot estimates is itself a process, which may follow the compensator and correlate with the estimation noise, and the block length balances its covariation with $c$, which its quadratic variation controls, against the discretisation error. The lower-bound constructions over the four main classes differ only in how large a shift the jumps can hide and how fast it may move, and this suggests a continuum of critical indices for intermediate time regularity.

Under infinite-variation jumps, optimal rates are best understood for integrated volatility. Jacod and Todorov \cite{jacod2014efficient} constructed estimators that attain the optimal rate under locally stable jumps of any index $\beta<2$ and are efficient for symmetric jumps; see \cite{jacod2018limit} for local empirical characteristic exponents, \cite{boniece2024efficient,boniece2025debiased} for truncated estimators of integrated and spot volatility, and \cite{mykland2009inference,jacod2012discretization,aitsahalia2014high} for the general framework. Optimal rates are also known for the jump activity index \cite{aitsahalia2012identifying,bull2016near,mies2020rate}, for covariances of L\'evy processes \cite{papagiannouli2020minimax}, for testing the characteristics of L\'evy processes \cite{reiss2013testing}, for time-changed L\'evy models observed with noise \cite{bull2014estimating}, and for the roughness of the volatility path \cite{chong2024minimax}. Without jumps, $n^{-1/4}$ is attained for the volatility of volatility and the leverage \cite{wang2014estimation,vetter2015estimation}, and Hoffmann's analysis of a parametric stochastic volatility model \cite{hoffmann2002rate} gives a lower bound of this order for the volatility of volatility; our construction gives it for both functionals over the nonparametric class. Estimation from option prices \cite{chong2024volatility} uses different information and is not considered here.

The paper is organised as follows. Section~\ref{sec:setting} introduces the model, the parameter classes and the notion of minimax rate. Section~\ref{sec:results} states the main results: the square-root law over the standard class (Theorem~\ref{thm:rough}), the rates for regular compensators, L\'evy jumps and time changes, the logarithm-exact rates and the lower bound for integrated volatility (Corollary~\ref{cor:IV}), and the consequences for the conditions of \cite{liu2025ecf}. Section~\ref{sec:ideas} explains the constructions behind the proofs, Section~\ref{sec:sim} reports simulations, and Section~\ref{sec:disc} discusses extensions and open problems. All proofs are in the supplement \cite{liu2026supp}, whose sections and results carry the prefix S.

\section{Setting and parameter classes}\label{sec:setting}

We write $a\vee b=\max\{a,b\}$, $a\wedge b=\min\{a,b\}$, $\Delta=\Delta_n=1/n$, $\Delta_iX=X_{i/n}-X_{(i-1)/n}$, and $a_n\lesssim b_n$ if $a_n\le Cb_n$ for a constant $C$ that does not depend on $n$ or on the model within the class under consideration; $a_n\asymp b_n$ means $a_n\lesssim b_n\lesssim a_n$. Throughout, $\epsn=\epsn(\beta)=(n\log n)^{-(2-\beta)/2}$, without the floor $n^{-1/2}$ of \eqref{eq:JR}, and $\log$ is the natural logarithm.

\subsection{Model and targets}

On a filtered probability space $(\Omega,\cF,(\cF_t)_{t\in[0,1]},\Prb)$ we observe $X_{i/n}$, $i=0,\dots,n$, where
\begin{equation}\label{eq:model}
 \begin{split}
 X_t={}&X_0+\int_0^tb_s\,ds+\int_0^t\sqrt{c_s}\,dW_s\\
 &+\int_0^t\!\!\int x\mathbf 1_{\{|x|\le1\}}(\mu-\nu)(ds,dx)+\int_0^t\!\!\int x\mathbf 1_{\{|x|>1\}}\mu(ds,dx),
 \end{split}
\end{equation}
\begin{equation}\label{eq:cmodel}
 c_t=c_0+\int_0^ta_s\,ds+\int_0^ts_s\,dB_s+\int_0^ts'_s\,dB'_s .
\end{equation}
Here $W,B,B'$ are $(\cF_t)$-Brownian motions with $d\qv{W,B}_t=\rho_t\,dt$, $|\rho_t|\le\bar\rho<1$, and $B'$ independent of $(W,B)$; $\mu$ is the jump measure of $X$, and its compensator is $\nu(dt,dx)=\nu_t(dx)\,dt$ with a predictable kernel $\nu_t$. The coefficients $b,a,s,s',\rho$ are predictable. The targets are
\begin{equation}\label{eq:targets}
 \VoV=\qv{c,c}_1=\int_0^1q_t\,dt,\qquad \Lev=\qv{X,c}_1=\int_0^1\varkappa_t\,dt,
\end{equation}
where $q_t=s_t^2+s_t'^2$ and $\varkappa_t=\sqrt{c_t}\,\rho_ts_t$. Both are random variables, and an estimator is a measurable function $T_n$ of $(X_{i/n})_{i\le n}$.

For a signed measure $m$ on $\R\setminus\{0\}$ and $\beta\in[0,2]$ we write
\[
 \BG m=\int(|x|^\beta\wedge1)\,d|m|(x),\qquad \psi_m(u)=\int\bigl(e^{iux}-1-iux\mathbf 1_{\{|x|\le1\}}\bigr)\,m(dx),
\]
and $\mathcal M_\beta$ for the space of signed measures with $\BG m<\infty$. For $m\ge0$, $\BG m$ is the Blumenthal--Getoor norm, and $\psi_m$ is the L\'evy exponent of the compensated jump part.

\subsection{Parameter classes}

\begin{definition}[Parameter classes]\label{def:classes}
Let $\beta\in[0,2)$, $R>0$ and $A>1$.
\begin{enumerate}
\item[(a)] $\Thz(A)$ is the class of models \eqref{eq:model}--\eqref{eq:cmodel} with $|b|,|a|,|s|,|s'|\le A$, $A^{-1}\le c\le A$ and $\nu_t(\{|x|>1\})\le A$ for all $t$.
\item[(b)] $\Throu(\beta,R,A)$ is the subclass of $\Thz(A)$ with $\BG{\nu_t}\le R$ for all $t$.
\item[(c)] $\Threg(\beta,R,A)$ is the subclass of $\Throu(\beta,R,A)$ in which $t\mapsto\nu_t$ is an It\^o process in $\mathcal M_\beta$ in the following weak sense: for every measurable $f:\R\to\mathbb C$ with $|f(x)|\le|x|^\beta\wedge1$,
\[
 \nu_t(f)=\nu_0(f)+\int_0^t\alpha_r(f)\,dr+\int_0^t\varsigma_r(f)\,dB_r+\int_0^t\varsigma'_r(f)\,dB'_r
\]
with predictable coefficients satisfying $|\alpha(f)|,|\varsigma(f)|,|\varsigma'(f)|\le A$.
\item[(d)] $\ThLevy(\beta,R,A)$ is the subclass of $\Throu(\beta,R,A)$ with $\nu_t\equiv\nu$ deterministic and constant in time.
\item[(e)] $\ThTC(\beta,R,A)$ is the subclass of $\Throu(\beta,R,A)$ of time-changed models, $\nu_t=(c_t/\bar c)\,\bar\nu$ for a constant $\bar c>0$ and a fixed measure $\bar\nu\ge0$.
\end{enumerate}
For each class $\Theta$ we write $\Theta^+$ for its intersection with Assumption~\ref{ass:R} below.
\end{definition}

Throughout, statements about $\VoV$ are over the classes $\Theta^+$. Lower bounds for $\Lev$ assume $\bar\rho>0$, since $\Lev\equiv0$ if $\bar\rho=0$.

The class $\Throu$ bounds the Blumenthal--Getoor norm of $\nu_t$ at each time and places no restriction on its time variation. It is the standard nonparametric jump class of high-frequency statistics. Indeed, its condition is the jump condition of the class $\mathcal S^\beta_A$ of Jacod and Rei\ss\ \cite{jacod2014remark} (defined before Corollary~\ref{cor:IV}), after localization, with a constant that depends on the localization, it follows from the jump part of Jacod's assumption (H-$\beta$) \cite{jacod2012discretization,aitsahalia2014high}, and it holds for the general jump component of index $\beta$ in \cite{liu2025ecf} when their bounds hold globally. With the volatility conditions of $\Thz(A)$, common to all our classes, $\Throu(\beta,R,A)\subset\mathcal S^\beta_{2A+R}$.

In the class $\Threg$ the compensator moves like an It\^o process with coefficients bounded in the same norm. Up to an arbitrarily small loss in $\beta$, this class covers the locally stable component $\gamma_t\,dL_t$ of \cite{liu2025ecf} with strictly stable $L$ and an It\^o process $\gamma$ bounded away from zero, stable-like jumps with It\^o-modulated intensities as in \cite{jacod2014efficient}, and a time-varying activity index \cite{todorov2017testing}. The loss arises because a locally $\beta$-stable measure has infinite $\BG\cdot$ but finite $\norm{\cdot}_{\beta'}$ for $\beta'>\beta$. Since $c$ is an It\^o process, $\Threg$ also contains the time-changed class $\ThTC$, the high-frequency version of the time-changed L\'evy models of \cite{carr2004time,bull2014estimating}: $\ThTC(\beta,R,A)\subset\Threg(\beta,R,A\vee RA^2)$.

Even without jumps, block-based estimation of $\VoV$ at the rate $n^{-1/4}$ needs some time regularity of the volatility coefficients. In $\Thz$ they are bounded and predictable, and they can be adapted to a fixed grid of blocks so that estimators on this grid have a bias of order one (Remark~S2.3). Following the literature (see condition (9) in \cite{liu2025ecf}), we therefore impose the following condition in the upper bounds for $\VoV$ and the other second-order functionals $\qv{\log c}_1$ and $\Lev/\sqrt\VoV$. The upper bounds for $\Lev$ and $\qv{X,\log c}_1$ hold without it. All our lower-bound constructions satisfy it, so the lower bounds hold over the smaller classes $\Theta^+$.

\begin{assumption}[Condition \condR]\label{ass:R}
For all $0\le u\le t\le1$,
\[
 \E|q_t-q_u|^2+\E|\varkappa_t-\varkappa_u|^2\le A\,|t-u| .
\]
\end{assumption}

For a shift-averaged version of $\widehat\VoV$ the leverage half \textup{(R$'$)} of \condR, $\E|\varkappa_t-\varkappa_u|^2\le A|t-u|$, suffices (Proposition~S2.17). Whether the logarithm in \eqref{eq:JR} is attainable depends on a weak form of continuity of the compensator at the sampling scale.

\begin{assumption}[Condition $\condS$]\label{ass:S}
Let $\kappa>0$. The model satisfies $\condS$ if, for all $u\in\R$ with $|u|\ge1$ and all $0\le r\le t\le1$ with $t-r\le2/n$,
\[
 \bigl(\E|\psi_{\nu_t}(u)-\psi_{\nu_r}(u)|^2\bigr)^{1/2}\le A\,|u|^{\beta\vee1}\,n^{-\kappa}.
\]
\end{assumption}

Since $|\psi_m(u)|\le3|u|^{\beta\vee1}\BG m$ for $|u|\ge1$, condition $(\mathrm S_{1/2})$ holds on $\Threg$, $\ThTC$ and $\ThLevy$ with $A$ replaced by a constant that depends only on $A$ and $R$, and $\condS$ holds with constant $A$ for every $\kappa<1/2$ and $n\ge n_0$. On $\Throu$, by contrast, it fails in general, since the compensator may react to the price within a sampling interval.

\subsection{Rates}

Let $\Theta$ be a class, $F$ a functional of the latent path, such as $\VoV$ or $\Lev$, and $r_n\to0$. We say that $r_n$ is a \emph{lower rate} for $F$ over $\Theta$ if there are constants $c,c'>0$ such that
\[
 \liminf_{n\to\infty}\ \inf_{T_n}\ \sup_{\Theta}\ \Prb\bigl(|T_n-F|\ge c\,r_n\bigr)\ \ge\ c',
\]
where the infimum extends over all estimators, that is, all measurable functions $T_n$ of $(X_{i/n})_{i\le n}$. We say that $r_n$ is an \emph{upper rate} if there are estimators $T_n$ with
\[
 \lim_{M\to\infty}\ \limsup_{n\to\infty}\ \sup_{\Theta}\ \Prb\bigl(|T_n-F|>M\,r_n\bigr)=0,
\]
that is, $T_n-F=O_{\Prb}(r_n)$ uniformly over $\Theta$. A rate that is both is the \emph{minimax rate}. As in \cite{jacod2014remark}, the models may depend on $n$, and so may the class, as the class defined by $\condS$ does through the factor $n^{-\kappa}$ and the lag $2/n$ in Assumption~\ref{ass:S}. In both displays the supremum at sample size $n$ then runs over the class at that $n$. Since $F$ is random, these are statements about the prediction of a functional of the latent path, as is usual in high-frequency statistics.

\section{Main results}\label{sec:results}

Table~\ref{tab:rates} lists the minimax rates proved in this section for each class of Definition~\ref{def:classes}, together with the block length of a rate-optimal estimator, the critical index and the result that contains the rate. The upper bounds of Theorems~\ref{thm:rough}, \ref{thm:reg} and~\ref{thm:levy} and of Propositions~\ref{prop:tc} and~\ref{prop:liu} are attained by the estimators of Definition~\ref{def:estimator} below, with a block length that depends on the class, and the logarithm-exact rates of Theorem~\ref{thm:sharp} by a two-scale version of them (Section~\ref{sec:log}). Section~\ref{sec:ideas} explains the constructions behind the lower bounds and the choice of the block length.

\begin{table}[tbp]
\caption{Minimax rates for $\VoV$ and $\Lev$. For $\VoV$ all classes are intersected with condition \condR, and for $\Lev$ the lower bounds assume $\bar\rho>0$. Here $\epsn=(n\log n)^{-(2-\beta)/2}$, $h$ is the block length of a rate-optimal estimator, and $\beta^*$ is the supremum of the indices $\beta$ for which $n^{-1/4}$ is attained. Where the rate involves $\epsn$ and exceeds $n^{-1/4}$, the rate-optimal estimator is the two-scale estimator of Theorem~\ref{thm:sharp}.}\label{tab:rates}
\centering\footnotesize
\setlength{\tabcolsep}{4.5pt}
\begin{tabular}{@{}lllll@{}}
\toprule
class & minimax rate & block length $h$ & $\beta^*$ & result\\
\midrule
no jumps & $n^{-1/4}$ & $n^{-1/2}$ & -- & Lem.~\ref{lem:nojump}, Thm.~\ref{thm:levy}\\[1pt]
$\Throu$ & $n^{-1/4}\vee n^{-(2-\beta)/4}$ & $n^{-1/2}\vee n^{-(2-\beta)/2}$ & $1$ & Thm.~\ref{thm:rough}\\[1pt]
$\Throu\cap\condS$, $\kappa<\beta/4$ & $n^{-1/4}\vee\epsn^{1/2}$ & $n^{-1/2}\vee\epsn$ & $1$ & Thms.~\ref{thm:rough}, \ref{thm:sharp}\\[1pt]
$\Threg$ & $n^{-1/4}\vee\epsn$ & $n^{-1/2}\vee\epsn^2$ & $3/2$ & Thms.~\ref{thm:reg}, \ref{thm:sharp}\\[1pt]
$\ThTC$ & $n^{-1/4}\vee\epsn$ & $n^{-1/2}\vee\epsn^2$ & $3/2$ & Prop.~\ref{prop:tc}, Thms.~\ref{thm:reg}, \ref{thm:sharp}\\[1pt]
$\ThTC$, scale-free functionals & $n^{-1/4}$ (attained) & $n^{-1/2}$ & $2$ & Prop.~\ref{prop:tc}\\[1pt]
$\ThLevy$ & $n^{-1/4}$ & $n^{-1/2}$ & $2$ & Thm.~\ref{thm:levy}\\
\bottomrule
\end{tabular}
\end{table}

\begin{definition}[Block characteristic-function estimators]\label{def:estimator}
Fix $x>0$, put $U=(xn)^{1/2}$, let $k$ be even, $h=k/n$ and $N=\lfloor1/h\rfloor$. Block $j<N$ is $[jh,(j+1)h)$ and contains the $k/2$ pairs of consecutive increments $(\Delta_{i_1}X,\Delta_{i_2}X)$, $i_1=jk+2p-1$, $i_2=jk+2p$, $p=1,\dots,k/2$, with symmetrised increments $Y_{j,p}=\Delta_{i_2}X-\Delta_{i_1}X$. Let $\underline\varphi_x=\frac14e^{-x(A+1)}$ and
\[
 \ECF_j=\frac2k\sum_{p=1}^{k/2}\cos(UY_{j,p}),\qquad \chat_j=-\frac1x\log\bigl(\ECF_j\vee\underline\varphi_x\bigr),\qquad \widehat V_j=\frac{2S_j}{kx^2(\ECF_j\vee\underline\varphi_x)^2},
\]
where $S_j$ is the empirical variance of the $k/2$ cosines. With $\clip(y)=(y\wedge1)\vee(-1)$,
\[
 \widehat\VoV=\frac32\sum_{j=0}^{N-2}\Bigl[(\chat_{j+1}-\chat_j)^2-\widehat V_j-\widehat V_{j+1}\Bigr],\qquad \widehat\Lev=\sum_{j=1}^{N-2}\clip\bigl(X_{(j+1)h}-X_{jh}\bigr)\,(\chat_{j+1}-\chat_{j-1}).
\]
The estimators of $\qv{\log c}_1$ and $\qv{X,\log c}_1$ are obtained by replacing $\chat_j$ with $\log\bigl(\chat_j\vee(2A)^{-1}\bigr)$ and $\widehat V_j$ with $\widehat V_j/\bigl(\chat_j\vee(2A)^{-1}\bigr)^2$ (Definition~S2.2).
\end{definition}

The symmetrisation removes the drift and the odd part of the jump exponent at first order. The factor $3/2$ compensates the weight that differences of adjacent block averages put on $q$, and $\widehat V_j$ estimates the variance of the noise in $\chat_j$, which would otherwise bias the squared differences.

\subsection{A benchmark without jumps}

\begin{lemma}[No jumps]\label{lem:nojump}
Let $A>1$. Over the jump-free models ($\nu\equiv0$) in $\Thz^+(A)$, $n^{-1/4}$ is a lower rate for $\VoV$, and, if $\bar\rho>0$, for $\Lev$.
\end{lemma}

Since the jump-free models belong to all classes of Definition~\ref{def:classes}, Lemma~\ref{lem:nojump} (proved in Section~S1.5) makes $n^{-1/4}$ a lower rate everywhere.

\subsection{The square-root law}

The following theorem contains the square-root law. Parts~(b) and~(c) are the matching upper and lower bounds over the standard class $\Throu$. Part~(a) is a lower bound that holds already over the models with the sampling-scale continuity $\condS$, where it carries the logarithm of $\epsn$ and is matched by the upper bound of Theorem~\ref{thm:sharp}(a).

\begin{theorem}[Rough compensators]\label{thm:rough}
Let $\beta\in[0,2)$, $R>0$ and $A>1$.
\begin{enumerate}
\item[(a)] Let $\beta\in(1,2)$ and $\kappa\in(0,\beta/4)$. Then $n^{-1/4}\vee\epsn^{1/2}=n^{-1/4}\vee(n\log n)^{-(2-\beta)/4}$ is a lower rate for $\VoV$ and $\Lev$ over the models in $\Throu^+(\beta,R,A)$ that satisfy $\condS$.
\item[(b)] The estimators of Definition~\ref{def:estimator} with block length $h\asymp n^{-1/2}\vee n^{-(2-\beta)/2}$ satisfy
\[
 \widehat\Lev-\Lev=O_{\Prb}\bigl(n^{-1/4}\vee n^{-(2-\beta)/4}\bigr)\quad\text{uniformly over }\Throu(\beta,R,A),
\]
and the same holds for $\widehat\VoV-\VoV$ uniformly over $\Throu^+(\beta,R,A)$.
\item[(c)] $n^{-1/4}\vee n^{-(2-\beta)/4}$ is a lower rate for $\VoV$ and $\Lev$ over $\Throu^+(\beta,R,A)$.
\end{enumerate}
Consequently, $n^{-1/4}\vee n^{-(2-\beta)/4}$ is the minimax rate for $\VoV$ over $\Throu^+(\beta,R,A)$ and for $\Lev$ over $\Throu(\beta,R,A)$. The critical index is $\beta^*=1$.
\end{theorem}

At the empirically typical values $\beta=1.5$ and $\beta=1.75$ the exponent $(2-\beta)/4$ is $1/8$ and $1/16$, respectively. Parts~(a) and~(b) are proved in Sections~S1 and~S2, and part~(c) is proved in Section~S3.6 (Proposition~S3.7) for $\beta\in(1,2)$ and follows from Lemma~\ref{lem:nojump} for $\beta\le1$.

The two-point models of part~(a) use no information about the sampling grid, and they satisfy $\condS$ for every $\kappa<\beta/4$ once $n\ge n_1(\kappa)$ (Corollary~S1.19(a)). Hence part~(a) and Lemma~\ref{lem:nojump} hold for every sampling scheme, deterministic or random and independent of the processes that drive $X$, whose spacings are at least $c/n$ for a constant $c>0$, for instance a jittered grid (Corollary~S1.15). The price-reactive compensators of part~(c), by contrast, restart at each sampling time.

Above the critical index, the block length in part~(b) exceeds the standard window $h\asymp n^{-1/2}$ used in the central limit theory. For $\beta>4/3$ the next proposition gives models on which the standard-window estimator of volatility of volatility misses the rate of Theorem~\ref{thm:rough}.

\begin{proposition}[The standard window over $\Throu$]\label{prop:stdwin}
Let $\beta\in(4/3,2)$, $R>0$, $A>1$ and $x>0$ with $\sqrt x\notin2\pi\mathbb N$, let $\widehat\VoV$ be the estimator of Definition~\ref{def:estimator} with $k\asymp n^{1/2}$, and put $B_n=n^{-(2-\beta)/2}$ and $S_n=\frac32(N-1)\bigl(2(1-\cos\sqrt x)RB_n/x\bigr)^2\asymp n^{\beta-3/2}$. There are models in $\Throu^+(\beta,R,A)$ with $c\equiv1$, so that $\VoV=0$, and with a deterministic compensator that alternates from block to block between $0$ and a measure of Blumenthal--Getoor norm $R$, such that
\[
 \widehat\VoV-\VoV=S_n+O_\Prb\bigl(n^{-1/4}\vee B_n\bigr).
\]
For $\beta\in(3/2,2)$, the same compensator with $c_t=1+d\tanh(B_t)$, $d=\min\{1/4,1-A^{-1}\}$, and $W$ independent of $B$ gives models in $\Throu^+(\beta,R,A)$ with $\VoV>0$ almost surely and $(\widehat\VoV-\VoV)/S_n\to1$ in probability.
\end{proposition}

For the standard window, the jump-bias terms $B_n/\sqrt h+B_n^2/h$ in the error bound for $\widehat\VoV$ over $\Throu$ (Section~\ref{sec:ideas} and Proposition~S2.15) become $n^{-(3-2\beta)/4}+n^{-(3-2\beta)/2}$. The first bounds the cross term with $c$ and exceeds $n^{-1/4}$ for $\beta>1$. The second bounds the quadratic variation of the jump bias at the block scale. It exceeds the first for $\beta>3/2$, when both bounds grow with $n$. The alternating compensator of Proposition~\ref{prop:stdwin} attains the order of the second term. Since $S_n/n^{-(2-\beta)/4}\asymp n^{(3\beta-4)/4}$, the standard window misses the minimax rate of Theorem~\ref{thm:rough} over $\Throu^+(\beta,R,A)$ for every $\beta>4/3$. At $\beta=3/2$ the bias $S_n$ stays bounded away from zero, giving inconsistency. For $\beta>3/2$ the error diverges at rate $n^{\beta-3/2}$, even on examples with $\VoV>0$. For $\beta\in(1,4/3]$ the constructed bias $S_n$ of order $n^{\beta-3/2}$ is smaller than the minimax rate in the interior and of the same order at the right endpoint. The error bound $n^{-(3-2\beta)/4}$ exceeds the minimax rate throughout this interval, so optimality of the standard window there remains open. The models in Proposition~\ref{prop:stdwin} depend on $n$ and are aligned with the estimator's blocks. Section~S2.4 gives the proof.

\subsection{Regular compensators, L\'evy jumps and time changes}

The following theorem shows that time regularity of the compensator raises the critical index to $3/2$.

\begin{theorem}[Regular compensators]\label{thm:reg}
Let $\beta\in[0,2)$, $R>0$ and $A>1$.
\begin{enumerate}
\item[(a)] $n^{-1/4}\vee\epsn$ is a lower rate for $\VoV$ and $\Lev$ over $\Threg^+(\beta,R,A)$.
\item[(b)] The estimators of Definition~\ref{def:estimator} with $h\asymp n^{-1/2}$ satisfy $\widehat\Lev-\Lev=O_{\Prb}(n^{-1/4}\vee n^{-(2-\beta)/2})$ uniformly over $\Threg(\beta,R,A)$, and the same holds for $\widehat\VoV-\VoV$ uniformly over $\Threg^+(\beta,R,A)$.
\end{enumerate}
Consequently, for $\beta\le3/2$ the minimax rate for $\VoV$ over $\Threg^+(\beta,R,A)$, and for $\Lev$ over $\Threg(\beta,R,A)$, is $n^{-1/4}$, and the critical index is $\beta^*=3/2$.
\end{theorem}

For $\beta>3/2$ the rate $\epsn$ is attained by the two-scale estimator of Theorem~\ref{thm:sharp}(b), while at a fixed frequency the window $n^{-1/2}$ loses the factor $(\log n)^{(2-\beta)/2}$. Parts~(a) and~(b) are proved in Sections~S1.4 and~S2.5.

The following theorem shows that for L\'evy jumps the rate $n^{-1/4}$ is attained for every $\beta<2$.

\begin{theorem}[L\'evy jumps]\label{thm:levy}
Let $\beta\in[0,2)$, $R>0$ and $A>1$. The minimax rate for $\VoV$ over $\ThLevy^+(\beta,R,A)$, and for $\Lev$ over $\ThLevy(\beta,R,A)$ if $\bar\rho>0$, is $n^{-1/4}$. It is attained by the estimators of Definition~\ref{def:estimator} with $h\asymp n^{-1/2}$.
\end{theorem}

Theorem~\ref{thm:levy} is proved in Section~S2.6, and its lower bound is Lemma~\ref{lem:nojump}. With a constant compensator the jump bias of the spot estimates is constant in time and cancels in the differences from which $\widehat\VoV$ and $\widehat\Lev$ are built, as Liu et al.\ \cite[Section~4.3]{liu2025ecf} observe. Longer windows add discretisation error here, by a factor $(hn^{1/2})^{1/2}$, so the optimal window depends on the class. In a time-changed model the bias is proportional to $c_t$, and it cancels in logarithms instead. For the scale-free functionals
\[
 \qv{\log c}_1=\int_0^1\frac{q_t}{c_t^2}\,dt,\qquad \qv{X,\log c}_1=\int_0^1\frac{\rho_ts_t}{\sqrt{c_t}}\,dt,\qquad \frac{\Lev}{\sqrt\VoV},
\]
this gives the following result, which is close in spirit to Bull's analysis of time-changed L\'evy models \cite{bull2014estimating}.

\begin{proposition}[Time changes]\label{prop:tc}
Let $\beta\in[0,2)$, $R>0$ and $A>1$, and use the estimators of Definition~\ref{def:estimator} with $h\asymp n^{-1/2}$. The estimator of $\qv{X,\log c}_1$ has error $O_{\Prb}(n^{-1/4})$ uniformly over $\ThTC(\beta,R,A)$, and the estimator of $\qv{\log c}_1$ has error $O_{\Prb}(n^{-1/4})$ uniformly over $\ThTC^+(\beta,R,A)$. The plug-in estimator $\widehat\Lev/(\widehat\VoV\vee n^{-1/4})^{1/2}$ of $\Lev/\sqrt\VoV$ has error $O_{\Prb}(n^{-1/4})$ on $\{\VoV\ge v_0\}$ uniformly over $\ThTC^+(\beta,R,A)$, for every $v_0>0$: $\lim_{M\to\infty}\limsup_{n\to\infty}\sup_{\ThTC^+(\beta,R,A)}\Prb(|\text{error}|>Mn^{-1/4},\ \VoV\ge v_0)=0$. For $\VoV$ and $\Lev$ themselves, $n^{-1/4}\vee\epsn$ is a lower rate over $\ThTC^+(\beta,R,A)$ (for $\Lev$ if $\bar\rho>0$).
\end{proposition}

Section~S2.7 proves Proposition~\ref{prop:tc}. The lower rate for $\VoV$ and $\Lev$ follows from Theorem~\ref{thm:reg}(a) because its two models belong to $\ThTC$. Their spot variances differ by the constant factor $1+c\,\epsn$, $c>0$, which leaves the scale-free functionals unchanged. For the two log functionals the jump-free models give a lower rate of $n^{-1/4}$. Together with the upper bounds this gives the minimax rate $n^{-1/4}$ for $\qv{\log c}_1$ and, if $\bar\rho>0$, for $\qv{X,\log c}_1$ over $\ThTC^+(\beta,R,A)$ (Remark~S1.16).

\subsection{Logarithm-exact rates}\label{sec:log}

At a fixed normalised frequency the spot bias has order $n^{-(2-\beta)/2}$, which exceeds $\epsn$. To attain $\epsn$ we evaluate the characteristic function of the increments at a frequency of order $(an\log n)^{1/2}$. Normalising the empirical characteristic function by its population scale then inflates the variance bound by $n^{\chi}$, with $\chi=2a(A+1)$. We take $a$ small to absorb this factor. Taking logarithms on short sub-blocks and averaging over the block controls the Jensen bias that would arise from a single whole-block logarithm. The relative error due to variation of the compensator within a pair of increments is amplified by $n^{\chi/2}$ and is controlled by $\condS$.

The resulting \emph{two-scale estimator} (Definition~S3.1) takes $x=a\log n$ and $U=(xn)^{1/2}$ in Definition~\ref{def:estimator} and cuts each block, of $k=mk_1$ increments and length $h=k/n$, into $m$ sub-blocks of $k_1$ increments. With $\ECF_{j,\mu}$ the average of $\cos(UY_{j,p})$ over the $k_1/2$ pairs of sub-block $\mu$ of block $j$, and $S_j$ the empirical variance of all $k/2$ cosines of the block,
\[
 \chat_{j,\mu}=-\frac1x\log\bigl(\ECF_{j,\mu}\vee\underline\varphi_x\bigr),\qquad \chat_j=\frac1m\sum_{\mu=1}^m\chat_{j,\mu},\qquad \widehat V_j=\frac{2}{kx^2}\,e^{2x\chat_j}S_j,
\]
and $\widehat\VoV$ and $\widehat\Lev$ are the sums of Definition~\ref{def:estimator} with these $\chat_j$ and $\widehat V_j$. For $m=1$ this is Definition~\ref{def:estimator}. The tuning~(S3.1) takes $m\asymp n^{\delta/2}$ sub-blocks, where $\delta=\beta-1-\chi$ and $h\asymp\epsn$ in the rough case, and $\delta=2\beta-3-\chi$ and $h\asymp\epsn^2$ in the regular case.

\begin{theorem}[Logarithm-exact rates]\label{thm:sharp}
Let $R>0$ and $A>1$, and use the two-scale estimators of Definition~S3.1 with the tuning~(S3.1).
\begin{enumerate}
\item[(a)] Let $\beta\in(1,2)$, $\kappa>0$ and $0<\chi<\min\{\beta-1,\,2-\beta,\,2\kappa\}$. Then $\widehat\Lev-\Lev=O_\Prb\big((n\log n)^{-(2-\beta)/4}\big)$ uniformly over the models in $\Throu(\beta,R,A)$ that satisfy \condS, and the same holds for $\widehat\VoV-\VoV$ uniformly over the models in $\Throu^+(\beta,R,A)$ that satisfy \condS.
\item[(b)] Let $\beta\in(3/2,2)$ and $0<\chi<2\beta-3$. Then $\widehat\Lev-\Lev=O_\Prb(\epsn)$ uniformly over $\Threg(\beta,R,A)$, and $\widehat\VoV-\VoV=O_\Prb(\epsn)$ uniformly over $\Threg^+(\beta,R,A)$.
\end{enumerate}
Consequently, for $\beta\in(1,2)$ and $\kappa\in(0,\beta/4)$ the minimax rate over the models that satisfy \condS\ is $n^{-1/4}\vee\epsn^{1/2}$, for $\VoV$ over $\Throu^+(\beta,R,A)$ and for $\Lev$ over $\Throu(\beta,R,A)$; and for every $\beta\in[0,2)$ the minimax rate for $\VoV$ over $\Threg^+(\beta,R,A)$, and for $\Lev$ over $\Threg(\beta,R,A)$, is $n^{-1/4}\vee\epsn$.
\end{theorem}

Thus, for $\beta\in(1,2)$ and under $\condS$ with $\kappa<\beta/4$, the minimax rate over $\Throu$ is the square root of the rate~\eqref{eq:JR} for integrated volatility. Theorem~\ref{thm:sharp} is proved in Section~S3. Its minimax statements combine it with Theorems~\ref{thm:rough}(a) and~\ref{thm:reg}(a), whose two-point models satisfy \condR\ and, for the rough pair, $\condS$ for every $\kappa<\beta/4$ (Corollary~S1.19). The range $\kappa\ge\beta/4$ is discussed in Section~\ref{sec:disc}.

For integrated volatility the price-reactive construction gives the corresponding lower bound. Let $\mathcal S^r_A$ denote the class of \cite[(3.1)]{jacod2014remark}, that is, all It\^o semimartingales with $|b_t|+c_t+\int(|y|^r\wedge1)\,\nu_t(dy)\le A$ for all $t$.

\begin{corollary}[Integrated volatility]\label{cor:IV}
Let $r\in(1,2)$ and $A>0$. Then $n^{-(2-r)/2}$ is a lower rate for $\int_0^1c_t\,dt$ over $\mathcal S^r_A$. In particular, no estimator attains the rate $(n\log n)^{-(2-r)/2}$ of \eqref{eq:JR} uniformly over $\mathcal S^r_A$.
\end{corollary}

Jacod and Rei\ss\ \cite{jacod2014remark} proved that $(n\log n)^{-(2-r)/2}$ is a lower rate over $\mathcal S^r_A$, attained over its L\'evy subclass, and asked at the end of their Remark~3.4 whether their spectral approach yields the same rate on the larger class $\mathcal S^r_A$. Corollary~\ref{cor:IV} answers this question in the negative, for all estimators. In its proof (Remark~S3.10) the two models are, up to a common scale factor, a Brownian motion with variance $1+\varepsilon$, $\varepsilon\asymp n^{-(2-r)/2}$, and a Brownian motion with variance $1$ plus price-reactive martingale jumps adapted to the sampling grid, with identical laws at the sampling times. The polynomial order is due to \cite{jacod2014remark}. Indeed, truncated realised volatility attains $n^{-\varpi(2-r)}$ uniformly over $\mathcal S^r_A$ for every $\varpi<1/2$ \cite[Theorem~3.2]{jacod2014remark}, so their two bounds determine the minimax rate over $\mathcal S^r_A$ up to a factor $n^{\epsilon}$ with arbitrarily small $\epsilon>0$, and Corollary~\ref{cor:IV} raises the lower end of this bracket from $(n\log n)^{-(2-r)/2}$ to $n^{-(2-r)/2}$.

Under sampling-scale continuity, by contrast, the logarithm is attained for integrated volatility: for $\beta\in(1,2)$, the block average $h\sum_{j<N}\chat_j$ of the two-scale estimator with the rough tuning and $\chi$ as in Theorem~\ref{thm:sharp}(a) estimates $\int_0^1c_t\,dt$ at the rate $\epsn$ of~\eqref{eq:JR}, uniformly over $\Throu(\beta,R,A)\cap\condS$ (Proposition~S3.11). For $\VoV$, $\Lev$ and integrated volatility alike, the time regularity of the compensator at the sampling scale therefore determines whether the logarithm appears (Theorems~\ref{thm:rough}(c) and~\ref{thm:sharp}, Corollary~\ref{cor:IV}).

\subsection{Consequences for the central limit theory}\label{sec:liu}

Assumption~1 of \cite{liu2025ecf}, the jump condition of their central limit theorems for $\VoV$ and $\Lev$, bounds the general jump component $J'$ in the Blumenthal--Getoor sense with index $r$ and adds the $L^2$ time-regularity condition (9), $\E(V_s-V_t)^2\le K(s-t)$ for $V=\tilde\sigma,\tilde\sigma',\delta,\gamma$, where $\delta$ is the jump coefficient of $J'$. For $r\in[0,2)$ and $K>0$ let $\Theta_{\mathrm{Liu}}(r,K,R,A)$ be the class of models in $\Throu(r,R,A)$ without locally stable component ($\gamma\equiv0$) in which the conditions of this assumption hold on all of $[0,1]$ with the constant $K$, for the reference measure and the control function specified in Remark~S1.20.

Condition (9) bounds the $L^2$ displacement of the jump sizes. For the perturbation of Theorem~\ref{thm:rough}(a) this displacement is controlled after truncation and the addition of a common background. For $1<\beta<\beta'<r$, take the extremal models of Theorem~\ref{thm:rough}(a) for the index $\beta$, truncate their jump measures at a common fixed size, and add to both the same time-homogeneous component of index $\beta'$ and weight proportional to $(r-\beta')^2$. The resulting models lie in $\Theta_{\mathrm{Liu}}(r,K,R,A)$ for $K\ge K_0(A,\bar\rho)$ and all large $n$, and they still give the lower rate $n^{-1/4}\vee\epsn^{1/2}$ (Remark~S1.20). Conversely, conditions (8) and (9) imply \condR\ with a constant $C_K$, so that Theorem~\ref{thm:rough}(b) with index $r$ applies over $\Theta_{\mathrm{Liu}}(r,K,R,A)$, with $A\vee C_K$ in place of $A$ for $\VoV$. Since $\beta<r$ is arbitrary, the minimax rate for $\VoV$ and $\Lev$ over $\Theta_{\mathrm{Liu}}(r,K,R,A)$, $K\ge K_0(A,\bar\rho)$, is therefore $n^{-1/4}\vee n^{-(2-r)/4}$ up to a factor $n^{\epsilon}$ with arbitrarily small $\epsilon>0$. In particular, $n^{-1/4}$ is attainable over this class if and only if $r\le1$. The conditions $r<1$ for $\VoV$ and $r\le1$ for $\Lev$ in \cite{liu2025ecf} thus cannot be relaxed beyond $r=1$, and for $\VoV$ the rate $n^{-1/4}$ is attained at $r=1$ itself.

The locally stable component behaves differently. In the model of \cite{liu2025ecf} the jumps are $\int\gamma_{s-}\,dL_s+J'$, where $L$ is a symmetric locally $\beta$-stable L\'evy process, and their leverage central limit theorem assumes $\max\{\beta,r\}\le1$. Their spot volatility is a continuous It\^o semimartingale driven by $(B,B')$ \cite[(6)--(7)]{liu2025ecf}, so $c=\sigma^2$ has the form~\eqref{eq:cmodel}. The following proposition shows that the leverage is then estimable at the rate $n^{-1/4}$ up to $\beta=3/2$.

\begin{proposition}[Leverage under locally stable jumps]\label{prop:liu}
Assume the model of \cite{liu2025ecf} under their Assumptions~1 and~2 with $r\le1$, and in addition that the coefficients $b,\sigma$ of $X$, the coefficients $\tilde b,\tilde\sigma,\tilde\sigma'$ of $\sigma$ in their~(6), the jump coefficient $\delta$ of $J'$ and $\gamma$ are bounded by $A$, that the compensator $\nu'_t$ of $J'$ satisfies $\int(|y|^r\wedge1)\,\nu'_t(dy)\le A$ for all $t$, that $\E(\gamma_t-\gamma_u)^2\le A|t-u|$, and that $c=\sigma^2\ge A^{-1}$. Then, for every $\beta\le3/2$, the block leverage estimator of Definition~\ref{def:estimator}, with fixed frequency, $h\asymp n^{-1/2}$ and the floor $\underline\varphi_x$ computed with the constant $A'$ of~(S2.22), satisfies $\widehat\Lev-\Lev=O_{\Prb}(n^{-1/4})$.
\end{proposition}

Proposition~\ref{prop:liu} is proved in Section~S2.8. The estimator in Proposition~\ref{prop:liu} is a block version of the overlapping-window estimator (20) of \cite{liu2025ecf}. Under the conditions of Proposition~\ref{prop:liu}, for the overlapping-window estimator with windows of order $n^{1/2}$, a symmetric $\beta$-stable $L$ and a continuous It\^o semimartingale $\gamma$ with bounded coefficients that is bounded away from zero, Proposition~S2.19 shows that the jump bias of the locally stable component contributes $c_{\beta,u}\,\Delta^{1-\beta/2}\qv{X^c,|\gamma|^\beta}_1$ to the estimator, up to $O_{\Prb}(\Delta^{1-\beta/2}n^{-1/4})$, with a constant $c_{\beta,u}>0$ and $X^c$ the continuous part of $X$. On the event $\{\qv{X^c,|\gamma|^\beta}_1\neq0\}$ this contribution is therefore of exact order $\Delta^{1-\beta/2}=n^{-(2-\beta)/2}$, which is $o(n^{-1/4})$ if and only if $\beta<3/2$.

\section{Ideas of the proofs}\label{sec:ideas}

This section explains the constructions behind the lower bounds of Section~\ref{sec:results} and the choice of the block length in the upper bounds, and it expresses the minimax rates over $\Throu$, $\Throu\cap\condS$, $\Threg$ and $\ThLevy$ through one quantity, the quadratic-variation capacity of a hidden shift.

\paragraph*{The drift budget} Let $U>0$. Jacod and Rei\ss\ \cite[Section~4]{jacod2014remark} construct a signed measure $m_U$ with
\begin{equation}\label{eq:JRm}
 \int(1-\cos uy)\,m_U(dy)=\frac{u^2}2\quad(|u|\le U),\qquad \BG{m_U}\asymp U^{2-\beta}.
\end{equation}
If the spot variance is increased by $D_t$ and the compensator decreased by $D_tm_U$, the characteristic function of a symmetrised increment is unchanged at all frequencies $|u|\le U$, and the Gaussian part damps the frequencies $|u|>U$ by $e^{-cu^2\Delta}$. With $U^2\asymp n\log n$ the two laws are indistinguishable from $n$ observations. If the base compensator is a suitable multiple of $|m_U|$, then $\nu_t-D_tm_U$ stays non-negative and the model stays in $\Throu(\beta,R,A)$ as long as $0\le D_t\lesssim U^{\beta-2}\asymp\epsn$ with a small enough constant. For integrated volatility, a constant $D$ of order $\epsn$ gives the jump term of the lower bound \eqref{eq:JR}.

For $\VoV$ the question is how much a perturbation of sup-norm $\epsn$ can change $\qv{c,c}$. If $c$ and $c+D$ are both It\^o processes with drifts bounded by $A$, then $D$ has drift bounded by $2A$ and is confined to $[0,\epsn]$. A continuous It\^o process $D$ with values in $[0,\eta]$ and drift bounded by $\delta$ satisfies $\E\qv D_1\le\eta^2/4+\eta\delta$ (Lemma~S4.1): in It\^o's formula for $(D-\eta/2)^2$ the martingale term has expectation zero, the terminal term is at most $\eta^2/4$ because $D$ is confined to $[0,\eta]$, and the drift term is at most $\eta\delta$. This energy inequality permits $\qv D_1\asymp\epsn$, that is, a volatility of order $\epsn^{1/2}$, and the process
\[
 D_t=\frac{\epsn}2(1+\tanh Y_t),\qquad dY_t=-\epsn^{-1}Y_t\,dt+(2/\epsn)^{1/2}\,dB_t,
\]
attains it. Since $D$ is driven by the same Brownian motion $B$ as $c$, on an event whose probability can be made arbitrarily close to one (Lemma~S1.6),
\[
 \qv{c+D}_1-\qv c_1=2\qv{c,D}_1+\qv D_1\asymp\epsn^{1/2}.
\]
For the leverage, the additional variance $D$ is placed on a Brownian motion independent of $(W,B)$, so that $\qv{X',c+D}_1-\qv{X,c}_1=\qv{X^c,D}_1=\int_0^1\sqrt{c_t}\,\rho_t\,\sigma^D_t\,dt\asymp\epsn^{1/2}$, where $X^c$ is the continuous part of $X$ and $\sigma^D\asymp\epsn^{1/2}$ the volatility of $D$. All coefficients of both models are functionals of $(Y_0,B,B')$, where $Y_0\sim N(0,1)$, independent of $(B,B')$, makes $Y$ stationary. Conditionally on $(Y_0,B,B')$ the increments of $X$ are independent in both models, their Gaussian conditional means coincide, and below the cut-off $U$ the change in the jump exponent offsets the change in Gaussian variance. The total variation bound of \cite{jacod2014remark} therefore applies conditionally, and integrating over $(Y_0,B,B')$ gives Theorem~\ref{thm:rough}(a). The perturbation satisfies condition \condR, because $Y$ decorrelates on the time scale $\epsn$, and it satisfies $\condS$ for every $\kappa<\beta/4$, because $D$ moves by only $(\epsn\Delta)^{1/2}$ in root mean square within a sampling interval.

In $\Threg$ the perturbation $-D_tm_U$ of the compensator must itself be an It\^o process with coefficients of order one in $\BG\cdot$, while $\BG{m_U}\asymp\epsn^{-1}$. This forces the drift and the volatility of $D$ to be $O(\epsn)$, and the best choice is a constant relative shift $D=\epsn c$, which moves $\VoV$ by about $\epsn$ (Theorem~\ref{thm:reg}(a)). Without jumps there is no compensation, the budget is $n^{-1/2}$, and the same construction gives Lemma~\ref{lem:nojump}.

\paragraph*{Price-reactive compensators} The construction of Jacod and Rei\ss\ hides the extra variance in the characteristic function at all frequencies up to the Gaussian cut-off $(n\log n)^{1/2}$, which costs the logarithm in $\epsn$. Over $\Throu$ an exact mechanism is available, because the compensator may depend on the path within the current sampling interval. In the second half of each interval, let the price jump from a neighbourhood of its conditional mean, at a rate that decreases with the distance from the mean, to a point of order $v^{1/2}$ on either side, where $v$ is the conditional variance accumulated so far. With a suitable rate and jump law, a Gaussian law of variance $v$ is carried exactly into a Gaussian law of variance $v+\int D$, so that the two models have \emph{identical} observation laws given $(Y_0,B,B')$. The construction is related to the martingales with Gaussian marginals of \cite{madan2002making,hamza2007family} (Section~S3.6). Adding variance at rate $d$ to a law of variance $v$ takes jumps of intensity of at most order $d/v$ and size of order $v^{1/2}$, so the Blumenthal--Getoor cost of a shift of amplitude $\eta$ is at most of order $\eta\,v^{(\beta-2)/2}$, and keeping the first half of the interval idle ensures $v\gtrsim\Delta$. Shifts of size $\eta_n\asymp n^{-(2-\beta)/2}$ are thus hidden without a logarithm, and combined with the drift-budget process $D$ at this amplitude they give Theorem~\ref{thm:rough}(c). These compensators switch on and off within every sampling interval and violate $\condS$ for every $\kappa>0$ (Remark~S3.9).

\paragraph*{Long windows} Put $B_n=n^{-(2-\beta)/2}$, the jump-bias level of a spot estimator at a fixed frequency, and $\bar B_n=n^{-1/2}\vee B_n$. On blocks of length $h$ the spot estimates $\chat_j$ of Definition~\ref{def:estimator} have a jump bias $\bar{\mathfrak b}_j$ of order $\bar B_n$, and $\widehat\VoV$ is, up to the noise correction, $\frac32\sum_j(\chat_{j+1}-\chat_j)^2$. Apart from terms that are $O(n^{-1/4})$ when $h\ge n^{-1/2}$, its error is bounded by
\[
 \sqrt h+\Bigl(\sum_j(\Delta\bar c_j)^2\Bigr)^{1/2}\Bigl(\sum_j(\Delta\bar{\mathfrak b}_j)^2\Bigr)^{1/2}+\sum_j(\Delta\bar{\mathfrak b}_j)^2,
\]
where $\Delta\bar c_j$ and $\Delta\bar{\mathfrak b}_j$ are increments of block averages, and the first term is the discretisation error. On $\Throu$ the bias may move arbitrarily from block to block, so $\sum_j(\Delta\bar{\mathfrak b}_j)^2\lesssim B_n^2/h$, and for $\beta>1$ the error is of order
\[
 \sqrt h+\frac{B_n}{\sqrt h}+\frac{B_n^2}h .
\]
For $h\ge B_n$ the last term is at most $B_n/\sqrt h$, and the error is minimised at $h\asymp B_n$, where it is of order $B_n^{1/2}$. Proposition~\ref{prop:stdwin} and the discussion after it compare this with the standard window $h\asymp n^{-1/2}$. On $\Threg$ the jump bias is an It\^o process with coefficients of order $B_n$, so $\sum_j(\Delta\bar{\mathfrak b}_j)^2\approx\qv{\mathfrak b}_1\lesssim B_n^2$ and the cross term is about $\qv{c,\mathfrak b}_1=O(B_n)$, whatever $h$. On $\ThLevy$ the bias is constant and $\Delta\bar{\mathfrak b}_j=0$. The bound over $\Throu$ has to hold for every predictable compensator: there the compensator may adapt to the phase of the empirical characteristic function, so that the jump bias is a predictable process correlated with the estimation noise, and the generic bounds of Section~S2.3 control this correlation uniformly.

\paragraph*{Quadratic-variation capacity} The minimax rates for $\VoV$ and $\Lev$ over $\Throu$, $\Throu\cap\condS$, $\Threg$ and $\ThLevy$ can be read off one quantity. For $\eta,\delta>0$ and $V\in(0,\infty]$ let the \emph{capacity} $\Lambda(\eta,\delta,V)$ be the supremum of $\E|\qv{c,D}_1|$ over pairs of continuous It\^o processes driven by a common Brownian motion, with the volatility of $c$ bounded by $A$, and $D\in[0,\eta]$ with drift at most $\delta$ and volatility at most $V$. By the energy inequality and a mean-reverting process of the above form, $\Lambda(\eta,\delta,V)$ lies between $c_0\min\{(\eta\delta)^{1/2},V\}$ and $A\min\{(\eta^2/4+\eta\delta)^{1/2},V\}$ for $A\ge1$ and an absolute constant $c_0>0$ (Lemma~S4.2). The extremal constructions constrain the shift by its amplitude $\eta_n$, the largest shift the jumps hide, and by the drift $\delta_n$ and volatility $V_n$ that the time constraint of the class leaves to $D$: $(\eta_n,\delta_n,V_n)=(B_n,1,\infty)$ on $\Throu$, $(\epsn,1,\infty)$ on $\Throu\cap\condS$ with $\kappa<\beta/4$, $(\epsn,\epsn,\epsn)$ on $\Threg$, because $\BG{m_U}\asymp\epsn^{-1}$, and $\delta_n=V_n=0$ on $\ThLevy$. Accordingly, $n^{-1/4}\vee\Lambda(\eta_n,\delta_n,V_n)$ is of order $n^{-1/4}\vee B_n^{1/2}$, $n^{-1/4}\vee\epsn^{1/2}$, $n^{-1/4}\vee\epsn$ and $n^{-1/4}$, respectively, with the convention that the capacity is zero on $\ThLevy$; these are the minimax rates of Theorems~\ref{thm:rough}, \ref{thm:sharp}, \ref{thm:reg} and~\ref{thm:levy}. The amplitude thus determines the logarithm, and the time constraint determines the exponent. The jump bias of the estimator obeys the same constraints as $D$, and on $\Throu$ the optimal block length is the correlation time $B_n$ of the extremal shift. The capacity also shows that the drift bound $A$ in Definition~\ref{def:classes} is part of the results: a shift of amplitude $\eta_n$ whose drift may be as large as $2A$ has capacity at least $c_0(2A\eta_n)^{1/2}$, so all rates are uniform only over classes with a fixed bound on the drift of $c$.

\section{Simulations}\label{sec:sim}

We illustrate Theorems~\ref{thm:rough}, \ref{thm:reg} and~\ref{thm:levy} with the estimators of Definition~\ref{def:estimator} on a model whose jump compensator moves at a controlled speed.

\paragraph*{Design} On $[0,1]$ with $\Delta=1/n$ we simulate a Heston variance $dc_t=4(1-c_t)\,dt+\sqrt{c_t}\,dB_t$ and a continuous price component $dX^c_t=\sqrt{c_t}\,(\rho\,dB_t+(1-\rho^2)^{1/2}dZ_t)$ with $\rho=-0.7$, giving $\Lev=-0.7\,\VoV<0$. Before clipping, the jump increments $\Delta_iJ=\lambda_{t_{i-1}}^{1/\beta}\Delta^{1/\beta}S_i$, with independent standard symmetric $\beta$-stable $S_i$, are exact increments for the compensator $\nu_t=\lambda_{t_{i-1}}F_\beta$ on $[t_{i-1},t_i)$. Thus the intensity multiplying the $\beta$-stable L\'evy measure $F_\beta$ is held at its left-endpoint value within each sampling interval. We set $\lambda_t=0.5\,(1+0.9\tanh Y_t)$, where $Y$ is a stationary Ornstein--Uhlenbeck process of rate $\theta$ driven by the Brownian motion $B$ of $c$. The spot-estimation bias from jumps is therefore correlated with $c$. For the \emph{moving compensator}, $\theta=\sqrt n/4$ gives the time scale of the standard window. For the \emph{budget compensator}, $\theta=1/\bar B_n$ with $\bar B_n=n^{-1/2}\vee n^{-(2-\beta)/2}$ gives the time scale of the drift-budget perturbation in Section~\ref{sec:ideas}. The \emph{regular compensator} uses $\theta=10$, so the underlying intensity follows It\^o dynamics as in $\Threg$. For \emph{L\'evy jumps} we take $\lambda_t\equiv0.5$. In the first two scenarios $\theta$ grows with $n$. Section~S5 describes the clipping of increments and the relation to the classes of Definition~\ref{def:classes}.

\paragraph*{Estimators and benchmark} We use the estimators of Definition~\ref{def:estimator} with $x=1/2$, the tuning constant $A=5$ and edge compensation (Section~S5), and two windows: the \emph{standard} window $k=4\sqrt n$, and the \emph{long} window $k=\max\{4\sqrt n,\,0.5\,n^{\hat\beta/2}\}$, that is, $h\asymp n^{-1/2}\vee n^{-(2-\beta)/2}$ as in Theorem~\ref{thm:rough}(b), with $\beta$ replaced by the estimator $\hat\beta$ of \cite{aitsahalia2009estimating} computed on the same path (Section~S5 discusses its consistency), and with at least four blocks. Every estimator is also applied, with the same window, to the jump-free path $X^c$ of the same replication. This \emph{jump-free benchmark} isolates the discretisation and noise error of a window, and the mean difference between the two, the \emph{paired bias}, isolates the effect of the jumps. We take $\beta\in\{1.5,1.75\}$ ($\beta\in\{1.25,1.5,1.75\}$ in the regular scenario) and $n=2^{12},\dots,2^{20}$, extended to $n=2^{22}$ for the moving compensator and L\'evy jumps, with $400$ replications per cell ($200$ for $n\ge2^{21}$) and independent seeds across cells. We report the relative $\mathrm{RMSE}$, the $\mathrm{RMSE}$ divided by $|\E F|$ for the target $F$, and the exponent $g$ in $n^{1/4}|\text{paired bias}|\propto n^g$, fitted by weighted least squares.

\begin{figure}[t]
\centering
\includegraphics[width=0.92\textwidth]{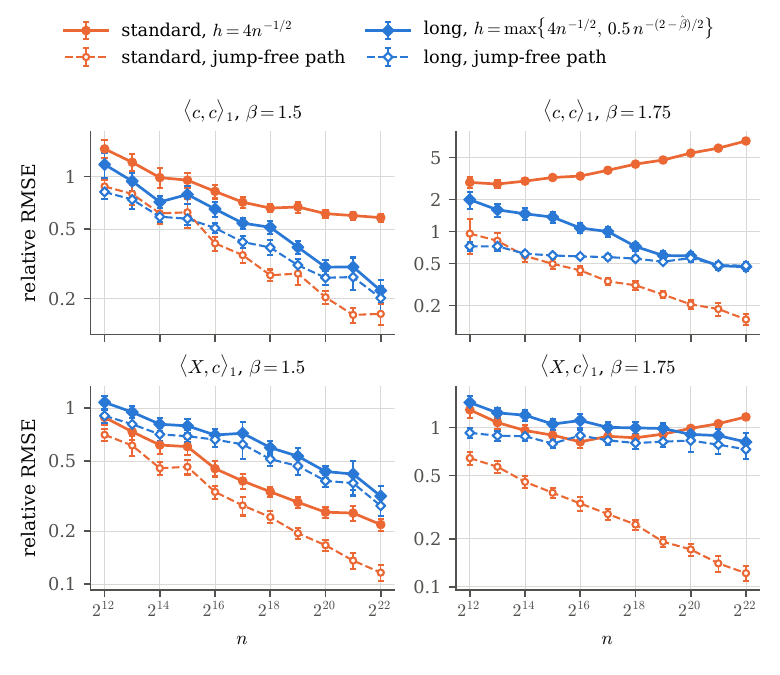}
\caption{Moving compensator ($\theta=\sqrt n/4$): relative $\mathrm{RMSE}$ of the estimators of Definition~\ref{def:estimator} for $\VoV=\qv{c,c}_1$ (top) and $\Lev=\qv{X,c}_1$ (bottom), for $\beta=1.5$ (left) and $\beta=1.75$ (right), against $n$ (log scales), with $95\%$ confidence bars. Solid: observed path; dashed: jump-free benchmark. Windows as in the text.}
\label{sim:fig:rmse}
\end{figure}

\paragraph*{Results} Figure~\ref{sim:fig:rmse} shows the moving-compensator scenario, and Table~S1 in Section~S5 gives the values. For $\beta=1.75$ the relative $\mathrm{RMSE}$ of the standard $\VoV$ estimator grows with $n$, from $2.9$ at $n=2^{12}$ to $7.2$ at $n=2^{22}$, which is consistent with the mechanism of Proposition~\ref{prop:stdwin}, the accumulation of the jump bias in the squared differences of the spot estimates. The long window reduces the relative $\mathrm{RMSE}$ at $n=2^{22}$ to $0.46$, and from $n=2^{21}$ on it is close to the jump-free benchmark of the same window ($0.46$ against $0.47$ at $n=2^{22}$), which is consistent with a discretisation error of order $\sqrt h$. For $\beta=1.5$ the paired bias of the standard window lies between $0.57$ and $0.67$ times $\VoV$ at every $n$. The jump bias is large already at moderate sample sizes: at $n=2^{14}\approx16{,}000$, about $4.5$ hours of one-second returns, the paired jump bias of the standard $\VoV$ estimator at $\beta=1.75$ is $2.6$ times $\VoV$.

\begin{figure}[t]
\centering
\includegraphics[width=\textwidth]{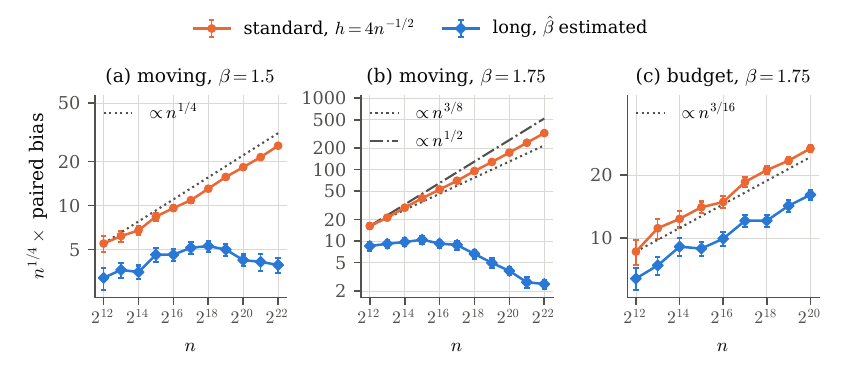}
\caption{$n^{1/4}$ times the paired bias of the $\VoV$ estimator against $n$ (log scales), with $95\%$ confidence bars. Windows as in the text. (a), (b): moving compensator ($\theta=\sqrt n/4$), $\beta=1.5$ and $1.75$; (c): budget compensator ($\theta=1/\bar B_n$), $\beta=1.75$. Reference lines, started at the first point of the standard window: $n^{1/4}$ in (a), where the cross and the squared bias terms have the same order; $n^{3/8}$ (dotted, cross term) and $n^{1/2}$ (dash-dotted, squared term, dominant for large $n$) in (b); $n^{3/16}$ in (c).}
\label{sim:fig:bias}
\end{figure}

Table~\ref{sim:tab:exp} compares the paired-bias exponents with the orders of the jump-bias terms derived in Sections~\ref{sec:results} and~\ref{sec:ideas}. For the moving compensator the standard window has the cross term $n^{-(3-2\beta)/4}$ and, for $\VoV$, the squared term $n^{-(3-2\beta)/2}$ discussed after Proposition~\ref{prop:stdwin}. The fitted exponents are close to these orders. For $\VoV$ at $\beta=1.75$ the fitted exponent lies between those of the two terms, and a fit with both exponents fixed separates them: $a\,n^{3/8}+b\,n^{1/2}$ fits $n^{1/4}|\text{paired bias}|$ at all eleven sample sizes to within $2.3\%$, whereas either power alone deviates by about $30\%$, so that the paired bias is described by the sum of the two predicted terms and by neither term alone (Figure~\ref{sim:fig:bias}(b)). For the budget compensator $n^{1/4}$ times the paired bias grows for both windows, with exponents close to that of $n^{1/4}\bar B_n^{1/2}$, so that over the simulated range neither paired bias decays at the rate $n^{-1/4}$, in line with Theorem~\ref{thm:rough}. For the regular compensator the exponent is negative at $\beta=1.25$, close to zero at $\beta=1.5$ and positive at $\beta=1.75$, in line with Theorem~\ref{thm:reg}. Under L\'evy jumps the paired bias of the standard window is within two standard errors of zero in $43$ of the $44$ cells, and the long window over-smooths: at $n=2^{22}$ and $\beta=1.75$ the relative $\mathrm{RMSE}$ of $\widehat\VoV$ is $0.49$, against $0.17$ for the standard window. The appropriate window thus depends on the class.

\begin{table}[t]
\caption{Exponent $g$ in $n^{1/4}|\text{paired bias}|\propto n^g$ (standard error), and the exponent predicted by the orders of the jump-bias terms. Moving compensator: $n=2^{12},\dots,2^{22}$; budget and regular compensators: $n=2^{12},\dots,2^{20}$. For $\VoV$ at $\beta=1.75$ under the moving compensator the predictions are $1/2$ for the squared term and $3/8$ for the cross term.}\label{sim:tab:exp}
\centering\footnotesize
\begin{tabular}{@{}llllll@{}}
\toprule
scenario & target & window & $\beta$ & $g$ & predicted\\
\midrule
moving & $\VoV$ & standard & $1.5$ & $0.235$ $(0.005)$ & $1/4$\\
 & & & $1.75$ & $0.437$ $(0.004)$ & $1/2$, $3/8$\\
 & $\Lev$ & standard & $1.5$ & $0.247$ $(0.011)$ & $1/4$\\
 & & & $1.75$ & $0.389$ $(0.007)$ & $3/8$\\
\midrule
budget & $\VoV$ & standard & $1.5$ & $0.146$ $(0.008)$ & $1/8$\\
 & & & $1.75$ & $0.191$ $(0.009)$ & $3/16$\\
 & & long & $1.5$ & $0.147$ $(0.009)$ & $1/8$\\
 & & & $1.75$ & $0.157$ $(0.013)$ & $3/16$\\
\midrule
regular & $\VoV$ & standard & $1.25$ & $-0.112$ $(0.019)$ & $-1/8$\\
 & & & $1.5$ & $0.025$ $(0.010)$ & $0$\\
 & & & $1.75$ & $0.137$ $(0.012)$ & $1/8$\\
\bottomrule
\end{tabular}
\end{table}

\newpage

\section{Discussion}\label{sec:disc}

The minimax rate for the volatility of volatility and the leverage under infinite-variation jumps is determined by the jump activity together with the time regularity of the compensator (Table~\ref{tab:rates}). Time-varying jump intensities \cite{bollerslev2011tails} and intraweek periodicity of volatility \cite{boudt2011robust} have been reported empirically. For example, the It\^o class contains $\nu_t=\lambda_t\bar\nu$ if $\bar\nu$ is a fixed L\'evy measure of finite $\beta$-norm and $\lambda$ is a nonnegative bounded It\^o process driven by $(B,B')$ with bounded coefficients, after adjusting the class constants. Chong and Todorov \cite{chong2025rough} impose an It\^o condition on the spot jump characteristic to safeguard their test for rough volatility against infinite-variation jumps whose intensity is much rougher than the volatility. Under a condition of this kind the critical index is $3/2$, and under the Blumenthal--Getoor bound of the standard class alone it is $1$, so Theorems~\ref{thm:rough} and~\ref{thm:reg} quantify the gain from such a condition.

\paragraph*{Extensions} For activity indices above one, the results leave a gap on $\Throu^+\cap\condS$ when $\kappa\ge\beta/4$. For $\VoV$ and $\Lev$, a lower rate is $n^{-1/4}\vee n^{1/2-\kappa}\epsn$ by Corollary~S1.19(d) and an upper rate is $n^{-1/4}\vee\epsn^{1/2}$ by Theorem~\ref{thm:sharp}(a). For integrated volatility on $\mathcal S^r_A$ in this activity range, an estimator attaining $n^{-(2-r)/2}$ would close the bracket in Section~\ref{sec:log}. The price-reactive construction in Theorem~\ref{thm:rough}(c) and Corollary~\ref{cor:IV} restarts at each sampling time. For random sampling independent of the processes driving $X$, that construction is unavailable and the minimax rates over $\Throu^+$ and $\mathcal S^r_A$ remain open. Spacings much shorter than $1/n$, as can occur with Poisson sampling at rate $n$, also remove the Gaussian damping needed to hide the Jacod--Rei\ss\ compensation on the shortest increments. Such grids require a different two-point construction.

\paragraph*{Intermediate time regularity} The capacity of Section~\ref{sec:ideas} also suggests rates for compensators whose time regularity lies between that of $\Throu$ and that of $\Threg$. For a Besov-type condition of order $\vartheta\in[0,1/2]$ on $t\mapsto\nu_t$ in the Blumenthal--Getoor norm, it predicts the critical index $1+\vartheta$, which interpolates between Theorems~\ref{thm:rough} and~\ref{thm:reg}. Section~S4 states this prediction as Conjecture~S4.3, together with versions in which the time variation is measured in the norm of another index, and shows the resulting phase diagram. A proof requires a Littlewood--Paley version of the bias bound and the admissibility of the Besov perturbations.

Other questions concern the assumptions. Under stable-like jumps it is open whether the debiasing of \cite{jacod2014efficient,boniece2025debiased} raises the critical index $3/2$, for $\VoV$ (Theorem~\ref{thm:reg} and the central limit theorem of \cite{liu2025ecf}) and for $\Lev$ (Proposition~\ref{prop:liu}). Dropping \textup{(R$'$)} from the $\VoV$ upper bound requires control of the phase-adaptive correlations described in Remark~S2.3. At the other end, for smoother compensators ($\vartheta>1/2$) and for intensities of bounded variation in time, such as self-exciting intensities \cite{aitsahalia2015modeling} and clustering at scheduled announcements \cite{lee2008jumps}, our perturbation argument gives no lower bound beyond $n^{-1/4}$. Matching upper bounds for highly active jumps then call for estimators that difference the bias explicitly or use known jump times of $\nu_t$.

The optimal block length and frequency depend on the class, and the simulations of Section~\ref{sec:sim} choose the block length with a plug-in estimate of $\beta$ \cite{aitsahalia2009estimating}. A Lepski-type choice of $h$ that also adapts to the class, possibly with other estimates of $\beta$ \cite{todorov2015jump,bull2016near}, and central limit theorems for the long-window estimators are the next steps towards inference that remains valid over $\Throu$.

Finally, with microstructure noise the jump-free rate for integrated volatility is already $n^{-1/4}$ \cite{gloter2001diffusions}, and it is attained under locally stable jumps of infinite variation \cite[Theorem~7(a)]{jacod2018limit}. Optimal rates over the Blumenthal--Getoor classes in the presence of noise, and the effect of the time variation of $\nu_t$ on them, remain open; see \cite{bull2014estimating} for time-changed L\'evy models and Problem~2 of \cite{reiss2013testing} for a related testing problem.

\begin{supplement}
\stitle{Supplement to ``Volatility of volatility and leverage under infinite-variation jumps: a square-root law''}
\sdescription{The supplement \cite{liu2026supp} contains the proofs of all results: the lower bounds (Section~S1), the upper bounds (Section~S2), the logarithm-exact rates and the price-reactive construction (Section~S3), the capacity lemmas and the conjecture for intermediate time regularity (Section~S4), and additional simulation results (Section~S5).}
\end{supplement}

\end{document}


\begin{frontmatter}
\title{Supplement to ``Volatility of volatility and leverage under infinite-variation jumps: a square-root law''}
\runtitle{Supplement: vol-of-vol and leverage under jumps}

\begin{aug}
\author[A]{\fnms{Yi}~\snm{Liu}\ead[label=e1]{yliu42@yorku.ca}}
\address[A]{York University\printead[presep={,\ }]{e1}}
\runauthor{Y. Liu}
\end{aug}

\begin{abstract}
This supplement contains the proofs of all results stated in the main paper: the lower bounds in Section~S1, the upper bounds in Section~S2, and the logarithm-exact rates and the price-reactive construction in Section~S3. Section~S4 proves the capacity lemmas used in Section~4 and states and examines a conjecture for intermediate time regularity, and Section~S5 reports additional simulation results. Equations, results and sections without the prefix S refer to the main paper.
\end{abstract}
\end{frontmatter}

\setcounter{tocdepth}{2}
\tableofcontents

\providecommand{\sech}{\operatorname{sech}}
\providecommand{\sgn}{\operatorname{sgn}}

\section{Proofs of the lower bounds}\label{app:lower}

This section proves the lower bounds in Theorems~3.3(a) and~3.5(a) and Lemma~3.2. An estimator is a Borel function $T_n$ of $(X_{i/n})_{i=0}^n$. For a class $\Theta$, a functional $F\in\{\VoV,\Lev\}$ and a sequence $r_n\to0$, a \emph{lower bound at rate $r_n$} means that there are constants $c,c'>0$ and $n_0$ such that
\begin{equation}\label{lo:eq:LB}
\inf_{T_n}\ \sup_{\Theta}\ \Prb\big(\abs{T_n(X_0,X_{1/n},\dots,X_1)-F}\ge c\,r_n\big)\ \ge\ c'\qquad(n\ge n_0),
\end{equation}
where the supremum runs over all models in $\Theta$ (Definition~2.1), and over the class at sample size $n$ if $\Theta$ depends on $n$, as for \condS, and $F$ is evaluated on the probability space of the model. The constants depend only on $(\beta,R,A,\bar\rho)$, and in addition on $\kappa$ for the classes defined through \condS, and in every case $c'$ may be taken to be any number in $(0,\frac12)$, at the expense of $c$. For $\Lev$ we assume $\bar\rho>0$, since otherwise $\Lev\equiv0$. Conditions on the predictable coefficients and on $\nu_t$ that Definition~2.1 states for all $t$ are required of some version, since these processes are determined only up to $dt\otimes d\Prb$-null sets.

All bounds rest on the drift-budget construction of Section~4: Sections~\ref{lo:sec:fourier}--\ref{lo:sec:construction} prepare it, Sections~\ref{lo:sec:thm1}--\ref{lo:sec:lemma0} prove the bounds and Section~\ref{lo:sec:R} verifies \condR\ and \condS.

\smallskip\noindent\textit{Conventions.} We write $\Delta:=1/n$, $t_i:=i\Delta$ and $I_i:=(t_{i-1},t_i]$. For probability measures, $\TV(P,Q):=\sup_S\abs{P(S)-Q(S)}$, which equals $\frac12\int\abs{f_P-f_Q}$ if $P,Q$ have Lebesgue densities $f_P,f_Q$. For $g\in L^1(\R)$ we use the Fourier convention of \cite{jacod2014remark}, $\widehat g(u):=\int e^{iux}g(x)\,dx$, so that $\check h(x):=(2\pi)^{-1}\int e^{-iux}h(u)\,du$ is the inverse transform and Plancherel's identity reads $\norm{\widehat g}_2^2=2\pi\norm{g}_2^2$. For a L\'evy measure $\nu$ on $\R\setminus\{0\}$,
\[
\psi_\nu(u):=\int\big(e^{iux}-1-iux\mathbf 1_{\{\abs x\le1\}}\big)\,\nu(dx).
\]
If $\nu$ is symmetric, then $\psi_\nu(u)=-\int(1-\cos ux)\,\nu(dx)$, because the imaginary part converges absolutely and is odd in $x$. Since $1-\cos y\le2(\abs y^\beta\wedge1)$ for $\beta\in[0,2]$, and $\abs{ux}^\beta\wedge1\le\abs u^\beta(\abs x^\beta\wedge1)$ for $\abs u\ge1$, every symmetric $\nu\ge0$ satisfies
\begin{equation}\label{lo:eq:psibound}
\abs{\psi_\nu(u)}\le2\abs u^\beta\BG\nu\qquad(\abs u\ge1).
\end{equation} We write $\BG m=\int(\abs x^\beta\wedge1)\,d\abs m(x)$ for signed measures $m$, as in the main text, and $\norm{\xi}_{L^2}:=(\E\abs\xi^2)^{1/2}$ for random variables. Finally, $N$ denotes a standard normal variable, and
\[
g:=\sech^2,\qquad\varpi:=\E\,g(N)\in(0,1)\quad(\varpi=0.6057\ldots).
\]
We use the elementary bounds $\sup\abs{g'}=4/(3\sqrt3)$ and $\sup\abs{g''}=2$, which follow from $g'=-2\tanh\cdot\sech^2$ and $g''=\sech^2(4-6\sech^2)$.

\subsection{The Fourier compensation of Jacod and Rei\ss}\label{lo:sec:fourier}

The Fourier compensation is due to Jacod and Rei\ss, and the multiplier $h_U$ below is that of \cite[\S4.1]{jacod2014remark}, with their parameters $a_n$ and $u_n$ replaced by $1$ and $U$. Since we use it with a latent time-varying weight $D_t$ and conditionally on a $\sigma$-field, we record the estimates with explicit constants.

For $U\ge1$ let $h_U$ be the even function with $h_U(u)=1$ for $\abs u\le U$ and $h_U(u)=e^{-(\abs u-U)^3}$ for $\abs u>U$. Put
\[
H_U:=\check h_U,\qquad m_U(dx):=H_U(x)x^{-2}dx,
\]
and define, for $u\in\R$,
\[
\tilde\varphi_U(u):=\int(1-\cos ux)\,\abs{m_U}(dx),\qquad
\tilde\eta_U(u):=\int(1-\cos ux)\,m_U(dx),
\]
and $\chi_U(u):=\frac12u^2-\tilde\eta_U(u)$.
Set $c_J:=\Gamma(4/3)/\pi=0.284\ldots$ and $c_h:=\int_0^\infty e^{-2t^3}dt+9\int_0^\infty t^4e^{-2t^3}dt=1.56\ldots\le2$. For $\beta\in(1,2)$ let
\[
K_\beta:=\frac{2}{\pi(\beta-1)}+\frac{2}{\pi(2-\beta)}+\frac{2c_J}{\beta-1}+\frac2\pi+2c_J .
\]

\begin{lemma}\label{lo:lem:JR}
Let $U\ge1$ and $\beta\in(1,2)$.
\begin{enumerate}
\item[(a)] $h_U\in C^2(\R)$ is even with $0<h_U\le1$. The function $H_U$ is real, even, continuous and bounded, $H_U\in L^1\cap L^2$, $\widehat{H_U}=h_U$ pointwise, and $\int\abs{H_U}\le\sqrt{U+c_h}$.
\item[(b)] $\abs{H_U(x)}\le\pi^{-1}\min\{U,\abs x^{-1}\}+c_J$ for all $x\ne0$.
\item[(c)] $\BG{m_U}\le K_\beta U^{2-\beta}$, $\abs{m_U}(\{\abs x>1\})\le2(\pi^{-1}+c_J)$ and $\int(x^2\wedge1)\,d\abs{m_U}<\infty$.
\item[(d)] $\tilde\eta_U\in C^2$ is even, with $\tilde\eta_U''=h_U$ and $\tilde\eta_U(0)=\tilde\eta_U'(0)=0$. Consequently $\tilde\eta_U(u)=u^2/2$ for $\abs u\le U$ (this is \cite[(4.7)]{jacod2014remark}), $\tilde\eta_U$ is non-decreasing in $\abs u$, and
\[
\tfrac12\min\{\abs u,U\}^2\le\tilde\eta_U(u)\le\tfrac12u^2 .
\]
Moreover $\chi_U\in C^1$ is even, $0\le\chi_U(u)\le u^2/2$, $\chi_U=0$ on $[-U,U]$, and $\abs{\chi_U'(u)}\le\abs u$.
\item[(e)] $\tilde\varphi_U\in C^1$, with $0\le\tilde\varphi_U(u)\le\frac{u^2}{2}\int\abs{H_U}$ and $\abs{\tilde\varphi_U'(u)}\le\abs u\int\abs{H_U}$.
\item[(f)] For $\abs u\ge1$, $\abs{\tilde\eta_U(u)}\le\tilde\varphi_U(u)\le2K_\beta U^{2-\beta}\abs u^\beta$.
\end{enumerate}
\end{lemma}

\begin{proof}
(a) The function $h_U$ is $C^2$ because the first two derivatives of $t\mapsto e^{-t^3}$ vanish at $t=0$. It lies in $L^1$, and
\[
\norm{h_U}_2^2=2U+2\int_0^\infty e^{-2t^3}dt,\qquad\norm{h_U'}_2^2=18\int_0^\infty t^4e^{-2t^3}dt .
\]
Since $h_U\in L^1$ is real and even, $H_U$ is real, even, continuous and bounded. By Plancherel, $\norm{H_U}_2^2=(2\pi)^{-1}\norm{h_U}_2^2$. Since $h_U'\in L^2$, the tempered distribution $xH_U$ has Fourier transform $-ih_U'\in L^2$, so $\norm{xH_U}_2^2=(2\pi)^{-1}\norm{h_U'}_2^2$. The Cauchy--Schwarz inequality with the weight $(1+x^2)^{-1}$, as in \cite[(4.5)]{jacod2014remark}, gives
\[
\int\abs{H_U}\le\sqrt\pi\big(\norm{H_U}_2^2+\norm{xH_U}_2^2\big)^{1/2}=\Big(\tfrac12\big(\norm{h_U}_2^2+\norm{h_U'}_2^2\big)\Big)^{1/2}=\sqrt{U+c_h}.
\]
Since $H_U\in L^1$ and $h_U\in L^1\cap C(\R)$, Fourier inversion gives $\widehat{H_U}=h_U$ everywhere.

(b) As in \cite[\S4.1, step (3)]{jacod2014remark}, we split the inversion integral at $\abs u=U$ and obtain
\[
H_U(x)=\frac{\sin(Ux)}{\pi x}+\frac1\pi\int_0^\infty\cos\big((U+t)x\big)e^{-t^3}dt .
\]
The first term is bounded by $\pi^{-1}\min\{U,\abs x^{-1}\}$, and the second by $\pi^{-1}\int_0^\infty e^{-t^3}dt=c_J$.

(c) By (b) and evenness,
\begin{align*}
\BG{m_U}&\le2\int_0^{1/U}\frac{U}{\pi}x^{\beta-2}dx+2\int_{1/U}^1\frac{x^{\beta-3}}{\pi}dx+2c_J\int_0^1x^{\beta-2}dx+2\Big(\frac1\pi+c_J\Big)\int_1^\infty x^{-2}dx\\
&=\frac{2U^{2-\beta}}{\pi(\beta-1)}+\frac{2(U^{2-\beta}-1)}{\pi(2-\beta)}+\frac{2c_J}{\beta-1}+2\Big(\frac1\pi+c_J\Big)\le K_\beta U^{2-\beta}.
\end{align*}
The other two claims follow from the same estimate.

(d) We have $\abs{\partial_u[(1-\cos ux)x^{-2}]}=\abs{\sin(ux)/x}\le\abs u$ and $\abs{\partial_u^2[(1-\cos ux)x^{-2}]}=\abs{\cos ux}\le1$. Since $H_U\in L^1$, we may differentiate twice under the integral sign, which gives $\tilde\eta_U''(u)=\int\cos(ux)H_U(x)\,dx=\mathrm{Re}\,\widehat{H_U}(u)=h_U(u)$. For $u\ge0$ this yields $\tilde\eta_U'(u)=\int_0^uh_U\in[0,u]$ and $\tilde\eta_U(u)=\int_0^u(u-v)h_U(v)\,dv\in[0,u^2/2]$, with equality when $u\le U$. Monotonicity follows from $\tilde\eta_U'\ge0$ on $[0,\infty)$, and then $\tilde\eta_U(u)\ge\tilde\eta_U(\min\{u,U\})=\frac12\min\{u,U\}^2$. The claims on $\chi_U$ follow from $\chi_U'(u)=u-\tilde\eta_U'(u)\in[0,u]$ for $u\ge0$. The case $u<0$ follows by evenness.

(e) The same domination argument applies with $\abs{H_U}$ in place of $H_U$.

(f) The first inequality follows from $\abs{H_U}\ge\pm H_U$, the second from~\eqref{lo:eq:psibound} applied to $\nu=\abs{m_U}$ and from (c).
\end{proof}

\subsection{The coupled construction and the conditional total-variation bound}\label{lo:sec:construction}

\subsubsection{A two-point lemma with a latent $\sigma$-field}

The lower bounds rest on the following version of Le Cam's two-point bound, in which the total variation distance is controlled conditionally on a $\sigma$-field that carries the latent drivers.

\begin{lemma}\label{lo:lem:lecam}
Let $(\Omega,\cF,\Prb)$ be a probability space with a sub-$\sigma$-field $\cG$. Let $Z^0,Z^1$ be $\R^n$-valued random vectors, and let $F_0,F_1$ be $\cG$-measurable real random variables. For $j=0,1$ let $\mathcal K_j(\omega,dz)$ be a regular conditional distribution of $Z^j$ given $\cG$, and assume $\sup_\omega\TV(\mathcal K_0(\omega,\cdot),\mathcal K_1(\omega,\cdot))\le\bar b$. Let $\delta>0$ and $\Gamma\in\cG$ with $\Gamma\subset\{\abs{F_1-F_0}\ge2\delta\}$. Then for every Borel $T:\R^n\to\R$,
\[
\max_{j=0,1}\Prb\big(\abs{T(Z^j)-F_j}\ge\delta\big)\ \ge\ \tfrac12\,\Prb(\Gamma)\,(1-\bar b).
\]
\end{lemma}

\begin{proof}
Let $S_j(\omega):=\{z:\abs{T(z)-F_j(\omega)}<\delta\}$. The map $(\omega,z)\mapsto\mathbf 1_{S_j(\omega)}(z)$ is $\cG\otimes\mathcal B(\R^n)$-measurable, so the disintegration theorem \cite[see Ch.~6]{kallenberg2002foundations} gives $\Prb(\abs{T(Z^j)-F_j}<\delta\mid\cG)=\mathcal K_j(\cdot,S_j)$ almost surely. For $\omega\in\Gamma$ the sets $S_0(\omega)$ and $S_1(\omega)$ are disjoint, and hence
\[
\mathcal K_0(\omega,S_0)+\mathcal K_1(\omega,S_1)\le\mathcal K_0(\omega,S_0)+\mathcal K_0(\omega,S_1)+\bar b\le1+\bar b.
\]
Taking expectations, we obtain $\sum_j\Prb(\abs{T(Z^j)-F_j}<\delta)\le(1+\bar b)\Prb(\Gamma)+2(1-\Prb(\Gamma))$, that is, $\sum_j\Prb(\abs{T(Z^j)-F_j}\ge\delta)\ge\Prb(\Gamma)(1-\bar b)$.
\end{proof}

We apply the lemma with $Z^j$ the vector of increments $(X^j_{t_i}-X^j_{t_{i-1}})_{i\le n}$ of model $j$, with $X^j_0=0$, so that every estimator is a Borel function of $Z^j$, and with the $\sigma$-field $\cG$ generated by the Brownian motions that drive the volatility, so that the targets $F_j$ are $\cG$-measurable by construction.

\subsubsection{The probability space}

Fix a symmetric $\sigma$-finite measure $\Lambda$ on $\R\setminus\{0\}$ with $\int(x^2\wedge1)\,d\Lambda<\infty$, where below either $\Lambda=0$ or $\Lambda=\abs{m_U}$. Let $(\Omega,\cF,\Prb)$ carry the following mutually independent objects: a random variable $Y_0\sim N(0,1)$; standard Brownian motions $B$, $B'$ and $W^\perp$ on $[0,1]$; and a Poisson random measure $p$ on $[0,1]\times E$, $E:=\R\times[0,\infty)$, with intensity $\bar p(dt,dx,dv)=dt\,\Lambda(dx)\,dv$. Let $(\cF_t)$ be the usual augmentation of the filtration generated by $Y_0$, $(B_r,B'_r,W^\perp_r)_{r\le t}$ and $p|_{[0,t]\times E}$, and put
\begin{equation}\label{lo:eq:G}
\cG:=\sigma\big(Y_0,(B_r)_{r\le1},(B'_r)_{r\le1}\big)\vee\mathcal N,\qquad\mathcal N:=\{\text{$\Prb$-null sets}\}.
\end{equation}
Then $B$, $B'$ and $W^\perp$ are $(\cF_t)$-Brownian motions, and $p$ is an $(\cF_t)$-Poisson random measure with compensator $\bar p$. We write $\cF^{\cG}_t:=\sigma(Y_0,B_r,B'_r:r\le t)\vee\mathcal N$.

\subsubsection{The base volatility and the fast factor}

Fix parameters $\tau,\gamma\in(0,\frac18]$ and $\varepsilon\in(0,\gamma/8]$, and define
\begin{align}
dZ_t&=-Z_t\,dt+\sqrt2\,dB_t,\quad Z_0=0, & c_t&:=1+\tau\tanh Z_t,\label{lo:eq:c}\\
dY_t&=-\theta Y_t\,dt+\sqrt{2\theta}\,dB_t,\quad\theta:=\gamma/\varepsilon\ge8, & D_t&:=\varepsilon(1+\tanh Y_t).\label{lo:eq:D}
\end{align}
Both equations are driven by the \emph{same} $B$, and $Y$ starts from $Y_0$, so $D_0$ is random, which is allowed since the classes of Definition~2.1 do not fix the initial value of $c$. Thus $Y$ is a stationary Ornstein--Uhlenbeck process with $Y_t\sim N(0,1)$ for all $t$, and $D$ is the process of Lemma~\ref{lem:energy} with $\eta=2\varepsilon$ and $\delta=2\gamma$. The pair $(Z,Y)$ is a strong solution, hence $(\cF^{\cG}_t)$-adapted, and in particular $c$ and $D$ are continuous, $(\cF^{\cG}_t)$-adapted and $\cG$-measurable. Let
\[
C_1:=\sup_y\abs{y\sech^2y}+2\sup_y\abs{\tanh y\,\sech^2y}=1.2175\ldots\le1.22 .
\]

\begin{lemma}[It\^o dynamics and drift budget]\label{lo:lem:ito}
We have $c_t\in[1-\tau,1+\tau]$ and $D_t\in[0,2\varepsilon]$. Moreover $dc_t=a_t\,dt+s_t\,dB_t$ and $dD_t=a^D_t\,dt+\sigma^D_t\,dB_t$, where
\begin{align*}
a_t&=-\tau\big(Z_t\sech^2Z_t+2\tanh Z_t\sech^2Z_t\big), & s_t&=\sqrt2\,\tau\,g(Z_t),\\
a^D_t&=-\gamma\big(Y_t\sech^2Y_t+2\tanh Y_t\sech^2Y_t\big), & \sigma^D_t&=\sqrt{2\gamma\varepsilon}\,g(Y_t).
\end{align*}
In particular $\abs a\le C_1\tau$, $0<s\le\sqrt2\tau$, $\abs{a^D}\le C_1\gamma$ \emph{uniformly in $\varepsilon$}, and $0<\sigma^D\le\sqrt{2\gamma\varepsilon}$.
\end{lemma}

\begin{proof}
We apply It\^o's formula to $\tanh$, using $\tanh'=\sech^2$ and $\tanh''=-2\tanh\sech^2$. For $Z$ this gives $d\tanh Z=\sech^2Z\,(-Z\,dt+\sqrt2\,dB)-2\tanh Z\sech^2Z\,dt$, which we multiply by $\tau$. For $Y$ it gives $d\tanh Y=\sech^2Y\,(-\theta Y\,dt+\sqrt{2\theta}\,dB)-2\theta\tanh Y\sech^2Y\,dt$, which we multiply by $\varepsilon$, using $\varepsilon\theta=\gamma$ and $\varepsilon\sqrt{2\theta}=\sqrt{2\gamma\varepsilon}$.
\end{proof}

\subsubsection{Ornstein--Uhlenbeck estimates}

Let $(h_k)_{k\ge0}$ be the orthonormal Hermite polynomials in $L^2(N(0,1))$, $h_k=\mathrm{He}_k/\sqrt{k!}$. For $f\in L^2(N(0,1))$ let $f_k:=\E[f(N)h_k(N)]$.

\begin{lemma}\label{lo:lem:OU}
Let $f\in C^1(\R)$ be bounded with $f'$ bounded, and let $0\le u\le t\le1$, $r:=t-u$. Then
\begin{align}
\mathrm{Cov}\big(f(Y_t),f(Y_u)\big)&=\sum_{k\ge1}f_k^2e^{-k\theta r}\ \in\ \big[0,\,e^{-\theta r}\mathrm{Var}f(N)\big],\label{lo:eq:OUcov}\\
\E\big(f(Y_t)-f(Y_u)\big)^2&=2\sum_{k\ge1}f_k^2\big(1-e^{-k\theta r}\big)\ \le\ 2\min\big\{\theta r\,\E f'(N)^2,\ \mathrm{Var}f(N)\big\},\label{lo:eq:OUinc}
\end{align}
and $\E(f(Y_t)-f(Y_u))^2\ge2(1-e^{-1})f_1^2\,\theta r$ whenever $\theta r\le1$. Moreover $\E(Z_t-Z_u)^2\le3r$.
\end{lemma}

\begin{proof}
Since $(Y_u,Y_t)$ is a centred Gaussian pair with unit variances and correlation $e^{-\theta r}$, Mehler's formula \cite[see Sect.~1.1]{nualart2006malliavin} gives $\E[h_k(Y_t)h_l(Y_u)]=\delta_{kl}e^{-k\theta r}$. Expanding $f(Y_t)$ and $f(Y_u)$ in $L^2(\Prb)$ yields~\eqref{lo:eq:OUcov} and the identity in~\eqref{lo:eq:OUinc}. Gaussian integration by parts, $\E[f'(N)\phi(N)]=\E[f(N)(N\phi(N)-\phi'(N))]$, together with $x\mathrm{He}_{k-1}-\mathrm{He}_{k-1}'=\mathrm{He}_k$, gives $\E[f'(N)h_{k-1}(N)]=\sqrt k\,f_k$. Parseval's identity then gives $\sum_kkf_k^2=\E f'(N)^2$, and the bound in~\eqref{lo:eq:OUinc} follows from $1-e^{-y}\le\min\{y,1\}$. For the lower bound we keep only $k=1$ and use $1-e^{-y}\ge(1-e^{-1})y$ for $y\in[0,1]$. Finally, $Z_t-Z_u=(e^{-r}-1)Z_u+\xi$, where $\xi=\sqrt2\int_u^te^{-(t-v)}dB_v$ is independent of $Z_u$, $\E Z_u^2\le1$ and $\E\xi^2=1-e^{-2r}\le2r$. Hence $\E(Z_t-Z_u)^2\le r^2+2r\le3r$.
\end{proof}

The next lemma is the ergodic bound for the fast factor against the slow one. Let
\[
\Xi:=\int_0^1g(Z_t)\,dt,\qquad R_\phi:=\int_0^1\phi(Z_t)\big(g(Y_t)-\varpi\big)\,dt\quad(\phi\in\{1,g\}).
\]
The law of $\Xi$ does not depend on $(\varepsilon,\gamma,n)$, and $\Xi>0$ everywhere.

\begin{lemma}[Ergodic bound]\label{lo:lem:ergodic}
For $\phi\in\{1,g\}$ we have $\norm{R_\phi}_{L^2}\le12\,\theta^{-1/2}=12\sqrt{\varepsilon/\gamma}$.
\end{lemma}

\begin{proof}
Let $\psi(y):=e^{y^2/2}\int_{-\infty}^y(g(z)-\varpi)e^{-z^2/2}dz$, the solution of the Stein equation $\psi'-y\psi=g-\varpi$. Since $\abs{g-\varpi}\le1$ and $y\mapsto e^{y^2/2}\int_{-\infty}^ye^{-z^2/2}dz$ is non-decreasing on $(-\infty,0]$ (by the Mills-ratio inequality) with value $\sqrt{\pi/2}$ at $0$, we have $\abs{\psi(y)}\le\sqrt{\pi/2}$ for $y\le0$. Writing $\psi(y)=-e^{y^2/2}\int_y^\infty(g-\varpi)e^{-z^2/2}dz$ gives the same bound for $y>0$. The function $\Phi(y):=\int_0^y\psi$ therefore satisfies $\Phi\in C^2$, $\abs{\Phi(y)}\le\sqrt{\pi/2}\,\abs y$ and $\Phi''-y\Phi'=g-\varpi$. By It\^o's formula and~\eqref{lo:eq:D},
\[
d\Phi(Y_t)=\theta\big(g(Y_t)-\varpi\big)dt+\sqrt{2\theta}\,\psi(Y_t)\,dB_t .
\]
Let $G_t:=\phi(Z_t)$, so that $dG_t=(\phi''(Z_t)-Z_t\phi'(Z_t))\,dt+\sqrt2\,\phi'(Z_t)\,dB_t$ and $d\qv{G,\Phi(Y)}_t=2\sqrt\theta\,\phi'(Z_t)\psi(Y_t)\,dt$. The product rule gives
\begin{multline*}
\theta R_\phi=G_1\Phi(Y_1)-G_0\Phi(Y_0)-\sqrt{2\theta}\int_0^1G_t\psi(Y_t)\,dB_t-\int_0^1\Phi(Y_t)\big(\phi''-z\phi'\big)(Z_t)\,dt\\
-\sqrt2\int_0^1\Phi(Y_t)\phi'(Z_t)\,dB_t-2\sqrt\theta\int_0^1\phi'(Z_t)\psi(Y_t)\,dt .
\end{multline*}
All integrands are square integrable, since $\E Y_t^2=1$. We bound each term in $L^2$, using Minkowski's inequality for the $dt$-integrals, the It\^o isometry, $\abs{\phi}\le1$, $\abs{\phi'}\le L_1:=4/(3\sqrt3)$, $\abs{\phi''}\le2$ and $\E[Y_t^2Z_t^2]\le(\E Y_t^4\,\E Z_t^4)^{1/2}\le3$, and obtain
\[
\theta\norm{R_\phi}_{L^2}\le2\sqrt{\pi/2}+\sqrt{\pi\theta}+\sqrt{\pi/2}\,(2+\sqrt3L_1)+\sqrt\pi L_1+\sqrt{2\pi}L_1\sqrt\theta\le8.1+3.8\sqrt\theta .
\]
Since $\theta\ge1$, the right-hand side is at most $12\sqrt\theta$.
\end{proof}

The next lemma provides the event on which the targets of the two models are separated.

\begin{lemma}[Separation]\label{lo:lem:sep}
For $\eta\in(0,\frac12]$ let
\[
\Gamma_\eta:=\{\Xi\ge2\eta\}\cap\{\abs{R_g}\le\varpi\eta\}\cap\{\abs{R_1}\le\varpi/2\}\in\cG .
\]
Then
\begin{equation}\label{lo:eq:PGamma}
\Prb(\Gamma_\eta^c)\le\Prb(\Xi<2\eta)+\frac{288\,\varepsilon}{\gamma\varpi^2\eta^2},\qquad\Prb\big(\Xi<\sech^2M\big)\le2e^{-M^2/16}\quad(M>0).
\end{equation}
On $\Gamma_\eta$,
\begin{equation}\label{lo:eq:sepbounds}
\int_0^1s_t\sigma^D_t\,dt\ \ge\ 2\varpi\eta\,\tau\sqrt{\gamma\varepsilon},\qquad
\int_0^1\sqrt{c_t}\,\sigma^D_t\,dt\ \ge\ \varpi\sqrt{(1-\tau)\gamma\varepsilon/2}.
\end{equation}
\end{lemma}

\begin{proof}
The first bound in~\eqref{lo:eq:PGamma} follows from Chebyshev's inequality and Lemma~\ref{lo:lem:ergodic}, using $4\le\eta^{-2}$. For the second, integration by parts gives $Z_t=\sqrt2\,(B_t-\int_0^te^{-(t-r)}B_r\,dr)$, so that $\sup_{t\le1}\abs{Z_t}\le2\sqrt2\sup_{t\le1}\abs{B_t}$. By the reflection principle and $\Prb(N\ge y)\le\frac12e^{-y^2/2}$, we have $\Prb(\sup_{t\le1}\abs{B_t}\ge y)\le2e^{-y^2/2}$, which we apply with $y=M/(2\sqrt2)$, and on $\{\sup_t\abs{Z_t}\le M\}$ we have $\Xi\ge\sech^2M$.

On $\Gamma_\eta$ we have $\int g(Z)g(Y)=\varpi\Xi+R_g\ge\varpi\eta$ and $\int g(Y)=\varpi+R_1\ge\varpi/2$, and~\eqref{lo:eq:sepbounds} follows from $s\sigma^D=2\tau\sqrt{\gamma\varepsilon}\,g(Z)g(Y)$ and $\sqrt c\,\sigma^D\ge\sqrt{1-\tau}\sqrt{2\gamma\varepsilon}\,g(Y)$.
\end{proof}

\begin{remark}[Probability of separation]\label{lo:rem:sepprob}
Fix $\zeta\in(0,1)$. With $M_\zeta:=4\sqrt{\log(4/\zeta)}$ and $\eta_\zeta:=\frac12\sech^2M_\zeta$, \eqref{lo:eq:PGamma} gives $\Prb(\Gamma_{\eta_\zeta})\ge1-\zeta$ as soon as $\varepsilon\le\gamma\varpi^2\eta_\zeta^2\zeta/576$.
\end{remark}

\subsubsection{The pair of models}

The two models of the lower bounds are defined as follows.

\begin{definition}[Models $\mathsf M_0$ and $\mathsf M_1$]\label{lo:def:pair}
Let $\cF^B_t:=\sigma(Y_0,B_r:r\le t)\vee\mathcal N$. Fix $\rho\in[0,\bar\rho]$, a continuous $(\cF^{\cG}_t)$-adapted process $\ell$, and an It\^o process
\[
D_t=D_0+\int_0^ta^D_r\,dr+\int_0^t\sigma^D_r\,dB_r,
\]
where $D_0$ is $\cF^B_0$-measurable and $a^D,\sigma^D$ are bounded and $(\cF^B_t)$-predictable, such that $0\le D_t\le\ell_t\le\bar\ell$. Let $\Lambda=\abs m$ for an even signed measure $m(dx)=H(x)x^{-2}dx$ with $\int(x^2\wedge1)\,d\abs m<\infty$, and put
\[
\lambda^0_t(x):=\ell_t,\qquad\lambda^1_t(x):=\ell_t-D_t\sgn H(x)\in[0,2\bar\ell].
\]
For $j\in\{0,1\}$ let $c^j:=c+jD$ and
\begin{align}
J^j_t&:=\int_0^t\!\!\int_Ex\mathbf 1_{\{\abs x\le1\}}\mathbf 1_{\{v\le\lambda^j_r(x)\}}\,(p-\bar p)(dr,dx,dv)\nonumber\\
&\qquad+\int_0^t\!\!\int_Ex\mathbf 1_{\{\abs x>1\}}\mathbf 1_{\{v\le\lambda^j_r(x)\}}\,p(dr,dx,dv),\label{lo:eq:J}\\
X^j_t&:=\rho\int_0^t\sqrt{c_r}\,dB_r+\int_0^t\sqrt{(1-\rho^2)c_r+jD_r}\,dW^\perp_r+J^j_t,\qquad X^j_0=0.\label{lo:eq:X}
\end{align}
In the jump-free case $\Lambda=0$ we have $J^j\equiv0$, and $\ell$ plays no role.
\end{definition}

The three perturbations used below are of this form, namely the fast factor~\eqref{lo:eq:D}, with $a^D,\sigma^D$ as in Lemma~\ref{lo:lem:ito}; $D=\varepsilon c$ (Section~\ref{lo:sec:thm2}), with $a^D=\varepsilon a$ and $\sigma^D=\varepsilon s$; and constants $D\equiv\varepsilon$ (Remark~\ref{sh:rem:IV}), with $a^D=\sigma^D=0$. The next lemma lists the properties of both models.

\begin{lemma}[Structure of $\mathsf M_j$]\label{lo:lem:pair}
For $j=0,1$ the following hold.
\begin{enumerate}
\item[(i)] $W^j:=\int_0^\cdot(c^j_r)^{-1/2}\big(\rho\sqrt{c_r}\,dB_r+\sqrt{(1-\rho^2)c_r+jD_r}\,dW^\perp_r\big)$ is an $(\cF_t)$-Brownian motion with $d\qv{W^j,B}_t=\rho^j_t\,dt$, where $\rho^j:=\rho\sqrt{c/c^j}\in[0,\rho]$. The Brownian motion $B'$ is independent of $(W^j,B)$.
\item[(ii)] $X^j=\int_0^\cdot\sqrt{c^j}\,dW^j+J^j$, with drift $b\equiv0$. The process $c^j$ has It\^o coefficients $a+ja^D$, $s+j\sigma^D$ and $s'\equiv0$.
\item[(iii)] The $(\cF_t)$-compensator of the jump measure of $X^j$ is $\nu^j_t(dx)\,dt$ with
\[
\nu^j_t(dx)=\lambda^j_t(x)\,\Lambda(dx)=\ell_t\abs m(dx)-jD_t\,m(dx).
\]
It is predictable, symmetric and non-negative, and $\BG{\nu^j_t}\le2\bar\ell\BG m$.
\item[(iv)] The targets are $\cG$-measurable and equal to
\[
\VoV_j=\int_0^1(s_t+j\sigma^D_t)^2\,dt,\qquad\Lev_j=\qv{X^j,c^j}_1=\rho\int_0^1\sqrt{c_t}\,(s_t+j\sigma^D_t)\,dt .
\]
\end{enumerate}
\end{lemma}

\begin{proof}
(i) $W^j$ is a continuous local martingale with $\qv{W^j}_t=\int_0^t(c^j)^{-1}(\rho^2c+(1-\rho^2)c+jD)\,dr=t$, hence a Brownian motion by L\'evy's characterisation. Its bracket with $B$ is $\int_0^t\rho\sqrt{c/c^j}\,dr$, and since $c$ and $D$ are $(\cF^B_t)$-adapted, the process $(W^j,B)$ is measurable with respect to $\sigma(Y_0,B,W^\perp)\vee\mathcal N$, which is independent of $B'$.

(ii) The first claim follows from associativity of the stochastic integral, and the second from $dc=a\,dt+s\,dB$ (Lemma~\ref{lo:lem:ito}) and the decomposition of $D$ in Definition~\ref{lo:def:pair}.

(iii) The integer-valued measure $\mu^j(dr,dx):=\int_v\mathbf 1_{\{v\le\lambda^j_r(x)\}}\,p(dr,dx,dv)$ is the jump measure of $J^j$, hence of $X^j$. The integrand $(\omega,r,x,v)\mapsto\mathbf 1_{\{v\le\lambda^j_r(\omega,x)\}}$ is $\mathcal P\otimes\mathcal B(E)$-measurable, because $\lambda^j(x)$ is continuous and adapted in $r$ and Borel in $x$. By \cite[Thm.~II.1.8]{jacod2003limit} the compensator of $\mu^j$ is $\int_v\mathbf 1_{\{v\le\lambda^j_r(x)\}}dv\,\Lambda(dx)\,dr=\lambda^j_r(x)\Lambda(dx)\,dr$. Since $\sgn H\cdot\abs m=m$, this equals $\ell\abs m-jDm$, and non-negativity follows from $\ell\ge D$, symmetry from the evenness of $H$, and the norm bound from $\lambda^j\le2\bar\ell$. Hence~\eqref{lo:eq:J} is the jump part of the canonical representation \cite[Thm.~II.2.34]{jacod2003limit} of $X^j$ with truncation function $x\mathbf 1_{\{\abs x\le1\}}$, as in the main text.

(iv) By (ii), $c^j$ is continuous and driven by $B$ only, so that $\qv{c^j}_1=\int(s+j\sigma^D)^2$. Moreover $\qv{X^j,c^j}=\int\sqrt{c^j}\rho^j(s+j\sigma^D)$ and $\sqrt{c^j}\rho^j=\rho\sqrt c$, and all integrands are $(\cF^B_t)$-adapted, hence $\cG$-measurable.
\end{proof}

For the rest of this section we fix $A>1$ and set
\begin{equation}\label{lo:eq:tauA}
\tau=\gamma:=\tau_A:=\min\Big\{\frac18,\ \frac{1-A^{-1}}2,\ \frac{A-1}2\Big\},
\end{equation}
and we put $s_0:=(1-\rho^2)(1-\tau)$ and $s_1:=(1-\rho^2)(1+\tau)$.
For $\VoV$ we take $\rho:=0$, and for $\Lev$ we take $\rho:=\bar\rho>0$. Recall that $\varepsilon\le\gamma/8$. The next lemma verifies admissibility.

\begin{lemma}[Admissibility]\label{lo:lem:adm}
Let $D$ be given by~\eqref{lo:eq:D}. Then $\mathsf M_0,\mathsf M_1$ belong to $\Thz(A)$ in the following two cases.
\begin{enumerate}
\item[(i)] The jump-free case $\Lambda=0$.
\item[(ii)] The case $\Lambda=\abs{m_U}$ and $\ell\equiv2\varepsilon$, provided $8\varepsilon(\pi^{-1}+c_J)\le A$. In this case $\BG{\nu^j_t}\le4\varepsilon\BG{m_U}$ for all $t$.
\end{enumerate}
\end{lemma}

\begin{proof}
By Lemma~\ref{lo:lem:pair}, $b\equiv0$, $s'\equiv0$ and $0\le\rho^j\le\bar\rho$. By Lemma~\ref{lo:lem:ito}, $c^j\in[1-\tau,1+\tau+2\varepsilon]\subset[A^{-1},A]$, because $1-\tau\ge A^{-1}$ and $\tau+2\varepsilon\le\frac54\tau\le A-1$. Moreover $\abs{a+ja^D}\le C_1(\tau+\gamma)\le0.31$ and $\abs{s+j\sigma^D}\le\sqrt2\tau+\sqrt{2\gamma\varepsilon}\le(\sqrt2+\frac12)\tau\le0.24$, both below $1<A$. In case (ii) we have $\lambda^j\le\ell+D\le4\varepsilon$, and hence $\nu^j_t(\{\abs x>1\})\le4\varepsilon\abs{m_U}(\{\abs x>1\})\le8\varepsilon(\pi^{-1}+c_J)\le A$ by Lemma~\ref{lo:lem:JR}(c), and $\BG{\nu^j_t}\le4\varepsilon\BG{m_U}$.
\end{proof}

\subsubsection{Conditional independence of the increments}

Set
\[
\mu_i:=\rho\int_{I_i}\sqrt{c_r}\,dB_r,\qquad V_i:=(1-\rho^2)\int_{I_i}c_r\,dr,\qquad\bar D_i:=\int_{I_i}D_r\,dr,\qquad L_i:=\int_{I_i}\ell_r\,dr .
\]

\begin{lemma}[Conditional law of the increments]\label{lo:lem:cond}
For $j\in\{0,1\}$ let $\Pi^j_i(\omega,\cdot)$ be the infinitely divisible law with characteristic function
\begin{equation}\label{lo:eq:condcf}
\widehat{\Pi^j_i}(u)=\exp\Big(iu\mu_i-\tfrac12u^2(V_i+j\bar D_i)+\int_{I_i}\psi_{\nu^j_r}(u)\,dr\Big).
\end{equation}
Then $\mathcal K_j(\omega,\cdot):=\bigotimes_{i=1}^n\Pi^j_i(\omega,\cdot)$ is a regular conditional distribution of $Z^j:=(X^j_{t_i}-X^j_{t_{i-1}})_{i\le n}$ given $\cG$. In particular, conditionally on $\cG$, the increments of $X^j$ are independent.
\end{lemma}

\begin{proof}
\emph{Step 1: an enlarged filtration.} Let $\mathcal H_t:=\cG\vee\sigma(W^\perp_r,p|_{[0,r]\times E}:r\le t)\vee\mathcal N$. Then $\cF_t\subset\mathcal H_t$, since $\cG$ contains $Y_0$, $B$ and $B'$. Because $\cG$ is independent of $(W^\perp,p)$ and $(W^\perp,p)$ has independent increments, the increments of $(W^\perp,p)$ after time $s$ are independent of $\mathcal H_s$. Hence $W^\perp$ is an $(\mathcal H_t)$-Brownian motion, and $p$ is an $(\mathcal H_t)$-Poisson random measure with compensator $\bar p$. Every $(\cF^{\cG}_t)$-adapted process is $\mathcal H_0$-measurable at each time, and in particular $c$, $D$, $\ell$ and $\lambda^j$ are $(\mathcal H_t)$-predictable.

\emph{Step 2: consistency of stochastic integrals.} Let $\xi$ be $(\cF_t)$-predictable. If $\E\int_0^1\xi^2\,dr<\infty$, the integrals $\int\xi\,dW^\perp$ computed in $(\cF_t)$ and in $(\mathcal H_t)$ coincide almost surely. If $\E\int\xi^2\,d\bar p<\infty$, the same holds for $\int\xi\,d(p-\bar p)$. Indeed, both integrals are given by the same finite sums for elementary integrands $\zeta\mathbf 1_{(s,t]}(r)$, respectively $\zeta\mathbf 1_{(s,t]}(r)\mathbf 1_{A'}(x,v)$, with $\zeta$ bounded and $\cF_s$-measurable and $\bar p(A')<\infty$. Moreover, both integrals are isometries on $L^2$ of the $(\cF_t)$-predictable $\sigma$-field, in which elementary integrands are dense. We apply this to the bounded integrand $\sqrt{(1-\rho^2)c+jD}$ and to $\xi=x\mathbf 1_{\{\abs x\le1\}}\mathbf 1_{\{v\le\lambda^j_r(x)\}}$, for which $\E\int\xi^2\,d\bar p\le2\bar\ell\int(x^2\wedge1)\,d\Lambda$. The large-jump part of~\eqref{lo:eq:J} is a finite pathwise sum, because $\bar p([0,1]\times\{\abs x>1\}\times[0,2\bar\ell])<\infty$. By the same argument for the filtrations $\cF^{\cG}\subset\cF$, $\mu_i$ coincides almost surely with the $\cF^{\cG}$-integral, so $\mu_i$ is $\cG$-measurable.

\emph{Step 3: conditional characteristic functions.} Let $K_t:=\int_0^t\sqrt{(1-\rho^2)c+jD}\,dW^\perp+J^j_t$. By Step~2, $K$ is an $(\mathcal H_t)$-semimartingale. For $u\in\R$ let
\[
\Psi_t(u):=-\tfrac12u^2\int_0^t\big((1-\rho^2)c_r+jD_r\big)dr+\int_0^t\psi_{\nu^j_r}(u)\,dr .
\]
Since $\nu^j_r$ is symmetric, $\Psi_t(u)$ is real and non-increasing in $t$. It is $\mathcal H_0$-measurable for each $t$, continuous in $t$, and bounded by a deterministic $C(u)<\infty$, because $\abs{\psi_{\nu^j_r}(u)}\le2\bar\ell\int(2\wedge u^2x^2)\,d\Lambda$. It\^o's formula \cite[Thm.~I.4.57]{jacod2003limit} applied to $e^{iuK}$ gives
\begin{multline*}
e^{iuK_t}=1+M_t-\tfrac12u^2\int_0^te^{iuK_r}\big((1-\rho^2)c_r+jD_r\big)dr\\
+\int_0^t\!\!\int e^{iuK_{r-}}\big(e^{iux}-1-iux\mathbf 1_{\{\abs x\le1\}}\big)\mu^j(dr,dx),
\end{multline*}
with $M$ an $(\mathcal H_t)$-local martingale. The last integrand is bounded by $C(u)(x^2\wedge1)$, which is $\nu^j$-integrable, so that by \cite[Thm.~II.1.8]{jacod2003limit} the last integral equals the same integral against $\nu^j_r(dx)\,dr$, up to a local martingale. Hence $e^{iuK_t}=1+\int_0^te^{iuK_{r-}}d\Psi_r(u)+M'_t$ with $M'$ an $(\mathcal H_t)$-local martingale. Since $\Psi$ is continuous and of finite variation, $\mathcal E_t:=e^{iuK_t-\Psi_t(u)}$ satisfies $d\mathcal E_t=e^{-\Psi_t(u)}dM'_t$. Thus $\mathcal E$ is a local martingale bounded by $e^{C(u)}$, hence a martingale, and because $e^{-\Psi_t(u)}$ is $\mathcal H_0$-measurable,
\[
\E\big[e^{iu(K_t-K_s)}\,\big|\,\mathcal H_s\big]=e^{\Psi_t(u)-\Psi_s(u)}\qquad(s\le t).
\]
Backward induction over $t_n,t_{n-1},\dots$ and the tower property give $\E[\exp(i\sum_ku_k(K_{t_k}-K_{t_{k-1}}))\mid\mathcal H_0]=\prod_k\exp(\Psi_{t_k}(u_k)-\Psi_{t_{k-1}}(u_k))$, where $\mathcal H_0=\cG$. Since $Z^j_i=\mu_i+K_{t_i}-K_{t_{i-1}}$ with $\mu_i$ $\cG$-measurable, $\E[e^{i\langle u,Z^j\rangle}\mid\cG]=\prod_i\widehat{\Pi^j_i}(u_i)$.

\emph{Step 4: identification.} Each $\Pi^j_i(\omega,\cdot)$ is a probability measure by the L\'evy--Khintchine formula, because $\int_{I_i}\nu^j_r\,dr$ is a L\'evy measure, and its characteristic function is $\cG$-measurable in $\omega$. By a monotone class argument, $\omega\mapsto\mathcal K_j(\omega,S)$ is $\cG$-measurable for each Borel set $S$. For $G\in\cG$, Step~3 shows that the finite measures $S\mapsto\E[\mathbf 1_G\mathbf 1_S(Z^j)]$ and $S\mapsto\E[\mathbf 1_G\mathcal K_j(\cdot,S)]$ have the same Fourier transform, and hence they coincide.
\end{proof}

\subsubsection{The per-increment comparison}

For $s_0>0$, $k\in\{2,4,6\}$ and $x\ge1$ let $I_k(x):=\int_{\abs v>\sqrt x}\abs v^ke^{-s_0v^2}dv$ and $C_k(s_0):=\frac1{2s_0}+\frac{k!}{(2s_0)^{k+1}}$.

\begin{lemma}\label{lo:lem:Iq}
For $x\ge1$, $I_k(x)\le2^kC_k(s_0)\,x^{(k-1)/2}e^{-s_0x}$.
\end{lemma}

\begin{proof}
Writing $I_k=2\int_0^\infty(\sqrt x+w)^ke^{-s_0(\sqrt x+w)^2}dw$, we use $(\sqrt x+w)^k\le2^{k-1}(x^{k/2}+w^k)$ and $e^{-s_0(\sqrt x+w)^2}\le e^{-s_0x}e^{-2s_0\sqrt xw}$, and in the $w^k$ term also $e^{-2s_0\sqrt xw}\le e^{-2s_0w}$, together with $\int_0^\infty e^{-2s_0\sqrt xw}dw=(2s_0\sqrt x)^{-1}$ and $\int_0^\infty w^ke^{-2s_0w}dw=k!/(2s_0)^{k+1}$.
\end{proof}

The next lemma compares the laws of one increment in the two models.

\begin{lemma}[Comparison of one increment, with jumps]\label{lo:lem:compare}
Let $U\ge1$ and $\Delta\in(0,1]$ with $x:=U^2\Delta\ge1$. Let $0<s_0\le s_1$, $\bar\ell,\bar d\ge0$, and let
\[
V\in[s_0\Delta,s_1\Delta],\qquad0\le\bar D\le L\le\bar\ell\Delta,\qquad\bar D\le\bar d\Delta,\qquad\mu\in\R .
\]
Let $P$ and $Q$ be the infinitely divisible laws with characteristic functions
\[
\widehat P(u)=\exp\big(iu\mu-\tfrac12Vu^2-L\tilde\varphi_U(u)\big),\qquad\widehat Q(u)=\widehat P(u)\,e^{-\bar D\chi_U(u)} .
\]
Thus $Q$ has Gaussian variance $V+\bar D$ and L\'evy measure $L\abs{m_U}-\bar Dm_U\ge0$. Put $S:=s_1+\bar\ell\sqrt{U+c_h}$. Then
\begin{equation}\label{lo:eq:TVi}
\TV(P,Q)\le2^{-3/2}\,\bar d\,\Big[\tfrac14I_4(x)+\tfrac12S^2I_6(x)+2I_2(x)\Big]^{1/2}\le C_*(s_0)\,\bar d\,(1+S)\,x^{5/4}e^{-s_0x/2},
\end{equation}
where $C_*(s_0):=2^{-3/2}\big(4C_4(s_0)+32C_6(s_0)+8C_2(s_0)\big)^{1/2}$.
\end{lemma}

\begin{proof}
Both laws have a Gaussian component, hence bounded continuous densities $f_P,f_Q$. A translation by $\mu$ changes neither side, so we may assume $\mu=0$, and then $\widehat P,\widehat Q$ are real and positive. Let $w:=f_P-f_Q\in L^1$ and $\eta:=\widehat P-\widehat Q=\widehat w$. By Lemma~\ref{lo:lem:JR}(d,e), $\eta\in C^1$. Since $\chi_U\ge0$ vanishes on $[-U,U]$, $1-e^{-y}\le y$ and $\tilde\varphi_U\ge0$,
\[
0\le\eta(u)=\widehat P(u)\big(1-e^{-\bar D\chi_U(u)}\big)\le e^{-s_0\Delta u^2/2}\,\bar D\,\tfrac{u^2}2\,\mathbf 1_{\{\abs u>U\}} .
\]
Next, we have $\eta'=\widehat P'(1-e^{-\bar D\chi_U})+\widehat Pe^{-\bar D\chi_U}\bar D\chi_U'$. By Lemma~\ref{lo:lem:JR}(a,e), $\abs{\widehat P'}=\widehat P\abs{Vu+L\tilde\varphi_U'(u)}\le\widehat P\,\Delta S\abs u$, and $\abs{\chi_U'(u)}\le\abs u\mathbf 1_{\{\abs u>U\}}$. Hence
\[
\abs{\eta'(u)}\le\mathbf 1_{\{\abs u>U\}}e^{-s_0\Delta u^2/2}\,\bar D\,\big(\tfrac12\Delta S\abs u^3+\abs u\big).
\]
Substituting $u=v/\sqrt\Delta$ and using $(\alpha+\alpha')^2\le2\alpha^2+2\alpha'^2$ gives
\[
\norm\eta_2^2\le\tfrac14\bar D^2\Delta^{-5/2}I_4(x),\qquad\norm{\eta'}_2^2\le2\bar D^2\Delta^{-3/2}\big(\tfrac14S^2I_6(x)+I_2(x)\big).
\]
As in \cite[\S4.1, step (5)]{jacod2014remark}, but with scale $\alpha:=\sqrt\Delta$, the Cauchy--Schwarz inequality with weight $(\alpha^2+y^2)^{-1}$ gives $\int\abs w\le(\pi/\alpha)^{1/2}(\alpha^2\norm w_2^2+\norm{yw}_2^2)^{1/2}$. Since $w\in L^1$ and $\widehat w=\eta\in L^2$, Plancherel gives $\norm w_2^2=\norm\eta_2^2/(2\pi)$. Since $\widehat{yw}=-i\eta'\in L^2$ in the sense of tempered distributions, also $\norm{yw}_2^2=\norm{\eta'}_2^2/(2\pi)$. Therefore
\[
\int\abs w\le(2\sqrt\Delta)^{-1/2}\big(\Delta\norm\eta_2^2+\norm{\eta'}_2^2\big)^{1/2}\le2^{-1/2}\,\bar D\,\Delta^{-1}\Big[\tfrac14I_4+\tfrac12S^2I_6+2I_2\Big]^{1/2}.
\]
Using $\bar D\le\bar d\Delta$ and $\TV=\frac12\int\abs w$ gives the first inequality in~\eqref{lo:eq:TVi}, and Lemma~\ref{lo:lem:Iq} and $x\ge1$ give the second.
\end{proof}

For the jump-free pair of Section~\ref{lo:sec:lemma0} we use the following comparison of Gaussian increments.

\begin{lemma}[Comparison without jumps]\label{lo:lem:gauss}
Let $V_i\ge s_0\Delta$ and $0\le\bar D_i\le\bar d\Delta$ for $i\le n$. Then
\[
\TV\Big(\bigotimes_{i=1}^nN(\mu_i,V_i),\ \bigotimes_{i=1}^nN(\mu_i,V_i+\bar D_i)\Big)\le\frac{\bar d\sqrt n}{\sqrt8\,s_0}.
\]
\end{lemma}

\begin{proof}
Let $r_i:=\bar D_i/V_i\in[0,\bar d/s_0]$. Then $\KL(N(\mu,V(1+r))\,\|\,N(\mu,V))=\frac12(r-\log(1+r))\le r^2/4$ for $r\ge0$, and since the Kullback--Leibler divergence is additive over products, Pinsker's inequality gives $\TV\le(\KL/2)^{1/2}\le(\sum_ir_i^2/8)^{1/2}$.
\end{proof}

\subsection{Proof of Theorem~3.3(a)}\label{lo:sec:thm1}

Recall that $\epsn=(n\log n)^{-(2-\beta)/2}$. If $\beta\le1$, then $\epsn^{1/2}\le n^{-1/4}$, and the claim is Lemma~3.2, proved in Section~\ref{lo:sec:lemma0}, whose jump-free models lie in every class considered here. The same applies, for every $\beta$, to the term $n^{-1/4}$. It therefore suffices to prove~\eqref{lo:eq:LB} with $r_n=\epsn^{1/2}=(n\log n)^{-(2-\beta)/4}$ for $\beta\in(1,2)$. Fix $\kappa\in(0,\beta/4)$. We prove~\eqref{lo:eq:LB} over the models in $\Throu^+(\beta,R,A)$ that satisfy $\condS$, and since this class is contained in $\Throu^+(\beta,R,A)$ and in $\Throu(\beta,R,A)$, the bound holds for all three classes. Fix $\zeta\in(0,1)$ and let $\eta=\eta_\zeta$ be as in Remark~\ref{lo:rem:sepprob}. Put
\[
a:=\frac3{s_0},\qquad U=U_n:=(a\,n\log n)^{1/2},\qquad\varepsilon:=c_\beta\,U_n^{\beta-2},\qquad c_\beta:=\min\Big\{1,\frac R{4K_\beta}\Big\}.
\]
We take $\Lambda=\abs{m_U}$, $\ell\equiv2\varepsilon$, and $D$ as in~\eqref{lo:eq:D}, and note that $\varepsilon=c_\beta a^{-(2-\beta)/2}\epsn$.

\emph{Admissibility.} For $n\ge n_0$ we have $\varepsilon\le\gamma/8$ and $8\varepsilon(\pi^{-1}+c_J)\le A$. By Lemmas~\ref{lo:lem:adm} and~\ref{lo:lem:JR}(c), both models lie in $\Thz(A)$, with $\BG{\nu^j_t}\le4\varepsilon K_\beta U^{2-\beta}=4c_\beta K_\beta\le R$ for all $t$. Hence both models lie in $\Throu(\beta,R,A)$, and by Lemma~\ref{lo:lem:R} they also satisfy~\condR. By Corollary~\ref{lo:cor:S}(a), applied with the constant $A$, there is $n_1=n_1(\kappa,\beta,R,A)$ such that for $n\ge n_1$ both models satisfy $\condS$ at all frequencies $\abs u\ge1$ (the compensator of $\mathsf M_0$ does not depend on $t$). We take $n_0\ge n_1$.

\emph{Indistinguishability.} By Lemma~\ref{lo:lem:cond}, with $\nu^0_r=2\varepsilon\abs{m_U}$ and $\nu^1_r=2\varepsilon\abs{m_U}-D_rm_U$, the jump exponent of $\Pi^1_i$ is
\[
\int_{I_i}\psi_{\nu^1_r}(u)\,dr=-\int_{I_i}\!\!\int(1-\cos ux)\big(2\varepsilon\abs{m_U}-D_rm_U\big)(dx)\,dr=-L_i\tilde\varphi_U(u)+\bar D_i\tilde\eta_U(u),
\]
and its Gaussian exponent is $-\frac12u^2(V_i+\bar D_i)$. The total exponent therefore differs from that of $\Pi^0_i$ by exactly $-\bar D_i\chi_U(u)$, which vanishes on $[-U,U]$. Thus $\Pi^0_i$ and $\Pi^1_i$ are the laws $P$ and $Q$ of Lemma~\ref{lo:lem:compare}, with $\mu=\mu_i$, $V=V_i\in[s_0\Delta,s_1\Delta]$, $L=L_i=2\varepsilon\Delta$ and $\bar D=\bar D_i\le2\varepsilon\Delta$. We take $\bar\ell=\bar d=2\varepsilon\le1$, and then $x=U^2/n=a\log n\ge1$ and $1+S\le3+\sqrt{U+2}\le5U^{1/2}$. Since the total variation distance of product measures is at most the sum of the marginal distances, \eqref{lo:eq:TVi} gives, for every $\omega$,
\begin{align*}
\TV\big(\mathcal K_0(\omega),\mathcal K_1(\omega)\big)&\le n\,C_*(s_0)\cdot5(a\,n\log n)^{1/4}(a\log n)^{5/4}n^{-s_0a/2}\\
&=5a^{3/2}C_*(s_0)\,n^{-1/4}(\log n)^{3/2}=:b_n .
\end{align*}
Here we used $s_0a/2=3/2$, and in particular $b_n\to0$.

\emph{Separation.} By Lemma~\ref{lo:lem:pair}(iv), Lemma~\ref{lo:lem:sep} and Remark~\ref{lo:rem:sepprob}, the event $\Gamma:=\Gamma_\eta\in\cG$ satisfies $\Prb(\Gamma)\ge1-\zeta$ for $n\ge n_0$. On $\Gamma$,
\begin{align*}
\VoV_1-\VoV_0&=\int_0^1\big(2s\sigma^D+(\sigma^D)^2\big)dt\ge4\varpi\eta\tau\sqrt{\gamma\varepsilon}\qquad(\rho=0),\\
\Lev_1-\Lev_0&=\bar\rho\int_0^1\sqrt c\,\sigma^D\,dt\ge\bar\rho\varpi\sqrt{(1-\tau)\gamma\varepsilon/2}\qquad(\rho=\bar\rho).
\end{align*}
Both right-hand sides are of the form $2c\,\epsn^{1/2}$, with $c>0$ depending only on $(\beta,R,A,\bar\rho,\zeta)$, because $\sqrt\varepsilon=c_\beta^{1/2}a^{-(2-\beta)/4}\epsn^{1/2}$.

\emph{Conclusion.} Lemma~\ref{lo:lem:lecam}, applied with $\delta=c\,\epsn^{1/2}$, gives, for every estimator,
\[
\max_{j=0,1}\Prb\big(\abs{T_n(Z^j)-F_j}\ge c\,\epsn^{1/2}\big)\ge\tfrac12(1-\zeta)(1-b_n)\ge\tfrac12(1-\zeta)^2\qquad(n\ge n_0).
\]
Since both models lie in $\Throu^+(\beta,R,A)$ and satisfy $\condS$ for $n\ge n_0$, this is~\eqref{lo:eq:LB} with $r_n=\epsn^{1/2}$ and $c'=\frac12(1-\zeta)^2$. Since $\zeta\in(0,1)$ was arbitrary, $c'$ can be any number in $(0,\frac12)$. \qed

Since the two-point models do not depend on the sampling times, the argument extends to other sampling schemes.

\begin{corollary}[Other sampling schemes]\label{lo:rem:grid}
The lower bound of Theorem~3.3(a) and Lemma~3.2 hold for observations $X_{t_0},\dots,X_{t_m}$ at times $0=t_0<t_1<\dots<t_m=1$, deterministic or random and independent of $(Y_0,B,B',W^\perp,p)$, whenever $t_i-t_{i-1}\ge c/n$ for all $i$ and a constant $c\in(0,1]$.
\end{corollary}

\begin{proof}
The two-point models do not depend on the times, and neither do their membership in the classes, \condR\ and \condS, since Assumption~2.3 involves $n$ only through the scale $2/n$. For random times we condition on them, that is, we replace $\cG$ by $\cG\vee\sigma(t_0,\dots,t_m)$ in Lemma~\ref{lo:lem:lecam}. Lemma~\ref{lo:lem:cond} holds for any partition, with $I_i:=(t_{i-1},t_i]$ and $m\le n/c$ increments. In Section~\ref{lo:sec:thm1} we replace $a$ by $a/c$ and apply Lemma~\ref{lo:lem:compare} to the $i$-th increment with $\Delta:=t_i-t_{i-1}$, and then $V_i\in[s_0\Delta,s_1\Delta]$, $L_i=2\varepsilon\Delta$ and $\bar D_i\le2\varepsilon\Delta$ as before, and $x_i=U^2(t_i-t_{i-1})\ge a\log n=(3/s_0)\log n$. Since $x\mapsto x^{5/4}e^{-s_0x/2}$ is non-increasing on $[5/(2s_0),\infty)$, the sum of the bounds~\eqref{lo:eq:TVi} over the increments is at most $\frac nc\,C_*(s_0)\cdot5\big(\tfrac ac\,n\log n\big)^{1/4}(a\log n)^{5/4}n^{-3/2}=c^{-5/4}b_n$. In Section~\ref{lo:sec:lemma0}, Lemma~\ref{lo:lem:gauss} with at most $n/c$ factors gives the bound $\zeta/\sqrt{2c}$, and $\zeta/\sqrt2$ after replacing $c_\zeta$ by $c^{1/2}c_\zeta$. Separation and the conclusion are unchanged, with constants that depend in addition on $c$.
\end{proof}

\begin{remark}[Log-volatility]\label{lo:rem:logvol}
For this pair, and for the jump-free pair of Section~\ref{lo:sec:lemma0}, $\qv{\log c^1}_1-\qv{\log c^0}_1=\int_0^1[(s+\sigma^D)^2(c+D)^{-2}-s^2c^{-2}]\,dt$. Using $(\sigma^D)^2\ge0$, $c+D\le2$, $(c+D)^{-2}-c^{-2}\ge-2D/c^3$, $s^2\le2\tau^2$, $D\le2\varepsilon$ and $(1-\tau)^{-3}\le3/2$, this is at least $\frac12\int s\sigma^D-12\tau^2\varepsilon$. On $\Gamma_\eta$ it is therefore at least $\varpi\eta\tau\sqrt{\gamma\varepsilon}-12\tau^2\varepsilon\gtrsim\sqrt\varepsilon$, so $\qv{\log c}_1$ obeys the same lower bounds over $\Throu$ as $\VoV$. Similarly, for the leverage pairs ($\rho=\bar\rho$), $\qv{X^1,\log c^1}_1-\qv{X^0,\log c^0}_1=\int_0^1\bar\rho\sqrt c\,[(s+\sigma^D)(c+D)^{-1}-sc^{-1}]\,dt$. Using $\sigma^D\ge0$, $c+D\le2$ and $\abs{(c+D)^{-1}-c^{-1}}\le2D/c^2$, this is at least $\frac12(\Lev_1-\Lev_0)-C\tau\varepsilon$, and on $\Gamma_\eta$ it is therefore $\gtrsim\sqrt\varepsilon$, so $\qv{X,\log c}_1$ obeys the same lower bounds as $\Lev$. The jump-free pair lies in $\ThTC$ (with $\bar\nu=0$), so $n^{-1/4}$ is a lower rate for $\qv{\log c}_1$ and, if $\bar\rho>0$, for $\qv{X,\log c}_1$ over $\ThTC^+(\beta,R,A)$; with Proposition~3.7, $n^{-1/4}$ is the minimax rate for both functionals there.
\end{remark}

\subsection{Proof of the lower bound in Theorem~3.5}\label{lo:sec:thm2}

For $\beta\le3/2$ we have $\epsn\le n^{-1/4}$ for large $n$, and the term $n^{-1/4}$ is covered by Lemma~3.2, since jump-free models lie in $\Threg(\beta,R,A)\cap\condR$. It remains to prove~\eqref{lo:eq:LB} with $r_n=\epsn=(n\log n)^{-(2-\beta)/2}$ for $\beta\in(1,2)$, over $\Threg(\beta,R,A)\cap\condR$. Fix $\zeta\in(0,1)$ and let $\eta=\eta_\zeta$ be as in Remark~\ref{lo:rem:sepprob}. With $a,U$ as in Section~\ref{lo:sec:thm1}, put
\[
\varepsilon:=c'_\beta U^{\beta-2}=c'_\beta a^{-(2-\beta)/2}\epsn,\qquad c'_\beta:=\min\Big\{1,\frac R{6K_\beta},\frac A{6K_\beta}\Big\}.
\]
The fast factor $Y$ is not used here, and we take instead
\[
D_t:=\varepsilon c_t,\qquad\ell_t:=2\varepsilon c_t,\qquad\Lambda=\abs{m_U}.
\]
Then $D\le\ell\le\bar\ell:=2\varepsilon(1+\tau)$ and $\bar D_i\le\bar d\Delta$ with $\bar d:=\varepsilon(1+\tau)$.

\emph{The models.} We have $c^0=c$ and $c^1=(1+\varepsilon)c$, with It\^o coefficients $(1+j\varepsilon)a$ and $(1+j\varepsilon)s$. The compensators are $\nu^j_t=c_t\bar\nu^j$, with $\bar\nu^0:=2\varepsilon\abs{m_U}$ and $\bar\nu^1:=\varepsilon(2\abs{m_U}-m_U)\ge0$. By Lemma~\ref{lo:lem:pair}(i), the correlation in $\mathsf M_1$ is $\rho^1=\rho/\sqrt{1+\varepsilon}$. Both models have the time-change form $\nu^j_t=(c^j_t/\bar c_j)\bar\nu^j$ of Definition~2.1(e), with $\bar c_j:=1+j\varepsilon$, so they also lie in $\ThTC$.

\emph{Membership in $\Threg(\beta,R,A)\cap\condR$.} By Lemma~\ref{lo:lem:ito},
\[
\nu^j_t=c_0\bar\nu^j+\int_0^ta_r\bar\nu^j\,dr+\int_0^ts_r\bar\nu^j\,dB_r .
\]
Since $\bar\nu^j$ is a fixed element of $(\mathcal M_\beta,\BG\cdot)$, this is an It\^o process in that space, with coefficients $\alpha=a\bar\nu^j$, $\varsigma=s\bar\nu^j$ and $\varsigma'=0$. By Lemma~\ref{lo:lem:JR}(c), $\BG{\bar\nu^j}\le3\varepsilon K_\beta U^{2-\beta}=3c'_\beta K_\beta\le\frac12\min\{R,A\}$. Hence $\BG{\nu^j_t}\le(1+\tau)\frac R2\le R$, $\BG\alpha\le C_1\tau\frac A2\le A$ and $\BG\varsigma\le\sqrt2\tau\frac A2\le A$. The $\Thz(A)$ conditions follow as in Lemma~\ref{lo:lem:adm}, because $(1+\varepsilon)(1+\tau)\le A$ and $\nu^j_t(\{\abs x>1\})\le3(1+\tau)\varepsilon\cdot2(\pi^{-1}+c_J)\le A$ for $n\ge n_0$. Condition~\condR\ holds by Lemma~\ref{lo:lem:R}.

\emph{Indistinguishability.} Here $\int_{I_i}\nu^1_r\,dr=L_i\abs{m_U}-\bar D_im_U$ with $L_i=2\varepsilon\int_{I_i}c\ge\bar D_i=\varepsilon\int_{I_i}c$. The argument of Section~\ref{lo:sec:thm1} applies verbatim, with $\bar\ell\le\frac94\varepsilon\le1$ and $\bar d\le\frac98\varepsilon$, and gives $\TV(\mathcal K_0(\omega),\mathcal K_1(\omega))\le b_n\to0$ for every $\omega$.

\emph{Separation.} By Jensen's inequality, $\int_0^1g(Z)^2\ge\Xi^2$. On $\{\Xi\ge2\eta\}$, which has probability at least $1-\zeta/2$,
\begin{align*}
\VoV_1-\VoV_0&=(2\varepsilon+\varepsilon^2)\int_0^1s^2\,dt\ge4\tau^2\varepsilon\,\Xi^2\ge16\tau^2\eta^2\varepsilon,\\
\Lev_1-\Lev_0&=\varepsilon\bar\rho\int_0^1\sqrt c\,s\,dt\ge\sqrt2\,\bar\rho\tau\sqrt{1-\tau}\,\varepsilon\,\Xi\ge2\sqrt2\,\bar\rho\tau\sqrt{1-\tau}\,\eta\,\varepsilon .
\end{align*}
For $\Lev$ we used $\Lev_1=\int\sqrt{c^1}\rho^1(1+\varepsilon)s=(1+\varepsilon)\bar\rho\int\sqrt c\,s$. Finally, Lemma~\ref{lo:lem:lecam} gives~\eqref{lo:eq:LB} with $r_n=\epsn$ and $c'=\frac12(1-\zeta)(1-b_n)$, which exceeds $\frac12(1-\zeta)^2$ for $n\ge n_0$. \qed

\subsection{Proof of Lemma~3.2}\label{lo:sec:lemma0}

We take $\Lambda=0$, fix $\zeta\in(0,1)$, let $\eta=\eta_\zeta$ be as in Remark~\ref{lo:rem:sepprob}, and put $\varepsilon:=c_\zeta n^{-1/2}$ with $c_\zeta:=s_0\zeta$. For $n\ge n_0$ we have $\varepsilon\le\gamma/8$, so that by Lemma~\ref{lo:lem:adm}(i) both models lie in $\Thz(A)$, and they satisfy~\condR\ by Lemma~\ref{lo:lem:R}. Being jump-free, they also lie in $\Throu$, $\Threg$ and $\ThLevy$ for all $(\beta,R)$, and in $\ThTC$ with $\bar\nu=0$.

By Lemma~\ref{lo:lem:cond} with $\nu^j\equiv0$, $\mathcal K_j(\omega)=\bigotimes_iN(\mu_i,V_i+j\bar D_i)$, where $V_i\ge s_0\Delta$ and $\bar D_i\le2\varepsilon\Delta$. Lemma~\ref{lo:lem:gauss} with $\bar d=2\varepsilon$ gives, for every $\omega$,
\[
\TV\big(\mathcal K_0(\omega),\mathcal K_1(\omega)\big)\le\frac{2c_\zeta}{\sqrt8\,s_0}=\frac{\zeta}{\sqrt2}<\zeta .
\]
By Lemma~\ref{lo:lem:sep} and Remark~\ref{lo:rem:sepprob}, for $n\ge n_0$ the event $\Gamma_\eta$ has probability at least $1-\zeta$, and on it
\begin{align*}
\VoV_1-\VoV_0&\ge4\varpi\eta\tau\sqrt{\gamma c_\zeta}\,n^{-1/4}\qquad(\rho=0),\\
\Lev_1-\Lev_0&\ge\bar\rho\varpi\sqrt{(1-\tau)\gamma c_\zeta/2}\,n^{-1/4}\qquad(\rho=\bar\rho).
\end{align*}
Hence Lemma~\ref{lo:lem:lecam} gives~\eqref{lo:eq:LB} with $r_n=n^{-1/4}$ and $c'=\frac12(1-\zeta)^2$, over every class that contains the jump-free models of $\Thz(A)\cap\condR$. In particular the lower bound $n^{-1/4}$ holds over $\ThLevy$, which is the lower half of Theorem~3.6. \qed

\subsection{Membership in the regularity conditions \condR\ and \condS}\label{lo:sec:R}

For the models of Sections~\ref{lo:sec:thm1}--\ref{lo:sec:lemma0}, Lemma~\ref{lo:lem:pair} gives the densities $q^j$ of $\qv{c^j}$ and $\varkappa^j$ of $\qv{X^j,c^j}$ in condition~\condR\ (Assumption~2.2):
\begin{equation}\label{lo:eq:qk}
\begin{aligned}
q^j&=(s+j\sigma^D)^2, &\varkappa^j&=\rho\sqrt c\,(s+j\sigma^D) &&\text{(drift-budget pairs)},\\
q^j&=(1+j\varepsilon)^2s^2, &\varkappa^j&=(1+j\varepsilon)\rho\sqrt c\,s &&\text{(regular pair)}.
\end{aligned}
\end{equation}

\begin{lemma}[Condition \condR]\label{lo:lem:R}
Let $\tau=\gamma\le\frac18$ and $\varepsilon\le\gamma/8$, and let $0\le u\le t\le1$ and $r:=t-u$ (in this lemma only). Then, uniformly in $\varepsilon$:
\begin{enumerate}
\item[(a)] $\E(s_t-s_u)^2\le\frac{32}9\tau^2r$;
\item[(b)] $\E(\sigma^D_t-\sigma^D_u)^2\le\gamma\min\{\frac{64}{27}\gamma r,\ \varepsilon\}$;
\item[(c)] $\E(D_t-D_u)^2\le2\varepsilon\min\{\gamma r,\varepsilon\}$, and $\E(D_t-D_u)^2\ge2(1-e^{-1})\varpi^2\gamma\varepsilon r$ if $\gamma r\le\varepsilon$;
\item[(d)] for each of the three pairs in~\eqref{lo:eq:qk}, each $j\in\{0,1\}$ and each $\rho\in[0,1)$,
\[
\E\abs{q^j_t-q^j_u}^2+\E\abs{\varkappa^j_t-\varkappa^j_u}^2\le C_Rr,\qquad C_R:=\tfrac12 .
\]
\end{enumerate}
In particular, all models used in this section satisfy~\condR\ with constant $\frac12<A$.
\end{lemma}

\begin{proof}
(a) Since $s=\sqrt2\tau g(Z)$ and $\abs{g'}\le4/(3\sqrt3)$, Lemma~\ref{lo:lem:OU} gives $\E(s_t-s_u)^2\le2\tau^2\cdot\frac{16}{27}\cdot3r$.

(b) Since $\sigma^D=\sqrt{2\gamma\varepsilon}\,g(Y)$, \eqref{lo:eq:OUinc} gives
\[
\E(\sigma^D_t-\sigma^D_u)^2\le2\gamma\varepsilon\cdot2\min\{\theta r\,\E g'(N)^2,\ \mathrm{Var}\,g(N)\}.
\]
Here $\E g'(N)^2\le16/27$, $\mathrm{Var}\,g(N)\le\frac14$ because $g$ takes values in $(0,1]$, and $\theta=\gamma/\varepsilon$.

(c) Since $D=\varepsilon(1+\tanh Y)$, \eqref{lo:eq:OUinc} with $f=\tanh$, $\E\sech^4(N)\le1$ and $\mathrm{Var}\tanh(N)\le1$ gives the upper bound. For the lower bound, the first Hermite coefficient of $\tanh$ is $\E[N\tanh N]=\E\sech^2N=\varpi$ by Gaussian integration by parts, and the claim follows from the lower bound of Lemma~\ref{lo:lem:OU}.

(d) We first consider the drift-budget pairs, and let $S:=s+j\sigma^D$. Then $0<S\le\bar S:=\sqrt2\tau+\sqrt{2\gamma\varepsilon}\le(\sqrt2+\frac12)\tau$, and by (a) and (b),
\[
\E(S_t-S_u)^2\le2\Big(\frac{32}9+\frac{64}{27}\Big)\tau^2r=\frac{320}{27}\tau^2r .
\]
Since $\abs{q_t-q_u}\le2\bar S\abs{S_t-S_u}$, we obtain $\E\abs{q_t-q_u}^2\le4(\sqrt2+\frac12)^2\frac{320}{27}\tau^4r\le174\,\tau^4r$. Next,
\[
\abs{\varkappa_t-\varkappa_u}\le\rho\big(\sqrt{c_t}\abs{S_t-S_u}+S_u\abs{\sqrt{c_t}-\sqrt{c_u}}\big),\qquad\abs{\sqrt{c_t}-\sqrt{c_u}}\le\frac{\tau\abs{Z_t-Z_u}}{2\sqrt{1-\tau}},
\]
because $\tanh$ is $1$-Lipschitz. By Lemma~\ref{lo:lem:OU},
\[
\E\abs{\varkappa_t-\varkappa_u}^2\le2(1+\tau)\frac{320}{27}\tau^2r+2\bar S^2\frac{3\tau^2r}{4(1-\tau)} .
\]
With $\tau\le\frac18$ the total is at most $(0.043+0.417+0.002)r\le\frac12r$. For the regular pair, \eqref{lo:eq:qk} shows that $q^j$ and $\varkappa^j$ are $(1+j\varepsilon)^2$ and $(1+j\varepsilon)$ times the quantities of the drift-budget pair with $j=0$. For $j=0$ the bounds above hold with $\frac{320}{27}$ replaced by $\frac{32}9$ and $\bar S=\sqrt2\tau$, which gives a total of at most $0.13\,r$, and since $(1+\varepsilon)^4\le2$, the total is at most $\frac12r$.
\end{proof}

We turn to the sampling-scale condition~\condS\ (Assumption~2.3), which bounds $\norm{\psi_{\nu_t}(u)-\psi_{\nu_r}(u)}_{L^2}$ by $A\abs u^{\beta\vee1}n^{-\kappa}$ simultaneously for all frequencies $\abs u\ge1$ and all $0\le r\le t\le1$ with $t-r\le2\Delta$.

\begin{lemma}[Condition \condS]\label{lo:lem:S}
Let $\beta\in(1,2)$.
\begin{enumerate}
\item[(i)] \emph{Regular pair and jump-free pair.} For the pair of Section~\ref{lo:sec:thm2}, for all $\abs u\ge1$ and $0\le t-r\le2\Delta$,
\[
\norm{\psi_{\nu^j_t}(u)-\psi_{\nu^j_r}(u)}_{L^2}\le A\abs u^\beta n^{-1/2}.
\]
So this pair satisfies $(\mathrm S_{1/2})$ at every frequency. The jump-free pair satisfies every $(\mathrm S_\kappa)$ trivially.
\item[(ii)] \emph{Rough pair, upper bound.} For the pair of Section~\ref{lo:sec:thm1}, $\nu^0_t$ does not depend on $t$. For all $u\in\R$ and $0\le r\le t\le1$,
\[
\psi_{\nu^1_t}(u)-\psi_{\nu^1_r}(u)=(D_t-D_r)\,\tilde\eta_U(u).
\]
For $\abs u\ge1$ and $0\le t-r\le2\Delta$ this gives
\begin{equation}\label{lo:eq:Sup}
\norm{\psi_{\nu^1_t}(u)-\psi_{\nu^1_r}(u)}_{L^2}\le C_S\,\abs u^\beta\,n^{-\beta/4}(\log n)^{(2-\beta)/4},\qquad C_S:=4K_\beta\sqrt{\gamma c_\beta}\,a^{(2-\beta)/4}.
\end{equation}
\item[(iii)] \emph{Rough pair, lower bound.} Let $n\ge n_0$, so that $2\Delta\le\varepsilon/\gamma$, and let $t-r=2\Delta$. Then
\[
\norm{\psi_{\nu^1_t}(u)-\psi_{\nu^1_r}(u)}_{L^2}\ge\varpi\sqrt{(1-e^{-1})\gamma\varepsilon\Delta}\,\min\{\abs u,U\}^2 .
\]
\end{enumerate}
\end{lemma}

\begin{proof}
(i) Here $\psi_{\nu^j_t}-\psi_{\nu^j_r}=(c_t-c_r)\psi_{\bar\nu^j}$, and by~\eqref{lo:eq:psibound} and the bound on $\BG{\bar\nu^j}$ in Section~\ref{lo:sec:thm2}, $\abs{\psi_{\bar\nu^j}(u)}\le2\abs u^\beta\BG{\bar\nu^j}\le A\abs u^\beta$. Moreover $\norm{c_t-c_r}_{L^2}\le\tau\norm{Z_t-Z_r}_{L^2}\le\tau\sqrt{6\Delta}\le\sqrt\Delta$ by Lemma~\ref{lo:lem:OU}.

(ii) Since $\nu^1_t$ and $\nu^1_r$ are symmetric, we have $\psi_{\nu^1_t}(u)=-2\varepsilon\tilde\varphi_U(u)+D_t\tilde\eta_U(u)$, which gives the identity. By Lemma~\ref{lo:lem:JR}(f), $\abs{\tilde\eta_U(u)}\le2K_\beta U^{2-\beta}\abs u^\beta$, and by Lemma~\ref{lo:lem:R}(c), $\norm{D_t-D_r}_{L^2}\le\sqrt{4\gamma\varepsilon\Delta}$. Since $U^{2-\beta}\sqrt\varepsilon=c_\beta^{1/2}U^{(2-\beta)/2}=c_\beta^{1/2}(a\,n\log n)^{(2-\beta)/4}$ and $\sqrt\Delta=n^{-1/2}$, \eqref{lo:eq:Sup} follows.

(iii) We combine the identity in (ii) with the lower bound $\tilde\eta_U(u)\ge\frac12\min\{\abs u,U\}^2$ from Lemma~\ref{lo:lem:JR}(d) and with the bound of Lemma~\ref{lo:lem:R}(c) with $t-u=2\Delta$.
\end{proof}

The following corollary records which of the conditions $\condS$ the rough pair satisfies.

\begin{corollary}[Which \condS\ the rough pair satisfies; the range $\kappa\ge\beta/4$]\label{lo:cor:S}
Let $\beta\in(1,2)$ and consider the pair of Section~\ref{lo:sec:thm1}.
\begin{enumerate}
\item[(a)] For every $\kappa<\beta/4$ and every constant $A'>0$ there is $n_1$ such that, for $n\ge n_1$, the pair satisfies $(\mathrm S_\kappa)$ with constant $A'$, simultaneously at all frequencies $\abs u\ge1$.
\item[(b)] At $\kappa=\beta/4$ the pair violates $(\mathrm S_\kappa)$, for every fixed constant and all large $n$, at every frequency $\abs u\in[c_0\sqrt{n\log n},C_0\sqrt{n\log n}]$ with $0<c_0\le C_0$ fixed. Indeed, by Lemma~\ref{lo:lem:S}(iii) the ratio of the left-hand side of $(\mathrm S_{\beta/4})$ to $\abs u^\beta n^{-\beta/4}$ is at least a positive constant times $(\log n)^{(2-\beta)/4}\to\infty$.
\item[(c)] At frequencies $\abs u=\sqrt{xn}$ with $x$ fixed, the bound in $(\mathrm S_{\beta/4})$ holds for large $n$, so the violation in (b) comes from frequencies of order $U$. Indeed, $\abs{\tilde\eta_U(u)}\le u^2/2$ and Lemma~\ref{lo:lem:R}(c) bound the ratio by
\[
x^{(2-\beta)/2}\sqrt{\gamma c_\beta}\,a^{-(2-\beta)/4}(\log n)^{-(2-\beta)/4}\to0 .
\]
\item[(d)] \emph{Reduced amplitude.} Let $\kappa>0$, and replace $\varepsilon$ in Section~\ref{lo:sec:thm1} by
\[
\varepsilon^{(\kappa)}:=\min\Big\{c_\beta U_n^{\beta-2},\ \frac{A^2}{16K_\beta^2\gamma}\,n^{1-2\kappa}U_n^{2(\beta-2)}\Big\}.
\]
Then for $n\ge n_0$ both models lie in $\Throu^+(\beta,R,A)$ and satisfy $(\mathrm S_\kappa)$ with constant $A$, simultaneously at all frequencies $\abs u\ge1$. For $\kappa\ge\beta/4$ there is $n_1=n_1(\kappa)$ such that, for $n\ge n_1$,
\[
\sqrt{\gamma\varepsilon^{(\kappa)}}=\frac{A}{4K_\beta}\,a^{-(2-\beta)/2}\,n^{1/2-\kappa}\epsn .
\]
Consequently, for every $\kappa\ge\beta/4$, $n^{-1/4}\vee n^{1/2-\kappa}\epsn$ is a lower rate in the sense of~\eqref{lo:eq:LB} for $\VoV$ and, if $\bar\rho>0$, for $\Lev$ over the models in $\Throu^+(\beta,R,A)$ that satisfy $\condS$. Since $n^{1/2-\kappa}\epsn=n^{(\beta-1)/2-\kappa}(\log n)^{-(2-\beta)/2}$, this rate equals $\epsn^{1/2}(\log n)^{-(2-\beta)/4}$ at $\kappa=\beta/4$, exceeds $n^{-1/4}$ for large $n$ exactly when $\kappa<(2\beta-1)/4$, and is at least $\epsn$ for $\kappa\le1/2$. The upper rate $n^{-1/4}\vee\epsn^{1/2}$ of Theorem~3.8(a) divided by it is $\min\{n^{\kappa-\beta/4}(\log n)^{(2-\beta)/4},\,n^{(\beta-1)/4}(\log n)^{-(2-\beta)/4}\}$.
\end{enumerate}
\end{corollary}

\begin{proof}
(a) follows from~\eqref{lo:eq:Sup}, since $n^{\kappa-\beta/4}(\log n)^{(2-\beta)/4}\to0$. For (b), we insert
\[
\min\{\abs u,U\}\ge\min\{c_0,\sqrt a\}\sqrt{n\log n},\quad\abs u\le C_0\sqrt{n\log n},\quad\varepsilon=c_\beta(a\,n\log n)^{-\frac{2-\beta}2}
\]
into Lemma~\ref{lo:lem:S}(iii). With $\Delta=n^{-1}$ this gives a ratio of at least
\[
c\,(n\log n)^{1-(2-\beta)/4-\beta/2}\,n^{-1/2+\beta/4}=c\,(\log n)^{(2-\beta)/4}.
\]

For (d), the identity in Lemma~\ref{lo:lem:S}(ii) holds for every amplitude, and Lemmas~\ref{lo:lem:JR}(f) and~\ref{lo:lem:R}(c) give, for $\abs u\ge1$ and $0\le t-r\le2\Delta$,
\[
\norm{\psi_{\nu^1_t}(u)-\psi_{\nu^1_r}(u)}_{L^2}\le2K_\beta U^{2-\beta}\abs u^\beta\,(4\gamma\varepsilon^{(\kappa)}\Delta)^{1/2}\le A\abs u^\beta n^{-\kappa},
\]
by the second term in the definition of $\varepsilon^{(\kappa)}$, while $\nu^0_t$ does not depend on $t$. For $\kappa\ge\beta/4$ the ratio of the second to the first term in the definition of $\varepsilon^{(\kappa)}$ is a constant times $n^{\beta/2-2\kappa}(\log n)^{-(2-\beta)/2}\to0$, so $\varepsilon^{(\kappa)}$ equals the second term for $n\ge n_1$, which gives the formula for $\sqrt{\gamma\varepsilon^{(\kappa)}}$. Since $\varepsilon^{(\kappa)}\le\varepsilon$, the conditions on $\varepsilon$ used in Section~\ref{lo:sec:thm1}, namely $\varepsilon\le\gamma/8$, $8\varepsilon(\pi^{-1}+c_J)\le A$, $4\varepsilon K_\beta U^{2-\beta}\le R$, $\bar\ell=\bar d=2\varepsilon\le1$ and $\varepsilon\le\gamma\varpi^2\eta_\zeta^2\zeta/576$, hold for $\varepsilon^{(\kappa)}$ with the same $n_0$. Lemma~\ref{lo:lem:R} holds uniformly in $\varepsilon$, and the right-hand side of~\eqref{lo:eq:TVi} is non-decreasing in $\bar\ell$ and $\bar d$. Hence, for $n\ge n_0\vee n_1$, the proof of Section~\ref{lo:sec:thm1} applies with $\varepsilon^{(\kappa)}$ in place of $\varepsilon$ and the same $U$, with the display above in place of the appeal to part~(a). It gives $\TV(\mathcal K_0(\omega),\mathcal K_1(\omega))\le b_n$ for every $\omega$ and, by~\eqref{lo:eq:sepbounds}, the gaps $\VoV_1-\VoV_0\ge4\varpi\eta\tau\sqrt{\gamma\varepsilon^{(\kappa)}}$ ($\rho=0$) and $\Lev_1-\Lev_0\ge\bar\rho\varpi\sqrt{(1-\tau)\gamma\varepsilon^{(\kappa)}/2}$ ($\rho=\bar\rho$) on $\Gamma_\eta$, where $\Prb(\Gamma_\eta)\ge1-\zeta$. By the formula for $\sqrt{\gamma\varepsilon^{(\kappa)}}$, both gaps are of the form $2c\,n^{1/2-\kappa}\epsn$, with $c>0$ depending only on $(\beta,R,A,\bar\rho,\zeta)$, and Lemma~\ref{lo:lem:lecam} with $\delta=c\,n^{1/2-\kappa}\epsn$ gives~\eqref{lo:eq:LB} with $r_n=n^{1/2-\kappa}\epsn$ over the models in $\Throu^+(\beta,R,A)$ that satisfy $\condS$. The term $n^{-1/4}$ is Lemma~3.2, whose jump-free models satisfy every $\condS$ (Lemma~\ref{lo:lem:S}(i)).
\end{proof}

\subsection{Lower bounds over the class \texorpdfstring{$\Theta_{\mathrm{Liu}}$}{Theta\_Liu}}\label{lo:sec:liu}

The following remark specifies the class $\Theta_{\mathrm{Liu}}$ of Section~3.5 and shows that the lower bounds of Sections~\ref{lo:sec:thm1} and~\ref{lo:sec:lemma0} hold over it.

\begin{remark}[The class $\Theta_{\mathrm{Liu}}$]\label{lo:rem:liu9}
In the notation of \cite{liu2025ecf}, $\delta$ is the jump coefficient of their representation (5), driven by a Poisson random measure with intensity $dt\otimes\lambda'$, $\gamma$ is the coefficient of their locally stable component $\int\gamma\,dL$, and $\sigma,\tilde b,\tilde\sigma,\tilde\sigma'$ are the volatility and its coefficients in their (6). Their condition (8) bounds $b,\gamma,\sigma,\delta,\tilde b,\tilde\sigma,\tilde\sigma'$ by $a_n$, and (10) requires $\abs{\delta(t,z)}^r\wedge1\le a_nG(z)$ and $\abs{\gamma_tz}^2\wedge1\le a_nG(z)$ for a control function $G$. The class $\Theta_{\mathrm{Liu}}(r,K,R,A)$ of Section~3.5 consists of the models in $\Throu(r,R,A)$ with $\gamma\equiv0$ that have a representation (5) of \cite{liu2025ecf} in which their conditions (8)--(10) hold on all of $[0,1]$ with the constant $K$, for the reference measure and control function
\begin{equation}\label{lo:eq:Gr}
\lambda'_0(dz):=z^{-2}\mathbf 1_{\{0<\abs z\le1\}}\,dz,\qquad G_r(z):=g_r(\iota(z))\,\mathbf 1_{\{0<\abs z\le1\}},
\end{equation}
where $\iota(z):=\sgn(z)(\abs z^{-1}-1)$, $g_r(w):=\min\{1,\,r^2\abs w^{-1}(\log\abs w)^{-2}\}$ for $\abs w>1$ and $g_r(w):=1$ for $\abs w\le1$. The map $\iota$ carries $\lambda'_0$ to Lebesgue measure on $\R$, so $\int G_r\,dz\le2$ and $\int G_r\,d\lambda'_0=\int g_r(w)\,dw\le2(e+r^2)$, as Assumption~1 of \cite{liu2025ecf} requires. Since $\lambda'_0$ charges only $\{\abs z\le1\}$, their representations (4) and (5) coincide, with $b'=b$. With $\gamma\equiv0$ the process $L$ does not enter $X$, and we take it to be a compound Poisson process with jumps $\pm1$, which satisfies their Assumption~2 with $\beta=0$ and gives $\int G_r\,d\lambda=2$. Conditions (8) and (9) with global bounds imply condition~\condR. Indeed, their Brownian motion $B$ is $W$ in~(2.1), so that $c=\sigma^2$, $q=4\sigma^2(\tilde\sigma^2+\tilde\sigma'^2)$ and $\varkappa=2\sigma^2\tilde\sigma$, which are Lipschitz functions of $(\sigma,\tilde\sigma,\tilde\sigma')$ on $[-K,K]^3$, and $\E(\sigma_s-\sigma_t)^2\le9K^2(s-t)$ by their (6) and (8). Hence \condR\ holds with a constant $C_K$ that depends only on $K$, and $\Theta_{\mathrm{Liu}}(r,K,R,A)\subset\Throu^+(r,R,A\vee C_K)$.

The pair of Lemma~\ref{lo:lem:adm}(ii) does not satisfy (9) as it stands, since in the thinning representation $\E(\delta(t,(x,v))-\delta(u,(x,v)))^2\asymp x^2(|t-u|/\varepsilon)^{1/2}$ for $0<v<4\varepsilon$ and $|t-u|\le\varepsilon$, and in a quantile representation with Lebesgue intensity the density of $\nu^1_t$ vanishes at the zeros of $H_U$. A time-homogeneous background removes both defects. Let $1<\beta<\beta'<r<2$, let $\varepsilon$, $U$ and $D$ be as in Section~\ref{lo:sec:thm1}, and put
\[
w_0:=k_R\,(r-\beta')^2,\quad k_R:=\min\{\tfrac14,\tfrac R8\},\qquad\bar\nu(dx):=w_0\abs x^{-1-\beta'}\mathbf 1_{\{0<\abs x\le2\}}\,dx,
\]
and $\nu_d:=\bar\nu+(2\varepsilon\abs{m_U}-d\,m_U)\mathbf 1_{\{\abs x\le2\}}\ge\bar\nu$ for $0\le d\le2\varepsilon$. Model $j\in\{0,1\}$ has the continuous part of~\eqref{lo:eq:X} and the jumps $\int\delta\,d(p'-dt\,\lambda'_0(dz))$, where $p'$ is a Poisson random measure on $[0,1]\times\R$ with intensity $dt\otimes\lambda'_0$, independent of $(Y_0,B,B',W^\perp)$, and $\delta(t,z):=Q(jD_t,\iota(z))\mathbf 1_{\{0<|z|\le1\}}$, where, with $\sup\emptyset:=0$,
\[
Q(d,w):=\sgn(w)\sup\{y>0:\bar N_d(y)\ge\abs w\},\qquad\bar N_d(y):=\nu_d([y,\infty))\quad(y>0).
\]
Since $\bar N_d$ is non-increasing and left-continuous, $\{w>0:Q(d,w)\ge y\}=(0,\bar N_d(y)]$, so $Q(d,\cdot)$ carries Lebesgue measure on $(0,\infty)$ to $\nu_d|_{(0,\infty)}$, and by symmetry Lebesgue measure on $\R$ to $\nu_d$. The map $Q$ is Borel, because $\{(d,w):w>0,\,Q(d,w)>y\}=\bigcup_{y'\in\mathbb Q,\,y'>y}\{(d,w):w>0,\,\bar N_d(y')\ge w\}$ and $d\mapsto\bar N_d(y')$ is affine, and hence $\delta$ is predictable. Since $\iota$ carries $\lambda'_0$ to Lebesgue measure, the compensator of the jumps is $\nu_{jD_t}(dx)\,dt$. Fix $K>0$. Below, $C$ and $n_0$ depend only on $(\beta,\beta',r,R,A,\bar\rho,K)$.
\begin{enumerate}
\item[(i)] \emph{The lower bound of Section~\ref{lo:sec:thm1} holds for this pair.} Lemma~\ref{lo:lem:cond} holds with $\nu^j_t=\nu_{jD_t}$, with the same proof, and for every $\omega$ the resulting conditional law of the observations of model $j$ given $\cG$ arises from the conditional law $\mathcal K_j(\omega)$ of the pair of Section~\ref{lo:sec:thm1} in two steps. Restricting the L\'evy measures to $\{\abs x\le2\}$ removes from each factor $\Pi^j_i$ a compound Poisson factor, of total intensity $\int_0^1\nu^j_r(\{\abs x>2\})\,dr\le4\varepsilon\abs{m_U}(\{\abs x>1\})\le8(\pi^{-1}+c_J)\varepsilon$ over all $i$, and changes the law by at most this amount in total variation. Adding the increments of a L\'evy process with L\'evy measure $\bar\nu$ applies one Markov kernel to both laws, which does not increase their total variation distance. Since the processes $c^j$ and the targets are unchanged, the separation of Section~\ref{lo:sec:thm1} and condition~\condR\ (Lemma~\ref{lo:lem:R}) persist, and so does~\condS, because $\bar\nu$ does not depend on time and the restriction to $\{\abs x\le2\}$ does not increase $\abs{m_U}$.
\item[(ii)] \emph{Membership in $\Throu(r,R,A)$.} With $\eta:=r-\beta'\in(0,1)$,
\[
\norm{\bar\nu}_r=2w_0\Big[\frac1{r-\beta'}+\frac{1-2^{-\beta'}}{\beta'}\Big]\le2k_R\big(\eta+\tfrac12\eta^2\big)\le\tfrac38R,\qquad\bar\nu(\{\abs x>1\})\le w_0\le\tfrac14,
\]
and, by Lemma~\ref{lo:lem:JR}(c) with index $r$, $\norm{\nu_d-\bar\nu}_r\le4\varepsilon K_rU^{2-r}\le4c_\beta K_rU^{\beta-r}\le\frac R2$ for $n\ge n_0$. Hence $\norm{\nu_d}_r\le R$ and $\nu_d(\{\abs x>1\})\le\frac14+8(\pi^{-1}+c_J)\varepsilon\le\frac12<A$ for $n\ge n_0$. The other conditions of $\Thz(A)$ hold as in Lemma~\ref{lo:lem:adm}, and $b=b'\equiv0$ because $\nu_d$ is symmetric.
\item[(iii)] \emph{Condition (9).} On $(0,2]$ the density $f_d$ of $\nu_d$ satisfies $f_d(y)\ge w_0y^{-1-\beta'}$, so $\bar N_d$ is $C^1$ and strictly decreasing, and $\partial_dQ(d,w)=-\bar M(y)/f_d(y)$ at $y=Q(d,w)$, with $\bar M(y):=m_U([y,2])$. By Lemma~\ref{lo:lem:JR}(b), $|\bar M(y)|\le CU/y$ for $y\le1/U$ and $|\bar M(y)|\le Cy^{-2}$ for $1/U\le y\le2$. Since $1<\beta'<r$,
\begin{gather*}
\sup_{d,w}|\partial_dQ(d,w)|\le\frac C{w_0}\sup_{0<y\le2}|\bar M(y)|\,y^{1+\beta'}\le\frac C{w_0},\\
\sup_d\int(\partial_dQ(d,w))^2dw=2\sup_d\int_0^2\frac{\bar M(y)^2}{f_d(y)}\,dy\le\frac C{w_0}\,U^{2-\beta'} .
\end{gather*}
By the Cauchy--Schwarz inequality in $d$, Tonelli's theorem, $\E(D_t-D_u)^2\le C\varepsilon|t-u|$ (Lemma~\ref{lo:lem:R}(c)) and $\varepsilon\le U^{\beta-2}$, for all $u\le t$,
\begin{gather*}
\sup_z\E\big(\delta(t,z)-\delta(u,z)\big)^2\le\frac C{w_0^2}\,\varepsilon\,|t-u|,\\
\int\E\big(\delta(t,z)-\delta(u,z)\big)^2\lambda'_0(dz)\le\frac C{w_0}\,U^{\beta-\beta'}|t-u| .
\end{gather*}
Since both constants tend to zero as $n\to\infty$, for $n\ge n_0$ condition (9) holds for $V=\delta$ with the constant $K$, for each $z$ and also integrated against $\lambda'_0$. In the parametrisation of \cite{liu2025ecf}, with their $B=W^j$ and $B'=(1-(\rho^j)^2)^{-1/2}\int(dB-\rho^j\,dW^j)$, which is a Brownian motion independent of $W^j$ by L\'evy's characterisation, $\tilde\sigma$ and $\tilde\sigma'$ are $\rho^j(s+j\sigma^D)/(2\sqrt{c^j})$ and $(1-(\rho^j)^2)^{1/2}(s+j\sigma^D)/(2\sqrt{c^j})$. These are Lipschitz functions of $(s,\sigma^D,c,D)$ on the range of Lemma~\ref{lo:lem:adm}, with constants depending only on $A$ and $\bar\rho$, so (9) holds for them by Lemma~\ref{lo:lem:R}(a)--(c). Hence there is $K_0\ge2$, depending only on $A$ and $\bar\rho$, such that $|\delta|$, $\sigma=\sqrt{c^j}$, $|\tilde b|$, $|\tilde\sigma|$ and $|\tilde\sigma'|$ are bounded by $K_0$ and (9) holds for $\tilde\sigma,\tilde\sigma'$ with the constant $K_0$, for this pair and for the jump-free pairs of Section~\ref{lo:sec:lemma0}. The coefficient $\gamma$ of \cite{liu2025ecf} vanishes.
\item[(iv)] \emph{Conditions (8) and (10).} Let $K\ge K_0$. Then (8) holds and $b\equiv0$. By Lemma~\ref{lo:lem:JR}(b), $\abs{m_U}([y,\infty))\le C\min\{U/y,y^{-2}\}\le CU^{2-\beta'}y^{-\beta'}$ for $0<y\le2$. With $\varepsilon\le U^{\beta-2}$ this gives $\bar N_d(y)\le w_0y^{-\beta'}+CU^{\beta-\beta'}y^{-\beta'}\le2w_0y^{-\beta'}$ for $n\ge n_0$, hence $|Q(d,w)|\le(2w_0/\abs w)^{1/\beta'}$. For $\abs w>1$ we use $2w_0\le\eta^2\le1$, $r/\beta'-1=\eta/\beta'\ge\eta/r$, and the maximum $(2r/(e\log\abs w))^2$ of $x\mapsto x^2\abs w^{-x/r}$ on $(0,\infty)$:
\[
|Q(d,w)|^r\le\Big(\frac{\eta^2}{\abs w}\Big)^{r/\beta'}\le\frac{\eta^2\abs w^{-\eta/r}}{\abs w}\le\Big(\frac{2r}{e\log\abs w}\Big)^2\frac1{\abs w}\le\frac{r^2}{\abs w\log^2\abs w} .
\]
Hence $\abs{\delta(t,z)}^r\wedge1\le g_r(\iota(z))=G_r(z)\le KG_r(z)$, which is (10) with $G=G_r$, and the quadratic weight $w_0\propto(r-\beta')^2$ makes this bound uniform in $\beta'\in(1,r)$.
\end{enumerate}
By (ii)--(iv), for $K\ge K_0$ and $n\ge n_0$ both models lie in $\Theta_{\mathrm{Liu}}(r,K,R,A)$, and by (i) they separate $\VoV$ and $\Lev$ at the order $\epsn^{1/2}$ with $\epsn=\epsn(\beta)$. Taking $\beta'=(\beta+r)/2$, $n^{-1/4}\vee\epsn(\beta)^{1/2}$ is therefore a lower rate for $\VoV$ and $\Lev$ over $\Theta_{\mathrm{Liu}}(r,K,R,A)$ for every $\beta\in(1,r)$, with $n_0$ depending on $\beta$. For $K\ge K_0$ the jump-free models of Section~\ref{lo:sec:lemma0} lie in $\Theta_{\mathrm{Liu}}(r,K,R,A)$ for every $r\in[0,2)$, with $\delta\equiv0$, so $n^{-1/4}$ is a lower rate over this class for every $r$. These lower bounds hold a fortiori over the larger class obtained by allowing any pair $(\lambda',G)$ as in Assumption~1 of \cite{liu2025ecf}.
\end{remark}

\section{Proofs of the upper bounds}\label{app:upper}

This section proves the upper bounds in Theorems~3.3, 3.5 and~3.6, Propositions~3.7 and~3.10, and the lower bound for the standard window in Proposition~3.4. All estimators are built from block-wise empirical characteristic functions (ECF) of \emph{symmetrised} pairs of increments, evaluated at a \emph{fixed} normalised frequency $x=U^2/n$. At fixed $x$ the jump bias of the spot estimator is of order $U^{\beta-2}\asymp n^{-(2-\beta)/2}$. Sections~\ref{up:sec:est}--\ref{up:sec:rough} construct the estimators, prove the spot lemma and derive generic bounds that give Theorem~3.3, and Sections~\ref{up:sec:stdwin}--\ref{up:sec:liu} treat the remaining results.

\paragraph*{Conventions}
We write $\Delta=1/n$, $t_i=i\Delta$ and $\Delta_iX=X_{t_i}-X_{t_{i-1}}$. The leverage density and the squared volatility of volatility are
\[
\varkappa_t:=\sqrt{c_t}\,\rho_ts_t=\frac{d\qv{X^c,c}_t}{dt},\qquad q_t:=s_t^2+s_t'^2=\frac{d\qv{c}_t}{dt},
\]
so that $\VoV=\int_0^1q_t\,dt$ and $\Lev=\int_0^1\varkappa_t\,dt$. Condition~\condR{} (Assumption~2.2) reads
\begin{equation}\label{up:eq:R}
\E|q_t-q_u|^2+\E|\varkappa_t-\varkappa_u|^2\le A\,|t-u|,\qquad 0\le u\le t\le1 .
\end{equation}
We write \textup{(R$'$)} for the leverage half of~\eqref{up:eq:R}, that is, $\E|\varkappa_t-\varkappa_u|^2\le A|t-u|$.

The constant $C$ may change from line to line and depends only on $(\beta,R,A,x)$ and, where indicated, on an auxiliary moment order, but never on $n$, on the block length $h$, or on the particular model in the class. A statement $Z_n=O_{\Prb}(w_n)$ \emph{uniformly over} $\Theta$ means $\lim_{M\to\infty}\limsup_n\sup_\Theta\Prb(|Z_n|>Mw_n)=0$. The upper-bound proofs never use $\bar\rho<1$ and use only $|\rho|\le1$.

For a signed measure $m$ with $\BG{m}<\infty$ and $u\in\R$, put
\begin{equation}\label{up:eq:psi}
\psi_m(u):=\int\big(e^{iuy}-1-iuy\mathbf 1_{\{|y|\le1\}}\big)\,m(dy),\qquad g_m(u):=\int(1-\cos uy)\,m(dy),
\end{equation}
so that $\psi_m(u)+\psi_m(-u)=-2g_m(u)$. The fixed-frequency jump-bias level is
\begin{equation}\label{up:eq:Bn}
\bar B_n:=U^{(\beta\vee1)-2}\asymp n^{-1/2}\vee n^{-(2-\beta)/2},\qquad U:=\sqrt{x/\Delta}=\sqrt{xn}.
\end{equation}

\subsection{The estimator}\label{up:sec:est}

This subsection gives the full construction behind Definition~3.1. Fix $x>0$ and an even integer $k$, and set $h=k\Delta$ and $N=\lfloor1/h\rfloor$. Block $j\in\{0,\dots,N-1\}$ is $\mathcal B_j=[jh,(j+1)h)$. It contains the $k/2$ pairs $p=(j,m)$, $m=1,\dots,k/2$. Pair $(j,m)$ consists of the increments with indices $i_1=jk+2m-1$ and $i_2=jk+2m$. Its left time is $s_p=t_{i_1-1}$, and its symmetrised increment is
\[
Y_p:=\Delta_{i_2}X-\Delta_{i_1}X .
\]

\begin{definition}[Block ECF spot estimator]\label{up:def:spot}
Let $\underline\varphi_x:=\frac14e^{-x(A+1)}$. For each block $j$ put
\begin{gather*}
\ECF_j:=\frac2k\sum_{m=1}^{k/2}\cos(UY_{j,m}),\qquad \chat_j:=-\frac1x\log\big(\ECF_j\vee\underline\varphi_x\big)\in\big[0,\,A+1+x^{-1}\log4\big],\\
S_j:=\frac2k\sum_{m=1}^{k/2}\cos^2(UY_{j,m})-\ECF_j^2,\qquad \widehat V_j:=\frac{2S_j}{k\,x^2\,(\ECF_j\vee\underline\varphi_x)^2}.
\end{gather*}
\end{definition}

The estimators of $\VoV$ and $\Lev$ are built from these spot estimates as follows.

\begin{definition}[VoV and leverage estimators]\label{up:def:est}
Let $\clip(y):=(y\wedge1)\vee(-1)$. Set
\begin{align}
\widehat\VoV&:=\frac32\sum_{j=0}^{N-2}\Big[(\chat_{j+1}-\chat_j)^2-\widehat V_j-\widehat V_{j+1}\Big],\label{up:eq:VoVhat}\\
\widehat\Lev&:=\sum_{j=1}^{N-2}\clip\big(X_{(j+1)h}-X_{jh}\big)\,(\chat_{j+1}-\chat_{j-1}).\label{up:eq:Levhat}
\end{align}
For the time-change functionals let $\log_*y:=\log(y\vee(2A)^{-1})$ and $\widehat\zeta_j:=\log_*\chat_j$, and set
\begin{align}
\widehat{\qv{\log c}}&:=\frac32\sum_{j=0}^{N-2}\Big[(\widehat\zeta_{j+1}-\widehat\zeta_j)^2-\frac{\widehat V_j}{(\chat_j\vee(2A)^{-1})^2}-\frac{\widehat V_{j+1}}{(\chat_{j+1}\vee(2A)^{-1})^2}\Big],\label{up:eq:logVoV}\\
\widehat{\qv{X,\log c}}&:=\sum_{j=1}^{N-2}\clip\big(X_{(j+1)h}-X_{jh}\big)\,(\widehat\zeta_{j+1}-\widehat\zeta_{j-1}).\label{up:eq:logLev}
\end{align}
\end{definition}

The factor $3/2$ in~\eqref{up:eq:VoVhat} undoes the weight $2h/3$ that differencing block averages puts on $q$ (Lemma~\ref{up:lem:discVoV}). In~\eqref{up:eq:Levhat} the corresponding weight equals one on block $j$ by Lemma~\ref{up:lem:discLev}, so no factor is needed. The clipping $\clip$ removes big jumps of $X$ from the outer increment.

\paragraph*{Shift-averaged VoV}
For an offset $o\in\{0,\dots,k/2-1\}$, we use the blocks $\mathcal B^{(o)}_j=[2o\Delta+jh,\,2o\Delta+(j+1)h)$, $0\le j<N_o:=\lfloor(1-2o\Delta)/h\rfloor$, which group the \emph{same} pairs $Y_p$ differently. Let $\widehat\VoV{}^{(o)}$ be~\eqref{up:eq:VoVhat} computed on these blocks, and set
\begin{equation}\label{up:eq:VoVsh}
\widehat\VoV{}^{\rm sh}:=\frac2k\sum_{o=0}^{k/2-1}\widehat\VoV{}^{(o)} .
\end{equation}
Proposition~\ref{up:prop:shift} shows that averaging over shifts removes the weight-aliasing bias of the fixed grid and thereby the need for the $q$-half of~\condR.

\paragraph*{Tuning}
The block length is
\begin{equation}\label{up:eq:tuning}
h=h_n=\begin{cases}n^{-(2-\beta)/2} & \text{for $\Lev$ and $\VoV$ on $\Throu$ with $\beta>1$},\\ n^{-1/2} & \text{in all other cases},\end{cases}
\end{equation}
rounded so that $k=nh$ is even. The frequency $x>0$ is arbitrary and fixed, and in the first case $h\asymp \bar B_n$.

\begin{remark}[On condition~\condR]\label{up:rem:R}
\condR{} enters only the VoV-type statements: VoV itself, $\qv{\log c}$, and $\Lev/\sqrt\VoV$. It is used in two places.

\emph{(i) Weight aliasing (the $q$-half).} In Lemma~\ref{up:lem:discVoV} the squared differences of adjacent block averages give $q$ the weight $W(r)\in[3/4,3/2]$, and $\int_{\mathcal B_m}(W-1)=0$ on each block. Without time regularity, $q$ can be large where $W>1$ and small where $W<1$, because $q$ is only predictable while $W$ is deterministic. The fixed-grid estimator can then have a bias of order one, and Section~\ref{sup:sim} gives a numerical example in which averaging over grid shifts, as in Proposition~\ref{up:prop:shift}, removes it.

\emph{(ii) Phase-adaptive leverage (the $\varkappa$-half, \textup{(R$'$)}).} Lemma~\ref{up:lem:Kn} bounds the covariance between the martingale part of $c$ inside a block and the ECF noise of the same block. Its proof uses \textup{(R$'$)} to replace $\varkappa_r$ by $\varkappa_{s_p}$ inside a pair. Let $c=1+\tau\tanh Z$ be the base volatility~\eqref{lo:eq:c} of Section~\ref{app:lower}, with $s'\equiv0$. Then $c\in[1-\tau,1+\tau]$, $q=s^2$ with $s=\sqrt2\,\tau\sech^2Z>0$ satisfies the $q$-half of~\condR\ (Lemma~\ref{lo:lem:R}), and $s\ge\bar s:=\sqrt2\,\tau\sech^2M$ on $\{\sup_{t\le1}|Z_t|\le M\}$, an event of probability at least $1-2e^{-M^2/16}$ (proof of Lemma~\ref{lo:lem:sep}). Inside a pair with sign function $\epsilon(r)$ (Lemma~\ref{up:lem:pair}), we choose
\[
\rho_r=-\rho_0\,\epsilon(r)\,v(r)\,\mathrm{sign}\big(\sin(UY_{r-})\big),
\]
where $Y_r$ is the running symmetrised increment and $v$ is the block weight of Lemma~\ref{up:lem:Kn}. This choice is bounded and predictable, but it violates \textup{(R$'$)}. The real part of the leverage term in the proof of Lemma~\ref{up:lem:Kn} then has a fixed sign, so the per-pair covariance is of order $U\Delta$ instead of $U\Delta^{3/2}$. For $x=1$, $\rho_0=0.9$, $c\equiv s\equiv1$ frozen within the pair and $v$ replaced by one, the integral equation in the proof of Lemma~\ref{up:lem:Kn} gives a per-pair value of modulus
\[
\rho_0\sqrt\Delta\int_0^2e^{-(2-\tau)/2}\,\E\big|\sin(\sqrt\tau Z)\big|\,d\tau=0.6305\sqrt\Delta,
\]
where $Z$ is standard normal. The induced VoV bias is of order $\sqrt\Delta/h$ on $\{\sup_{t\le1}|Z_t|\le M\}$, which is of order one for $h=n^{-1/2}$. For the long window $h\asymp n^{-(2-\beta)/2}$ it is $n^{(1-\beta)/2}$, which lies below the rate $n^{-(2-\beta)/4}$ if and only if $\beta\ge4/3$.
\end{remark}

\subsection{The ECF spot lemma}\label{up:sec:spot}

We first record bounds on the L\'evy exponent that are used throughout.

\begin{lemma}[Symbol bounds]\label{up:lem:symbol}
For $|u|\ge1$,
\[
|\psi_m(u)|\le3|u|^{\beta\vee1}\BG{m},\qquad|g_m(u)|\le2|u|^\beta\BG{m}.
\]
If $m\ge0$, then $g_m(u)\ge0$.
\end{lemma}

\begin{proof}
Let $f_u(y)=e^{iuy}-1-iuy\mathbf 1_{\{|y|\le1\}}$. For $|y|\le1$, $|f_u(y)|\le\min(u^2y^2/2,\,2+|uy|)$, which is at most $|uy|^\beta/2$ if $|uy|\le1$ and at most $3|uy|\le3|u|^{\beta\vee1}|y|^\beta$ if $|uy|>1$ (since $|uy|\le|uy|^\beta$ for $\beta\ge1$ and $|uy|\le|u||y|^\beta$ for $\beta<1$). For $|y|>1$, $|f_u(y)|\le2$. Hence $|f_u(y)|\le3|u|^{\beta\vee1}(|y|^\beta\wedge1)$. Similarly, $1-\cos uy\le\min(2,u^2y^2/2)\le2|u|^\beta(|y|^\beta\wedge1)$.
\end{proof}

Let $\psi_r(u):=iub_r-c_ru^2/2+\psi_{\nu_r}(u)$ denote the L\'evy--Khintchine exponent of $X$ at time $r$. The next lemma freezes this exponent over a pair.

\begin{lemma}[Frozen-exponent expansion]\label{up:lem:pair}
Fix a pair with left time $s$, and let $T=s+2\Delta$. Let $\epsilon(r)=-1$ on $(s,s+\Delta]$ and $\epsilon(r)=+1$ on $(s+\Delta,T]$, and put $Y_r:=\int_s^r\epsilon\,dX$, so that $Y_T=Y_p$. Let $\bar\nu\ge0$ be an $\cF_s$-measurable L\'evy measure. Assume that $\sup_{q\in[s,T]}|\psi_{\nu_q}(\pm U)|+|\psi_{\bar\nu}(\pm U)|$ is bounded by a constant $K_n$ (which may depend on $n$). Set
\[
\bar\psi(u):=-c_su^2/2+\psi_{\bar\nu}(u),\qquad\Lambda(r):=\int_s^r\bar\psi(\epsilon(q)U)\,dq .
\]
Then $\Lambda(T)=-xc_s-2\Delta g_{\bar\nu}(U)$ is real, and for every $r\in[s,T]$
\begin{equation}\label{up:eq:pair}
\big|\E[e^{iUY_r}\mid\cF_s]-e^{\Lambda(r)}\big|\le\E\Big[\int_s^r\big|\psi_q(\epsilon(q)U)-\bar\psi(\epsilon(q)U)\big|\,dq\ \Big|\ \cF_s\Big].
\end{equation}
Moreover, if $|b|\le A$ and $c$ is an It\^o process with coefficients bounded by $A$, then, a.s.,
\begin{equation}\label{up:eq:pair2}
\E\Big[\int_s^T|\psi_q(\epsilon U)-\bar\psi(\epsilon U)|\,dq\,\Big|\,\cF_s\Big]\le C_0\big(\sqrt{x\Delta}+x\sqrt\Delta\big)+\Xi_s,
\end{equation}
where $C_0$ depends only on $A$ and
\[
\Xi_s:=\E\Big[\int_s^T\big|\psi_{\nu_q}(\epsilon(q)U)-\psi_{\bar\nu}(\epsilon(q)U)\big|\,dq\,\Big|\,\cF_s\Big].
\]
\end{lemma}

\begin{proof}
On $[s,T]$, $Y$ is an It\^o semimartingale with drift $\epsilon b$, diffusion coefficient $c$, and jump compensator equal to the image of $\nu_r$ under $y\mapsto\epsilon(r)y$. The truncation $\mathbf 1_{\{|y|\le1\}}$ is invariant under $y\mapsto-y$, so the exponent of $Y$ at time $r$ is $\psi_r(\epsilon(r)\,\cdot)$. By It\^o's formula for $e^{iuY}$ \cite[II.2.42]{jacod2003limit},
\[
e^{iUY_r}-\int_s^re^{iUY_{q-}}\psi_q(\epsilon(q)U)\,dq
\]
is a local martingale. Since $\Lambda$ is continuous, of finite variation and $\cF_s$-measurable, integration by parts shows that
\[
G_r:=e^{iUY_r-\Lambda(r)}-\int_s^re^{iUY_{q-}-\Lambda(q)}\big(\psi_q(\epsilon U)-\bar\psi(\epsilon U)\big)\,dq
\]
is a local martingale on $[s,T]$. We have
\[
|e^{-\Lambda(q)}|=\exp\Big(-\int_s^q\mathrm{Re}\,\bar\psi\Big)\le e^{xA+2\Delta K_n},\qquad |\psi_q-\bar\psi|\le AU+AU^2+2K_n .
\]
Consequently $G$ is bounded, hence a martingale, and
\[
\E[e^{iUY_r-\Lambda(r)}\mid\cF_s]=1+\E\Big[\int_s^re^{iUY_{q-}-\Lambda(q)}(\psi_q-\bar\psi)\,dq\,\Big|\,\cF_s\Big].
\]
We multiply by the $\cF_s$-measurable factor $e^{\Lambda(r)}$. Since $\mathrm{Re}\,\bar\psi(u)=-c_su^2/2-g_{\bar\nu}(u)\le0$, we have $|e^{\Lambda(r)-\Lambda(q)}|\le1$ for $q\le r$, and~\eqref{up:eq:pair} follows. Next, $\Lambda(T)=\Delta\bar\psi(-U)+\Delta\bar\psi(U)=-U^2\Delta c_s-2\Delta g_{\bar\nu}(U)$, and $U^2\Delta=x$.

For~\eqref{up:eq:pair2}, we write
\[
|\psi_q(u)-\bar\psi(u)|\le|u||b_q|+\tfrac{u^2}2|c_q-c_s|+|\psi_{\nu_q}(u)-\psi_{\bar\nu}(u)|,
\]
and use the Burkholder--Davis--Gundy bound $\E[\sup_{q\le T}|c_q-c_s|\mid\cF_s]\le C\sqrt\Delta$, with $C$ depending only on $A$. Hence the integral is at most
\[
2\Delta(AU+CU^2\sqrt\Delta)+\Xi_s=2A\sqrt{x\Delta}+Cx\sqrt\Delta+\Xi_s .\qedhere
\]
\end{proof}

The next lemma collects the bias, mean and noise variance of the ECF of a single pair.

\begin{lemma}[ECF spot lemma]\label{up:lem:spot}
Take $\bar\nu=\nu_{s_p}$, which is $\cF_{s_p}$-measurable because $\nu$ is predictable. Define
\[
\mathfrak b_p:=\frac2{U^2}\,g_{\nu_{s_p}}(U),\qquad c^\sharp_p:=c_{s_p}+\mathfrak b_p,\qquad m_p:=\E[\cos(UY_p)\mid\cF_{s_p}] .
\]
\begin{enumerate}
\item[\textup{(a)}] \emph{Bias.} On $\Throu(\beta,R,A)$,
\[
0\le\mathfrak b_p\le4R\,U^{\beta-2}=4R\,x^{(\beta-2)/2}\,n^{-(2-\beta)/2}.
\]
\item[\textup{(b)}] \emph{Mean.} Let $\Xi_p:=\Xi_{s_p}$ be as in~\eqref{up:eq:pair2}, and let $\mathfrak b'_p,c^{\sharp\prime}_p,\Xi'_p$ denote $\mathfrak b_p,c^\sharp_p,\Xi_p$ with $2U$ in place of $U$. Then, with $C_0=C_0(A)$,
\begin{gather*}
|m_p-e^{-xc^\sharp_p}|\le C_0(\sqrt{x\Delta}+x\sqrt\Delta)+\Xi_p,\\
\big|\E[\cos(2UY_p)\mid\cF_{s_p}]-e^{-4xc^{\sharp\prime}_p}\big|\le C_0(\sqrt{4x\Delta}+4x\sqrt\Delta)+\Xi'_p.
\end{gather*}
Almost surely, with $\theta_n:=U^{\beta\vee1}\Delta=x\bar B_n$:
\begin{itemize}
\item on $\Throu$, $\Xi_p\le12R\theta_n$ and $\Xi'_p\le48R\theta_n$;
\item on $\Threg$, $\Xi_p+\Xi'_p\le C_0\theta_n\sqrt\Delta$;
\item on $\ThLevy$, $\Xi_p=\Xi'_p=0$.
\end{itemize}
Hence $m_p=e^{-xc^\sharp_p}(1+\varrho_p)$ with $\varrho_p$ real and $|\varrho_p|\le e^{xc^\sharp_p}\big(C_0(\sqrt{x\Delta}+x\sqrt\Delta)+\Xi_p\big)$; on $\Throu$, $e^{xc^\sharp_p}\le e^{x(A+1)}$ once $4RU^{\beta-2}\le1$.
\item[\textup{(c)}] \emph{Noise variance.} Let $\xi_p:=\cos(UY_p)-m_p$. Then $\E[\xi_p\mid\cF_{s_p}]=0$, $|\xi_p|\le2$, and
\[
\E[\xi_p^2\mid\cF_{s_p}]=\tfrac12\big(1+\E[\cos(2UY_p)\mid\cF_{s_p}]\big)-m_p^2 .
\]
\item[\textup{(d)}] \emph{Well-definedness.} For $n\ge n_0$ we have $c^\sharp_p\in[A^{-1},A+1]$, so $m_p\ge\frac78e^{-x(A+1)}>\underline\varphi_x$.
\end{enumerate}
\end{lemma}

\begin{proof}
(a) We have $\mathfrak b_p\ge0$ because $\nu\ge0$, and the upper bound follows from Lemma~\ref{up:lem:symbol}, since $\BG{\nu_{s_p}}\le R$.

(b) We have $m_p=\mathrm{Re}\,\E[e^{iUY_p}\mid\cF_{s_p}]$. By~\eqref{up:eq:pair} with $r=T$ and~\eqref{up:eq:pair2}, this differs from the real number $e^{\Lambda(T)}=e^{-xc^\sharp_p}$ by at most $C_0(\sqrt{x\Delta}+x\sqrt\Delta)+\Xi_p$, since the hypothesis of Lemma~\ref{up:lem:pair} holds with $K_n=6RU^{\beta\vee1}$ by Lemma~\ref{up:lem:symbol}. At $2U$ the same argument applies with $K_n=24RU^{\beta\vee1}$ and with $x$ replaced by $4x$, since $(2U)^2\Delta=4x$.
\begin{itemize}
\item \emph{Rough class.} By Lemma~\ref{up:lem:symbol}, $|\psi_{\nu_q}(u)|\le3R|u|^{\beta\vee1}$ for $|u|\ge1$, so the integrands of $\Xi_p$ and $\Xi'_p$ are at most $6RU^{\beta\vee1}$ and $6R(2U)^{\beta\vee1}\le24RU^{\beta\vee1}$.
\item \emph{Regular class.} The functions $f_{\pm U}/(3U^{\beta\vee1})$ and $f_{\pm2U}/(3(2U)^{\beta\vee1})$ are admissible in Definition~2.1(c). Hence $q\mapsto\psi_{\nu_q}(\pm U)$ is $3U^{\beta\vee1}$ times an It\^o process with coefficients bounded by $A$, and likewise at $\pm2U$. BDG gives $\E[\sup_{q\le T}|\psi_{\nu_q}-\psi_{\nu_s}|^p\mid\cF_s]^{1/p}\le C_pU^{\beta\vee1}\sqrt\Delta$, with $C_p$ depending only on $A$ and $p$. We enlarge $C_0(A)$ so that $C_0\ge10\,C_p$ for $p=1$. Since $2(1+2^{\beta\vee1})\le10$, this gives $\Xi_p+\Xi'_p\le C_0\theta_n\sqrt\Delta$.
\end{itemize}
Finally, by (a), $c^\sharp_p\le A+\mathfrak b_p\le A+1$ once $4RU^{\beta-2}\le1$.

(c) This holds because $\cos^2=\frac12(1+\cos2\cdot)$.

(d) We have $\mathfrak b_p\le4RU^{\beta-2}\le1$ for $n\ge n_0$, and $|\varrho_p|\le1/8$ for $n\ge n_0$ by (b).
\end{proof}

\begin{remark}\label{up:rem:bias}
For jumps $\gamma_t\,dL_t$ with $L$ symmetric $\beta$-stable, as in \cite{liu2025ecf}, the bias is $\mathfrak b_t=2\bar C_\beta|\gamma_t|^\beta u^{\beta-2}\Delta^{1-\beta/2}$ with $u=\sqrt x$ and $\bar C_\beta$ as in~\eqref{up:eq:Cbeta}, which is~(13) of \cite{liu2025ecf}.
\end{remark}

\paragraph*{Block decomposition}
We fix a block $j$ with pairs $(j,m)$ and $p_0=(j,1)$, so that $s_{p_0}=jh$, and define
\begin{gather*}
\varphi^0_j:=e^{-xc^\sharp_{p_0}},\qquad M_j:=\frac2k\sum_m\xi_{j,m},\qquad\varphi_j:=\frac2k\sum_mm_{j,m},\\ e_j:=-\frac{M_j}{x\varphi^0_j},\qquad
\bar c_j:=\frac1h\int_{\mathcal B_j}c_r\,dr,\\ \bar{\mathfrak b}_j:=\frac2k\sum_m\mathfrak b_{j,m},\qquad\iota_j:=\frac2k\sum_mc_{s_{j,m}}-\bar c_j,\\
\mathrm{osc}_j:=\sup_{r\in[jh,(j+1)h]}|c_r-c_{jh}|,\qquad\omega_j:=\max_m|\mathfrak b_{j,m}-\mathfrak b_{p_0}|,\\ \varrho^*_j:=\max_m|\varrho_{j,m}|,\qquad\varrho^{\rm av}_j:=\frac2k\sum_m|\varrho_{j,m}| .
\end{gather*}
Let $\bar\varrho_n$ be a deterministic bound with $\varrho^*_j\le\bar\varrho_n$ a.s. By Lemma~\ref{up:lem:spot}(b) we may take
\begin{itemize}
\item $\bar\varrho_n=C(\sqrt\Delta+\theta_n)\le C\bar B_n$ on $\Throu$,
\item $\bar\varrho_n=C\sqrt\Delta$ on $\Threg$ and $\ThLevy$.
\end{itemize}
Let $n\ge n_0$, so that $\bar\varrho_n\le1/16$ and $4RU^{\beta-2}\le1$, and put $\sigma_n^2:=1/k=1/(nh)$. The following deterministic lemma expands the logarithm of a block ECF.

\begin{lemma}[Logarithm of a block ECF]\label{up:lem:logECF}
Let $x>0$, $\eta\ge0$, $M\in\R$, and let $y_1,\dots,y_K$ and $\varrho_1,\dots,\varrho_K$ be real numbers with $|y_m-y_1|\le\eta$. Put $\varphi^0:=e^{-xy_1}$, $\varphi:=\frac1K\sum_me^{-xy_m}(1+\varrho_m)$, $\bar y:=\frac1K\sum_my_m$, $\varrho^{\rm av}:=\frac1K\sum_m|\varrho_m|$, $e_M:=-M/(x\varphi^0)$, $\pi_m:=e^{-xy_m}/\sum_{m'}e^{-xy_{m'}}$, and
\begin{gather*}
d:=-\frac1x\log\Big(\frac1K\sum_me^{-x(y_m-\bar y)}\Big),\qquad\tilde\varrho:=-\frac1x\log\Big(\sum_m\pi_m(1+\varrho_m)\Big),\\
w:=\frac{\varphi^0}{\varphi}-1,\qquad Q:=-\frac1x\Big[\log\Big(1+\frac M\varphi\Big)-\frac M\varphi\Big].
\end{gather*}
Here $\tilde\varrho$, $w$ and $Q$ are defined whenever $\varphi\ne0$ and the arguments of the logarithms are positive; this holds under the further conditions below. Then $-\frac x2\eta^2\le d\le0$. If moreover $|\varrho_m|\le1/16$, $x\eta\le1/4$ and $|M|\le\varphi^0/8$, then $\varphi+M\ge0.6\,\varphi^0$,
\[
-\frac1x\log(\varphi+M)=\bar y+d+\tilde\varrho+e_M+e_Mw+Q,
\]
$|\tilde\varrho|\le4\varrho^{\rm av}/x$, $|w|\le2(x\eta+\varrho^{\rm av})$, $|w|\le\frac38$, $|Q|\le2xe_M^2$, and $|\log(\varphi+M)+x\bar y|\le\frac12$.
\end{lemma}

\begin{proof}
By definition $-\frac1x\log\varphi=\bar y+d+\tilde\varrho$. The $y_m$ lie in an interval of length $2\eta$, so Jensen's inequality and Hoeffding's lemma, applied to the uniform distribution on them, give $-x(2\eta)^2/8\le d\le0$. Assume now the further conditions.
\begin{itemize}
\item \emph{Bound on $\tilde\varrho$.} Since $\pi_m\le e^{2x\eta}/K\le e^{1/2}/K$, we have $|\sum_m\pi_m\varrho_m|\le e^{1/2}\varrho^{\rm av}\le\frac18$, and the inequality $|\log(1+z)|\le2|z|$ for $|z|\le\frac12$ gives $|\tilde\varrho|\le2e^{1/2}\varrho^{\rm av}/x\le4\varrho^{\rm av}/x$.
\item \emph{Bound on $w$.} $\varphi/\varphi^0=\frac1K\sum_me^{-x(y_m-y_1)}(1+\varrho_m)$ with $x|y_m-y_1|\le\frac14$ and $|\varrho_m|\le\frac1{16}$, so, by convexity of the exponential on $[-\frac14,\frac14]$,
\[
0.73\le e^{-1/4}\tfrac{15}{16}\le\varphi/\varphi^0\le e^{1/4}\tfrac{17}{16}\le1.365,\qquad|\varphi/\varphi^0-1|\le1.21\,x\eta+\varrho^{\rm av}.
\]
Hence $|w|\le|\varphi/\varphi^0-1|/0.73\le2(x\eta+\varrho^{\rm av})$ and $-0.27\le w\le0.37$.
\item \emph{Bound on $Q$.} Since $|M|\le\varphi^0/8$, we have $|M/\varphi|\le0.18$ and $\varphi+M\ge0.6\varphi^0$. Hence $-\frac1x\log(\varphi+M)=-\frac1x\log\varphi-\frac M{x\varphi}+Q$, and $-M/(x\varphi)=e_M(1+w)$. Since $|\log(1+z)-z|\le z^2$ for $|z|\le\frac12$, it follows that $|Q|\le xe_M^2(\varphi^0/\varphi)^2\le2xe_M^2$.
\item \emph{Last claim.} This follows from $x|d|\le2^{-5}$, $x|\tilde\varrho|\le\frac14$ and $|\log(1+M/\varphi)|\le0.2$.\qedhere
\end{itemize}
\end{proof}

Lemmas~\ref{up:lem:spot} and~\ref{up:lem:logECF} combine into the following decomposition.

\begin{lemma}[Block decomposition]\label{up:lem:decomp}
Let $G_j:=\{|M_j|\le\varphi^0_j/8\}\cap\{x(\mathrm{osc}_j+\omega_j)\le1/16\}$. On $G_j$ the floor is inactive, $\ECF_j\ge0.6\,\varphi^0_j$, and
\begin{equation}\label{up:eq:decomp}
\chat_j=\bar c_j+\chi_j+e_j+r_j,\qquad\chi_j:=\bar{\mathfrak b}_j+\iota_j+d_j+\tilde\varrho_j,\qquad r_j:=e_jw_j+Q_j,
\end{equation}
where $d_j,\tilde\varrho_j,w_j,Q_j$ are the quantities $d,\tilde\varrho,w,Q$ of Lemma~\ref{up:lem:logECF} for $K=k/2$, $y_m=c^\sharp_{j,m}$, $\varrho_m=\varrho_{j,m}$, $M=M_j$ and $\eta=\mathrm{osc}_j+\omega_j$, so that $e_j$ is its $e_M$. The following hold.
\begin{enumerate}
\item[\textup{(a)}] $e_j$ is $\cF_{(j+1)h}$-measurable, $\E[e_j\mid\cF_{jh}]=0$, and $\E[|e_j|^p\mid\cF_{jh}]\le C_p\sigma_n^p$ for every $p\ge2$. Moreover
\[
V_j:=\E[e_j^2\mid\cF_{jh}]=\frac{2}{kx^2(\varphi^0_j)^2}\,\E\Big[\frac2k\sum_m\E[\xi_{j,m}^2\mid\cF_{s_{j,m}}]\,\Big|\,\cF_{jh}\Big]\le C\sigma_n^2 .
\]
\item[\textup{(b)}] $0\le\bar{\mathfrak b}_j\le4RU^{\beta-2}$ and $\omega_j\le4RU^{\beta-2}$.
\item[\textup{(c)}] $\E[\iota_j^2\mid\cF_{jh}]\le C\Delta$.
\item[\textup{(d)}] $-\frac x2(\mathrm{osc}_j+\omega_j)^2\le d_j\le0$.
\item[\textup{(e)}] On $G_j$, $|\tilde\varrho_j|\le4\varrho^{\rm av}_j/x\le4\bar\varrho_n/x$.
\item[\textup{(f)}] $\E[r_j^2\mathbf 1_{G_j}]\le C\sigma_n^2\big(h+\E[\omega_j^4]^{1/2}+\E[(\varrho^{\rm av}_j)^4]^{1/2}\big)+C\sigma_n^4$.
\item[\textup{(g)}] For every $p\ge2$, $\Prb(G_j^c\mid\cF_{jh})\le C_p(k^{-p/2}+h^{p/2})+\Prb(x\omega_j>1/32\mid\cF_{jh})$.
\item[\textup{(h)}] $\E[|\chat_j-c_{jh}|\mid\cF_{jh}]\le C(\sqrt h+\bar B_n+\sigma_n)$ a.s.
\end{enumerate}
\end{lemma}

\begin{proof}
(a) The $\xi_{j,m}$ are martingale differences with respect to $(\cF_{s_{j,m}+2\Delta})_m$, and $|\xi|\le2$. Burkholder's inequality gives $\E[|\sum_m\xi_{j,m}|^p\mid\cF_{jh}]\le C_pk^{p/2}$. Since $\varphi^0_j\ge e^{-x(A+1)}$ is $\cF_{jh}$-measurable, the moment bound and $\E[e_j\mid\cF_{jh}]=0$ follow, and the formula for $V_j$ follows from the orthogonality of the $\xi_{j,m}$.

(b) This is Lemma~\ref{up:lem:spot}(a).

(c) We have
\[
\iota_j=\frac2k\sum_m\frac1{2\Delta}\int_{\text{pair }m}(c_{s_{j,m}}-c_r)\,dr .
\]
The claim follows from the Cauchy--Schwarz inequality and $\E[\sup_{r\le s+2\Delta}|c_r-c_s|^2\mid\cF_s]\le C\Delta$.

\emph{Expansion.} Put $\bar c^\sharp_j:=\frac2k\sum_mc^\sharp_{j,m}=\bar c_j+\iota_j+\bar{\mathfrak b}_j$. By Lemma~\ref{up:lem:spot}(b), $\varphi_j$ is the $\varphi$ of Lemma~\ref{up:lem:logECF}, and $\varphi^0_j$ its $\varphi^0$. We always have $|c^\sharp_{j,m}-c^\sharp_{p_0}|\le\mathrm{osc}_j+\omega_j$, and on $G_j$ also $x(\mathrm{osc}_j+\omega_j)\le1/16$, $|M_j|\le\varphi^0_j/8$ and $|\varrho_{j,m}|\le\bar\varrho_n\le1/16$ (see Remark~\ref{up:rem:log}). Hence, on $G_j$, Lemma~\ref{up:lem:logECF} gives $\ECF_j=\varphi_j+M_j\ge0.6\,\varphi^0_j\ge0.6e^{-x(A+1)}>\underline\varphi_x$, the floor is inactive, and $\chat_j=-\frac1x\log\ECF_j$ satisfies~\eqref{up:eq:decomp}.

(d), (e) These are bounds of Lemma~\ref{up:lem:logECF}, where the bound on $d$ needs only $|c^\sharp_{j,m}-c^\sharp_{p_0}|\le\mathrm{osc}_j+\omega_j$.

(f) On $G_j$, Lemma~\ref{up:lem:logECF} gives $|Q_j|\le2xe_j^2\le CM_j^2$ and $|w_j|\le2\big(x(\mathrm{osc}_j+\omega_j)+\varrho^{\rm av}_j\big)$. By Cauchy--Schwarz, $\E[e_j^2w_j^2\mathbf 1_{G_j}]\le\E[e_j^4]^{1/2}\E[w_j^4\mathbf 1_{G_j}]^{1/2}$, and combining this with (a) and $\E[\mathrm{osc}_j^4]\le Ch^2$ gives the claim.

(g) Markov's inequality and (a) give $\Prb(|M_j|>\varphi^0_j/8\mid\cF_{jh})\le C_pk^{-p/2}$, and BDG gives $\Prb(x\,\mathrm{osc}_j>1/32\mid\cF_{jh})\le C_ph^{p/2}$.

(h) On $G_j$ we use~\eqref{up:eq:decomp}, $\E[|\bar c_j-c_{jh}|\mid\cF_{jh}]\le C\sqrt h$, and (a)--(f) in their conditional form, where the conditional form of (f) holds with $\bar\varrho_n^2$ and $(4RU^{\beta-2})^2$ in place of the fourth moments. On $G_j^c$, $|\chat_j-c_{jh}|\le C$. Moreover, by (g) with $p=4$ and (b), $\Prb(G_j^c\mid\cF_{jh})\le C(k^{-2}+h^2)\le C\sqrt h$ for $n\ge n_0$, because $x\omega_j\le4xRU^{\beta-2}<1/32$.
\end{proof}

\begin{remark}\label{up:rem:Omega}
Let $\Omega_n:=\bigcap_jG_j$. By Lemma~\ref{up:lem:decomp}(g) with $p=4$, $\Prb(\Omega_n^c)\le C(Nk^{-2}+Nh^2)\le C(n^{-2}h^{-3}+h)\to0$ uniformly, because $h\ge n^{-1/2}$. Hence all error bounds may be proved on $\Omega_n$.
\end{remark}

\subsection{Proof of the upper bound in Theorem~3.3}\label{up:sec:rough}

We first prove error bounds for generic block functionals in Lemmas~\ref{up:lem:discVoV}--\ref{up:lem:Vhat} and Propositions~\ref{up:prop:VoV}--\ref{up:prop:Lev}, which are reused in Sections~\ref{up:sec:reg}--\ref{up:sec:liu}, and then apply them to the decomposition of Lemma~\ref{up:lem:decomp}.

\paragraph*{Generic setting}
Let $\zeta$ be a continuous It\^o process
\[
\zeta=\zeta_0+\int a^\zeta\,dr+\int s^\zeta\,dB+\int s'^\zeta\,dB'
\]
with coefficients bounded by a constant. We write $\zeta^M$ for its martingale part, and set $q^\zeta=(s^\zeta)^2+(s'^\zeta)^2$ and $\varkappa^\zeta=\sqrt c\rho s^\zeta=d\qv{X^c,\zeta}/dt$. Let $\bar\zeta_j=h^{-1}\int_{\mathcal B_j}\zeta$. Suppose that $\cF_{(j+1)h}$-measurable spot estimates $|\widehat\zeta_j|\le C$ satisfy, on events $\Omega_n$ with $\Prb(\Omega_n^c)\to0$ uniformly,
\begin{equation}\label{up:eq:gen}
\widehat\zeta_j=\bar\zeta_j+\zeta_*+\chi_j+e_j+r_j .
\end{equation}
Here $\zeta_*$ is a deterministic constant, and $e_j$ is $\cF_{(j+1)h}$-measurable with $\E[e_j\mid\cF_{jh}]=0$ and $\E[e_j^4\mid\cF_{jh}]\le C_4\sigma^4$ for numbers $C_4,\sigma>0$. By Lemma~\ref{up:lem:decomp}(a) this holds with $\sigma=\sigma_n$ if $e_j$ is $-M_j/(x\varphi^0_j)$ times an $\cF_{jh}$-measurable factor bounded by $C$, as in Sections~\ref{up:sec:rough}--\ref{up:sec:liu}. In Propositions~\ref{up:prop:VoV} and~\ref{up:prop:Lev} the constants depend only on $A$, $C_4$, the bounds on the coefficients of $\zeta$ and on $|\widehat\zeta_j|$, and the constants in~\eqref{up:eq:R} for $\zeta$ and in the hypotheses of Lemma~\ref{up:lem:discLev}. Put $V_j:=\E[e_j^2\mid\cF_{jh}]$, $\delta\chi_j:=\chi_{j+1}-\chi_j$ (similarly $\delta e_j$, $\delta r_j$), and
\begin{gather*}
D_\chi:=\sum_j(\delta\chi_j)^2+\sum_j(\chi_{j+1}-\chi_{j-1})^2,\qquad D_r:=\sum_j(\delta r_j)^2+\sum_j(r_{j+1}-r_{j-1})^2,\\
\bar D_\chi:=\E[D_\chi\mathbf 1_{\Omega_n}],\qquad\bar D_r:=\E[D_r\mathbf 1_{\Omega_n}],\qquad K_n:=\E\sum_j\Big|\E\Big[\Big(\int_{\mathcal B_j}v_j\,d\zeta^M\Big)e_j\,\Big|\,\cF_{jh}\Big]\Big|,
\end{gather*}
with $v_j(r):=1-2(r-jh)/h$. The first two lemmas control the discretisation error.

\begin{lemma}[Discretisation, VoV]\label{up:lem:discVoV}
Let $a_j:=\bar\zeta_{j+1}-\bar\zeta_j$. Then
\[
\frac32\sum_{j=0}^{N-2}a_j^2=\int_0^1W(r)\,q^\zeta_r\,dr+\mathcal E,\qquad\E|\mathcal E|\le C\sqrt h,
\]
where $W(r)=\frac3{2h^2}\big[(r-mh)^2+((m+1)h-r)^2\big]\in[\frac34,\frac32]$ for $r\in\mathcal B_m$, $1\le m\le N-2$, and $0\le W\le\frac32$ elsewhere. If $q^\zeta$ satisfies the $q$-half of~\eqref{up:eq:R}, then $\E|\frac32\sum a_j^2-\qv{\zeta}_1|\le C\sqrt h$.
\end{lemma}

\begin{proof}
By Fubini, $a_j=h^{-1}\int w_j\,d\zeta$, where $w_j(r)=r-jh$ on $\mathcal B_j$, $w_j(r)=(j+2)h-r$ on $\mathcal B_{j+1}$, and $w_j=0$ elsewhere. We split $a_j=a_j^M+a_j^A$ into the martingale and drift parts. Then $|a_j^A|\le Ch$, and hence
\[
\E\sum_j\big(2|a^M_ja^A_j|+(a^A_j)^2\big)\le C\sqrt h .
\]
By It\^o's formula,
\[
(a^M_j)^2=h^{-2}\int w_j^2q^\zeta\,dr+m_j,\qquad m_j:=2h^{-2}\int w_j(r)I_j(r)\,d\zeta^M_r,
\]
with $I_j(r):=\int_0^rw_j\,d\zeta^M$.
The $m_j$ with $j$ of the same parity are orthogonal, and hence $\E(\sum_jm_j)^2\le2\sum_j\E m_j^2\le CNh^{-4}\cdot h^2\cdot h^3\cdot h=Ch$.

Next, $\frac32h^{-2}\sum_j\int w_j^2q^\zeta=\int Wq^\zeta$, with $W$ as stated. On inner blocks, $\int_{\mathcal B_m}(W-1)\,dr=0$, so
\[
\Big|\int_{\mathcal B_m}(W-1)q^\zeta_r\,dr\Big|=\Big|\int_{\mathcal B_m}(W-1)(q^\zeta_r-q^\zeta_{mh})\,dr\Big| .
\]
Under~\eqref{up:eq:R} the expectation of this is at most $Ch^{3/2}$, and summing over the blocks gives $C\sqrt h$. The edge blocks and $[Nh,1]$ contribute $O(h)$, which completes the proof.
\end{proof}

The next lemma is the analogue of Lemma~\ref{up:lem:discVoV} for the leverage.

\begin{lemma}[Discretisation, leverage]\label{up:lem:discLev}
Let $v_1:=1/32$ and let $X'$ be $X$ with all jumps of size $>v_1$ removed:
\[
X'=X_0+\int b'\,dr+\int\sqrt c\,dW+\int\!\!\int y\mathbf 1_{\{|y|\le v_1\}}(\mu-\nu)(dr,dy),
\]
with
\[
b'=b-\int y\mathbf 1_{\{v_1<|y|\le1\}}\nu_r(dy).
\]
Assume $|b'|\le C$, $\int y^2\mathbf 1_{\{|y|\le v_1\}}\nu_r(dy)\le C$ and $\nu_r(\{|y|>v_1\})\le C$. (On $\Throu$ these hold with $C=A+32^\beta R$.) Let $\Delta X'_j:=X'_{(j+1)h}-X'_{jh}$. Then, without~\condR,
\[
\E\Big|\sum_{j=1}^{N-2}\Delta X'_j(\bar\zeta_{j+1}-\bar\zeta_{j-1})-\qv{X,\zeta}_1\Big|\le C\sqrt h .
\]
\end{lemma}

\begin{proof}
We have $\bar\zeta_{j+1}-\bar\zeta_{j-1}=h^{-1}\int\tilde w_j\,d\zeta$, where $\tilde w_j$ equals $r-(j-1)h$ on $\mathcal B_{j-1}$, $h$ on $\mathcal B_j$, and $(j+2)h-r$ on $\mathcal B_{j+1}$. Since $\zeta$ is continuous, $\qv{X',\zeta}=\qv{X^c,\zeta}=\qv{X,\zeta}$. By the product formula,
\[
\Delta X'_j\cdot h^{-1}\!\int\tilde w_j\,d\zeta=\int_{\mathcal B_j}\varkappa^\zeta\,dr+h^{-1}\!\int H^{(1)}_j\,d\zeta+h^{-1}\!\int H^{(2)}_j\,dX',
\]
with
\[
H^{(1)}_j(r)=\tilde w_j(r)\big(X'_{(r\wedge(j+1)h)-}-X'_{jh}\big)\mathbf 1_{\{r>jh\}},\qquad H^{(2)}_j(r)=\mathbf 1_{\mathcal B_j}(r)\int_{(j-1)h}^r\tilde w_j\,d\zeta .
\]
The first terms sum to $\int_h^{(N-1)h}\varkappa^\zeta=\qv{X,\zeta}_1+O(h)$.

For the martingale parts, we note that $H^{(1)}_j$ lives on $\mathcal B_j\cup\mathcal B_{j+1}$ and $H^{(2)}_j$ on $\mathcal B_j$, so the $j$'s split into three orthogonal residue classes mod $3$. Moreover
\[
\E\int(H^{(1)}_j)^2\,dr\le Ch^2\cdot h\cdot h,\qquad\E\int(H^{(2)}_j)^2\,dr\le Ch\cdot h^3 .
\]
Each martingale sum therefore has second moment at most $C\sum_jh^{-2}h^4=Ch$.

For the drift parts, $h^{-1}\E\int|H^{(1)}_j||a^\zeta|\le C\E\int_{\mathcal B_j\cup\mathcal B_{j+1}}|X'_{r\wedge(j+1)h}-X'_{jh}|\,dr\le Ch^{3/2}$, and similarly $h^{-1}\E\int|H^{(2)}_j||b'|\le Ch^{3/2}$. Summing over the $N$ blocks completes the proof.
\end{proof}

The next lemma bounds the cross-covariance term.

\begin{lemma}[Cross-covariance]\label{up:lem:Kn}
On $\Throu(\beta,R,A)$, let $\varkappa^\zeta$ satisfy \textup{(R$'$)}, and let $e_j=\sum_pa_p\xi_p$, the sum over the pairs $p$ of block $j$, where $a_p$ is $\cF_{s_p}$-measurable and $|a_p|\le2\Phi/(kx)$ for a constant $\Phi\ge1$. Set
\[
J^{(2)}_n:=\sup_{p,\ u=\pm U,\ q\in[s_p,s_p+2\Delta]}\big\|\psi_{\nu_q}(u)-\psi_{\nu_{s_p}}(u)\big\|_{L^2}.
\]
Then
\[
K_n\le C_1\frac{\Phi\Delta}{xh}\big(1+x^{3/2}\big)\big(1+\sqrt\Delta J^{(2)}_n\big),
\]
where $C_1$ depends only on $A$, the bound on the coefficients of $\zeta$ and the constant in \textup{(R$'$)} for $\varkappa^\zeta$. Moreover $J^{(2)}_n\le6RU^{\beta\vee1}$ on $\Throu$, $J^{(2)}_n\le C_1U^{\beta\vee1}\sqrt\Delta$ on $\Threg$, and $J^{(2)}_n=0$ on $\ThLevy$. If $e_j$ is $-M_j/(x\varphi^0_j)$ times an $\cF_{jh}$-measurable factor bounded by $C$, this holds with $\Phi=Ce^{x(A+1)}$, so $K_n\le C(\Delta/h)(1+\sqrt\Delta J^{(2)}_n)$. In particular, $K_n\le C\Delta^{(3-(\beta\vee1))/2}/h$ on $\Throu$, and $K_n\le C\Delta/h$ on $\Threg$ and $\ThLevy$.
\end{lemma}

\begin{proof}
\emph{Reduction to single pairs.} Fix a block and a pair $p$, with left time $s$ and $T=s+2\Delta$. Let $N_r:=\int_s^rv\,d\zeta^M$ and $Z_r:=e^{iUY_r}$. If $p'\ne p$, the part of $\int v\,d\zeta^M$ over pair $p'$ is orthogonal to $a_p\xi_p$:
\begin{itemize}
\item if $p'$ is later, this follows by conditioning on $\cF_{s_{p'}}$,
\item if $p'$ is earlier, it follows by conditioning on $\cF_{s_p}$ and using $a_p\in\cF_{s_p}$ and $\E[\xi_p\mid\cF_{s_p}]=0$.
\end{itemize}
Since also $\E[N_Tm_p\mid\cF_s]=0$,
\[
\E\Big[\Big(\int_{\mathcal B_j}v\,d\zeta^M\Big)e_j\,\Big|\,\cF_{jh}\Big]=\sum_p\E[a_p\mathfrak k_p\mid\cF_{jh}],\qquad\mathfrak k_p:=\mathrm{Re}\,\E[N_TZ_T\mid\cF_s].
\]
It suffices to show that $\E|\mathfrak k_p|\le C_1\Delta(1+x^{3/2})(1+\sqrt\Delta J^{(2)}_n)$, since then $K_n\le N\cdot\frac k2\cdot\frac{2\Phi}{kx}\max_p\E|\mathfrak k_p|\le\frac{\Phi}{xh}\max_p\E|\mathfrak k_p|$.

\emph{An integral equation.} We use the product formula and $d[N,Z]_r=iU\epsilon(r)v(r)\varkappa^\zeta_rZ_r\,dr$. The jumps of $Z$ do not charge the continuous $N$. With $\Lambda,\bar\psi$ as in Lemma~\ref{up:lem:pair} (taking $\bar\nu=\nu_s$), the process
\[
e^{-\Lambda(r)}N_rZ_r-\int_s^re^{-\Lambda(q)}\big(N_qZ_{q-}(\psi_q-\bar\psi)+iU\epsilon v\varkappa^\zeta_qZ_q\big)\,dq
\]
is a local martingale. Here $\psi_q,\bar\psi$ are evaluated at $\epsilon(q)U$. Its martingale parts, $\int e^{-\Lambda}Z\,dN$ and $\int e^{-\Lambda}N_{-}\,dZ^{\rm mart}$, are square-integrable, because $e^{-\Lambda}$ and $Z$ are bounded, $\E\sup_{[s,T]}N^2<\infty$, and $d\qv{Z^{\rm mart}}_r/dr\le U^2A+2g_{\nu_r}(U)\le C(U^2+U^\beta)$. Hence it is a true martingale. Multiplying by $e^{\Lambda(T)}$ and using $|e^{\Lambda(T)-\Lambda(q)}|\le1$ gives
\[
\E[N_TZ_T\mid\cF_s]=\E\Big[\int_s^Te^{\Lambda(T)-\Lambda(q)}\big(N_qZ_{q-}(\psi_q-\bar\psi)+iU\epsilon v\varkappa^\zeta_qZ_q\big)\,dq\,\Big|\,\cF_s\Big].
\]

\emph{Main term.} We write
\[
\varkappa^\zeta_qZ_q=\varkappa^\zeta_se^{\Lambda(q)}+\varkappa^\zeta_s\big(Z_q-e^{\Lambda(q)}\big)+(\varkappa^\zeta_q-\varkappa^\zeta_s)Z_q .
\]
The first piece contributes $iU\varkappa^\zeta_se^{\Lambda(T)}\int_s^T\epsilon v\,dq$, which is purely imaginary because $e^{\Lambda(T)}$, $\varkappa^\zeta_s$, $\epsilon$ and $v$ are real, and therefore does not contribute to $\mathfrak k_p$.

\emph{Remainders.} We bound the other three contributions in expectation, with constants $C$ depending only on $A$, the bound on the coefficients of $\zeta$ and the constant in \textup{(R$'$)} for $\varkappa^\zeta$.
\begin{itemize}
\item By Cauchy--Schwarz, $\E N_q^2\le C\Delta$, and the $L^2$ version of the bound in the proof of~\eqref{up:eq:pair2},
\[
\int_s^T\E\big[|N_q||\psi_q-\bar\psi|\big]\,dq\le C\Delta\sqrt\Delta\,\big(U+U^2\sqrt\Delta+J^{(2)}_n\big)=C\Delta\big(\sqrt x+x+\sqrt\Delta J^{(2)}_n\big).
\]
\item By~\eqref{up:eq:pair} at time $q$, \eqref{up:eq:pair2} and $\E\,\Xi_s\le2\Delta J^{(2)}_n$, and since $|\varkappa^\zeta_s|\le C$,
\[
\begin{split}
U\int_s^T\E\big|\E[Z_q\mid\cF_s]-e^{\Lambda(q)}\big|\,dq&\le CU\Delta\big(\sqrt{x\Delta}+x\sqrt\Delta+\Delta J^{(2)}_n\big)\\&=C\Delta\big(x+x^{3/2}+\sqrt{x\Delta}\,J^{(2)}_n\big).
\end{split}
\]
\item By \textup{(R$'$)},
\[
U\int_s^T\E|\varkappa^\zeta_q-\varkappa^\zeta_s|\,dq\le CU\Delta\sqrt\Delta=C\sqrt x\,\Delta .
\]
\end{itemize}
Since $\sqrt x+x\le2(1+x^{3/2})$ and $1+\sqrt x\le2(1+x^{3/2})$, the three bounds sum to at most $C_1\Delta(1+x^{3/2})(1+\sqrt\Delta J^{(2)}_n)$.

\emph{Class bounds.} On $\Throu$, $J^{(2)}_n\le6RU^{\beta\vee1}$ by Lemma~\ref{up:lem:symbol}, so $\sqrt\Delta J^{(2)}_n\le C\Delta^{(1-(\beta\vee1))/2}$. On $\Threg$, $J^{(2)}_n\le CU^{\beta\vee1}\sqrt\Delta$ by the proof of Lemma~\ref{up:lem:spot}(b), so $\sqrt\Delta J^{(2)}_n\le C\theta_n\le C$. On $\ThLevy$, $J^{(2)}_n=0$. If $e_j=-fM_j/(x\varphi^0_j)$ with $f\in\cF_{jh}$, $|f|\le C$, then $a_p=-2f/(kx\varphi^0_j)$ is $\cF_{jh}$-measurable, and $1/\varphi^0_j\le e^{x(A+1)}$ by Lemma~\ref{up:lem:spot}(d).
\end{proof}

The next lemma controls the estimated noise variances $\widehat V_j$.

\begin{lemma}[Variance correction]\label{up:lem:Vhat}
In the setting of Lemma~\ref{up:lem:decomp},
\[
\E\sum_j|\widehat V_j-V_j|\mathbf 1_{G_j}\le C\frac{\sigma_n^2}h\big(\sqrt h+\sup_j\E\,\omega_j+\sup_j\E\,\omega'_j+\bar\varrho_n\big)=:\Upsilon_n .
\]
Here $\omega'_j$ is the analogue of $\omega_j$ for the $\mathfrak b'_p$ of Lemma~\ref{up:lem:spot}(b). On $\Throu$, $\Upsilon_n\le C(\sigma_n^2/h)(\sqrt h+\bar B_n)$.
\end{lemma}

\begin{proof}
Let $\mathrm{Var}_p:=\E[\xi_p^2\mid\cF_{s_p}]$ and let $\overline{\mathrm{Var}}_j$ be its average over the block. By Lemma~\ref{up:lem:decomp}(a), $V_j=2\E[\overline{\mathrm{Var}}_j\mid\cF_{jh}]/(kx^2(\varphi^0_j)^2)$. On $G_j$, $\widehat V_j=2S_j/(kx^2\ECF_j^2)$.

\emph{$\mathrm{Var}_p$ varies little inside a block.} Lemma~\ref{up:lem:spot}(b),(c) gives
\[
\mathrm{Var}_p=F(c^\sharp_p,c^{\sharp\prime}_p)+O(\bar\varrho_n),\qquad F(a,a')=\tfrac12\big(1+e^{-4xa'}\big)-e^{-2xa} .
\]
Since $F$ is Lipschitz, $|c^\sharp_{j,m}-c^\sharp_{p_0}|\le\mathrm{osc}_j+\omega_j$, and similarly at $2U$, it follows that $\E|\overline{\mathrm{Var}}_j-\E[\overline{\mathrm{Var}}_j\mid\cF_{jh}]|\le C(\sqrt h+\E\omega_j+\E\omega'_j+\bar\varrho_n)$.

\emph{$S_j$ is close to $\overline{\mathrm{Var}}_j$.} We have
\[
\begin{split}
S_j-\overline{\mathrm{Var}}_j={}&\frac2k\sum_m\big(\cos^2(UY_{j,m})-\E[\cos^2(UY_{j,m})\mid\cF_{s_{j,m}}]\big)\\&+\Big(\frac2k\sum_mm_{j,m}^2-\varphi_j^2\Big)-2\varphi_jM_j-M_j^2 .
\end{split}
\]
The second bracket is the empirical variance of the $m_{j,m}$, which is at most $C(\mathrm{osc}_j+\omega_j+\bar\varrho_n)^2$. Hence $\E|S_j-\overline{\mathrm{Var}}_j|\le C(k^{-1/2}+h+\E\omega_j^2+\bar\varrho_n^2)$.

\emph{Denominator.} On $G_j$, $|\ECF_j^{-2}-(\varphi^0_j)^{-2}|\le C(|M_j|+x(\mathrm{osc}_j+\omega_j)+\varrho^*_j)$.

Combining these bounds with $0\le S_j\le1$ and $k^{-1/2}\le\sqrt h$ (which holds because $h\ge n^{-1/2}$) and summing over the $N=1/h$ blocks, we obtain the first claim. The bound on $\Throu$ follows from $\omega_j,\omega'_j\le CU^{\beta-2}$ and $\bar\varrho_n\le C\bar B_n$.
\end{proof}

Together, these lemmas give the following generic bound for $\widehat\VoV$.

\begin{proposition}[Generic VoV bound]\label{up:prop:VoV}
Assume~\eqref{up:eq:gen} and $\E\sum_j|\widehat V_j-V_j|\mathbf 1_{\Omega_n}\le\Upsilon_n$. Then
\[
\frac32\sum_{j=0}^{N-2}\big[(\widehat\zeta_{j+1}-\widehat\zeta_j)^2-\widehat V_j-\widehat V_{j+1}\big]-\int_0^1Wq^\zeta\,dr=O_{\Prb}\big(\mathrm{Err}_n\big),
\]
where
\[
\mathrm{Err}_n:=\sqrt h+\sigma+\frac{\sigma^2}{\sqrt h}+K_n+\Upsilon_n+\Big(1+\frac{\sigma}{\sqrt h}\Big)\big(\sqrt{\bar D_\chi}+\sqrt{\bar D_r}\big)+\bar D_\chi+\bar D_r .
\]
More precisely, the left-hand side times $\mathbf 1_{\Omega_n}$ is bounded in $L^1$ by $C\,\mathrm{Err}_n$. If $q^\zeta$ also satisfies the $q$-half of~\eqref{up:eq:R}, then $\int Wq^\zeta$ may be replaced by $\qv{\zeta}_1$.
\end{proposition}

\begin{proof}
We work on $\Omega_n$. With $a_j=\bar\zeta_{j+1}-\bar\zeta_j$ (the constant $\zeta_*$ cancels), the error is the sum of the following terms:
\begin{align*}
&T_1=\tfrac32\textstyle\sum a_j^2-\int Wq^\zeta,\qquad T_2=\tfrac32\sum(\delta\chi_j)^2,\qquad T_3=3\sum a_j\delta\chi_j,\\ &T_4=\tfrac32\sum[(\delta e_j)^2-\widehat V_j-\widehat V_{j+1}],\qquad T_5=3\textstyle\sum a_j\delta e_j,\qquad T_6=3\sum\delta\chi_j\delta e_j,\\
&T_7=\tfrac32\sum(\delta r_j)^2,\qquad T_8=3\sum(a_j+\delta\chi_j+\delta e_j)\delta r_j .
\end{align*}

$T_1$ is handled by Lemma~\ref{up:lem:discVoV}.

For $T_2,T_3,T_6,T_7,T_8$ we use Cauchy--Schwarz with $\E\sum a_j^2\le C$ and $\E\sum(\delta e_j)^2\le CN\sigma^2=C\sigma^2/h$.

For $T_4$ we write
\[
\sum[(\delta e_j)^2-V_j-V_{j+1}]=\sum(e_{j+1}^2-V_{j+1})+\sum(e_j^2-V_j)-2\sum e_je_{j+1}.
\]
These are sums of martingale differences with second moments $\le C\sigma^4$, so they are $O(\sigma^2h^{-1/2})$ in $L^2$, and replacing $V_j$ by $\widehat V_j$ costs $\Upsilon_n$.

For $T_5$ we write $a_j=a^{\rm up}_j+a^{\rm dn}_j$, where
\[
a^{\rm up}_j=h^{-1}\int_{\mathcal B_j}(r-jh)\,d\zeta,\qquad a^{\rm dn}_j=h^{-1}\int_{\mathcal B_{j+1}}((j+2)h-r)\,d\zeta .
\]
\begin{itemize}
\item $\sum a^{\rm up}_je_{j+1}$ is a martingale transform, because $a^{\rm up}_j\in\cF_{(j+1)h}$, and its $L^2$ norm is $O(\sigma)$.
\item In $\sum a^{\rm dn}_je_j$, the martingale part $e_j\cdot h^{-1}\int_{\mathcal B_{j+1}}(\cdots)\,d\zeta^M$ has conditional mean zero given $\cF_{(j+1)h}$ and is $\cF_{(j+2)h}$-measurable, so its sum is $O(\sigma)$ in $L^2$, while the drift part is at most $\sum Ch|e_j|=O(\sigma)$ in $L^1$.
\item After re-indexing, and up to two boundary terms of size $O(\sigma\sqrt h)$, the remaining part is
\[
\sum_m\big(a^{\rm dn}_{m-1}-a^{\rm up}_m\big)e_m=\sum_m\Big(\int_{\mathcal B_m}v_m\,d\zeta\Big)e_m .
\]
After subtraction of the conditional means $\E[(\int v_m\,d\zeta^M)e_m\mid\cF_{mh}]$, what remains is a sum of martingale differences with second moments $\le Ch\sigma^2$, hence $O(\sigma)$ in $L^2$, and the drift part is $O(\sigma)$ in $L^1$. The conditional means sum to at most $K_n$ in $L^1$.
\end{itemize}
Since $\Prb(\Omega_n^c)\to0$, this completes the proof.
\end{proof}

The corresponding bound for $\widehat\Lev$ is the following.

\begin{proposition}[Generic leverage bound]\label{up:prop:Lev}
Assume~\eqref{up:eq:gen} and the hypotheses on $\nu$ in Lemma~\ref{up:lem:discLev}. Let $\Gamma_n,\Gamma'_n\ge0$, and let $A'_j$ be random variables with $\|A'_j\|_{L^2}\le\Gamma'_n$ such that, almost surely for all $j$,
\[
\E\big[|\widehat\zeta_j-\zeta_*-\zeta_{jh}|\,\big|\,\cF_{jh}\big]\le\Gamma_n+\E\big[|A'_j|\,\big|\,\cF_{jh}\big].
\]
Then, with no regularity assumption on $q$ or $\varkappa$,
\[
\sum_{j=1}^{N-2}\clip\big(X_{(j+1)h}-X_{jh}\big)\big(\widehat\zeta_{j+1}-\widehat\zeta_{j-1}\big)-\qv{X,\zeta}_1=O_{\Prb}\Big(\sqrt h+\sigma+\Gamma_n+\frac{\Gamma'_n}{\sqrt h}+\sqrt{\bar D_\chi}+\sqrt{\bar D_r}\Big).
\]
In Sections~\ref{up:sec:rough}--\ref{up:sec:liu}, $A'_j=0$, $\Gamma'_n=0$ and $\Gamma_n:=\sup_j\operatorname*{ess\,sup}\E\big[|\widehat\zeta_j-\zeta_*-\zeta_{jh}|\,\big|\,\cF_{jh}\big]$.
\end{proposition}

\begin{proof}
Let $\Delta X_j:=X_{(j+1)h}-X_{jh}$, with $X'$ as in Lemma~\ref{up:lem:discLev}, and let $\eta_j:=\clip(\Delta X_j)-\Delta X'_j$. Since $X-X'=\int\!\!\int y\mathbf 1_{\{|y|>v_1\}}\mu$, we have $\eta_j=0$ if $\mathcal B_j$ contains no jump of size $>v_1$ and $|\Delta X'_j|\le1$.

\emph{(i) Tail of $\Delta X'_j$.} Let $J'$ be the compensated jumps of size $\le v_1$. For $\lambda>0$,
\[
\int(e^{\lambda y}-1-\lambda y)\mathbf 1_{\{|y|\le v_1\}}\nu_r(dy)\le\tfrac{\lambda^2}2e^{\lambda v_1}C .
\]
The exponential supermartingale bound then gives
\[
\Prb(|\Delta J'_j|>1/4)\le2\exp\big(-\lambda/4+hC\lambda^2e^{\lambda v_1}/2\big).
\]
With $\lambda=16\log(1/h)$ we have $e^{\lambda v_1}=h^{-1/2}$, and this is $\le Ch^4$. The continuous martingale part has quadratic variation $\le Ah$ on $\mathcal B_j$, so it exceeds $1/8$ with probability at most $2e^{-1/(128Ah)}$, and the drift is at most $Ch<1/8$. Hence $\Prb(|\Delta X'_j|>1/2)\le Ch^4$. Since $|\widehat\zeta|\le C$ and $|\eta_j|\le1+|\Delta X'_j|$, Cauchy--Schwarz gives
\[
\E\sum_j|\eta_j|\mathbf 1_{\{|\Delta X'_j|>1/2\}}|\widehat\zeta_{j+1}-\widehat\zeta_{j-1}|\le CNh^2=Ch .
\]

\emph{(ii) Blocks with a jump of size $>v_1$.} Let $N_j$ be the number of such jumps in $\mathcal B_j$. Then $\E[N_j\mid\cF_{jh}]\le Ch$, $\E N_j^2\le Ch$, and $|\eta_j|\le3/2$ off the event in (i). We split
\[
|\widehat\zeta_{j+1}-\widehat\zeta_{j-1}|\le|\widehat\zeta_{j+1}-\zeta_*-\zeta_{(j+1)h}|+|\zeta_{(j+1)h}-\zeta_{jh}|+|\zeta_{jh}-\zeta_{(j-1)h}|+|\zeta_{(j-1)h}+\zeta_*-\widehat\zeta_{j-1}| .
\]
\begin{itemize}
\item The last two terms are $\cF_{jh}$-measurable, with expectation at most $C\sqrt h+\Gamma_n+\Gamma'_n$, and their product with $N_j$ has expectation $\le Ch(\sqrt h+\Gamma_n+\Gamma'_n)$.
\item For the first term, we condition on $\cF_{(j+1)h}$, with respect to which $N_j$ is measurable, and obtain the bound $\le\E[N_j(\Gamma_n+|A'_{j+1}|)]\le Ch\Gamma_n+C\sqrt h\,\Gamma'_n$.
\item For the second term, let $S_1<S_2<\cdots$ be the successive jump times of size $>v_1$, which are stopping times. Then $N_j|\zeta_{(j+1)h}-\zeta_{jh}|\le\sum_l\mathbf 1_{\{S_l\in\mathcal B_j\}}\big(|\zeta_{S_l}-\zeta_{jh}|+|\zeta_{(j+1)h}-\zeta_{S_l}|\big)$. Since $\zeta$ is continuous and adapted,
\[
\E\sum_l\mathbf 1_{\{S_l\in\mathcal B_j\}}|\zeta_{S_l}-\zeta_{jh}|=\E\int_{\mathcal B_j}|\zeta_r-\zeta_{jh}|\,\nu_r(\{|y|>v_1\})\,dr\le Ch^{3/2}.
\]
By BDG at the stopping time $S_l$, $\E[|\zeta_{(j+1)h}-\zeta_{S_l}|\mid\cF_{S_l}]\le C\sqrt h$ on $\{S_l\in\mathcal B_j\}$. Hence the second sum is at most $C\sqrt h\,\E N_j\le Ch^{3/2}$.
\end{itemize}
Summing over $N=1/h$ blocks gives $O(\sqrt h+\Gamma_n+\Gamma'_n/\sqrt h)$ in $L^1$.

\emph{(iii) The main sum.} It remains to handle $\sum\Delta X'_j(\widehat\zeta_{j+1}-\widehat\zeta_{j-1})$. On $\Omega_n$ it equals
\[
\begin{split}
&\sum\Delta X'_j(\bar\zeta_{j+1}-\bar\zeta_{j-1})+\sum\Delta X'_j(\chi_{j+1}-\chi_{j-1})\\&\quad+\sum\Delta X'_j(e_{j+1}-e_{j-1})+\sum\Delta X'_j(r_{j+1}-r_{j-1}).
\end{split}
\]
\begin{itemize}
\item The first sum is handled by Lemma~\ref{up:lem:discLev}.
\item The second and fourth sums are handled by Cauchy--Schwarz with $\E\sum(\Delta X'_j)^2\le C$.
\item For the third, $\sum\Delta X'_je_{j+1}$ is a martingale transform with second moment $\le C\sigma^2$. Moreover, $\Delta X'_j=\Delta X'^M_j+\int_{\mathcal B_j}b'$, and $\sum\Delta X'^M_je_{j-1}$ is a martingale transform with second moment $\le C\sigma^2$, while the drift part is $\le Ch\sum|e_{j-1}|=O_{\Prb}(\sigma)$.\qedhere
\end{itemize}
\end{proof}

\paragraph*{Proof of the upper bound in Theorem~3.3}
We apply Propositions~\ref{up:prop:VoV} and~\ref{up:prop:Lev} with $\zeta=c$, $\zeta_*=0$, and the decomposition of Lemma~\ref{up:lem:decomp} on $\Omega_n=\bigcap_jG_j$. Since $D_\chi\le8\sum_j\chi_j^2$ and $|d_j|\le C(\mathrm{osc}_j^2+\omega_j^2)$, Lemmas~\ref{up:lem:decomp}, \ref{up:lem:Kn} and~\ref{up:lem:Vhat} give
\begin{align}
\bar D_\chi&\le CN\sup_j\big(\E\bar{\mathfrak b}_j^2+\Delta+h^2+\E\omega_j^4+\bar\varrho_n^2\big),\label{up:eq:Dchi}\\
\bar D_r&\le C\frac{\sigma_n^2}h\big(h+\sup_j\E[\omega_j^4]^{1/2}+\bar\varrho_n^2\big)+C\frac{\sigma_n^4}h,\label{up:eq:Dr}\\
\Gamma_n&\le C(\sqrt h+\bar B_n+\sigma_n).\label{up:eq:Gamma}
\end{align}
On $\Throu$ we have $\bar{\mathfrak b}_j,\omega_j\le CU^{\beta-2}\le C\bar B_n$ and $\bar\varrho_n\le C\bar B_n$, and moreover $\Delta\le C\bar B_n^2$ and $\Upsilon_n\le C(\sigma_n^2/h)(\sqrt h+\bar B_n)$. Hence
\[
\bar D_\chi\le C\Big(\frac{\bar B_n^2}h+h\Big),\qquad\bar D_r\le C\frac{\sigma_n^2}h(h+\bar B_n^2)+C\frac{\sigma_n^4}h,\qquad K_n\le C\frac{\Delta^{(3-(\beta\vee1))/2}}h .
\]

\emph{Case $\beta\le1$, $h=n^{-1/2}$.} Here $\bar B_n\asymp n^{-1/2}$, $\sigma_n^2=n^{-1/2}$ and $\sigma_n^2/h=1$, so $\sqrt h=\sigma_n=\sigma_n^2/\sqrt h=n^{-1/4}$, $K_n,\bar D_\chi,\bar D_r\le Cn^{-1/2}$ and $\Upsilon_n,\Gamma_n\le Cn^{-1/4}$.

\emph{Case $\beta>1$, $h=n^{-(2-\beta)/2}\asymp \bar B_n$.} We write $\tilde r_n:=\sqrt h=n^{-(2-\beta)/4}$. Then $\sigma_n^2=n^{-\beta/2}$ and $\sigma_n^2/h=n^{1-\beta}\le1$. Since $\beta\ge1$, we have $\sigma_n=n^{-\beta/4}\le\tilde r_n$, $\sigma_n^2h^{-1/2}=n^{(2-3\beta)/4}\le\tilde r_n$ and $\sigma_n^4/h=n^{(2-3\beta)/2}\le h$. Hence $K_n\le Cn^{-(3-\beta)/2+(2-\beta)/2}=Cn^{-1/2}$, $\Upsilon_n\le C\sqrt h$, $\bar D_\chi\le Ch$, $\bar D_r\le C(h+\sigma_n^4/h)\le Ch$ and $\Gamma_n\le C\tilde r_n$.

In both cases Proposition~\ref{up:prop:Lev} gives $\widehat\Lev-\Lev=O_{\Prb}(n^{-1/4}\vee n^{-(2-\beta)/4})$ uniformly over $\Throu$, without~\condR. Under~\condR, Proposition~\ref{up:prop:VoV} with Lemma~\ref{up:lem:discVoV} gives the same for $\widehat\VoV-\VoV$ uniformly over $\Throu\cap\condR$. \qed

If the estimator is averaged over shifts of the block grid, the leverage half \textup{(R$'$)} of \condR\ suffices.

\begin{proposition}[Shift averaging removes the $q$-half of~\condR]\label{up:prop:shift}
Let $h$ be as in~\eqref{up:eq:tuning}. Uniformly over $\Throu\cap\textup{(R$'$)}$,
\[
\widehat\VoV{}^{\rm sh}-\VoV=O_{\Prb}\big(n^{-1/4}\vee n^{-(2-\beta)/4}\big).
\]
The same holds over $\Threg\cap\textup{(R$'$)}$ and $\ThLevy\cap\textup{(R$'$)}$, with the rates of Theorems~3.5 and~3.6.
\end{proposition}

\begin{proof}
\emph{Averaged weight.} For fixed $o$, Lemma~\ref{up:lem:discVoV} applies to the grid $o$ with its weight $W^{(o)}$, without any assumption on $q$. For $r\in[2h,1-2h]$, $r$ lies in an inner block of every grid. With $g(u):=\frac32(u^2+(1-u)^2)$,
\[
W^{(o)}(r)=g\big(\mathrm{frac}(r/h-2o/k)\big).
\]
The function $g$ is $1$-periodic after the identification $g(0)=g(1)$, it is Lipschitz with constant $3$, and $\int_0^1g=1$. Since the points $\mathrm{frac}(r/h-2o/k)$, $o=0,\dots,k/2-1$, form an equispaced grid of mesh $2/k$ on the circle, the Riemann-sum error is at most $6/k$:
\[
\Big|\frac2k\sum_oW^{(o)}(r)-1\Big|\le\frac6k\qquad\text{for }r\in[2h,1-2h].
\]
On the rest of $[0,1]$, $0\le W^{(o)}\le3/2$. Hence
\[
\Big|\frac2k\sum_o\int_0^1W^{(o)}q\,dr-\VoV\Big|\le C(k^{-1}+h)\le C(\sigma_n^2+h)\quad\text{a.s.}
\]

\emph{Other terms.} For each $o$, the proof of Proposition~\ref{up:prop:VoV} bounds every remaining term, times $\mathbf 1_{\Omega_n^{(o)}}$, in $L^1$ by $C\,\mathrm{Err}_n$, with the same constant for all $o$. By Minkowski's inequality the same bound holds for the average over $o$ on $\Omega_n^{\rm sh}:=\bigcap_o\Omega_n^{(o)}$.

\emph{Good events.} Since there are at most $kN\le n$ pairs $(o,j)$, Lemma~\ref{up:lem:decomp}(g) with $p$ large gives
\[
\Prb\big((\Omega_n^{\rm sh})^c\big)\le C_pn\big(k^{-p/2}+h^{p/2}\big)\to0
\]
uniformly, and for this it suffices that $p>4$ and $p(2-(\beta\vee1))/4>1$, because $k\ge n^{1/2}$ and $h\le Cn^{-(2-(\beta\vee1))/2}$. The rate bookkeeping is then that of the proof of Theorem~3.3 (Sections~\ref{up:sec:reg} and~\ref{up:sec:levy} for the other classes), with $\sigma_n^2+h\le C\,\mathrm{Err}_n$.
\end{proof}

\begin{remark}[Logarithmic frequency]\label{up:rem:log}
Section~\ref{app:sharp} takes $x=x_n=a\log n$. Then $\sigma_n^2$ becomes $e^{2x(A+1)}/(x^2k)=n^\chi/((a\log n)^2nh)$, with $\chi:=2a(A+1)$, and the Jensen term $d_j$, of order $x\,\mathrm{osc}_j^2$, gains a factor $\log n$. Moreover, Lemma~\ref{up:lem:decomp} uses the a.s.\ bound $\varrho^*_j\le1/16$ (through Lemma~\ref{up:lem:logECF}). Since $e^{xc^\sharp}\le e^{x(A+1)}=n^{\chi/2}$, the available a.s.\ bound on $\Throu$ is $\varrho^*_j\le Cn^{\chi/2}\,x\,U^{\beta-2}$, which tends to zero only if $\chi<2-\beta$. For $\beta>3/2$ this constraint is not implied by $\chi<\beta-1$, and Section~\ref{app:sharp} therefore imposes it in the rough case (Theorem~3.8(a)).

Finally, the remainder $\varrho_p$ enters relative to $e^{-xc}$. A predictable compensator that switches on when $\cos(UY_{r-})>0$ inside a pair keeps $\BG{\nu_r}\le R$, yet produces an absolute error of order $U^{\beta-2}$ in $m_p$. At $x=a\log n$ this is inflated by $e^{xc}$, so some control of the time variation of $\nu$ at the sampling scale, such as~\condS{}, is needed for this route.
\end{remark}

\subsection{Proof of Proposition~3.4}\label{up:sec:stdwin}

Let $k$ be even with $k\asymp n^{1/2}$, $h=k/n$, $N=\lfloor1/h\rfloor$, $m=k/2$ and $B_n=n^{-(2-\beta)/2}$. Constants $C$ depend only on $(\beta,R,A,x)$ and on the constants in $k\asymp n^{1/2}$, and we note that $N/k\asymp1$ and $N\asymp n^{1/2}$.

\emph{The models.} Put $\lambda_j:=R$ for even $j$ and $\lambda_j:=0$ for odd $j$, and
\[
\nu_t:=\frac{\lambda_jn^{\beta/2}}2\big(\delta_{n^{-1/2}}+\delta_{-n^{-1/2}}\big)\quad(t\in\mathcal B_j,\ j<N),\qquad\nu_t:=0\quad(t\ge Nh).
\]
Let $c\equiv1$ and $b=a=s=s'=0$. Then $X=W+J$, where $J$ is a compound Poisson process with jumps $\pm n^{-1/2}$, whose compensating drift vanishes by symmetry, and $X$ has independent increments. The kernel is deterministic, hence predictable, $\BG{\nu_t}=\lambda_jn^{\beta/2}n^{-\beta/2}=\lambda_j\le R$, and $\nu_t(\{|x|>1\})=0$. Since $q=\varkappa=0$, condition~\condR\ holds and $\VoV=0$, so the model lies in $\Throu^+(\beta,R,A)$ for every $A>1$.

\emph{Population values.} Each pair lies in one block. In $\mathcal B_j$ the two increments of a pair are independent with the real characteristic function $\phi_j(u)=\exp\{-u^2/(2n)-n^{-1}\lambda_jn^{\beta/2}(1-\cos(un^{-1/2}))\}$. With $U=(xn)^{1/2}$,
\[
p_j:=\E\cos(UY_{j,m})=\phi_j(U)^2=e^{-xc^*_j},\qquad c^*_j:=1+d_n\lambda_j,\qquad d_n:=\frac{2(1-\cos\sqrt x)}x\,B_n .
\]
These are the values $c^\sharp_p=c_{s_p}+\mathfrak b_p$ of Lemma~\ref{up:lem:spot}, with $\mathfrak b_p=d_n\lambda_j$ and $\varrho_p=0$. Since $1-\cos y\le y^2/2$, $d_n\le B_n$, so $c^*_j\le A+1$ and $p_j\ge e^{-x(A+1)}=4\underline\varphi_x$ for $n\ge n_0$. Since $\sqrt x\notin2\pi\mathbb N$, $1-\cos\sqrt x>0$ and $d_n\asymp B_n$. The population counterpart of $\widehat\VoV$ is therefore
\[
\frac32\sum_{j=0}^{N-2}(c^*_{j+1}-c^*_j)^2=\frac32(N-1)(d_nR)^2=S_n,\qquad 0<S_n\asymp\frac nk\,B_n^2\asymp n^{\beta-3/2}.
\]

\emph{Spot errors.} Put $z_j:=\chat_j-c^*_j$ and $M_j:=\ECF_j-p_j$. The $z_j$ are independent, because they are functions of the increments in disjoint blocks. In block $j$ the cosines $\cos(UY_{j,m})$ are i.i.d., bounded by one, with mean $p_j$ and variance $\sigma_j^2$, so $\E|M_j|^r\le C_rk^{-r/2}$. On $G_j:=\{|M_j|\le p_j/2\}$ the floor is inactive and
\[
z_j=-\frac1x\log\Big(1+\frac{M_j}{p_j}\Big)=e_j+Q_j,\qquad e_j:=-\frac{M_j}{xp_j},\qquad|Q_j|\le\frac{M_j^2}{xp_j^2};
\]
moreover $\Prb(G_j^c)\le2e^{-ck}$ by Hoeffding's inequality, and $|z_j|\le C$ everywhere, since $\chat_j\in[0,A+1+x^{-1}\log4]$. Since $\E e_j=0$ and $\E e_j^2=\sigma_j^2/(mx^2p_j^2)$, this gives, for $r\le4$,
\[
\E|z_j|^r\le Ck^{-r/2},\qquad|\E z_j|\le Ck^{-1},\qquad\Big|\E z_j^2-\frac{\sigma_j^2}{mx^2p_j^2}\Big|\le Ck^{-3/2},
\]
the last because $|z_j^2-e_j^2|\le C(|M_j|^3+M_j^4)$ on $G_j$. On $G_j$, $\widehat V_j=S_j/(mx^2\ECF_j^2)$ with $S_j\in[0,1]$, $\E S_j=\sigma_j^2(1-1/m)$ and $|\ECF_j^{-2}-p_j^{-2}|\le C|M_j|$. Since moreover $0\le\widehat V_j\le C/k$ everywhere, these bounds give
\[
\Big|\E\widehat V_j-\frac{\sigma_j^2}{mx^2p_j^2}\Big|\le Ck^{-3/2},\qquad\E\widehat V_j^2\le Ck^{-2}.
\]

\emph{Decomposition.} Since $\chat_j=c^*_j+z_j$,
\[
\widehat\VoV-\VoV=S_n+\underbrace{3\sum_{j=0}^{N-2}(c^*_{j+1}-c^*_j)(z_{j+1}-z_j)}_{T}+\underbrace{\frac32\sum_{j=0}^{N-2}\big[(z_{j+1}-z_j)^2-\widehat V_j-\widehat V_{j+1}\big]}_{T'} .
\]
\emph{The cross term.} $T=3\sum_{j<N}w_jz_j$ with deterministic $|w_j|\le2d_nR$. By independence, $\E\big(\sum_jw_j(z_j-\E z_j)\big)^2\le4d_n^2R^2NCk^{-1}\le CB_n^2$, and $|\sum_jw_j\E z_j|\le2d_nRNCk^{-1}\le CB_n$. Hence $T=O_\Prb(B_n)$.

\emph{The noise term.} Expanding the squares,
\[
\tfrac23T'=\sum_{j=1}^{N-1}(z_j^2-\widehat V_j)+\sum_{j=0}^{N-2}(z_j^2-\widehat V_j)-2\sum_{j=0}^{N-2}z_jz_{j+1}.
\]
The summands $z_j^2-\widehat V_j$ are independent, with means at most $Ck^{-3/2}$ and variances at most $Ck^{-2}$, so each of the first two sums has mean at most $CNk^{-3/2}$ and standard deviation at most $CN^{1/2}k^{-1}$, both of order $n^{-1/4}$. The products $z_jz_{j+1}$ have means $\E z_j\E z_{j+1}=O(k^{-2})$ and form a $1$-dependent sequence with variances at most $\E z_j^2z_{j+1}^2\le Ck^{-2}$, so their sum is $O(Nk^{-2})+O_\Prb(N^{1/2}k^{-1})=O_\Prb(n^{-1/4})$. Hence $T'=O_\Prb(n^{-1/4})$, and
\[
\widehat\VoV-\VoV=S_n+O_\Prb\big(n^{-1/4}\vee B_n\big).
\]

\emph{A positive target, $\beta>3/2$.} Let $d:=\min\{1/4,1-A^{-1}\}$, $c_t:=1+d\tanh B_t$, $s'=b=0$, $\rho=0$, with $W$ independent of $B$, and keep the compensator above. The coefficients satisfy the bounds of $\Thz(A)$, $q=d^2\operatorname{sech}^4B$ and $\varkappa=0$, and \condR\ holds, as in the model with non-trivial events of Section~\ref{up:sec:tc}. Hence the model lies in $\Throu^+(\beta,R,A)$, and $\VoV=d^2\int_0^1\operatorname{sech}^4(B_t)\,dt>0$ almost surely. Conditionally on $B$ the increments of $X$ are independent, and the pair $(j,m)$ has $\E[\cos(UY_{j,m})\mid B]=e^{-x(v_{j,m}+d_n\lambda_j)}$ with $v_{j,m}:=\frac n2\int_{\text{pair }(j,m)}c_t\,dt$. Hence
\[
p_j:=\E[\ECF_j\mid B]=e^{-x(\tilde c_j+d_n\lambda_j)},\qquad \tilde c_j:=-\frac1x\log\Big(\frac1m\sum_me^{-xv_{j,m}}\Big),
\]
and by Jensen's inequality and Hoeffding's lemma, as in the proof of Lemma~\ref{up:lem:logECF}, $|\tilde c_j-\bar c_j|\le x\,\mathrm{osc}_j^2/2$. We write $\chat_j=\tilde c_j+d_n\lambda_j+z_j$. Conditionally on $B$ the $z_j$ are independent and satisfy the bounds above with constants that do not depend on $B$, except that $\E[S_j\mid B]$ contains in addition the empirical variance of the conditional means of the cosines, which is at most $C\mathrm{osc}_j^2$ and therefore adds at most $Ck^{-1}\mathrm{osc}_j^2$ to the bias of $\widehat V_j$ and $CNk^{-1}\E\,\mathrm{osc}_j^2\le Ch$ to $T'$. With $\delta$ denoting forward differences in $j$,
\begin{multline*}
\widehat\VoV-\VoV=S_n+3\sum\delta(d_n\lambda)_j\,\delta \tilde c_j+\Big[\frac32\sum(\delta \tilde c_j)^2-\VoV\Big]\\
+3\sum\delta(d_n\lambda)_j\,\delta z_j+3\sum\delta \tilde c_j\,\delta z_j+T'.
\end{multline*}
By Lemma~\ref{up:lem:discVoV}, \condR\ and $\E\sum_j\mathrm{osc}_j^4\le CNh^2$, the bracket is $O_\Prb(\sqrt h)$ and $\sum(\delta \tilde c_j)^2=O_\Prb(1)$, so the second term is $O_\Prb(S_n^{1/2})$ by Cauchy--Schwarz. The fourth term is $O_\Prb(B_n)$ and $T'=O_\Prb(n^{-1/4}+h)$, as above, conditionally on $B$. In the fifth term the weights $\delta\tilde c_{j-1}-\delta \tilde c_j$ are $B$-measurable, and the term's conditional variance is at most $Ck^{-1}\sum_j(\delta \tilde c_j)^2$ and its conditional mean at most $Ck^{-1}\sum_j|\delta \tilde c_j|$, so it is $O_\Prb(k^{-1}N\sqrt h)=O_\Prb(n^{-1/4})$. Hence $\widehat\VoV-\VoV=S_n+O_\Prb(S_n^{1/2}+1)$, and $(\widehat\VoV-\VoV)/S_n\to1$ in probability since $S_n\to\infty$ for $\beta>3/2$. \qed

\subsection{Proof of Theorem~3.5 (upper bound)}\label{up:sec:reg}

Let $h=n^{-1/2}$, so that $\sigma_n^2=n^{-1/2}$ and $\sigma_n^2/h=1$. Since $\Threg\subset\Throu$, Lemma~\ref{up:lem:decomp} applies with $\bar\varrho_n=C\sqrt\Delta$.

\emph{The bias is an It\^o process.} By Lemma~\ref{up:lem:symbol}, the function $f:=(1-\cos Uy)/(2U^\beta)$ satisfies $|f|\le|y|^\beta\wedge1$. By Definition~2.1(c), the process
\[
t\mapsto\mathfrak b_t:=2g_{\nu_t}(U)/U^2=4U^{\beta-2}\nu_t(f)
\]
is a real It\^o process with coefficients bounded by $4AU^{\beta-2}\le C\bar B_n$, and $\mathfrak b_{j,m}=\mathfrak b_{s_{j,m}}$. Hence:
\begin{itemize}
\item $\delta\bar{\mathfrak b}_j=\frac2k\sum_m(\mathfrak b_{s_{j,m}+h}-\mathfrak b_{s_{j,m}})$ satisfies $\E(\delta\bar{\mathfrak b}_j)^2\le C\bar B_n^2h$, and the same holds for $\bar{\mathfrak b}_{j+1}-\bar{\mathfrak b}_{j-1}$.
\item $\E\omega_j^p\le C_p\bar B_n^ph^{p/2}$ by BDG, and likewise for $\omega'_j$.
\end{itemize}

\emph{The other parts of $\chi_j$.} We have $\E(\iota_j^2+d_j^2+\tilde\varrho_j^2)\le C(\Delta+h^2)$.

\emph{Conclusion.} Collecting,
\[
\bar D_\chi\le C\big(\bar B_n^2+N(\Delta+h^2)\big)\le C(\bar B_n^2+n^{-1/2}),\qquad\bar D_r\le Cn^{-1/2},
\]
\[
K_n\le C\Delta/h=Cn^{-1/2},\qquad\Upsilon_n\le Cn^{-1/4},\qquad\Gamma_n\le C(n^{-1/4}+\bar B_n).
\]
Propositions~\ref{up:prop:VoV} and~\ref{up:prop:Lev} give the error $O_{\Prb}(n^{-1/4}+\bar B_n)$, with $\bar B_n\asymp n^{-1/2}\vee n^{-(2-\beta)/2}$, for $\Lev$ on $\Threg$ and for $\VoV$ on $\Threg\cap\condR$. Since $\bar B_n\le Cn^{-1/4}$ if and only if $\beta\le3/2$, the rate is $n^{-1/4}$ for $\beta\le3/2$, and for $\beta>3/2$ it is $n^{-(2-\beta)/2}=\epsn(\log n)^{(2-\beta)/2}$. \qed

\subsection{Proof of Theorem~3.6 (upper bound)}\label{up:sec:levy}

Here $\nu_{s_p}=\nu$ for all $p$, so $\mathfrak b_p\equiv\mathfrak b:=2g_\nu(U)/U^2$ is a deterministic constant, and $\omega_j=\omega'_j=0$. We take $h=n^{-1/2}$, $\zeta_*:=\mathfrak b$, and $\chi_j:=\iota_j+d_j+\tilde\varrho_j$, so that~\eqref{up:eq:gen} holds on $\Omega_n$.

Since $\Xi_p=J^{(2)}_n=0$, we have $\bar\varrho_n\le C\sqrt\Delta$ and $K_n\le C\Delta/h$. Hence
\[
\bar D_\chi\le CN(\Delta+h^2)\le Cn^{-1/2},\qquad\bar D_r\le Cn^{-1/2},
\]
\[
\Upsilon_n\le C(\sqrt h+\sqrt\Delta),\qquad\Gamma_n\le C(n^{-1/4}+\sqrt\Delta).
\]
In $\Gamma_n$ the constant $\mathfrak b$ is absorbed by $\zeta_*$, and in $\Upsilon_n$ the jump bias enters only through $\omega_j,\omega'_j$, which vanish. Therefore all terms are $\le Cn^{-1/4}$ for every $\beta<2$ and every fixed $x>0$, which gives $\widehat\Lev-\Lev=O_{\Prb}(n^{-1/4})$ on $\ThLevy$, and $\widehat\VoV-\VoV=O_{\Prb}(n^{-1/4})$ on $\ThLevy\cap\condR$. The constants are uniform over $x$ in compact subsets of $(0,\infty)$. \qed

\subsection{Proof of Proposition~3.7}\label{up:sec:tc}

\paragraph*{Setting}
In $\ThTC$, $\nu_t=(c_t/\bar c)\bar\nu$, and replacing $(\bar c,\bar\nu)$ by $(1,\bar\nu/\bar c)$ we may take $\bar c=1$, so that $\nu_t=c_t\bar\nu$ and $\BG{\bar\nu}\le RA$. The class $\ThTC$ is contained in $\Threg(\beta,R,A\vee RA^2)$, since $\nu_t(f)=c_t\bar\nu(f)$ satisfies Definition~2.1(c). Hence Lemma~\ref{up:lem:spot}(b) gives $\bar\varrho_n\le C\sqrt\Delta$, and $J^{(2)}_n\le CU^{\beta\vee1}\sqrt\Delta$.

\paragraph*{Multiplicative bias}
We have
\[
\mathfrak b_p=c_{s_p}\cdot2g_{\bar\nu}(U)/U^2=\upsilon_nc_{s_p},\qquad\upsilon_n:=2g_{\bar\nu}(U)/U^2\in[0,4RAU^{\beta-2}],
\]
so that $c^\sharp_p=(1+\upsilon_n)c_{s_p}$ exactly. Likewise $c^{\sharp\prime}_p=(1+\upsilon'_n)c_{s_p}$ at $2U$. Consequently:
\begin{itemize}
\item $\omega_j=\upsilon_n\max_m|c_{s_{j,m}}-c_{jh}|\le\upsilon_n\,\mathrm{osc}_j$, and $\omega'_j\le\upsilon'_n\,\mathrm{osc}_j$.
\item $\bar{\mathfrak b}_j=\upsilon_n(\bar c_j+\iota_j)$.
\item The numbers $c^\sharp_{j,m}$ lie in an interval of length $\le2(1+\upsilon_n)\mathrm{osc}_j$, so $|d_j|\le Cx\,\mathrm{osc}_j^2$.
\item $\Prb(x\omega_j>1/32\mid\cF_{jh})\le\Prb(\mathrm{osc}_j>1\mid\cF_{jh})\le C_ph^{p/2}$ for $n\ge n_0$.
\end{itemize}
Lemma~\ref{up:lem:decomp} gives, on $G_j$,
\begin{equation}\label{up:eq:tcdecomp}
\chat_j=(1+\upsilon_n)\bar c_j+\chi'_j+e_j+r_j,\qquad\chi'_j:=(1+\upsilon_n)\iota_j+d_j+\tilde\varrho_j .
\end{equation}
\emph{In $\ThTC$, $\bar B_n$ enters none of the error terms.} Indeed:
\begin{itemize}
\item $\E\chi_j'^2\le C(\Delta+h^2)$.
\item $\E\omega_j^4\le C\bar B_n^4h^2$.
\item Lemma~\ref{up:lem:Vhat} gives
\begin{equation}\label{up:eq:tcUps}
\Upsilon^{\rm TC}_n\le C\frac{\sigma_n^2}h\big(\sqrt h+\sqrt\Delta\big).
\end{equation}
\item The proof of Lemma~\ref{up:lem:decomp}(h), with $\bar{\mathfrak b}_j$ absorbed into $(1+\upsilon_n)\bar c_j$, gives
\begin{equation}\label{up:eq:tcGamma}
\Gamma^{\rm TC}_n:=\sup_j\operatorname*{ess\,sup}\E\big[|\chat_j-(1+\upsilon_n)c_{jh}|\,\big|\,\cF_{jh}\big]\le C(\sqrt h+\sigma_n).
\end{equation}
\end{itemize}
With $h\asymp n^{-1/2}$, both~\eqref{up:eq:tcUps} and~\eqref{up:eq:tcGamma} are $\le Cn^{-1/4}$ for every $\beta<2$.

\paragraph*{Raw functionals and the ratio}
We apply Propositions~\ref{up:prop:VoV} and~\ref{up:prop:Lev} with $\zeta=(1+\upsilon_n)c$, $\zeta_*=0$, $\Upsilon_n=\Upsilon^{\rm TC}_n$ and $\Gamma_n=\Gamma^{\rm TC}_n$. The process $\zeta$ has uniformly bounded coefficients and satisfies~\condR{} with constant $(1+C\bar B_n)^2A$. Moreover $\bar D_{\chi'}\le Cn^{-1/2}$, $\bar D_r\le Cn^{-1/2}$ and $K_n\le C\Delta/h$. Hence
\begin{equation}\label{up:eq:tcraw}
\widehat\VoV=(1+\upsilon_n)^2\VoV+O_{\Prb}(n^{-1/4}),\qquad\widehat\Lev=(1+\upsilon_n)\Lev+O_{\Prb}(n^{-1/4}).
\end{equation}
Since $\upsilon_n\le CU^{\beta-2}$, this gives the Theorem~3.5 rate $n^{-1/4}\vee n^{-(2-\beta)/2}$ for raw $\VoV$ and $\Lev$, and the matching lower bound over $\ThTC$ is proved in Section~\ref{app:lower}.

\emph{No deterministic lower bound.} No model in $\Thz(A)$ has $\VoV\ge v_0$ almost surely for a constant $v_0>0$, and a fortiori none has $q\ge q_0>0$. Indeed, $M_t:=c_t-c_0-\int_0^ta_r\,dr$ is a continuous local martingale with $M_0=0$, $|M_t|\le K:=2A$ and $\qv M_1=\VoV$. If $\VoV\ge v_0$ almost surely, we take $\lambda:=4K/v_0$. The local martingale $Z:=\exp(\lambda M-\lambda^2\qv M/2)$ is bounded by $e^{\lambda K}$, hence a martingale with $\E Z_1=1$, whereas $Z_1\le\exp(\lambda K-\lambda^2v_0/2)=\exp(-4K^2/v_0)<1$ almost surely. The ratio is therefore treated on the event $\{\VoV\ge v_0\}$. As $v_0\downarrow0$ the events $\{\VoV\ge v_0\}$ increase to $\{\VoV>0\}$, on which the ratio is defined.

\emph{A model with non-trivial events.} Let $d:=\min\{1/4,1-A^{-1}\}$, $c_t:=1+d\tanh B_t$, $s'\equiv0$, $b\equiv0$, $\rho\equiv\rho_0$ with $|\rho_0|\le\bar\rho$, and $\nu_t:=c_t\bar\nu$ with $\bar\nu\ge0$, $\BG{\bar\nu}\le R/2$ and $\bar\nu(\{|x|>1\})\le A/2$. By It\^o's formula $a=-d\operatorname{sech}^2B\tanh B$ and $s=d\operatorname{sech}^2B$, so $|a|,|s|\le d\le A$ and $c\in[1-d,1+d]\subset[A^{-1},A]$. Moreover, $\nu_t$ is predictable, $\BG{\nu_t}\le R$ and $\nu_t(\{|x|>1\})\le A$. The densities $q=d^2\operatorname{sech}^4B$ and $\varkappa=\rho_0d\sqrt c\operatorname{sech}^2B$ are functions of $B_t$ with Lipschitz constants at most $1.2d^2$ and $1.1d$, because $\sup_y\operatorname{sech}^4y\,|\tanh y|<0.29$, $\sup_y\operatorname{sech}^2y\,|\tanh y|<0.39$ and $d\le1/4$. Hence $\E|q_t-q_u|^2+\E|\varkappa_t-\varkappa_u|^2\le(1.44d^4+1.21d^2)|t-u|\le A|t-u|$, and the model lies in $\ThTC^+(\beta,R,A)$ with $\bar c=1$. Its target is $\VoV=d^2\int_0^1\operatorname{sech}^4(B_t)\,dt\in(0,d^2]$, and $\VoV\ge d^2\operatorname{sech}^4M$ on $\{\sup_{t\le1}|B_t|\le M\}$. Consequently $\Prb(\VoV\ge v_0)>0$ for every $v_0<d^2$, and $\Prb(\VoV\ge v_0)\to1$ as $v_0\downarrow0$.

\emph{Risk on the event.} By~\eqref{up:eq:tcraw},
\[
\widehat\Lev=(1+\upsilon_n)\Lev+E^L_n,\qquad\widehat\VoV=(1+\upsilon_n)^2\VoV+E^V_n,\qquad E^L_n,E^V_n=O_{\Prb}(n^{-1/4})
\]
uniformly over $\ThTC^+$. Fix $v_0>0$, let $n\ge n_0$ with $n^{-1/4}\le v_0/2$ and $\upsilon_n\le1$, and put $\Omega''_n:=\{\VoV\ge v_0,\ |E^V_n|\le v_0/2\}$. Then $\Prb(\{\VoV\ge v_0\}\setminus\Omega''_n)\le\Prb(|E^V_n|>v_0/2)\to0$ uniformly. On $\Omega''_n$ we have $V':=(1+\upsilon_n)^2\VoV\ge v_0$ and $\widehat\VoV\ge v_0/2\ge n^{-1/4}$, so the floor is inactive, and since $\Lev/\sqrt\VoV=(1+\upsilon_n)\Lev/\sqrt{V'}$,
\[
\frac{\widehat\Lev}{\sqrt{\widehat\VoV\vee n^{-1/4}}}-\frac{\Lev}{\sqrt\VoV}=\frac{E^L_n}{\sqrt{\widehat\VoV}}+(1+\upsilon_n)\Lev\Big(\frac1{\sqrt{\widehat\VoV}}-\frac1{\sqrt{V'}}\Big).
\]
The factor $1+\upsilon_n$ has cancelled. By $|y^{-1/2}-y'^{-1/2}|\le|y-y'|/(2\min\{y,y'\}^{3/2})$, $|\Lev|\le A^{3/2}$ and $1+\upsilon_n\le2$, the right-hand side is at most $(2/v_0)^{1/2}|E^L_n|+(2A/v_0)^{3/2}|E^V_n|$ on $\Omega''_n$. Hence, for every $v_0>0$,
\[
\lim_{M\to\infty}\limsup_{n\to\infty}\sup_{\ThTC^+(\beta,R,A)}\Prb\Big(\Big|\frac{\widehat\Lev}{\sqrt{\widehat\VoV\vee n^{-1/4}}}-\frac{\Lev}{\sqrt\VoV}\Big|>Mn^{-1/4},\ \VoV\ge v_0\Big)=0 .
\]
\paragraph*{Log-volatility}
The process $\zeta=\log c$ is a continuous It\^o process with bounded coefficients, with $q^\zeta=q/c^2$ and $\varkappa^\zeta=\varkappa/c$. If $(q,\varkappa)$ satisfy~\eqref{up:eq:R}, so do $(q^\zeta,\varkappa^\zeta)$, with a constant depending on $A$, by $A^{-1}\le c\le A$ and $\E|c_t-c_u|^2\le C|t-u|$.

\emph{The event $\Omega'_n$.} On $G_j$ alone we only have $|e_j|\le C/x$, which need not be small. Fix $\delta_0=\delta_0(A,R,x)>0$ and put
\[
\Omega'_n:=\Omega_n\cap\bigcap_j\big\{|M_j|\le\delta_0,\ \mathrm{osc}_j\le\delta_0\big\}.
\]
By Markov's inequality, Lemma~\ref{up:lem:decomp}(a) and BDG,
\[
\Prb(\Omega_n\setminus\Omega'_n)\le N\big(C\delta_0^{-4}k^{-2}+C\delta_0^{-6}h^3\big)\to0 .
\]
On $\Omega'_n$, by~\eqref{up:eq:tcdecomp} and the bounds of Lemma~\ref{up:lem:logECF},
\[
|\chat_j-(1+\upsilon_n)\bar c_j|\le C_2\delta_0+C\bar\varrho_n .
\]
Here $C_2$ does not depend on $\delta_0\le1$, since $|\iota_j|\le\mathrm{osc}_j$, $|d_j|\le C\mathrm{osc}_j^2$, $|e_j|\le C|M_j|$ and $|r_j|\le C(|M_j|+M_j^2)$. We choose $\delta_0:=1\wedge(4AC_2)^{-1}$, so that the right-hand side is $\le(2A)^{-1}$ for $n\ge n_0$. Hence, on $\Omega'_n$, the floor in $\log_*$ is inactive, since $\chat_j\ge A^{-1}-(2A)^{-1}$. Moreover
\[
y_j:=\frac{\chi'_j+e_j+r_j}{(1+\upsilon_n)\bar c_j}\quad\text{satisfies}\quad|y_j|\le\frac12 .
\]

\emph{Decomposition.} Let $\overline{\log c}_j$ be the block average of $\log c$ and $\lambda_j:=\log\bar c_j-\overline{\log c}_j$. By Taylor's formula $|\lambda_j|\le C\,\mathrm{osc}_j^2$. On $\Omega'_n$,
\[
\widehat\zeta_j=\overline{\log c}_j+\log(1+\upsilon_n)+\chi''_j+\tilde e_j+r''_j,
\]
with
\begin{gather*}
\tilde e_j:=\frac{e_j}{(1+\upsilon_n)c_{jh}},\qquad\chi''_j:=\lambda_j+\frac{\chi'_j}{(1+\upsilon_n)\bar c_j}+\big(\log(1+y_j)-y_j\big),\\
r''_j:=\frac{e_j}{1+\upsilon_n}\Big(\frac1{\bar c_j}-\frac1{c_{jh}}\Big)+\frac{r_j}{(1+\upsilon_n)\bar c_j}.
\end{gather*}
These terms satisfy the following.
\begin{itemize}
\item $\tilde e_j$ is $e_j$ times an $\cF_{jh}$-measurable factor bounded by $A$, so it satisfies Lemma~\ref{up:lem:decomp}(a), and Lemma~\ref{up:lem:Kn} applies with $\zeta=\log c$ and gives $K_n\le C\Delta/h$.
\item We have $|\log(1+y)-y|\le y^2$ for $|y|\le1/2$, and $\E y_j^4\le C(\E\chi_j'^4+\sigma_n^4+\E[r_j^2\mathbf 1_{\Omega'_n}])$, because $|r_j|\le C$ on $\Omega'_n$. Therefore
\[
\bar D_{\chi''}\le CN\big(h^2+\Delta+\sigma_n^4+\E[r_j^2\mathbf 1_{\Omega'_n}]\big)\le Cn^{-1/2}.
\]
\item $\bar D_{r''}\le CN\big(\sigma_n^2h+\E[r_j^2\mathbf 1_{\Omega'_n}]\big)\le Cn^{-1/2}$.
\item The variance $\tilde V_j:=\E[\tilde e_j^2\mid\cF_{jh}]=V_j/((1+\upsilon_n)c_{jh})^2$ is estimated by $\widehat V_j/(\chat_j\vee(2A)^{-1})^2$, which equals $\widehat V_j/\chat_j^2$ on $\Omega'_n$. Since $(1+\upsilon_n)c_{jh}\ge A^{-1}$, the map $y\mapsto y\vee(2A)^{-1}$ is $1$-Lipschitz and fixes $(1+\upsilon_n)c_{jh}$, and $y\mapsto y^{-2}$ is $16A^3$-Lipschitz on $[(2A)^{-1},\infty)$, the error satisfies, everywhere,
\[
\Big|\frac{\widehat V_j}{(\chat_j\vee(2A)^{-1})^2}-\tilde V_j\Big|\le C|\widehat V_j-V_j|+C\sigma_n^2\,|\chat_j-(1+\upsilon_n)c_{jh}| .
\]
By~\eqref{up:eq:tcUps} and~\eqref{up:eq:tcGamma}, its sum over $j$ has expectation at most
\[
C\Upsilon^{\rm TC}_n+C\frac{\sigma_n^2}h\Gamma^{\rm TC}_n\le C\frac{\sigma_n^2}h(\sqrt h+\sigma_n)\le Cn^{-1/4}.
\]
This is the bound that fails for $\beta>3/2$ if the generic $\Upsilon_n$ and $\Gamma_n$, which contain $\bar B_n$, are used.
\item $\log_*$ is $2A$-Lipschitz on $[(2A)^{-1},\infty)$, and $(1+\upsilon_n)c_{jh}\ge A^{-1}$. Hence $\E[|\widehat\zeta_j-\log(1+\upsilon_n)-\log c_{jh}|\mid\cF_{jh}]\le2A\,\Gamma^{\rm TC}_n\le Cn^{-1/4}$.
\end{itemize}
Proposition~\ref{up:prop:VoV} (on $\ThTC\cap\condR$) and Proposition~\ref{up:prop:Lev} (on $\ThTC$, without~\condR) now give
\[
\widehat{\qv{\log c}}-\qv{\log c}_1=O_{\Prb}(n^{-1/4}),\qquad\widehat{\qv{X,\log c}}-\qv{X,\log c}_1=O_{\Prb}(n^{-1/4}).
\]
The additive constant $\log(1+\upsilon_n)$ cancels in all differences. \qed

\subsection{Proof of Proposition~3.10, and the overlapping-window estimator}\label{up:sec:liu}

\paragraph*{Model and estimator}
We work in the model of \cite{liu2025ecf}, with jumps $\int\gamma_{s-}\,dL_s+J'$ under their Assumptions~1--2. Specifically:
\begin{itemize}
\item $L$ is a symmetric L\'evy process with L\'evy measure $F_L$ and tail functions $\bar F^\pm$ satisfying their~(11): $|\bar F^\pm(y)-y^{-\beta}|\le f(y)$ on $(0,1]$, where $f$ is decreasing with $\int_0^1y^{r_f-1}f(y)\,dy<\infty$ for some $r_f\in[0,1)$.
\item $J'$ is given by their~(4), with Poisson coordinate $z$, intensity measure $dt\otimes\lambda'(dz)$ and jump coefficient $\delta(t,z)$. Its jump compensator $\nu'_t$ is the image of $\lambda'$ under $z\mapsto\delta(t,z)$, and $J'$ has index $r\le1$.
\item $\gamma$ satisfies their~(9), $\E(\gamma_t-\gamma_u)^2\le A|t-u|$.
\item $\sigma$ is the continuous It\^o semimartingale of their~(6), driven by $(B,B')$, so by their~(7) $c=\sigma^2$ satisfies~(2.2) with $a=2\sigma\tilde b+\tilde\sigma^2+\tilde\sigma'^2$, $s=2\sigma\tilde\sigma$ and $s'=2\sigma\tilde\sigma'$.
\item $b,\sigma,\tilde b,\tilde\sigma,\tilde\sigma',\gamma$ and $\delta$ are bounded by $A$, $\int(|y|^r\wedge1)\,\nu'_t(dy)\le A$ for all $t$, and $c\ge A^{-1}$.
\end{itemize}
Their $X$ and $\sigma$ are driven by the same Brownian motion, i.e.\ $\rho\equiv1$, which is allowed since our upper-bound proofs do not use $\bar\rho<1$.

We write $\nu_t=\nu^L_t+\nu'_t$ for the jump compensator of $X$, where $\nu^L_t$ is the image of $F_L$ under $y\mapsto\gamma_ty$.

\emph{Drift convention.} Their~(1) and~(4) truncate the jumps of $L$ and $J'$ in the Poisson coordinate, at $|z|\le1$, while~(2.1) truncates the jump sizes of $X$, at $|y|\le1$. For the $L$-part the change of truncation alters the drift by $\int\gamma_tz(\mathbf 1_{\{|z|\le1\}}-\mathbf 1_{\{|\gamma_tz|\le1\}})\,F_L(dz)=0$, because $F_L$ is symmetric and the integrand is odd and supported in a bounded set away from zero. For the $J'$-part it alters the drift by the integral below, so that the drift of $X$ in~(2.1) is
\begin{equation}\label{up:eq:liudrift}
b^X_t=b_t+\int\delta(t,z)\big(\mathbf 1_{\{|z|>1\}}-\mathbf 1_{\{|\delta(t,z)|>1\}}\big)\,\lambda'(dz).
\end{equation}
The integrand in~\eqref{up:eq:liudrift} equals $\delta$ on $\{|z|>1,\ |\delta|\le1\}$, equals $-\delta$ on $\{|z|\le1,\ |\delta|>1\}$, and vanishes elsewhere. On the first set $|\delta|\le|\delta|^r\wedge1$ because $r\le1$, and on the second $|\delta|\le A$. Hence
\[
|b^X_t-b_t|\le\int(|y|^r\wedge1)\,\nu'_t(dy)+A\,\nu'_t(\{|y|>1\})\le A+A^2 .
\]
Together with $|a|\le4A^2$, $|s|,|s'|\le2A^2$, $A^{-1}\le c\le A^2$ and $\nu_t(\{|y|>1\})\le F_L(\{|y|>1/A\})+A$, this shows that the model lies in $\Thz(A')$, except for $\rho\equiv1$, with
\begin{equation}\label{up:eq:liuA}
A':=\max\big\{4A^2,\ A+F_L(\{|y|>1/A\})\big\}.
\end{equation}

The estimator is~\eqref{up:eq:Levhat}, with fixed $x=u^2$ (so $U=u/\sqrt\Delta$) and $h=n^{-1/2}$. Its floor is $\underline\varphi_x=\frac14e^{-x(A'+1)}$, with $A'$ of~\eqref{up:eq:liuA} in place of $A$, since $A'$ bounds $c$. It is a block version of their plug-in estimator~(20), with a clipped outer increment, symmetrised pairs $Y_p$ in the ECF, and the floor $\underline\varphi_x$ in place of $1/\sqrt{k_n}$. Proposition~3.10 concerns this block version, and Proposition~\ref{up:prop:liubias} below concerns~(20) itself.

The measure $\nu^L_t$ is not in $\Throu(\beta)$, because $\int(|y|^\beta\wedge1)F_L(dy)=\infty$, so we argue directly through
\[
G(u):=\int_{0<|y|\le1}(1-\cos uy)\,F_L(dy).
\]

\emph{Step 1: properties of $G$.} By symmetry, $\psi_{\nu^L_t}(u)$ is real:
\[
\psi_{\nu^L_t}(u)=-G(u\gamma_t)-G_{>1}(u\gamma_t),
\]
where
\[
G_{>1}(u):=\int_{|y|>1}(1-\cos uy)F_L(dy)\in[0,2F_L(\{|y|>1\})].
\]
Also
\[
G'(u)=2\int_{(0,1]}y\sin(uy)\,F^+(dy),\qquad|G'(u)|\le2\int_{(0,1]}\phi\,dF^+,
\]
with $\phi(y):=y\min(1,|u|y)$. We integrate by parts against $\bar F^+$, using
\begin{itemize}
\item $\bar F^+(y)\le y^{-\beta}+f(y)$,
\item $y^2\bar F^+(y)\to0$ as $y\downarrow0$, because $yf(y)\le\int_0^yf\to0$ for decreasing integrable $f$,
\item $0\le\phi'\le2|u|y$ on $(0,1/|u|)$ and $\phi'=1$ on $(1/|u|,1)$,
\item $|u|\int_0^{1/|u|}yf(y)\,dy\le|u|^{r_f-1}\int_0^1y^{r_f-1}f\le C$ for $|u|\ge1$.
\end{itemize}
This gives, for all $u$,
\[
|G'(u)|\le C\big(1+|u|^{(\beta-1)\vee0}\ell(u)\big),\qquad\ell(u):=\log(2+|u|)\mathbf 1_{\{\beta=1\}}+\mathbf 1_{\{\beta\ne1\}},
\]
and in the same way $0\le G(u)\le C(1+|u|^{\beta\vee r_f})$.

\emph{Step 2: the bias.} Since $g_m$ is linear in $m$, the bias of Lemma~\ref{up:lem:spot} splits as $\mathfrak b_p=\mathfrak b^L_{s_p}+\mathfrak b'_{s_p}$, where
\[
\mathfrak b^L_t:=\frac2{U^2}\,g_{\nu^L_t}(U)=\frac2{U^2}\,(G+G_{>1})(U\gamma_t),\qquad\mathfrak b'_t:=\frac2{U^2}\,g_{\nu'_t}(U).
\]
$\mathfrak b^L$ is the jump bias due to the locally stable component. Since $|\gamma|\le A$ and $r_f<1$, Step~1 gives $0\le\mathfrak b^L_t\le C\bar B_n$. Its small-jump part $\mathfrak b^{L,\le}_t:=2G(U\gamma_t)/U^2$ satisfies
\[
|\mathfrak b^{L,\le}_t-\mathfrak b^{L,\le}_u|\le\frac2U\sup_{|v|\le AU}|G'(v)|\,|\gamma_t-\gamma_u|\le C\bar B_n\,\ell(U)\,|\gamma_t-\gamma_u|,
\]
and the remainder $\mathfrak b^L_t-\mathfrak b^{L,\le}_t=2G_{>1}(U\gamma_t)/U^2$ lies in $[0,4F_L(\{|y|>1\})U^{-2}]$. By Lemma~\ref{up:lem:symbol} with index $r$, $0\le\mathfrak b'_t\le4AU^{r-2}\le CU^{-1}$. The parts $\mathfrak b^L-\mathfrak b^{L,\le}$ and $\mathfrak b'$ are thus rough-type biases of level $\le Cn^{-1/2}$.

\emph{Step 3: the remainder $\varrho_p$.}
\begin{itemize}
\item \emph{A.s.\ bound.} By Step~1, $|\psi_{\nu^L_q}(\pm U)-\psi_{\nu^L_s}(\pm U)|\le C(1+U^{\beta\vee r_f})$. By Lemma~\ref{up:lem:symbol}, $|\psi_{\nu'_q}(\pm U)|\le CU$. For $n\ge n_0$, Step~2 gives $c^\sharp_p\le A'+1$, so $e^{xc^\sharp_p}\le e^{x(A'+1)}$ in Lemma~\ref{up:lem:spot}(b). Hence $\Xi_p\le CU^{\beta\vee1}\Delta\to0$, and $\varrho^*_j\le\bar\varrho_n:=CU^{\beta\vee1}\Delta+C\sqrt\Delta\le C\bar B_n$. The hypothesis of Lemma~\ref{up:lem:pair} holds with $K_n=C(1+U^{\beta\vee1})$.
\item \emph{$L^2$ bound.} For the $\nu'$ part we use the a.s.\ bound $\Delta\cdot CU=C\sqrt{x\Delta}$. For the $\nu^L$ part,
\[
\psi_{\nu^L_q}(\pm U)-\psi_{\nu^L_s}(\pm U)=-\big[G(U\gamma_q)-G(U\gamma_s)\big]-\big[G_{>1}(U\gamma_q)-G_{>1}(U\gamma_s)\big].
\]
Step~1 and~(9) give $\E|G(U\gamma_q)-G(U\gamma_s)|^2\le C(U^{\beta\vee1}\ell(U))^2\Delta$ for $|q-s|\le2\Delta$. The second bracket has modulus at most $2F_L(\{|y|>1\})$ a.s., by Step~1, so it contributes at most $C\Delta$ to $\Xi_p$, which is absorbed in the bound for the $\nu'$ part. Hence
\[
\E\varrho_p^2\le C\Delta\big(1+(U^{\beta\vee1}\Delta\,\ell(U))^2\big)\le C\Delta,
\]
since $U^{\beta\vee1}\Delta\,\ell(U)\le C\bar B_n\ell(U)\to0$. Thus $\E(\varrho^{\rm av}_j)^2\le C\Delta$, and $\E(\varrho^{\rm av}_j)^4\le\bar\varrho_n^2\,C\Delta$.
\end{itemize}
Lemma~\ref{up:lem:decomp}(f) was stated with unconditional moments, so only these unconditional bounds and the a.s.\ bound $\bar\varrho_n$ are used.

\emph{Step 4: collecting.} Let $\bar{\mathfrak b}^{L,\le}_j$ be the block average of the $\mathfrak b^{L,\le}_{s_{j,m}}$. By Step~2 and~(9), $\E(\bar{\mathfrak b}^{L,\le}_{j+1}-\bar{\mathfrak b}^{L,\le}_{j-1})^2\le C(\bar B_n\ell(U))^2h$. The rough-type parts of $\mathfrak b_p$ are at most $CU^{-1}$ and contribute $CNn^{-1}$ to $\bar D_\chi$. With the crude bound $\omega_j\le C\bar B_n$ we get
\[
\bar D_\chi\le C\big((\bar B_n\ell(U))^2+N(\Delta+h^2+\bar B_n^4)+Nn^{-1}\big)\le C\big(n^{-1/2}+n^{1/2}\bar B_n^4\big)\le Cn^{-1/2}
\]
for $\beta\le3/2$, since $\bar B_n\le Cn^{-1/4}$ if and only if $\beta\le3/2$. Also $\bar D_r\le Cn^{-1/2}$ and $\Gamma_n\le C(n^{-1/4}+\bar B_n)\le Cn^{-1/4}$. The hypotheses of Lemma~\ref{up:lem:discLev} hold, because $\nu_t(\{|y|>v_1\})\le F_L(\{|y|>v_1/A\})+C$ and $\int y^2\mathbf 1_{\{|y|\le v_1\}}\nu_t\le A^2\int(y^2\wedge1)F_L+C$. Proposition~\ref{up:prop:Lev} yields
\[
\widehat\Lev-\Lev=O_{\Prb}(n^{-1/4})\qquad\text{for }\beta\le3/2 ,
\]
which completes the proof of Proposition~3.10. \qed

The next proposition concerns the overlapping-window estimator (20) of \cite{liu2025ecf} itself. It shows that the jump bias of the locally stable component enters this estimator at the exact order $\Delta^{1-\beta/2}$.

\begin{proposition}[Bias of the overlapping-window estimator]\label{up:prop:liubias}
Assume the conditions of Proposition~3.10. In addition, let $L$ be symmetric $\beta$-stable and $\gamma$ a continuous It\^o semimartingale with bounded coefficients and $|\gamma|\ge\gamma_0>0$, let $\mathfrak b^L_t$ be the jump bias of the spot estimator due to the locally stable component, and let $\bar{\mathfrak b}^L_{i\pm}$ be its averages over the two windows of the overlapping-window estimator (20) of \cite{liu2025ecf} with $k_n\asymp n^{1/2}$. The bias channel of this estimator satisfies
\[
 \sum_i\Delta_iX\,\bigl(\bar{\mathfrak b}^L_{i+}-\bar{\mathfrak b}^L_{i-}\bigr)=\qv{X^c,\mathfrak b^L}_1+O_\Prb\bigl(\Delta^{1-\beta/2}n^{-1/4}\bigr),
\]
where $\qv{X^c,\mathfrak b^L}_1=c_{\beta,u}\Delta^{1-\beta/2}\qv{X^c,|\gamma|^\beta}_1$ with the constant $c_{\beta,u}>0$ of~\eqref{up:eq:liubias}. The bias channel is therefore of exact order $\Delta^{1-\beta/2}$ on the event $\{\qv{X^c,|\gamma|^\beta}_1\neq0\}$.
\end{proposition}

\emph{Proof of Proposition~\ref{up:prop:liubias}.} We use Steps~1--4 above. Let $L$ be symmetric $\beta$-stable, with L\'evy measure $F_L(dy)=\beta|y|^{-1-\beta}\,dy$ (a different scale multiplies $c_{\beta,u}$ by the same factor), and let $\gamma$ be a continuous It\^o semimartingale with bounded coefficients and $|\gamma|\ge\gamma_0>0$. Then $(G+G_{>1})(u)=\bar C_\beta|u|^\beta$, where
\begin{equation}\label{up:eq:Cbeta}
\bar C_\beta:=2\beta\int_0^\infty\frac{1-\cos z}{z^{1+\beta}}\,dz=2\Gamma(1-\beta)\cos\frac{\pi\beta}2\quad(\beta\ne1),\qquad\bar C_1:=\pi .
\end{equation}
Hence, with $B^L_n:=U^{\beta-2}=u^{\beta-2}\Delta^{1-\beta/2}$,
\begin{equation}\label{up:eq:liubias}
\mathfrak b^L_t=2\bar C_\beta B^L_n|\gamma_t|^\beta=c_{\beta,u}\Delta^{1-\beta/2}|\gamma_t|^\beta,\qquad c_{\beta,u}:=2\bar C_\beta u^{\beta-2}>0 .
\end{equation}
The path of $\gamma$ is continuous and does not vanish, so it has a constant sign, and $y\mapsto|y|^\beta$ is smooth on $[\gamma_0,A]$ and on $[-A,-\gamma_0]$. By It\^o's formula, $\mathfrak b^L$ is a continuous It\^o semimartingale,
\begin{equation}\label{up:eq:liuIto}
\mathfrak b^L_t=\mathfrak b^L_0+\int_0^ta^{\mathfrak b}_r\,dr+\mathfrak b^M_t,\qquad|\mathfrak b^L|+|a^{\mathfrak b}|\le CB^L_n,\qquad d\qv{\mathfrak b^M}_t\le C(B^L_n)^2\,dt .
\end{equation}

\emph{The bias channel.} The estimator~(20) of \cite{liu2025ecf} is $\sum_{i=k+1}^{n-k}\Delta_iX(\widehat\sigma^2_{i+}-\widehat\sigma^2_{i-})$, where $\widehat\sigma^2_{i\pm}$ are spot estimates from the windows $I_{i+}=\{i+1,\dots,i+k\}$ and $I_{i-}=\{i-k,\dots,i-1\}$ of their~(21)--(22), with $k=k_n\asymp\sqrt n$ (their $b=1/2$). Put $h:=k\Delta\asymp n^{-1/2}$. The window averages of the bias are $\bar{\mathfrak b}^L_{i\pm}:=k^{-1}\sum_{l\in I_{i\pm}}\mathfrak b^L_{t_{l-1}}$, and we show
\begin{equation}\label{up:eq:liuchannel}
\sum_{i=k+1}^{n-k}\Delta_iX\big(\bar{\mathfrak b}^L_{i+}-\bar{\mathfrak b}^L_{i-}\big)=\qv{X^c,\mathfrak b^L}_1+O_{\Prb}\big(B^L_n\sqrt h\big)=\qv{X^c,\mathfrak b^L}_1+O_{\Prb}\big(\Delta^{1-\beta/2}n^{-1/4}\big),
\end{equation}
where $X^c=\int\sigma\,dB$ is the continuous martingale part of $X$. All sums over $i$ below run over $k<i\le n-k$.

\emph{Weights.} Put $D_i:=\bar{\mathfrak b}^L_{i+}-\bar{\mathfrak b}^L_{i-}$. Writing each $\mathfrak b^L_{t_{l-1}}$ as $\mathfrak b^L_{t_i}$ or $\mathfrak b^L_{t_{i-1}}$ plus an increment gives $D_i=P_i+\Delta_i\mathfrak b^L+Q_i$, with
\[
P_i:=\bar{\mathfrak b}^L_{i+}-\mathfrak b^L_{t_i}=\int_{t_i}^{t_i+h}w_i(r)\,d\mathfrak b^L_r,\qquad Q_i:=\mathfrak b^L_{t_{i-1}}-\bar{\mathfrak b}^L_{i-}=\int_{t_{i-1}-h}^{t_{i-1}}\tilde w_i(r)\,d\mathfrak b^L_r,
\]
and deterministic weights $w_i(r):=k^{-1}\#\{l\in I_{i+}:t_{l-1}\ge r\}$ and $\tilde w_i(r):=k^{-1}\#\{l\in I_{i-}:t_{l-1}<r\}$ in $[0,1]$. Here $Q_i$ is $\cF_{t_{i-1}}$-measurable, and by~\eqref{up:eq:liuIto}
\[
\E P_i^2+\E Q_i^2\le C(B^L_n)^2h,\qquad\E(\Delta_i\mathfrak b^L)^2\le C(B^L_n)^2\Delta,\qquad\E|D_i|\le CB^L_n\sqrt h .
\]

\emph{Decomposition of $X$.} In the convention~(2.1), $X=X_0+\int b^X\,dr+M+X^{(2)}$, where $M:=X^c+\int\!\!\int y\mathbf 1_{\{|y|\le1\}}(\mu-\nu)$ and $X^{(2)}:=\int\!\!\int y\mathbf 1_{\{|y|>1\}}\mu$. $M$ is a square-integrable martingale with
\[
\frac{d\qv M_t}{dt}=c_t+\int y^2\mathbf 1_{\{|y|\le1\}}\nu_t(dy)\le A^2+A^2\int(y^2\wedge1)\,F_L(dy)+A=:C_M,
\]
because $\int y^2\mathbf 1_{\{|y|\le1\}}\nu'_t(dy)\le\int(|y|^r\wedge1)\nu'_t(dy)$. Since $\mathfrak b^L$ is continuous, $[M,\mathfrak b^L]=\qv{X^c,\mathfrak b^L}$.

\emph{(i) The martingale part.} The sum $\sum_i\Delta_iM\,D_i$ splits into three sums.
\begin{itemize}
\item $\sum_i\Delta_iM\,Q_i$ is a martingale transform, with second moment $\sum_i\E\big[Q_i^2\,\E[(\Delta_iM)^2\mid\cF_{t_{i-1}}]\big]\le C_M\Delta\sum_i\E Q_i^2\le C(B^L_n)^2h$.
\item $\sum_i\Delta_iM\,P_i=\int_0^1\Phi_r\,d\mathfrak b^L_r$, with
\[
\Phi_r:=\sum_iw_i(r)\mathbf 1_{(t_i,t_i+h]}(r)\,\Delta_iM .
\]
$\Phi_r$ involves only increments $\Delta_iM$ with $t_i<r$, and it is left-continuous in $r$, so $\Phi$ is predictable. At most $k+1$ indices contribute at each $r$, the weights are deterministic and the increments are orthogonal, so $\E\Phi_r^2\le(k+1)C_M\Delta\le Ch$. By~\eqref{up:eq:liuIto},
\[
\E\Big(\int_0^1\Phi_r\,d\mathfrak b^M_r\Big)^2=\E\int_0^1\Phi_r^2\,d\qv{\mathfrak b^M}_r\le C(B^L_n)^2h,\qquad\E\Big|\int_0^1\Phi_ra^{\mathfrak b}_r\,dr\Big|\le CB^L_n\sqrt h .
\]
\item By the product formula on $[t_{i-1},t_i]$,
\[
\begin{split}
\Delta_iM\,\Delta_i\mathfrak b^L={}&\int_{t_{i-1}}^{t_i}(M_{r-}-M_{t_{i-1}})\,d\mathfrak b^L_r+\int_{t_{i-1}}^{t_i}(\mathfrak b^L_r-\mathfrak b^L_{t_{i-1}})\,dM_r\\&+\qv{X^c,\mathfrak b^L}_{t_i}-\qv{X^c,\mathfrak b^L}_{t_{i-1}} .
\end{split}
\]
The integrals against $\mathfrak b^M$ and $M$ are martingale increments in $i$ with second moments at most $C(B^L_n)^2\Delta^2$, so their sums have second moments at most $C(B^L_n)^2\Delta$. The integrals against $a^{\mathfrak b}\,dr$ sum to at most $CB^L_n\sqrt\Delta$ in $L^1$. The covariation terms sum to $\qv{X^c,\mathfrak b^L}$ over $[t_k,t_{n-k}]$, which differs from $\qv{X^c,\mathfrak b^L}_1$ by at most $CB^L_nh$, because $|d\qv{X^c,\mathfrak b^L}_t/dt|\le CB^L_n$ by the Kunita--Watanabe inequality. Hence $\sum_i\Delta_iM\,\Delta_i\mathfrak b^L=\qv{X^c,\mathfrak b^L}_1+O_{\Prb}(B^L_n(\sqrt\Delta+h))$.
\end{itemize}
Hence $\sum_i\Delta_iM\,D_i=\qv{X^c,\mathfrak b^L}_1+O_{\Prb}(B^L_n\sqrt h)$.

\emph{(ii) Drift and big jumps.} The drift part is at most $A'\Delta\sum_i|D_i|$, which is $O(B^L_n\sqrt h)$ in $L^1$. Let $S_1<S_2<\cdots$ be the successive times of jumps of $X$ of size $>1$, and $N^{(2)}$ their number in $[0,1]$, so that $\E N^{(2)}\le A'$. If $S_l\in(t_{i-1},t_i]$, then
\[
|D_i|\le\big|\bar{\mathfrak b}^L_{i+}-\mathfrak b^L_{S_l}\big|+\big|\mathfrak b^L_{S_l}-\mathfrak b^L_{t_{i-1}}\big|+|Q_i| .
\]
The averages in $\bar{\mathfrak b}^L_{i+}$ use times in $[S_l,S_l+h]$, so BDG at the stopping time $S_l$ gives $\E[|\bar{\mathfrak b}^L_{i+}-\mathfrak b^L_{S_l}|\mid\cF_{S_l}]\le CB^L_n\sqrt h$, and summed over $l$ this is at most $CB^L_n\sqrt h\,\E N^{(2)}$. The second terms have expected sum $\E\int_0^1|\mathfrak b^L_r-\mathfrak b^L_{\Delta\lceil r/\Delta\rceil-\Delta}|\,\nu_r(\{|y|>1\})\,dr\le CB^L_n\sqrt\Delta$. For the third, $\E[\#\{l:S_l\in(t_{i-1},t_i]\}\mid\cF_{t_{i-1}}]\le A'\Delta$ and $Q_i\in\cF_{t_{i-1}}$, so their expected sum is at most $A'\Delta\sum_i\E|Q_i|\le CB^L_n\sqrt h$. Hence
\[
\Big|\sum_i\Delta_iX^{(2)}D_i\Big|\le\max_{S_l\le1}|\Delta X_{S_l}|\cdot\sum_{l:\,S_l\le1}|D_{i(l)}|=O_{\Prb}(B^L_n\sqrt h),
\]
where $i(l)$ is the index with $S_l\in(t_{i-1},t_i]$, because the largest jump is finite a.s.

\emph{Conclusion.} Parts~(i) and~(ii) give~\eqref{up:eq:liuchannel}, since $\sqrt h\asymp n^{-1/4}$ and $B^L_n=u^{\beta-2}\Delta^{1-\beta/2}$. By~\eqref{up:eq:liubias}, $\qv{X^c,\mathfrak b^L}_1=c_{\beta,u}\Delta^{1-\beta/2}\qv{X^c,|\gamma|^\beta}_1$. The variable $\qv{X^c,|\gamma|^\beta}_1$ does not depend on $n$, so the bias channel divided by $\Delta^{1-\beta/2}$ converges in probability to $c_{\beta,u}\qv{X^c,|\gamma|^\beta}_1$, and the bias channel is of exact order $\Delta^{1-\beta/2}$ on the event $\{\qv{X^c,|\gamma|^\beta}_1\neq0\}$. This event has probability one when, for example, $\gamma\ge\gamma_0$ and $d\qv{X^c,\gamma}_t/dt>0$ for all $t$, since then $\qv{X^c,|\gamma|^\beta}_1=\beta\int_0^1\gamma_t^{\beta-1}\,d\qv{X^c,\gamma}_t>0$. The order $\Delta^{1-\beta/2}$ is $o(n^{-1/4})$ if and only if $\beta<3/2$, and $O(n^{-1/4})$ at $\beta=3/2$. Thus $\beta=3/2$ is the threshold at which this bias channel ceases to be $o_{\Prb}(n^{-1/4})$. \qed

\section{Proofs of the logarithm-exact rates}\label{app:sharp}

This section proves Theorem~3.8, Proposition~\ref{sh:prop:nolog} (Theorem~3.3(c)), Corollary~3.9 and Proposition~\ref{sh:prop:IV}. For the upper bounds we follow the block strategy of Section~\ref{app:upper} at the frequency $x=a\log n$ instead of the fixed $x=U^2/n$. Dividing the empirical characteristic function by $e^{-xc}$ inflates its variance by $e^{2x(A+1)}=n^{\chi}$, $\chi:=2a(A+1)$, which is absorbed by taking $a$ small. The new point is the two-scale estimator of Section~\ref{sh:sec:result}, which removes the Jensen term of order $xh$ that the logarithm of a block average would carry, by taking logarithms on short sub-blocks and averaging them over the block. Section~\ref{sh:sec:frozen} bounds the absolute error caused by the time variation of the compensator inside a pair. The relative error carries the factor $e^{xc}\le n^{\chi/2}$, and it is small enough over $\Threg$, while over $\Throu$ the required bound follows from \condS. Sections~\ref{sh:sec:blocks}--\ref{sh:sec:proof} expand the estimators, bound the cross-covariance and the noise correction, and complete the proof of Theorem~3.8. Section~\ref{sh:sec:nolog} proves Proposition~\ref{sh:prop:nolog} and Corollary~3.9 with a price-reactive model that has the observation law of a jump-free model, and closes with Proposition~\ref{sh:prop:IV}.

\emph{Conventions.} Write $\Delta=1/n$, $t_i=i\Delta$, $\epsn=(n\log n)^{-(2-\beta)/2}$, $\varkappa_t=\sqrt{c_t}\rho_ts_t$ for the leverage density, and $c^M$ for the continuous martingale part of $c$. For a measure $\nu$ on $\R$ put $g_\nu(u):=\int(1-\cos uy)\,\nu(dy)$. Constants $C$ and thresholds $n_0$ depend only on $(\beta,R,A,\bar\rho,a,\kappa)$ and on the tuning below, never on $n$ or on the model. All $O_\Prb$ statements are uniform over the stated classes.

\subsection{The two-scale estimator}\label{sh:sec:result}

The estimator of Theorem~3.8 is defined as follows.

\begin{definition}[Two-scale block estimator]\label{sh:def:twoscale}
Let $a>0$, $x=x_n:=a\log n$ and $U=U_n:=(xn)^{1/2}$. Let $k_1\ge2$ be even, $m\ge1$, $k:=mk_1$, $h:=k\Delta$ and $N:=\lfloor1/h\rfloor$.
\begin{itemize}
\item Block $\mathcal B_j=[jh,(j+1)h)$, $j<N$, is cut into $m$ sub-blocks $\mathcal B_{j,\mu}$ of $k_1$ consecutive increments each, $\mu=1,\dots,m$.
\item The increments of a sub-block are grouped into $k_1/2$ consecutive pairs. A pair $p$ has left time $s_p$ and symmetrised increment
\[
Y_p:=(X_{s_p+2\Delta}-X_{s_p+\Delta})-(X_{s_p+\Delta}-X_{s_p}).
\]
\item $\mathcal P_{j,\mu}$ denotes the pairs of $\mathcal B_{j,\mu}$, and $\mathcal P_j:=\bigcup_\mu\mathcal P_{j,\mu}$ the $k/2$ pairs of $\mathcal B_j$.
\end{itemize}
With $\underline\varphi_x:=\frac14e^{-x(A+1)}$, put
\begin{gather*}
\ECF_{j,\mu}:=\frac2{k_1}\sum_{p\in\mathcal P_{j,\mu}}\cos(UY_p),\qquad \chat_{j,\mu}:=-\frac1x\log\big(\ECF_{j,\mu}\vee\underline\varphi_x\big),\qquad \chat_j:=\frac1m\sum_{\mu=1}^m\chat_{j,\mu},\\
S_j:=\frac2k\sum_{p\in\mathcal P_j}\cos^2(UY_p)-\Big(\frac2k\sum_{p\in\mathcal P_j}\cos(UY_p)\Big)^2,\qquad \widehat V_j:=\frac{2}{kx^2}\,e^{2x\chat_j}S_j ,
\end{gather*}
and, with $\clip(y):=(y\wedge1)\vee(-1)$,
\begin{gather*}
\widehat\VoV:=\frac32\sum_{j=0}^{N-2}\Big[(\chat_{j+1}-\chat_j)^2-\widehat V_j-\widehat V_{j+1}\Big],\\
\widehat\Lev:=\sum_{j=1}^{N-2}\clip\big(X_{(j+1)h}-X_{jh}\big)\,(\chat_{j+1}-\chat_{j-1}).
\end{gather*}
\end{definition}

For $m=1$ and fixed $x$ this is the block estimator of Definitions~\ref{up:def:spot}--\ref{up:def:est}, since then $e^{2x\chat_j}=(\ECF_j\vee\underline\varphi_x)^{-2}$. The only new feature is the average of sub-block logarithms, where the sub-block length $\ell:=k_1\Delta$ is much shorter than $h$ but much longer than $\Delta$.

\paragraph*{Tuning} Put $\chi:=2a(A+1)$, so that $e^{x(A+1)}=n^{\chi/2}$.
\begin{equation}\label{sh:eq:tuning}
\begin{aligned}
&\text{rough:}\quad &&\delta:=\beta-1-\chi,\qquad &&k_1:=2\big\lceil\tfrac12n\epsn n^{-\delta/2}\big\rceil,\qquad &&m:=\lceil n^{\delta/2}\rceil,\\
&\text{regular:}\quad &&\delta:=2\beta-3-\chi,\qquad &&k_1:=2\big\lceil\tfrac12n\epsn^2 n^{-\delta/2}\big\rceil,\qquad &&m:=\lceil n^{\delta/2}\rceil.
\end{aligned}
\end{equation}
Thus $\ell\asymp\epsn n^{-\delta/2}$ and $h\asymp\epsn$ in the rough case, and $\ell\asymp\epsn^2n^{-\delta/2}$ and $h\asymp\epsn^2$ in the regular case.

\subsection{The frozen exponent at a growing frequency}\label{sh:sec:frozen}

Lemma~\ref{up:lem:pair} and Lemma~\ref{up:lem:spot}(a)--(c) hold for every $x>0$ and every $n$, with the explicit constants stated there ($C_0$ depends only on $A$), and we use them with $x=a\log n$ and $U=(xn)^{1/2}$. For a pair $p$ of Definition~\ref{sh:def:twoscale} let $\mathfrak b_p$, $c^\sharp_p$, $m_p$, $\Xi_p$ and their analogues $\mathfrak b'_p$, $c^{\sharp\prime}_p$, $\Xi'_p$ at $2U$ be as in Lemma~\ref{up:lem:spot}, with $\bar\nu=\nu_{s_p}$ in Lemma~\ref{up:lem:pair}, whose hypothesis holds by Lemma~\ref{up:lem:symbol}, and the bound~\eqref{up:eq:pair} contains no constant. Let $n\ge n_0$, so that $x\ge1$. Since $\beta>1$, $\theta_n=U^\beta\Delta=xU^{\beta-2}$, and Lemma~\ref{up:lem:spot}(a),(b) give $0\le\mathfrak b_p\le4RU^{\beta-2}$ and $\abs{m_p-e^{-xc^\sharp_p}}\le2C_0x\sqrt\Delta+\Xi_p$, where almost surely
\[
\Xi_p\le12R\,xU^{\beta-2},\quad\Xi'_p\le48R\,xU^{\beta-2}\ \ \text{on }\Throu,\qquad \Xi_p+\Xi'_p\le C_0\,xU^{\beta-2}\sqrt\Delta\ \ \text{on }\Threg.
\]
Here $U^{\beta-2}=a^{-(2-\beta)/2}\epsn$, and under \condS\ the rough-class bound improves in mean square.

\begin{lemma}\label{sh:lem:mean}
Under \condS, $\norm{\Xi_p}_{L^2}\le2A\,xU^{\beta-2}n^{-\kappa}$.
\end{lemma}

\begin{proof}
Since conditional expectation is an $L^2$-contraction, Minkowski's inequality and \condS\ at $u=\pm U$ give $\norm{\Xi_p}_{L^2}\le2\Delta\,AU^\beta n^{-\kappa}$, and $\Delta U^\beta=xU^{\beta-2}$.
\end{proof}

\subsection{Sub-blocks and blocks}\label{sh:sec:blocks}

Fix a sub-block $\mathcal B_{j,\mu}$ with left end $t_0$ and first pair $p_0$, so that $s_{p_0}=t_0$. With the real, $\cF_{s_p}$-measurable $\varrho_p$ of Lemma~\ref{up:lem:spot}(b), given by $m_p=e^{-xc^\sharp_p}(1+\varrho_p)$, put
\[
\varphi^0:=e^{-xc^\sharp_{p_0}},\qquad M:=\ECF_{j,\mu}-\frac2{k_1}\sum_{p\in\mathcal P_{j,\mu}}m_p,\qquad e_{j,\mu}:=-\frac{M}{x\varphi^0},\qquad \varrho^{\rm av}:=\frac2{k_1}\sum_{p\in\mathcal P_{j,\mu}}\abs{\varrho_p},
\]
\[
\mathrm{osc}:=\sup_{r\in\mathcal B_{j,\mu}}\abs{c_r-c_{t_0}},\qquad \omega:=\max_{p\in\mathcal P_{j,\mu}}\abs{\mathfrak b_p-\mathfrak b_{p_0}}\le4RU^{\beta-2},\qquad \bar c^\sharp_{j,\mu}:=\frac2{k_1}\sum_{p\in\mathcal P_{j,\mu}}c^\sharp_p ,
\]
and the good event
\[
G_{j,\mu}:=\{\abs M\le\varphi^0/8\}\cap\{x(\mathrm{osc}+\omega)\le1/4\}.
\]
Since $e^{x(A+1)}=n^{\chi/2}$, Lemma~\ref{up:lem:spot}(b) gives $\abs{\varrho_p}\le n^{\chi/2}(2C_0x\sqrt\Delta+\Xi_p)$. Let $\bar\varrho_n$ denote the resulting almost-sure bound:
\[
\bar\varrho_n:=n^{\chi/2}x\big(2C_0\sqrt\Delta+12RU^{\beta-2}\big)\ \ (\Throu),\qquad \bar\varrho_n:=Cn^{\chi/2}x\sqrt\Delta\ \ (\Threg).
\]
Under~\eqref{sh:eq:tuning}, $\bar\varrho_n\to0$. In the rough case this uses $\chi<1$ and $\chi<2-\beta$, and in the regular case it uses $\chi<1$. We take $n_0$ so large that $\bar\varrho_n\le1/16$ and $4RxU^{\beta-2}\le1/32$ for $n\ge n_0$.

For the expansions below we put
\[
\sigma_\ell^2:=\frac{n^\chi}{k_1x^2},\qquad \sigma_h^2:=\frac{n^\chi}{kx^2}=\frac{\sigma_\ell^2}m .
\]

\begin{lemma}[Sub-block expansion]\label{sh:lem:sub}
Let $n\ge n_0$.
\begin{enumerate}
\item[(a)] $e_{j,\mu}$ is $\cF_{t_0+\ell}$-measurable, with $\E[e_{j,\mu}\mid\cF_{t_0}]=0$ and $\E[e_{j,\mu}^4\mid\cF_{t_0}]\le C\sigma_\ell^4$. Moreover
\[
\E[e_{j,\mu}^2\mid\cF_{t_0}]=\frac{4}{k_1^2x^2(\varphi^0)^2}\sum_{p\in\mathcal P_{j,\mu}}\E[\mathrm{Var}_p\mid\cF_{t_0}],\qquad \mathrm{Var}_p:=\E[\cos^2(UY_p)\mid\cF_{s_p}]-m_p^2 .
\]
\item[(b)] On $G_{j,\mu}$,
\[
\chat_{j,\mu}=\bar c^\sharp_{j,\mu}+d_{j,\mu}+\tilde\varrho_{j,\mu}+e_{j,\mu}+e_{j,\mu}w_{j,\mu}+Q_{j,\mu},
\]
where
\begin{gather*}
-\tfrac x2(\mathrm{osc}+\omega)^2\le d_{j,\mu}\le0,\qquad \abs{\tilde\varrho_{j,\mu}}\le4\varrho^{\rm av}/x,\qquad \abs{Q_{j,\mu}}\le2x\,e_{j,\mu}^2,\\
\abs{w_{j,\mu}}\le2\big(x(\mathrm{osc}+\omega)+\varrho^{\rm av}\big),\qquad \abs{w_{j,\mu}}\le\tfrac38 .
\end{gather*}
Moreover $x\abs{\chat_{j,\mu}-\bar c^\sharp_{j,\mu}}\le1/2$.
\item[(c)] Almost surely,
\[
\Prb(G_{j,\mu}^c\mid\cF_{t_0})\le\pi_n:=2\exp\big(-k_1n^{-\chi}/1024\big)+2\exp\big(-1/(100A^2x^2\ell)\big).
\]
\end{enumerate}
\end{lemma}

\begin{proof}
(a) The variables $\xi_p:=\cos(UY_p)-m_p$ are martingale differences with respect to $(\cF_{s_p+2\Delta})_p$, with $\abs{\xi_p}\le2$. Moreover $\varphi^0$ is $\cF_{t_0}$-measurable with $1/\varphi^0\le n^{\chi/2}$. Hence Burkholder's inequality gives the fourth moment, and the conditional variance formula follows because the $\xi_p$ are orthogonal.

(b) We apply Lemma~\ref{up:lem:logECF} with $K=k_1/2$, the numbers $y_p=c^\sharp_p$ (first $y_{p_0}$) and $\varrho_p$, $M$ and $\eta=\mathrm{osc}+\omega$. Its $\varphi^0$ is $\varphi^0$, and $\varphi:=\frac2{k_1}\sum_pm_p$ satisfies $\ECF_{j,\mu}=\varphi+M$. We have $\abs{c^\sharp_p-c^\sharp_{p_0}}\le\mathrm{osc}+\omega$, and on $G_{j,\mu}$ also $x(\mathrm{osc}+\omega)\le1/4$, $\abs M\le\varphi^0/8$ and $\abs{\varrho_p}\le\bar\varrho_n\le1/16$. The lemma gives $\ECF_{j,\mu}\ge0.6\varphi^0\ge0.6n^{-\chi/2}>\underline\varphi_x$, so that the floor is inactive, and it yields all claims, with $d_{j,\mu},\tilde\varrho_{j,\mu},w_{j,\mu},Q_{j,\mu}$ the quantities $d,\tilde\varrho,w,Q$ there and $e_{j,\mu}$ its $e_M$.

(c) By the Azuma--Hoeffding inequality \cite[see Ch.~2]{hall1980martingale},
\[
\Prb(\abs M>t\mid\cF_{t_0})\le2\exp(-k_1t^2/16),
\]
and $(\varphi^0)^2\ge n^{-\chi}$. For the oscillation, we write $c_r-c_{t_0}$ as its drift increment plus $c^M_r-c^M_{t_0}$. The drift increment is at most $A\ell\le1/(64x)$ in absolute value for $n\ge n_0$, and $\qv{c^M}$ grows at rate at most $2A^2$. The exponential inequality for continuous martingales with bounded quadratic variation \cite[see Ch.~IV]{revuz1999continuous} gives
\[
\Prb\big(\sup_r\abs{c^M_r-c^M_{t_0}}>1/(5x)\ \big|\ \cF_{t_0}\big)\le2\exp\big(-1/(100A^2x^2\ell)\big).
\]
Finally $x\omega\le4RxU^{\beta-2}\le1/32$, and (c) follows since $\frac1{64}+\frac15+\frac1{32}<\frac14$.
\end{proof}

To decompose the block estimator in the next lemma, we put for block $j$
\begin{gather*}
e_j:=\frac1m\sum_\mu e_{j,\mu},\qquad \bar{\mathfrak b}_j:=\frac2k\sum_{p\in\mathcal P_j}\mathfrak b_p,\qquad \bar c_j:=\frac1h\int_{\mathcal B_j}c_r\,dr,\\
G_j:=\bigcap_\mu G_{j,\mu},\qquad \Omega_n:=\bigcap_{j<N}G_j .
\end{gather*}

\begin{lemma}[Block decomposition]\label{sh:lem:block}
Let $n\ge n_0$ and use the tuning~\eqref{sh:eq:tuning}. Write $\epsilon_\star:=\epsn$ in the rough case and $\epsilon_\star:=\epsn^2$ in the regular case.
\begin{enumerate}
\item[(a)] \emph{Noise.} $e_j$ is $\cF_{(j+1)h}$-measurable, with $\E[e_j\mid\cF_{jh}]=0$ and $\E[e_j^4\mid\cF_{jh}]\le C\sigma_h^4$. Its conditional variance is
\[
V_j:=\E[e_j^2\mid\cF_{jh}]=\frac{4}{k^2x^2}\sum_{p\in\mathcal P_j}\E\big[e^{2xc^\sharp_{p_0(p)}}\mathrm{Var}_p\,\big|\,\cF_{jh}\big],
\]
where $p_0(p)$ is the first pair of the sub-block containing $p$.
\item[(b)] \emph{Remainder.} On $G_j$, $\chat_j=\bar c_j+\bar{\mathfrak b}_j+e_j+R_j$ with $\E[R_j^2\mathbf 1_{G_j}]\le C\epsilon_\star^2$. In the rough case this holds over $\Throu(\beta,R,A)\cap\condS$ under the constraint of Theorem~3.8(a). In the regular case it holds over $\Threg(\beta,R,A)$ under the constraint of Theorem~3.8(b).
\item[(c)] \emph{Conditional bound.} Almost surely,
\[
\E[\abs{\chat_j-c_{jh}}\mid\cF_{jh}]\le g_n+\E[\abs{A'_j}\mid\cF_{jh}]
\]
for some random variables $A'_j$. In the rough case $g_n\le C\epsn^{1/2}$ and $\norm{A'_j}_{L^2}\le C\epsn$. In the regular case $g_n\le C\epsn$ and $A'_j=0$.
\item[(d)] \emph{Good events.} $\Prb(G_j^c\mid\cF_{jh})\le n^{-2}$ almost surely, and $\Prb(\Omega_n^c)\le n^{-1}$.
\end{enumerate}
\end{lemma}

\begin{proof}
\emph{Two exponent facts.} Write $L:=\log n$. In the rough case,
\[
n^{\chi-1}=n^{-(2-\beta)-\delta}=\epsn^2L^{2-\beta}n^{-\delta}\le\epsn^2n^{-3\delta/4},
\]
and $\ell\asymp\epsn n^{-\delta/2}$. Hence
\begin{equation}\label{sh:eq:sigmas-rough}
\sigma_\ell^2\asymp\frac{n^{\chi-1}}{x^2\ell}\le C\frac{\epsn}{x^2}n^{-\delta/4},\qquad \sigma_h^2\le C\frac{\epsn}{x^2}n^{-\delta/2},\qquad x\sigma_\ell\sqrt\ell\asymp n^{(\chi-1)/2}\le\epsn n^{-\delta/4}.
\end{equation}
In the regular case, $n^{\chi-1}=n^{-2(2-\beta)-\delta}\le\epsn^4n^{-3\delta/4}$ and $\ell\asymp\epsn^2n^{-\delta/2}$. Hence
\begin{equation}\label{sh:eq:sigmas-reg}
\sigma_\ell^2\le C\frac{\epsn^2}{x^2}n^{-\delta/4},\qquad \sigma_h^2\le C\frac{\epsn^2}{x^2}n^{-\delta/2},\qquad x\sigma_\ell\sqrt\ell\asymp n^{(\chi-1)/2}\le\epsn^2n^{-\delta/4}.
\end{equation}

(a) Since the $e_{j,\mu}$, $\mu=1,\dots,m$, are martingale differences along the sub-blocks, Burkholder's inequality and Lemma~\ref{sh:lem:sub}(a) give
\[
\E[e_j^4\mid\cF_{jh}]\le Cm^{-4}\cdot m\sum_\mu\E[e_{j,\mu}^4\mid\cF_{jh}]\le C\sigma_\ell^4/m^2=C\sigma_h^4 .
\]
Orthogonality and Lemma~\ref{sh:lem:sub}(a) give $V_j$.

(b) Averaging Lemma~\ref{sh:lem:sub}(b) over $\mu$ and using $\frac1m\sum_\mu\bar c^\sharp_{j,\mu}=\frac2k\sum_{p\in\mathcal P_j}c_{s_p}+\bar{\mathfrak b}_j$ gives
\[
R_j=\iota_j+\frac1m\sum_\mu\big(d_{j,\mu}+\tilde\varrho_{j,\mu}+e_{j,\mu}w_{j,\mu}+Q_{j,\mu}\big),\qquad \iota_j:=\frac2k\sum_{p\in\mathcal P_j}c_{s_p}-\bar c_j .
\]
By Minkowski's inequality it suffices to bound each term in $L^2(\mathbf 1_{G_{j,\mu}}d\Prb)$, uniformly in $\mu$. We use $\norm{\mathrm{osc}}_{L^4}\le C\sqrt\ell$, and also, on $\Threg$, $\norm\omega_{L^4}\le CU^{\beta-2}\sqrt\ell$. The latter holds because $t\mapsto\mathfrak b_t=2g_{\nu_t}(U)/U^2=4U^{\beta-2}\nu_t\big((1-\cos U\cdot)/(2U^\beta)\big)$ is an It\^o process with coefficients at most $4AU^{\beta-2}$.
\begin{enumerate}
\item[(i)] $\norm{\iota_j}_{L^2}\le C\sqrt\Delta$. This is at most $\epsn$ when $\beta>1$, and at most $\epsn^2$ when $\beta>3/2$.
\item[(ii)] $\norm{d\mathbf 1_G}_{L^2}\le x(\norm{\mathrm{osc}}_{L^4}^2+\norm\omega_{L^4}^2)\le Cx(\ell+U^{2(\beta-2)})$ in the rough case, which is at most $C\epsn$. In the regular case it is at most $Cx\ell\le\epsn^2$.
\item[(iii)] $\norm{\tilde\varrho\mathbf 1_G}_{L^2}\le\frac4x\max_p\norm{\varrho_p}_{L^2}$. In the rough case, by Lemma~\ref{sh:lem:mean} and~\eqref{sh:eq:sigmas-rough},
\[
\frac4x\max_p\norm{\varrho_p}_{L^2}\le Cn^{\chi/2}\big(\sqrt\Delta+U^{\beta-2}n^{-\kappa}\big)\le C\big(n^{(\chi-1)/2}+\epsn n^{\chi/2-\kappa}\big)\le C\epsn ,
\]
because $\chi<2\kappa$. In the regular case, by the bound on $\Xi_p$ over $\Threg$, it is $Cn^{(\chi-1)/2}\le C\epsn^2$.
\item[(iv)] $\norm{ew\mathbf 1_G}_{L^2}\le\norm e_{L^4}\norm{w\mathbf 1_G}_{L^4}\le C\sigma_\ell\big(x\sqrt\ell+x\norm\omega_{L^4}+\norm{\varrho^{\rm av}}_{L^4}\big)$. Since $\abs{\varrho_p}\le1$ almost surely, $\norm{\varrho^{\rm av}}_{L^4}\le\max_p\norm{\varrho_p}_{L^2}^{1/2}$, and by (iii) $\max_p\norm{\varrho_p}_{L^2}\le Cx\epsilon_\star$. The three contributions are bounded as follows.
\begin{itemize}
\item $\sigma_\ell x\sqrt\ell\le\epsilon_\star$, by~\eqref{sh:eq:sigmas-rough}--\eqref{sh:eq:sigmas-reg}.
\item $\sigma_\ell x\norm\omega_{L^4}\le C\sigma_\ell xU^{\beta-2}\le C\epsn(\epsn n^{-\delta/4})^{1/2}$ in the rough case. In the regular case it is at most $C\sigma_\ell x\sqrt\ell\,U^{\beta-2}$. Both are at most $C\epsilon_\star$.
\item By~\eqref{sh:eq:sigmas-rough}--\eqref{sh:eq:sigmas-reg}, $\sigma_\ell^2\le C\epsilon_\star x^{-2}n^{-\delta/4}$ in both cases. Hence
\[
\sigma_\ell(x\epsilon_\star)^{1/2}\le C(\epsilon_\star^2n^{-\delta/4}/x)^{1/2}\le C\epsilon_\star .
\]
\end{itemize}
\item[(v)] $\norm{Q\mathbf 1_G}_{L^2}\le2x\norm e_{L^4}^2\le Cx\sigma_\ell^2\le C\epsilon_\star$.
\end{enumerate}

(c) On $G_j$, Lemma~\ref{sh:lem:sub}(b) gives an everywhere-defined majorant:
\[
\abs{\chat_j-c_{jh}}\le\abs{\bar c_j-c_{jh}}+\abs{\iota_j}+\bar{\mathfrak b}_j+\abs{e_j}+\frac1m\sum_\mu\Big(\tfrac x2(\mathrm{osc}+\omega)^2+\tfrac38\abs{e_{j,\mu}}+2xe_{j,\mu}^2\Big)+A'_j ,
\]
with $A'_j:=\frac4{mx}\sum_\mu\varrho^{\rm av}_{j,\mu}$. On $G_j^c$, $\abs{\chat_j-c_{jh}}\le A+3$, since $\chat_j\in[0,A+1+x^{-1}\log4]$, $c_{jh}\in[A^{-1},A]$ and $x\ge1$. Taking conditional expectations and using (d), we obtain $g_n\le C(\sqrt h+U^{\beta-2}+x(\ell+U^{2(\beta-2)})+\sigma_\ell+x\sigma_\ell^2+n^{-2})$. This is at most $C\epsn^{1/2}$ in the rough case and at most $C\epsn$ in the regular case. Moreover $\norm{A'_j}_{L^2}\le C\epsn$ by (iii). In the regular case $A'_j\le4\bar\varrho_n/x\le C\epsn^2$ almost surely, so it can be moved into $g_n$.

(d) By Lemma~\ref{sh:lem:sub}(c), $\Prb(G_j^c\mid\cF_{jh})\le m\pi_n$. In both cases
\[
k_1n^{-\chi}\ge n^{(2-\beta)/2+\delta/2}/L\quad\text{(rough)},\qquad k_1n^{-\chi}\ge n^{(2-\beta)+\delta/2}/L^{2}\quad\text{(regular)},
\]
while $x^2\ell\le n^{-(2-\beta)/2}$. Hence $m\pi_n\le n^{-2}$ for $n\ge n_0$, and $\Prb(\Omega_n^c)\le Nn^{-2}\le n^{-1}$.
\end{proof}

\subsection{Cross-covariance and noise correction}\label{sh:sec:KV}

Let $K_n$ and $J_n:=J^{(2)}_n$ be as in Section~\ref{up:sec:rough} and Lemma~\ref{up:lem:Kn}, with $\zeta=c$, $U=(xn)^{1/2}$ and the $e_j$ of Lemma~\ref{sh:lem:block}. The following two lemmas bound the cross-covariance and the noise correction.

\begin{lemma}[Cross-covariance]\label{sh:lem:K}
Under Assumption~2.2, $K_n\le Cn^{\chi/2}(\Delta/h)\sqrt x\,(1+\sqrt\Delta J_n)$. Moreover $J_n\le6RU^\beta$ on $\Throu$, and $J_n\le CU^\beta\sqrt\Delta$ on $\Threg$.
\end{lemma}

\begin{proof}
By definition, $e_j=\sum_{p\in\mathcal P_j}a_p\xi_p$, where $\xi_p:=\cos(UY_p)-m_p$, $a_p:=-2/(kx\varphi^0)$ and $\varphi^0$ belongs to the sub-block containing $p$. Hence $a_p$ is $\cF_{s_p}$-measurable and $\abs{a_p}\le2n^{\chi/2}/(kx)$. Lemma~\ref{up:lem:Kn} with $\Phi=n^{\chi/2}$, where $C_1$ depends only on $A$ (for $\zeta=c$, \textup{(R$'$)} holds with constant $A$), and $1+x^{3/2}\le2x^{3/2}$ give the claim.
\end{proof}

The next lemma controls the noise correction.

\begin{lemma}[Noise correction]\label{sh:lem:V}
Let $\mathcal V_n:=\E\sum_{j<N}\abs{\widehat V_j-V_j}\mathbf 1_{G_j}$. Under the assumptions of Lemma~\ref{sh:lem:block},
\[
\mathcal V_n\le C\frac{\sigma_h^2}h\Big(x\big(\sqrt h+\epsn+\sigma_h\big)+k^{-1/2}\Big).
\]
\end{lemma}

\begin{proof}
\emph{Step 1: decomposition.} By Lemma~\ref{sh:lem:block}(a),
\begin{multline*}
\frac{kx^2}2(\widehat V_j-V_j)=\big(e^{2x\chat_j}-e^{2xc_{jh}}\big)S_j+e^{2xc_{jh}}\Big(S_j-\frac2k\sum_p\E[\mathrm{Var}_p\mid\cF_{jh}]\Big)\\
+\frac2k\sum_p\E\big[(e^{2xc_{jh}}-e^{2xc^\sharp_{p_0(p)}})\mathrm{Var}_p\,\big|\,\cF_{jh}\big].
\end{multline*}
Here $0\le S_j,\mathrm{Var}_p\le1$ and $e^{2xc_{jh}}\le n^\chi$. Let $\mathrm{osc}_h:=\sup_{r\in\mathcal B_j}\abs{c_r-c_{jh}}$. Since $x^2h\to0$, $\E e^{4x\,\mathrm{osc}_h}\le C$.

\emph{Step 2: the first term.} On $G_j$, Lemma~\ref{sh:lem:sub}(b) gives
\[
x\abs{\chat_j-c_{jh}}\le\tfrac12+x\,\mathrm{osc}_h+4RxU^{\beta-2}\le1+x\,\mathrm{osc}_h .
\]
With $\abs{e^y-1}\le\abs ye^{\abs y}$ and the Cauchy--Schwarz inequality,
\[
\E\abs{e^{2x\chat_j}-e^{2xc_{jh}}}\mathbf 1_{G_j}\le Cn^\chi x\norm{(\chat_j-c_{jh})\mathbf 1_{G_j}}_{L^2}\le Cn^\chi x(\sqrt h+\epsn+\sigma_h),
\]
by Lemma~\ref{sh:lem:block}(b).

\emph{Step 3: the third term.} In the same way it is at most $Cn^\chi x(\sqrt h+\epsn)$, since $\abs{c^\sharp_{p_0}-c_{jh}}\le\mathrm{osc}_h+4RU^{\beta-2}$.

\emph{Step 4: the second term.} Let $v(y):=\frac12+\frac12e^{-4xy}-e^{-2xy}$, so that $\abs{v'}\le4x$. By Lemma~\ref{up:lem:spot}(b) and the bounds on $\Xi_p,\Xi'_p$,
\[
\abs{\mathrm{Var}_p-v(c_{jh})}\le C\big(x\sqrt\Delta+xU^{\beta-2}+x\,\mathrm{osc}_h\big)=:C\Upsilon_j .
\]
Hence $\E\abs{\frac2k\sum_p(\mathrm{Var}_p-\E[\mathrm{Var}_p\mid\cF_{jh}])}\le C\E\Upsilon_j\le Cx(\sqrt h+\epsn)$. Moreover
\[
S_j-\frac2k\sum_p\mathrm{Var}_p=\frac2k\sum_p\big(\cos^2(UY_p)-\E[\cos^2(UY_p)\mid\cF_{s_p}]\big)+\Big(\frac2k\sum_pm_p^2-\big(\varphi_j+\bar M\big)^2\Big),
\]
with $\varphi_j:=\frac2k\sum_pm_p$ and $\bar M:=\frac2k\sum_p\xi_p$. The first sum and $\bar M$ have $L^2$-norm at most $Ck^{-1/2}$. The dispersion $\frac2k\sum m_p^2-\varphi_j^2\le4\max_p\abs{m_p-e^{-xc_{jh}}}$ has expectation at most $C\E\Upsilon_j$.

\emph{Step 5: summation.} Collecting the terms, dividing by $kx^2/2$ and summing over $N\le1/h$ blocks gives the claim.
\end{proof}

\subsection{Proof of Theorem~3.8}\label{sh:sec:proof}

\begin{proof}[Proof of Theorem~3.8]
We apply Propositions~\ref{up:prop:VoV} and~\ref{up:prop:Lev} with $\zeta=c$, $\zeta_*=0$, the term $\chi_j$ of~\eqref{up:eq:gen} equal to $\theta_j:=\bar{\mathfrak b}_j+R_j$, $r_j=0$, $\sigma:=\sigma_h$, $\Upsilon_n:=\mathcal V_n$, $\Gamma_n:=g_n$, $\Gamma'_n:=\sup_j\norm{A'_j}_{L^2}$, and $\Omega_n$ as in Lemma~\ref{sh:lem:block}, and we write $\bar D$ for the resulting $\bar D_\chi$ and note $\bar D_r=0$. The hypotheses hold by Lemma~\ref{sh:lem:block}. On $\Omega_n$ the floor is inactive and $\chat_j=\bar c_j+\theta_j+e_j$ by (b), and $0\le\chat_j\le A+1+x^{-1}\log4\le A+3$ since $x\ge1$. Moreover $\Prb(\Omega_n^c)\le n^{-1}$ by (d), and $\E\sum_j\abs{\widehat V_j-V_j}\mathbf 1_{\Omega_n}\le\mathcal V_n$ since $\Omega_n\subset G_j$. The conditional bound of Proposition~\ref{up:prop:Lev} is (c). Finally, by (a), $e_j$ is $\cF_{(j+1)h}$-measurable with $\E[e_j\mid\cF_{jh}]=0$ and $\E[e_j^4\mid\cF_{jh}]\le C_4\sigma_h^4$, where $C_4$ is numerical because the proofs of Lemmas~\ref{sh:lem:sub}(a) and~\ref{sh:lem:block}(a) use only $\abs{\xi_p}\le2$, $1/(x\varphi^0)\le n^{\chi/2}/x$ and Burkholder's inequality. The hypotheses of Lemma~\ref{up:lem:discLev} hold with the constant $A+32^\beta R$. The constants of the two propositions therefore depend only on $(\beta,R,A)$. Moreover $\sigma_h\le\sqrt h$ for $n\ge n_0$, since~\eqref{sh:eq:sigmas-rough}--\eqref{sh:eq:sigmas-reg} give $\sigma_h^2/h\le Cx^{-2}n^{-\delta/2}$. Hence, uniformly over the classes of Theorem~3.8(a) and~(b), whose $\widehat\VoV$ part assumes \condR,
\begin{gather*}
\widehat\VoV-\VoV=O_\Prb\big(\sqrt h+\sigma_h+\sigma_h^2/\sqrt h+K_n+\mathcal V_n+\sqrt{\bar D}+\bar D\big),\\
\widehat\Lev-\Lev=O_\Prb\big(\sqrt h+\sigma_h+g_n+\Gamma'_n/\sqrt h+\sqrt{\bar D}\big).
\end{gather*}

\emph{(a) Rough case.} Here $h\asymp\epsn$ and the target is $\epsn^{1/2}$. The terms are bounded as follows.
\begin{itemize}
\item $\sqrt h\asymp\epsn^{1/2}$.
\item $\sigma_h\le C\epsn^{1/2}$ and $\sigma_h^2/\sqrt h\le C\epsn^{1/2}n^{-\delta/2}$, by~\eqref{sh:eq:sigmas-rough}.
\item Since $\bar{\mathfrak b}_j\le4RU^{\beta-2}\le C\epsn$ and $\E[R_j^2\mathbf 1_{G_j}]\le C\epsn^2$, we get $\bar D\le8N\max_j\E[\theta_j^2\mathbf 1_{G_j}]\le C\epsn^2/h\le C\epsn$. Hence $\sqrt{\bar D}+\bar D\le C\epsn^{1/2}$.
\item By Lemma~\ref{sh:lem:K}, $\sqrt\Delta J_n\le6Rx^{\beta/2}n^{(\beta-1)/2}$ and $n^{\chi/2}\le n^{(\beta-1)/2}$. Hence
\[
K_n\le Cx^{3/2}\,n^{\beta-2}/\epsn=Cx^{3/2}\,(\log n)^{(2-\beta)/2}n^{-(2-\beta)/2}\le C\epsn^{1/2}.
\]
\item By Lemma~\ref{sh:lem:V} and $\sigma_h^2/h\le Cx^{-2}n^{-\delta/2}$,
\[
\mathcal V_n\le Cn^{-\delta/2}\big(\epsn^{1/2}+(n\epsn)^{-1/2}\big)\le C\epsn^{1/2},
\]
since $n\epsn^2\to\infty$.
\item By Lemma~\ref{sh:lem:block}(c), $g_n\le C\epsn^{1/2}$ and $\Gamma'_n/\sqrt h\le C\epsn/\sqrt h\le C\epsn^{1/2}$.
\end{itemize}

\emph{(b) Regular case.} Here $h\asymp\epsn^2$ and the target is $\epsn$. The terms are bounded as follows.
\begin{itemize}
\item $\sqrt h\asymp\epsn$.
\item $\sigma_h\le C\epsn$ and $\sigma_h^2/\sqrt h\le C\epsn n^{-\delta/2}$, by~\eqref{sh:eq:sigmas-reg}.
\item The bias is an It\^o process with coefficients at most $4AU^{\beta-2}$. Hence $\E(\bar{\mathfrak b}_{j+1}-\bar{\mathfrak b}_j)^2+\E(\bar{\mathfrak b}_{j+1}-\bar{\mathfrak b}_{j-1})^2\le CU^{2(\beta-2)}h$, and
\[
\bar D\le C\big(NU^{2(\beta-2)}h+N\epsn^4\big)\le C\epsn^2 .
\]
\item By Lemma~\ref{sh:lem:K} with $\sqrt\Delta J_n\le C$ and $n^{\chi/2}\le n^{\beta-3/2}$,
\[
K_n\le C\sqrt x\,n^{\beta-5/2}\epsn^{-2}=C\sqrt x\,(\log n)^{2-\beta}n^{-1/2}\le C\epsn .
\]
\item By Lemma~\ref{sh:lem:V} with $\sigma_h^2/h\le Cx^{-2}n^{-\delta/2}$, $\mathcal V_n\le Cn^{-\delta/2}(\epsn+n^{-1/2}\epsn^{-1})\le C\epsn$, since $\epsn^2\ge n^{-1/2}$ for $\beta>3/2$ and $n\ge n_0$.
\item $g_n\le C\epsn$ and $\Gamma'_n=0$.
\end{itemize}

\emph{Minimax rates.} The lower bounds of Theorems~3.3(a) and~3.5(a) are proved with two-point models in $\Throu^+$ and $\Threg^+$ respectively. By Corollary~\ref{lo:cor:S}(a), the rough pair satisfies \condS\ for every $\kappa<\beta/4$ and $n\ge n_1(\kappa)$. Combining these lower bounds with (a) and (b) gives the minimax rates, and for $\beta\le3/2$ the regular rate $n^{-1/4}\vee\epsn=n^{-1/4}$ is that of Theorem~3.5.
\end{proof}

\subsection{The full rough class: the logarithm is lost}\label{sh:sec:nolog}

Over $\Throu$ the compensator may depend on the path inside the current sampling interval. For the estimator, this allows the phase-adaptive bias of Remark~\ref{up:rem:log}. For the lower bound, it allows jumps to imitate Gaussian variance \emph{exactly}, as we now show. The idea of jumps that carry a Gaussian law into a Gaussian law of larger variance goes back to the constructions of Markov martingales with prescribed marginals in \cite{madan2002making} and of non-Gaussian martingales with Gaussian marginals in \cite{hamza2007family}, and it is related to the fake Brownian motions of \cite{albin2008continuous,oleszkiewicz2008fake}. The cost is measured at the sampling scale $\Delta^{1/2}$ rather than at the scale $(n\log n)^{-1/2}$ of \cite{jacod2014remark}, and this removes the logarithm from the lower bound.

\begin{proposition}[No logarithm without sampling-scale regularity]\label{sh:prop:nolog}
Let $\beta\in(1,2)$, $R>0$ and $A>1$. Then $n^{-(2-\beta)/4}$ is a lower rate for $\VoV$ over $\Throu^+(\beta,R,A)$. If $\bar\rho>0$, it is also a lower rate for $\Lev$. Together with Theorem~3.3(b), the minimax rate is exactly
\[
n^{-1/4}\vee n^{-(2-\beta)/4}
\]
for $\VoV$ over $\Throu^+(\beta,R,A)$ and, if $\bar\rho>0$, for $\Lev$ over $\Throu(\beta,R,A)$ and over $\Throu^+(\beta,R,A)$. In particular, the fixed-frequency estimator of Definition~\ref{up:def:est} is rate-optimal over $\Throu$.
\end{proposition}

\emph{The construction.} We work on the probability space of Section~\ref{app:lower}, with $\cG$ as in~\eqref{lo:eq:G}, $c$ and $D$ as in~\eqref{lo:eq:c}--\eqref{lo:eq:D}, and $\tau=\gamma=\tau_A$, $s_0,s_1$ as in~\eqref{lo:eq:tauA}. We enlarge the space by a Poisson random measure $p'$ on $[0,1]\times[0,\infty)\times(0,1)^2$ with intensity $dt\,d\theta\,d\theta'\,dz$, independent of everything else, and add it to $(\cF_t)$. The construction uses the known sampling grid: the compensator vanishes on the first half of each sampling interval and restarts at each sampling time. The models may depend on $n$, as those of \cite{jacod2014remark} do.

Let $\phi$ be the standard normal density, and let $\nu_+$ be the law on $(1,\infty)$ with density $(z^2-1)\phi(z)/\phi(1)$. Its mean is $2$ and $C_\nu:=\int(1+z)^2\nu_+(dz)\le10$. Let $Q_+$ be its quantile function. On $I_i=(t_{i-1},t_i]$ write $I_i''=(t_{i-1}+\Delta/2,t_i]$, and for $r\in I_i$ define the $(\cF^\cG_t)$-adapted processes
\[
d_r:=\begin{cases}D_r+D_{r-\Delta/2},&r\in I_i'',\\0,&r\in I_i\setminus I_i'',\end{cases}\qquad v_r:=(1-\rho^2)\int_{t_{i-1}}^rc_q\,dq+\int_{t_{i-1}}^rd_q\,dq .
\]
Here $d$ is left-continuous, hence predictable, $v$ is continuous within each sampling interval, and $\int_{I_i}d_q\,dq=\int_{I_i}D_q\,dq=\bar D_i$. For $y\in\R$ let
\[
\lambda_r(y):=\frac{d_r}2\Big(\frac1{v_r}-\frac{y^2}{v_r^2}\Big)_+,\qquad w_r(y):=\min\Big\{1,\max\Big\{0,\frac12\Big(1+\frac y{2\sqrt{v_r}}\Big)\Big\}\Big\},
\]
and let $K_r(y,\cdot)$ be the law of $\sqrt{v_r}\,\epsilon\,Z$, where $Z\sim\nu_+$ and, independently, $\epsilon=+1$ with probability $w_r(y)$ and $\epsilon=-1$ otherwise. Wherever $\lambda_r(y)>0$ we have $\abs y<\sqrt{v_r}$, so that $w_r(y)=\frac12(1+y/(2\sqrt{v_r}))\in[\frac14,\frac34]$.

\emph{Model $\mathsf M_1$} is the jump-free model $\mathsf M_1$ of Definition~\ref{lo:def:pair} ($\Lambda=0$, $c^1=c+D$).

\emph{Model $\mathsf M_0$} has spot variance $c$ and correlation $\rho$, and on each $I_i$ its price moves as follows. Let $\tilde Y_r:=X^0_r-X^0_{t_{i-1}}-\rho\int_{t_{i-1}}^r\sqrt{c_q}\,dB_q$ for $r\in I_i$. Then $\tilde Y$ follows $\int\sqrt{(1-\rho^2)c}\,dW^\perp$ between jumps. At each atom $(r,\theta,\theta',z)$ of $p'$ with $r\in I_i''$ and $\theta\le\lambda_r(\tilde Y_{r-})$, $\tilde Y$ jumps to the point
\[
\sqrt{v_r}\,\mathrm{sgn}\big(w_r(\tilde Y_{r-})-\theta'\big)\,Q_+(z).
\]
Since $\lambda\le\bar\lambda_n:=4\varepsilon/(s_0\Delta)$, only finitely many atoms are relevant, and $\tilde Y$ and $X^0$ are well defined pathwise. Each jump has conditional mean zero, because $2\sqrt{v_r}(2w_r(y)-1)=y$ wherever $\lambda_r(y)>0$. Hence the jump part of $X^0$ is a martingale with predictable compensator
\[
\nu^0_r(d\xi)=\lambda_r(\tilde Y_{r-})\,K_r\big(\tilde Y_{r-},\tilde Y_{r-}+d\xi\big).
\]
The following lemma shows that the two models are admissible and have the same observation law.

\begin{lemma}\label{sh:lem:mimic}
Let $\varepsilon:=c_\star n^{-(2-\beta)/2}$ with $c_\star:=R(s_0/2)^{(2-\beta)/2}/(2C_\nu)$.
\begin{enumerate}
\item[(a)] For $n\ge n_0$, $\mathsf M_0$ and $\mathsf M_1$ belong to $\Throu^+(\beta,R,A)$.
\item[(b)] Conditionally on $\cG$, the increments $X^0_{t_i}-X^0_{t_{i-1}}$ are independent with laws $N(\mu_i,V_i+\bar D_i)$, in the notation of Lemma~\ref{lo:lem:cond}. Hence the conditional laws of the observations under $\mathsf M_0$ and $\mathsf M_1$ coincide for every $\omega$.
\end{enumerate}
\end{lemma}

\begin{proof}
(a) \emph{Model $\mathsf M_1$.} It is covered by Lemmas~\ref{lo:lem:adm}(i) and~\ref{lo:lem:R}.

\emph{Model $\mathsf M_0$: volatility.} $c$, $\rho$ and Assumption~2.2 are as for the model $j=0$ of Definition~\ref{lo:def:pair}, by Lemma~\ref{lo:lem:R}.

\emph{Model $\mathsf M_0$: Blumenthal--Getoor budget.} Where $\lambda_r(y)>0$ we have $\abs y\le\sqrt{v_r}$, so every jump has size at most $\sqrt{v_r}(1+Z)$. On $I_i''$ we have $v_r\ge s_0\Delta/2$ and $d_r\le4\varepsilon$. Hence
\[
\BG{\nu^0_r}\le\lambda_r(y)\,v_r^{\beta/2}\E(1+Z)^\beta\le\tfrac{d_r}2\,v_r^{(\beta-2)/2}C_\nu\le2\varepsilon\,C_\nu(s_0\Delta/2)^{(\beta-2)/2}=R .
\]
\emph{Model $\mathsf M_0$: large jumps and drift.} On $I_i$ we have $v_r\le(s_1+2\varepsilon)\Delta\le3\Delta$, so every jump has size at most $(1+Z)\sqrt{3\Delta}$, and $\nu^0_r(\{\abs\xi>1\})\le\bar\lambda_n\Prb\big((1+Z)\sqrt{3\Delta}>1\big)\to0$, because $\nu_+$ has Gaussian tails. In the representation of the main text the drift is $b^0_r=-\int\xi\mathbf 1_{\{\abs\xi>1\}}\nu^0_r(d\xi)$. It tends to zero uniformly for the same reason.

(b) Let $\mathcal H_t:=\cG\vee\sigma(W^\perp_r,p'|_{[0,r]}:r\le t)\vee\mathcal N$. As in Lemma~\ref{lo:lem:cond} (Steps 1--2), $c$, $D$, $d$ and $v$ are $\mathcal H_0$-measurable. The restriction of $\tilde Y$ to $I_i$ is a functional of $\cG$ and of $(W^\perp,p')$ on $I_i$, which is independent of $\mathcal H_{t_{i-1}}$. Given $\mathcal H_{t_{i-1}}$, $\tilde Y$ on $I_i$ is therefore a time-inhomogeneous Markov process started at $0$, with generator
\[
\mathcal L_rf(y)=\frac{(1-\rho^2)c_r}2f''(y)+\mathcal J_rf(y),\qquad \mathcal J_rf(y):=\lambda_r(y)\int\big(f(y')-f(y)\big)K_r(y,dy') .
\]
\emph{The Gaussian flow solves the forward equation.} Let $q_r$ be the $N(0,v_r)$ density. Then $q_r''=\varphi^+_r-\varphi^-_r$ with $\varphi^\mp_r:=(\pm v_r^{-1}\mp y^2v_r^{-2})_+q_r$. Moreover:
\begin{itemize}
\item $\lambda_rq_r=\frac{d_r}2\varphi^-_r$.
\item $\varphi^-_r$ has mass $2\phi(1)/v_r$ and is even.
\item $\varphi^+_r$ restricted to $(\sqrt{v_r},\infty)$ is $\phi(1)/v_r$ times the law of $\sqrt{v_r}Z$.
\item $\int\varphi^-_r(y)w_r(y)\,dy=\frac12\norm{\varphi^-_r}$.
\end{itemize}
Hence $\int\varphi^-_r(y)K_r(y,\cdot)\,dy=\varphi^+_r$, and for bounded $f$,
\[
\int q_r\,\mathcal J_rf=\frac{d_r}2\Big(\int f\varphi^+_r-\int f\varphi^-_r\Big)=\frac{d_r}2\int fq_r'' .
\]
Since $\partial_rq_r=\frac12\dot v_rq_r''$ with $\dot v_r=(1-\rho^2)c_r+d_r$, the family $(q_r)$ solves the forward equation $\frac{d}{dr}\int f_rq_r=\int(\partial_rf_r+\mathcal L_rf_r)q_r$ for $f\in C_b^{1,2}$.

\emph{So does the conditional law.} Given $\mathcal H_{t_{i-1}}$ and $f\in C_b^{1,2}$, the process $f_r(\tilde Y_r)-\int_{t_{i-1}}^r(\partial_qf_q+\mathcal L_qf_q)(\tilde Y_q)\,dq$ is a true martingale by It\^o's formula, because $f$ and its derivatives are bounded and $\lambda\le\bar\lambda_n$. Taking expectations shows that the conditional law $\pi_r$ of $\tilde Y_r$ given $\mathcal H_{t_{i-1}}$ solves the same equation.

\emph{Uniqueness.} Fix $t\in I_i$ and $f\in C_b^\infty$. Let $f_r:=P_{r,t}f$ be the Gaussian smoothing with variance $(1-\rho^2)\int_r^tc$, so that $\partial_rf_r+\frac12(1-\rho^2)c_rf_r''=0$. Since $c$ is continuous and bounded below, $f_r$ is in $C_b^{1,2}$ in $(r,y)$. Then the signed measure $\varsigma_r:=\pi_r-q_r$ satisfies
\[
\int f\,d\varsigma_t=\int_{t_{i-1}}^t\int\mathcal J_rf_r\,d\varsigma_r\,dr .
\]
Since $\norm{\mathcal J_rf_r}_\infty\le2\bar\lambda_n\norm f_\infty$, we get $\norm{\varsigma_t}_{\TV}\le2\bar\lambda_n\int_{t_{i-1}}^t\norm{\varsigma_r}_{\TV}\,dr$, and Gronwall's lemma gives $\varsigma\equiv0$.

\emph{Conclusion.} The conditional law of $X^0_{t_i}-X^0_{t_{i-1}}=\mu_i+\tilde Y_{t_i}$ given $\mathcal H_{t_{i-1}}$ is $N(\mu_i,v_{t_i})=N(\mu_i,V_i+\bar D_i)$, which is $\cG$-measurable. Backward induction over $i$, as in Step~3 of Lemma~\ref{lo:lem:cond}, gives the product form. Lemma~\ref{lo:lem:cond} with $\Lambda=0$ and $j=1$ gives the same conditional law for $\mathsf M_1$.
\end{proof}

\begin{proof}[Proof of Proposition~\ref{sh:prop:nolog}]
By Lemma~\ref{sh:lem:mimic}(b), Lemma~\ref{lo:lem:lecam} applies with $\bar{\mathfrak b}=0$.
\begin{itemize}
\item The targets of $\mathsf M_0$ and $\mathsf M_1$ are those of the models $j=0,1$ of Lemma~\ref{lo:lem:pair}(iv): the jumps of $X^0$ do not contribute to $\qv{X^0,c}$, and $\VoV$ is unchanged.
\item By Lemma~\ref{lo:lem:sep} and Remark~\ref{lo:rem:sepprob}, on an event of probability at least $1-\zeta$, $\VoV_1-\VoV_0\ge4\varpi\eta_\zeta\tau\sqrt{\gamma\varepsilon}$ and $\Lev_1-\Lev_0\ge\bar\rho\varpi\sqrt{(1-\tau)\gamma\varepsilon/2}$, once $\varepsilon\le\gamma/8$ and $\varepsilon\le\gamma\varpi^2\eta_\zeta^2\zeta/576$.
\end{itemize}
Since $\sqrt\varepsilon=c_\star^{1/2}n^{-(2-\beta)/4}$, every estimator has
\[
\max_j\Prb\big(\abs{T_n-F_j}\ge c\,n^{-(2-\beta)/4}\big)\ge(1-\zeta)/2 .
\]
\end{proof}

\begin{remark}[The model $\mathsf M_0$ violates \condS]\label{sh:rem:Sviol}
The model $\mathsf M_1$ is jump-free and satisfies every $(\mathrm S_\kappa)$. The model $\mathsf M_0$ violates \condS\ for every $\kappa>0$, because $d$ switches on at $t_{i-1}+\Delta/2$. Indeed, $\nu^0_r=0$ for every $r\in(t_{i-1},t_{i-1}+\Delta/2]$, since $d_r=0$ there. Let $t\in[t_{i-1}+5\Delta/8,\,t_{i-1}+7\Delta/8]$, so that $0<t-r\le\Delta$, and let $\abs u\asymp(n\log n)^{1/2}$. On the event $E:=\{D_t\ge\varepsilon/2,\ \abs{\tilde Y_{t}}\le\sqrt{v_t}/2\}$ we have $d_t\ge D_t\ge\varepsilon/2$ and $v_t\le3\Delta$, hence $\lambda_t(\tilde Y_t)\ge\frac{d_t}2\cdot\frac3{4v_t}\ge\varepsilon n/16$. Given $\tilde Y_{t-}=y$, a jump moves $\tilde Y$ to $\sqrt{v_t}\,\epsilon Z$, so its size is $\xi=\sqrt{v_t}\,\epsilon Z-y$, with $Z\sim\nu_+$ and $\Prb(\epsilon=1)=w_t(y)$. With $\phi_+$ the characteristic function of $\nu_+$,
\[
\E\cos(u\xi)=\mathrm{Re}\Big\{e^{-iuy}\big(w_t(y)\,\phi_+(u\sqrt{v_t})+(1-w_t(y))\,\overline{\phi_+(u\sqrt{v_t})}\big)\Big\}\le\abs{\phi_+(u\sqrt{v_t})},
\]
so that $-\mathrm{Re}\,\psi_{\nu^0_t}(u)=\lambda_t(y)\,\E[1-\cos(u\xi)]\ge\lambda_t(y)\big(1-\abs{\phi_+(u\sqrt{v_t})}\big)$, uniformly in $y$. Since $v_t\ge s_0\Delta/2$, $\abs u\sqrt{v_t}\to\infty$ uniformly, and since $\nu_+$ has a density, the Riemann--Lebesgue lemma gives $\abs{\phi_+(u\sqrt{v_t})}\le\frac12$ for $n\ge n_0$. Therefore $\abs{\psi_{\nu^0_t}(u)-\psi_{\nu^0_r}(u)}\ge\abs{\mathrm{Re}\,\psi_{\nu^0_t}(u)}\ge\varepsilon n/32$ on $E$. Given $\mathcal H_{t_{i-1}}\supseteq\cG$, $\tilde Y_t\sim N(0,v_t)$ (proof of Lemma~\ref{sh:lem:mimic}(b)), and $D$ is stationary, so $\Prb(E)=\Prb(\tanh N\ge-\frac12)\,\Prb(\abs N\le\frac12)=:p_0=0.271\ldots$ for $N\sim N(0,1)$, which depends neither on $n$ nor on $t$. With $\varepsilon n=c_\star n^{\beta/2}$,
\[
\norm{\psi_{\nu^0_t}(u)-\psi_{\nu^0_r}(u)}_{L^2}\ge\frac{p_0^{1/2}c_\star}{32}\,n^{\beta/2},
\]
while $A\abs u^\beta n^{-\kappa}\asymp n^{\beta/2-\kappa}(\log n)^{\beta/2}$. The ratio tends to infinity for every $\kappa>0$, and $t-r\le2/n$. Since this holds for all $(r,t)$ in a set of positive Lebesgue measure, it holds for every version of $\nu^0$.
\end{remark}

\begin{remark}[Integrated volatility]\label{sh:rem:IV}
\emph{Proof of Corollary~3.9.} Let $A>0$ and put $R:=A/4$, $\beta:=r$ and $\sigma:=\min\{1,(A/3)^{1/2}\}$. We use the construction of Lemma~\ref{sh:lem:mimic} with $\tau=0$, $\rho=0$ and $D\equiv\varepsilon$, so that $c\equiv1$ and $s_0=1$, and the proof of Lemma~\ref{sh:lem:mimic}(b) applies to this choice. Then a Brownian motion with variance $1+\varepsilon$ and a Brownian motion with variance $1$ plus the martingale jumps above have \emph{identical} laws at the sampling times $i/n$, where $\varepsilon\asymp Rn^{-(2-r)/2}$. The second process has $\BG{\nu^0_t}\le R$, and $\nu^0_t(\{|\xi|>1\})\to0$ uniformly, because every jump is at most $(1+Z)\sqrt{3\Delta}$ with $Z\sim\nu_+$. Multiplying both processes by $\sigma$ keeps their observation laws identical. The first becomes a Brownian motion with variance $\sigma^2(1+\varepsilon)$. The second has spot variance $\sigma^2$ and jump compensator $\nu^\sigma_t$, the image of $\nu^0_t$ under $\xi\mapsto\sigma\xi$, with $\int(|\xi|^r\wedge1)\,\nu^\sigma_t(d\xi)\le\sigma^r\BG{\nu^0_t}+\nu^0_t(\{|\xi|>1\})\le R+o(1)$, and its drift $b_t=-\int\xi\mathbf 1_{\{|\xi|>1\}}\nu^\sigma_t(d\xi)$ tends to zero uniformly, because $\nu_+$ has Gaussian tails. Since $\sigma^2\le A/3$, for $n\ge n_0$ both processes satisfy $|b_t|+c_t+\int(|\xi|^r\wedge1)\,\nu_t(d\xi)\le\frac A3(1+\varepsilon)+\frac A4+o(1)\le A$, that is, both lie in $\mathcal S^r_A$. Their integrated volatilities differ by $\sigma^2\varepsilon\asymp n^{-(2-r)/2}$, and Lemma~\ref{lo:lem:lecam} with total variation zero gives the lower rate $n^{-(2-r)/2}$. Since $(n\log n)^{-(2-r)/2}=o(n^{-(2-r)/2})$, no estimator attains the rate~(1.1) with $\beta=r$ uniformly over $\mathcal S^r_A$.
\end{remark}

Under $\condS$ the block average of the two-scale estimator attains the rate~(1.1) for integrated volatility.

\begin{proposition}[Integrated volatility under sampling-scale continuity]\label{sh:prop:IV}
Let $\beta\in(1,2)$, $R>0$, $A>1$, $\kappa>0$ and $0<\chi<\min\{\beta-1,2-\beta,2\kappa\}$, and use Definition~\ref{sh:def:twoscale} with the rough tuning in~\eqref{sh:eq:tuning}. Then $\widehat{\mathrm{IV}}:=h\sum_{j<N}\chat_j$ satisfies
\[
\widehat{\mathrm{IV}}-\int_0^1c_t\,dt=O_\Prb(\epsn)\qquad\text{uniformly over }\Throu(\beta,R,A)\cap\condS .
\]
So the rate $\epsn$ of~(1.1), with its logarithm, is attained for integrated volatility over this class.
\end{proposition}

\begin{proof}
Let $n\ge n_0$. On $\Omega_n$, Lemma~\ref{sh:lem:block}(b) gives $\chat_j=\bar c_j+\bar{\mathfrak b}_j+e_j+R_j$ for all $j<N$, and $h\sum_{j<N}\bar c_j=\int_0^{Nh}c_t\,dt$. Hence, on $\Omega_n$,
\[
\widehat{\mathrm{IV}}-\int_0^1c_t\,dt=-\int_{Nh}^1c_t\,dt+h\sum_{j<N}\bar{\mathfrak b}_j+h\sum_{j<N}e_j+h\sum_{j<N}R_j\mathbf 1_{G_j}.
\]
The first term is at most $Ah$ in absolute value, since $1-Nh<h$ and $c\le A$, and $h\asymp\epsn$. Since $0\le\mathfrak b_p\le4RU^{\beta-2}$ and $Nh\le1$, the second term lies in $[0,4RU^{\beta-2}]=[0,4Ra^{-(2-\beta)/2}\epsn]$. By Lemma~\ref{sh:lem:block}(a), $e_j$ is $\cF_{(j+1)h}$-measurable with $\E[e_j\mid\cF_{jh}]=0$, so the $e_j$ are orthogonal, and $\E e_j^2\le(\E e_j^4)^{1/2}\le C\sigma_h^2$. Hence $\E(h\sum_je_j)^2\le Ch^2N\sigma_h^2\le Ch\sigma_h^2=Cn^{\chi-1}x^{-2}$, and $n^{\chi-1}=\epsn^2(\log n)^{2-\beta}n^{-\delta}\le\epsn^2$ for $n\ge n_0$, with $\delta=\beta-1-\chi>0$. By Lemma~\ref{sh:lem:block}(b), $\E\abs{h\sum_jR_j\mathbf 1_{G_j}}\le hN\max_j\norm{R_j\mathbf 1_{G_j}}_{L^2}\le C\epsn$. Finally $\Prb(\Omega_n^c)\le n^{-1}$ by Lemma~\ref{sh:lem:block}(d), which completes the proof.
\end{proof}

\section{Quadratic-variation capacity and intermediate time regularity}\label{sup:conj}

This section proves the two capacity lemmas used in Section~4, and states the conjecture for intermediate time regularity of Section~6.

\subsection{The capacity lemmas}\label{sup:sec:capacity}

The first lemma is the energy inequality, together with a mean-reverting process that attains its order.

\begin{lemma}[Energy inequality]\label{lem:energy}
Let $\eta,\delta>0$, and let $D=D_0+\int a^D\,dr+\int\sigma^D\,d\widetilde B$ be a continuous It\^o process with values in $[0,\eta]$, $|a^D|\le\delta$ and bounded $\sigma^D$. Then $\E\qv D_1\le\eta^2/4+\eta\delta$. Conversely, if $Y$ is the stationary solution of $dY=-\theta Y\,dt+(2\theta)^{1/2}d\widetilde B$ with $\theta=\delta/\eta$, then $D=\frac\eta2(1+\tanh Y)$ takes values in $[0,\eta]$, has drift at most $0.61\,\delta$ and volatility at most $(\eta\delta/2)^{1/2}$, and $\E\qv D_1\ge0.23\,\eta\delta$.
\end{lemma}

\begin{proof}
With $\bar m=\eta/2$, It\^o's formula gives $\qv D_1=(D_1-\bar m)^2-(D_0-\bar m)^2-2\int(D-\bar m)a^D\,dr-2\int(D-\bar m)\sigma^D\,d\widetilde B$; take expectations. For the converse, $dD=\frac\eta2\theta\operatorname{sech}^2Y(-Y-2\tanh Y)\,dt+\frac\eta2(2\theta)^{1/2}\operatorname{sech}^2Y\,d\widetilde B$, $\sup_y\operatorname{sech}^2y\,|y+2\tanh y|<1.212$, and $\E\operatorname{sech}^4Z=0.464\ldots$ for $Z\sim N(0,1)$.
\end{proof}

By Kunita--Watanabe, Lemma~\ref{lem:energy} gives $\E|\qv{c,D}_1|\le A(\eta^2/4+\eta\delta)^{1/2}$. As in Section~4, for $\eta,\delta>0$ and $V\in(0,\infty]$ the capacity $\Lambda(\eta,\delta,V)$ is the supremum of $\E|\qv{c,D}_1|$ over pairs of continuous It\^o processes driven by a common Brownian motion, with the volatility of $c$ bounded by $A$, and $D\in[0,\eta]$ with drift at most $\delta$ and volatility at most $V$. The second lemma bounds the capacity from both sides.

\begin{lemma}\label{lem:capacity}
For $A\ge1$,
\[
 0.42\min\{(\eta\delta)^{1/2},V\}\le\Lambda(\eta,\delta,V)\le A\min\{(\eta^2/4+\eta\delta)^{1/2},V\}.
\]
\end{lemma}

\begin{proof}
The upper bound is Lemma~\ref{lem:energy}, $\qv D_1\le V^2$ and Kunita--Watanabe. For the lower bound take $c=\widetilde B$ and $D$ as in Lemma~\ref{lem:energy} with $\delta$ replaced by $\min\{\delta,2V^2/\eta\}$, and use $\E\operatorname{sech}^2Z=0.6057\ldots$
\end{proof}

\subsection{A conjecture for intermediate time regularity}\label{sup:sec:conj}

The capacity calculation of Section~4 predicts the following rates for compensators of intermediate time regularity.

\begin{conjecture}[Intermediate time regularity]\label{conj:besov}
Let $\beta\in[0,2)$, $\beta'\in[0,2]$, $\vartheta\in[0,1/2]$, $\epsn'=\epsn(\beta')$, and let $\Theta_{\rm B}(\beta,\beta',\vartheta)$ be the subclass of $\Throu(\beta,R,A)$ with
\[
 \sup_{0<\tau\le1}\tau^{-\vartheta}\Bigl(\int_0^{1-\tau}\E\norm{\nu_{t+\tau}-\nu_t}_{\beta'}^2\,dt\Bigr)^{1/2}\le A,
\]
(for $\beta'\ge\beta$ and $A\ge2R$ this holds on all of $\Throu(\beta,R,A)$ when $\vartheta=0$, since $\norm\cdot_{\beta'}\le\BG\cdot$; for $\beta'<\beta$ it restricts $\Throu$ already at $\vartheta=0$), and $\Theta_{\rm I}(\beta,\beta')$ the class $\Threg(\beta,R,A)$ with $\norm\cdot_{\beta'}$ in place of $\BG\cdot$ in the coefficient bounds. For $\VoV$ (under \condR) and $\Lev$, up to logarithmic factors:
\begin{enumerate}
\item[(a)] over $\Theta_{\rm B}(\beta,\beta',\vartheta)$ the minimax rate is $n^{-1/4}\vee\min\{\epsn^{1/2},(\epsn')^{1/(2(1-\vartheta))}\}$; $n^{-1/4}$ is attainable if and only if $\beta\le1$ or $\beta'\le1+\vartheta$, and on the diagonal $\beta'=\beta$ the critical index is $1+\vartheta$;
\item[(b)] over $\Theta_{\rm I}(\beta,\beta')$ the minimax rate is $n^{-1/4}\vee\min\{(\epsn\epsn')^{1/2},\epsn'\}$, and $n^{-1/4}$ is attainable if and only if $\beta'+\min\{\beta,\beta'\}\le3$.
\end{enumerate}
\end{conjecture}

The rates of both parts agree, up to logarithmic factors, with the proved rates at their endpoints ($\vartheta=0$ with $\beta'\ge\beta$, or $\beta'=2$, gives Theorem~3.3, $\beta'\le1$ gives $n^{-1/4}$, and $\beta'=\beta$ in (b) gives Theorem~3.5). The rates are $n^{-1/4}\vee\Lambda$ at the constraints that the Besov and It\^o conditions place on $D=\frac\eta2(1+\tanh Y)$. We examined the internal consistency of the conjecture in two ways, by explicit error bounds and by pathwise simulation of the extremal perturbations.

\paragraph*{Explicit error bounds} We evaluated the error bound of the block estimator of Section~4 with explicit constants and minimised it over the block length and the frequency. For the lower bound we maximised the change of $\VoV$ over the family $D=\frac\eta2(1+\tanh Y)$, with the explicit Jacod--Rei\ss\ measure $m_U$ and with all constraints of the class evaluated exactly. Both computations cover $n$ between $10^4$ and $10^{40}$. In twelve cases covering both parts of the conjecture, the fitted upper- and lower-bound exponents agree with the conjectured ones to within $0.005$, and their ratio stabilises in $n$.

\paragraph*{Pathwise simulation} We simulated the extremal perturbations pathwise for $\epsn$ between $10^{-3}$ and $10^{-1}$. The fitted exponents of the change of $\VoV$ in $\epsn$ are $0.677$, $0.847$ and $0.736$, against the predicted $2/3$ for $\vartheta=1/4$, $5/6$ for $\vartheta=0.4$ and $3/4$ for the It\^o class with $\epsn'=\epsn^{1/2}$, while the constraint ratios of the class stay flat. By contrast, the perturbation of Theorem~3.3 violates the Besov constraint by a factor growing like $\epsn^{-\vartheta}$.

\begin{figure}[tbp]
\centering
\includegraphics[width=\textwidth]{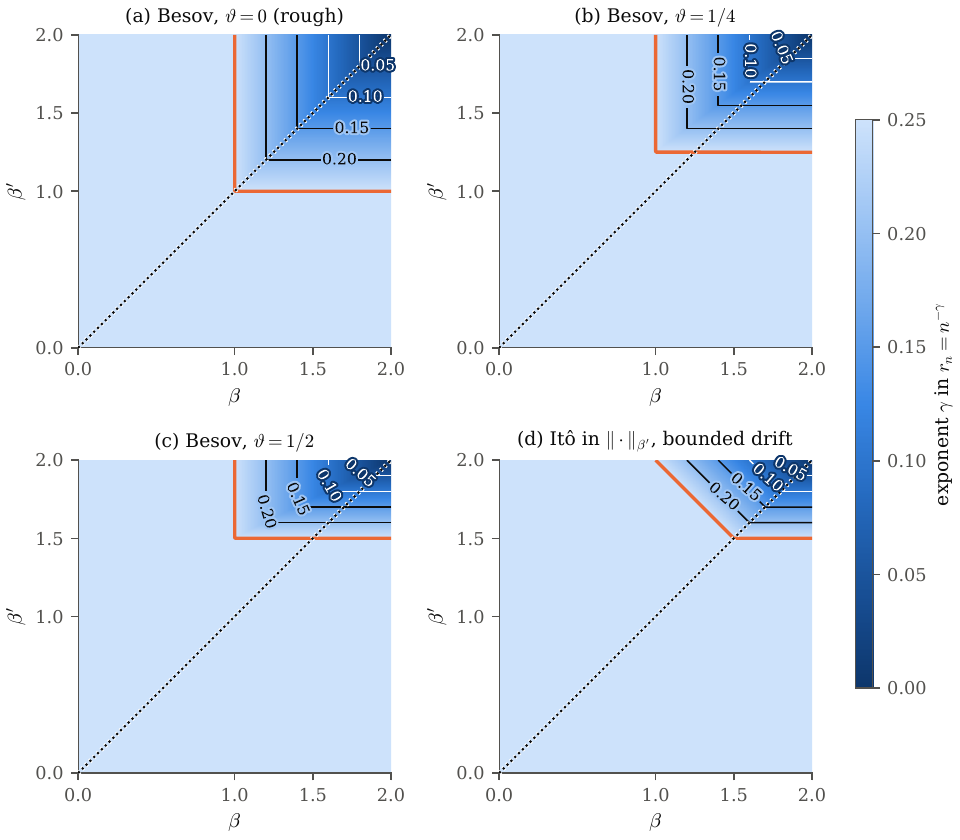}
\caption{Conjectured rate exponents $\gamma$, $r_n=n^{-\gamma}$ up to logarithmic factors (Conjecture~\ref{conj:besov}), as functions of the Blumenthal--Getoor index $\beta$ of $\nu_t$ (horizontal axis) and the index $\beta'$ of the norm that measures its time variation (vertical axis). Panels (a)--(c) show Besov time regularity $\vartheta=0,1/4,1/2$, and panel (d) shows the It\^o class with bounded drift. The lightest shade is $\gamma=1/4$, that is, the rate $n^{-1/4}$, and darker shades are smaller exponents. Thin labelled contours are drawn at $\gamma=0.05,0.10,0.15,0.20$, the orange line bounds the region where $n^{-1/4}$ is attainable, and the dotted line is the diagonal $\beta'=\beta$. On the diagonal, panel (a) is Theorem~3.3 up to a logarithmic factor, and panel (d) is Theorem~3.5.}
\label{sup:fig:phase}
\end{figure}

Figure~\ref{sup:fig:phase} shows the phase diagram of Conjecture~\ref{conj:besov}.

\begin{remark}[It\^o regularity is not H\"older-$1/2$ regularity]\label{rem:ito-holder}
On the diagonal, the classes $\Theta_{\rm B}(\beta,\beta,1/2)$ and $\Theta_{\rm I}(\beta,\beta)$ have the same rate, but off the diagonal they differ. The capacity of the H\"older-$1/2$ class $\Theta_{\rm B}(\beta,\beta',1/2)$, which bounds the increments of $\nu_t$ but not its drift, predicts the rate $n^{-1/4}\vee\min\{\epsn^{1/2},\epsn'\}$. With bounded drift, Lemma~\ref{lem:energy} applied to $D$, whose drift is at most of order $\epsn'$, gives the smaller capacity $(\epsn\,\epsn')^{1/2}$ whenever $\beta<\beta'<2$. What matters is therefore not only the modulus of continuity of $\nu_t$ but also how fast it can mean-revert. If $\nu_t$ is It\^o in $\BG\cdot$ with drift bounded by $\theta_\nu$, the same calculation gives the candidate rate $n^{-1/4}\vee\epsn\theta_\nu^{1/2}$ for $1\le\theta_\nu\le\epsn^{-1}$, which interpolates between Theorem~3.5 ($\theta_\nu\asymp1$) and Theorem~3.3 ($\theta_\nu\asymp\epsn^{-1}$). An $L^2$-H\"older condition on $t\mapsto\nu_t$ in a norm $\norm{\cdot}_{\beta'}$ cannot distinguish these cases.
\end{remark}

\clearpage
\section{Additional simulation results}\label{sup:sim}

This section complements Section~5. We describe how the design relates to the classes of Definition~2.1, the estimation of the jump index, the tuning constants, the edge compensation and the standard errors, and we explain the predicted slopes in Table~\ref{sim:tab:rough}, which gives the moving-compensator results in full.

\begin{table}[!ht]
\caption{Moving compensator ($\theta=\sqrt n/4$): relative $\mathrm{RMSE}$ ($\mathrm{RMSE}$ divided by $|\E F|$) of the edge-compensated estimators of Definition~3.1, the fitted slope of $\log\mathrm{RMSE}$ in $\log n$ over $n=2^{12},\dots,2^{22}$ (standard error), and the predicted asymptotic slope. Standard: $h=4n^{-1/2}$. Long, $\hat\beta$: $h=\max\{4n^{-1/2},0.5\,n^{-(2-\hat\beta)/2}\}$ with $\hat\beta$ estimated on each path and at least four blocks. Jump-free: the same estimator and window applied to the jump-free path of the same replication. There are $400$ replications per cell ($200$ for $n\ge2^{21}$). The predicted slopes are explained in Section~\ref{sup:sim}.}\label{sim:tab:rough}
\centering\footnotesize
\setlength{\tabcolsep}{3.2pt}
\begin{tabular}{@{}lllcccccccc@{}}
\toprule
 & $\beta$ & estimator & $2^{12}$ & $2^{14}$ & $2^{16}$ & $2^{18}$ & $2^{20}$ & $2^{22}$ & slope & predicted\\
\midrule
$\VoV$ & $1.5$ & standard & 1.44 & 0.98 & 0.82 & 0.66 & 0.61 & 0.58 & $-0.114$ (0.014) & $0$\\
 &  & long, $\hat\beta$ & 1.17 & 0.71 & 0.65 & 0.51 & 0.30 & 0.22 & $-0.217$ (0.016) & ${-}0.125$\\
 &  & standard, jump-free & 0.88 & 0.61 & 0.41 & 0.27 & 0.20 & 0.16 & $-0.270$ (0.011) & ${-}0.25$\\
 &  & long, $\hat\beta$, jump-free & 0.81 & 0.59 & 0.51 & 0.39 & 0.26 & 0.20 & $-0.198$ (0.009) & ${-}0.125$\\
\midrule
 & $1.75$ & standard & 2.91 & 2.99 & 3.34 & 4.33 & 5.50 & 7.16 & $+0.173$ (0.007) & ${+}0.25$\\
 &  & long, $\hat\beta$ & 2.00 & 1.47 & 1.08 & 0.72 & 0.59 & 0.46 & $-0.219$ (0.012) & ${-}0.0625$\\
 &  & standard, jump-free & 0.96 & 0.59 & 0.43 & 0.31 & 0.20 & 0.15 & $-0.253$ (0.010) & ${-}0.25$\\
 &  & long, $\hat\beta$, jump-free & 0.72 & 0.62 & 0.58 & 0.55 & 0.56 & 0.47 & $-0.051$ (0.006) & ${-}0.0625$\\
\midrule[0.8pt]
$\Lev$ & $1.5$ & standard & 0.89 & 0.62 & 0.45 & 0.33 & 0.26 & 0.22 & $-0.209$ (0.010) & $0$\\
 &  & long, $\hat\beta$ & 1.08 & 0.81 & 0.70 & 0.60 & 0.44 & 0.32 & $-0.160$ (0.009) & ${-}0.125$\\
 &  & standard, jump-free & 0.71 & 0.46 & 0.33 & 0.24 & 0.17 & 0.12 & $-0.266$ (0.008) & ${-}0.25$\\
 &  & long, $\hat\beta$, jump-free & 0.91 & 0.71 & 0.66 & 0.51 & 0.39 & 0.28 & $-0.156$ (0.009) & ${-}0.125$\\
\midrule
 & $1.75$ & standard & 1.29 & 0.96 & 0.81 & 0.86 & 0.99 & 1.16 & $+0.030$ (0.019) & ${+}0.125$\\
 &  & long, $\hat\beta$ & 1.43 & 1.19 & 1.11 & 0.99 & 0.90 & 0.81 & $-0.063$ (0.008) & ${-}0.0625$\\
 &  & standard, jump-free & 0.64 & 0.46 & 0.33 & 0.25 & 0.17 & 0.12 & $-0.241$ (0.006) & ${-}0.25$\\
 &  & long, $\hat\beta$, jump-free & 0.92 & 0.88 & 0.89 & 0.80 & 0.83 & 0.73 & $-0.023$ (0.007) & ${-}0.0625$\\
\bottomrule
\end{tabular}
\end{table}

\paragraph*{Design and the parameter classes} The jump increments use the intensity at the start of each sampling interval, so that the simulated compensator is $\lambda_{t_{i-1}}F_\beta$ on $[t_{i-1},t_i)$ and, before clipping, each $\Delta_iJ$ is an exact increment of the pure-jump process with this compensator. The clipping at $\pm0.2$ acts on the increments, not on individual jumps. By the tail of the stable law, the expected number of clipped increments per path is $\E[\lambda]\,C_\beta\,0.2^{-\beta}(1+o(1))$ with $C_\beta=\frac2\pi\Gamma(\beta)\sin(\pi\beta/2)$, independently of $n$, which gives $2.0$, $2.2$ and $1.9$ for $\beta=1.25$, $1.5$ and $1.75$. Clipping changes the characteristic function of one increment by at most $2\Prb(|\Delta_iJ|>0.2)=O(\Delta)$, which is negligible relative to the order $\Delta^{1-\beta/2}$ of the spot bias at a fixed frequency. Two features of the design lie outside the constants of Definition~2.1. First, the stable measure has $\BG{F_\beta}=\infty$. Since $\norm{F_\beta}_{\beta'}=2C/(\beta'-\beta)+2C/\beta$ for $\beta'>\beta$ if $F_\beta(dz)=C|z|^{-1-\beta}dz$, we have $\lambda_tF_\beta\in\Throu(\beta',R',A)$ with $R'\asymp(\beta'-\beta)^{-1}$, and by Remark~\ref{up:rem:bias} its jump bias at a fixed frequency has the exact order $n^{-(2-\beta)/2}$, which is the bias level of $\Throu(\beta,R,A)$. Second, the Heston variance, simulated by a reflected Euler scheme from its stationary law, is not confined to a fixed interval. In $4000$ simulated paths of the same scheme none exceeds $5$ and about $2\%$ dip below $1/5$, while the drift $4(1-c)$ exceeds $A=5$ in absolute value on the paths on which $c$ exceeds $2.25$, about $7\%$ of them. Here $A=5$ is a tuning constant of the estimator, which enters only through the floor $\underline\varphi_x$.

\paragraph*{Estimation of $\beta$} The index $\beta$ in the long window is estimated on each path by the threshold-count ratio of \cite{aitsahalia2009estimating}, truncated to $[1,1.95]$, with thresholds $\alpha\hat\sigma\Delta^{0.4}$ for $\alpha\in\{2,4\}$ and with $\hat\sigma^2$ the bipower variation. At $\beta=1.75$ the upper truncation point is attained on $61\%$, $34\%$, $7.5\%$ and none of the paths at $n=2^{12}$, $2^{16}$, $2^{20}$ and $2^{22}$, and the standard deviation of $\hat\beta$ falls from $0.30$ at $n=2^{12}$ to $0.06$ at $n=2^{22}$. The window ratio $h(\hat\beta)/h(\beta)=\exp\{(\hat\beta-\beta)\log n/2\}$ tends to $1$ in probability when $(\hat\beta-\beta)\log n\to0$ in probability, and this holds for a fixed model of the simulated form, that is, the model of Remark~3 of \cite{aitsahalia2009estimating} with a symmetric stable driver and no second jump component. Indeed, Theorem~1 of \cite{aitsahalia2009estimating} with truncation exponent $\varpi_{\rm tr}=0.4$ gives tightness of $n^{\chi'}(\hat\beta-\beta)$ for every $\chi'<\chi=\frac{1-\varpi_{\rm tr}\beta}3\wedge\frac{1-2\varpi_{\rm tr}}2\wedge\frac{\varpi_{\rm tr}\beta}2$, and $\chi=0.1$ for $\beta=1.25$, $1.5$ and $1.75$. Hence $(\hat\beta-\beta)\log n\to0$ and $h(\hat\beta)/h(\beta)\to1$ in probability. The moving and budget scenarios depend on $n$, and for them we report the behaviour of $\hat\beta$ directly. In the moving-compensator scenario the standard deviation of $(\hat\beta-\beta)\log n$ decreases from $2.5$ to $0.9$ between $n=2^{12}$ and $n=2^{22}$ for $\beta=1.75$, and from about $3$ for $n\le2^{15}$ to $1.2$ at $n=2^{22}$ for $\beta=1.5$.

\paragraph*{Constants, edge blocks and standard errors} The constant $4$ in the standard window $k=4\sqrt n$ was tuned on the jump-free model. The long window uses the constant $0.5$, and the constants $0.25$ and $1$ give the same qualitative picture. The edge blocks that Definition~3.1 omits are compensated by the factors $((N-1)h)^{-1}$ and $((N-2)h)^{-1}$, which leaves the rates unchanged, and all reported numbers use these compensated estimators. With the minimum of four blocks the factors are $4/3$ and $2$. Without them, at $n=2^{22}$ and $\beta=1.75$, the relative $\mathrm{RMSE}$ of the long window is $0.51$ instead of $0.46$ for $\VoV$ and $0.73$ instead of $0.81$ for $\Lev$. In the simulations $S_j$ is the unbiased empirical variance of the $k/2$ cosines, that is, $S_j$ of Definition~\ref{up:def:spot} multiplied by $(k/2)/(k/2-1)\le1.008$. With the normalisation of Definition~\ref{up:def:spot} the reported relative $\mathrm{RMSE}$ changes by at most $0.014$, and the leverage estimator is unchanged. Standard errors of the $\mathrm{RMSE}$ are obtained by the delta method. Slopes are weighted least-squares fits of $\log\mathrm{RMSE}$ on $\log n$, and paired-bias exponents are weighted least-squares fits of $\log(n^{1/4}|\text{paired bias}|)$ on $\log n$ over the $n$ at which the paired bias exceeds two standard errors. The standard errors of the slopes are inflated by the residual dispersion when it exceeds one. For the exponents we report the larger of the inflated weighted-least-squares standard error and a bootstrap standard error over replications, multiplied by $1.35$, a factor that calibrates them to the variability of the exponents between the reported run and an independent run with other seeds. With these standard errors the ten exponents and nineteen slopes of the independent run agree with the reported ones to within $2.5$ and $2.0$ standard errors, respectively.

\paragraph*{Predicted slopes in Table~\ref{sim:tab:rough}} By the discussion after Proposition~3.4, the $\mathrm{RMSE}$ of the standard $\VoV$ window has the predicted log-log slope $\max\{-1/4,-(3-2\beta)/4,-(3-2\beta)/2\}$, which is $1/4$ at $\beta=7/4$. The leverage estimator is linear in the $\chat_j$ and has only the cross term, so that the predicted slope of the standard $\Lev$ window is $\max\{-1/4,-(3-2\beta)/4\}$. For the long window the predicted slope is at most $\max\{-1/4,-(2-\beta)/4\}$, the slope of its discretisation error $\sqrt h\asymp n^{-(2-\beta)/4}$. On the jump-free path it is $-1/4$ for the standard window and the asymptotic slope $-(2-\beta)/4$ of $\sqrt h$ for the long window. Over the simulated range, the four-block constraint and the downward drift of $\hat\beta$ at $\beta=1.5$, whose mean is $1.63$ at $n=2^{12}$ and $1.52$ at $n=2^{22}$, give the realised $\sqrt h$ the slopes $-0.170$ for $\beta=1.5$ and $-0.033$ for $\beta=1.75$. Where the jump bias does not decay, the noise term still decays over the simulated range, so that the fitted slopes are steeper than predicted. Over $n=2^{16},\dots,2^{22}$ the slopes of the standard window are $-0.070$ $(0.010)$ for $\VoV$ at $\beta=1.5$ and $+0.093$ $(0.012)$ for $\Lev$ at $\beta=1.75$, against the predicted $0$ and $+0.125$.

\paragraph*{Further results for the moving compensator} For $\beta=1.75$ the slope $+0.173$ $(0.007)$ of the standard $\VoV$ window lies between the slope $1/8$ of the cross term and the slope $1/4$ of the squared term, which takes over within the simulated range: in the fit $a\,n^{3/8}+b\,n^{1/2}$ of Section~5 the two terms are equal at $n=2^{18.9}$. At $n=2^{22}$ its paired bias is $7.1$ times $\VoV$, against $0.05$ times $\VoV$ for the long window.

\paragraph*{Weight aliasing without condition \condR} Remark~\ref{up:rem:R}(i) describes how a predictable $q$ can bias the fixed-grid estimator. In the model $c=1+0.4\tanh Z$, $dZ_t=-5Z_t\,dt+v_t\,dB_t$ with $v_t=3$ where $W>1$ and $v_t=0.3$ elsewhere, so that $q_t=0.16\,v_t^2\sech^4Z_t$ and the model lies in $\Thz(A)$ for $A\ge2.3$, the oracle fixed-grid bias over $200$ replications is $0.071$ at $n=4096$ and $0.081$ at $n=16384$ ($h=n^{-1/2}$), and averaging over $8$ grid shifts brings it to the level of a non-adversarial control, in line with Proposition~\ref{up:prop:shift}.